\documentclass[a4paper,twoside,11pt]{article}
\usepackage[T1]{fontenc}
\usepackage[leqno]{amsmath}
\usepackage{lmodern,amssymb,amsthm,mathtools,mathrsfs}
\usepackage[hmargin=23mm,vmargin=22.5mm,headheight=14pt,headsep=15pt]{geometry}
\usepackage{microtype,enumitem,needspace}
\usepackage[hidelinks,bookmarksnumbered=true,bookmarksopen=true,
  bookmarksopenlevel=1,bookmarksdepth=3,linktoc=all]{hyperref}
\allowdisplaybreaks[2]
\setlist[enumerate,1]{label=\textup{(\roman*)},ref=\textup{(\roman*)},
  leftmargin=2.1em,itemsep=2pt,topsep=4pt,parsep=0pt}
\makeatletter
\renewcommand{\@seccntformat}[1]{\csname the#1\endcsname.\enspace}
\renewcommand{\section}{\@startsection{section}{1}{\z@}%
  {-3.3ex plus -.8ex minus -.3ex}{1.6ex plus .3ex}%
  {\normalfont\large\bfseries\raggedright}}
\renewcommand{\subsection}{\@startsection{subsection}{2}{\z@}%
  {-2.8ex plus -.7ex minus -.3ex}{1.1ex plus .2ex}%
  {\normalfont\normalsize\bfseries\raggedright}}
\renewcommand{\subsubsection}{\@startsection{subsubsection}{3}{\z@}%
  {-2.2ex plus -.6ex minus -.2ex}{.7ex plus .2ex}%
  {\normalfont\normalsize\itshape\raggedright}}
\renewcommand{\l@section}[2]{\ifnum\c@tocdepth>\z@
  \addpenalty{-250}\addvspace{.9em plus .1em}%
  {\bfseries\@dottedtocline{1}{0em}{1.8em}{#1}{#2}}\nobreak
  \fi}
\renewcommand{\l@subsection}{\@dottedtocline{2}{1.8em}{3em}}
\renewcommand{\l@subsubsection}[2]{%
  \begingroup
  \fontsize{9}{11}\selectfont\itshape
  \@dottedtocline{3}{4.8em}{3.65em}{#1}{#2}%
  \endgroup}
\renewcommand{\@pnumwidth}{2.4em}
\renewcommand{\@tocrmarg}{3.2em}
\renewcommand{\@dotsep}{4}
\renewcommand{\tableofcontents}{%
  \par\addvspace{1em}\pdfbookmark[1]{Contents}{contents}%
  \centerline{\normalfont\scshape Contents}\nobreak\smallskip
  \begingroup\small
    \setlength{\baselineskip}{15.5pt}%
    \@starttoc{toc}%
  \endgroup}
\newcommand{\runningauthor}{PHAM HOANG HIEP}
\def\ps@paper{%
  \let\@oddfoot\@empty\let\@evenfoot\@empty
  \def\@evenhead{\normalfont\small\rlap{\thepage}\hfil
    \runningauthor\hfil}%
  \def\@oddhead{\normalfont\small\hfil
    \textsc{\leftmark}\hfil\llap{\thepage}}%
  \def\sectionmark##1{\markboth{\thesection.\enspace ##1}{}}%
  \def\subsectionmark##1{}}
\renewcommand{\maketitle}{%
  \thispagestyle{plain}\markboth{Contents}{}%
  \begingroup\centering
  {\large\bfseries\MakeUppercase{\@title}\par}\medskip
  {\normalfont\normalsize\@author\par}%
  \endgroup\par\medskip}
\renewenvironment{abstract}
  {\par\begingroup\small\centerline{\normalfont\scshape Abstract}\nobreak
   \smallskip\noindent\ignorespaces}
  {\par\endgroup\medskip}
\makeatother

\newtheoremstyle{result}{7pt plus 2pt minus 2pt}{6pt plus 2pt minus 2pt}
  {\itshape}{}{\bfseries}{.\enspace\textnormal{\textemdash}}{.45em}{}
\newtheoremstyle{statement}{7pt plus 2pt minus 2pt}{6pt plus 2pt minus 2pt}
  {\normalfont}{}{\bfseries}{.\enspace\textnormal{\textemdash}}{.45em}{}
\theoremstyle{result}
\newtheorem{mainresult}{Theorem}

\newtheorem{theorem}{Theorem}[section]
\newtheorem{lemma}[theorem]{Lemma}
\newtheorem{proposition}[theorem]{Proposition}
\newtheorem{corollary}[theorem]{Corollary}
\theoremstyle{statement}
\newtheorem{definition}[theorem]{Definition}

\newtheorem{example}[theorem]{Example}
\numberwithin{equation}{section}

\newcommand{\C}{\mathbb C}

\newcommand{\Q}{\mathbb Q}
\newcommand{\m}{\mathfrak m}
\newcommand{\OO}{\mathcal O}
\newcommand{\cl}[1]{\overline{#1}}
\newcommand{\Bih}{\operatorname{Bih}}
\newcommand{\Aut}{\operatorname{Aut}}
\newcommand{\Gr}{\operatorname{Gr}}
\newcommand{\ord}{\operatorname{ord}}
\newcommand{\PSH}{\operatorname{PSH}}

\hypersetup{pdftitle={Monge\textendash Amp\`ere invariants and the classification of plurisubharmonic singularities},
  pdfauthor={Pham Hoang Hiep},pdfsubject={Classification by radial and jet Monge--Ampere masses}}
\title{Monge--Amp\`ere invariants and the classification of\\
       plurisubharmonic singularities}
\author{PHAM HOANG HIEP}
\date{}
\AtBeginDocument{%
  \setlength{\abovedisplayskip}{8.75pt plus 2pt minus 4pt}%
  \setlength{\belowdisplayskip}{\abovedisplayskip}}
\begin{document}
\pagestyle{paper}
\maketitle

\begin{abstract}
To each plurisubharmonic germ $u$ at $0\in\C^n$ we associate two countable systems $\mathscr M(u)$ and $\mathscr L(u)$ of Monge--Amp\`{e}re and Lelong invariants, respectively. We prove that, for two germs $u,v$ in the Lelong closure of analytic singularities, the conditions $\mathscr M(u)=\mathscr M(v)$, $\mathscr L(u)=\mathscr L(v)$ and $\rho(u,v)=0$ are equivalent, where $\rho$ is the Lelong orbit pseudodistance. For an arbitrary plurisubharmonic germ $u$, $\mathscr L(u)$ determines the multiplier ideals of $u$ at any finite set of positive levels up to a common biholomorphic change of coordinates. For each $a>0$, the set of indices $(\ell,k,j)$ such that $\nu^{(\ell,k,j)}(u)\geq a$ determines the reduced germ of the Siu set $\{\nu(u,\cdot)\geq a\}$ up to biholomorphism. As applications, we obtain two classifications of complex space germs, including nonreduced germs. Finally, for $n\geq2$, we establish an orthogonal decomposition of the local Cegrell class into the closure of logarithmically bounded germs and the class of germs with zero Lelong number, modulo the residual mass pseudodistance. We give a representation of additive functionals on this class which are monotone with respect to singularities in terms of mixed Monge--Amp\`{e}re masses at the origin and establish a duality formula for the Lelong comparison cost.
\end{abstract}

{\small
\par}

\tableofcontents
\clearpage

\section{Introduction and main results}\label{sec:introduction}

Let $n\geq1$. We use the normalization \[ d^c=\frac{i}{2\pi}(\bar\partial-\partial),\qquad dd^c=\frac{i}{\pi}\partial\bar\partial. \] We put $g(z)=\log\|z\|$, where $\|\cdot\|$ is the Euclidean norm. Then $(dd^c g)^n=\delta_0$.

Let $u$ be a plurisubharmonic (psh) germ at $0\in\C^n$. We associate to $u$ a countable system $\mathscr M(u)$ of Monge--Amp\`ere invariants. In Theorem~\ref{intro:A} we prove that
\[
\mathscr M(u)=\mathscr M(v)
\quad\Longleftrightarrow\quad
\rho(u,v)=0
\]
for all $u,v\in\mathcal B_n$, where $\mathcal B_n$ is the Lelong closure of analytic singularities and $\rho$ is the Lelong orbit pseudodistance. The system $\mathscr L(u)$ of jet Lelong invariants gives the same classification on $\mathcal B_n$. More generally, let $u,v$ be arbitrary psh germs. We prove in Theorem~\ref{intro:B} that $\mathscr L(u)=\mathscr L(v)$ if and only if for each finite subset $T$ of $(0,\infty)$ there is a biholomorphism $F$ at $0$ such that
\[
 \mathcal J(tu)=F^*\mathcal J(tv)\qquad(t\in T).
\]
Here $F$ may depend on $T$.

At a fixed positive level $a$, we recover the reduced germ of the Siu set $E_a(u)$ from the Lelong saturation sets at this level (Theorem~\ref{thm:siu-saturation}). We apply both systems to the classification of complex space germs, including nonreduced germs (see Corollaries~\ref{intro:corA} and~\ref{intro:nonred}). For $n\geq2$, we establish in Theorem~\ref{intro:C} an orthogonal decomposition of the local Cegrell class into the closure of logarithmically bounded germs and the class of germs with zero Lelong number, modulo the residual mass pseudodistance. In Theorem~\ref{intro:D} we represent additive functionals on the local Cegrell class which are monotone with respect to singularities in terms of mixed Monge--Amp\`ere masses at the origin. In Theorem~\ref{intro:E} we establish a duality formula for the Lelong comparison cost.

\subsection{Plurisubharmonic germs}\label{intro:jet}
\leavevmode\phantomsection\label{not:Germ}For a domain $\Omega\subset\C^n$, let $\PSH(\Omega)$ and $\PSH(\C^n,0)$ denote the psh functions on $\Omega$ and the psh germs at $0$, respectively, excluding the constant $-\infty$ in both cases. For $u,v\in\PSH(\C^n,0)$ we write $u\leq v+O(1)$ if $u\leq v+c$ near $0$ for some constant $c$, and $u\simeq v$ if $u\leq v+O(1)$ and $v\leq u+O(1)$. The Lelong number of $u$ at $0$ is
\[
 \nu(u,0)=\max\{a\geq0:u\leq ag+O(1)\}.
\]

\begin{definition}\label{def:rho}
\leavevmode\phantomsection\label{not:bigF}Let $\Bih(\C^n,0)$ denote the group of germs of biholomorphisms of $(\C^n,0)$ onto itself. For $u,v\in\PSH(\C^n,0)$, we call a nonpositive psh function $h$ defined in a neighborhood of $0$ a \emph{common correction} for $u$ and $v$ if
\[
 u+h\leq v,\qquad v+h\leq u.
\]
\leavevmode\phantomsection\label{not:comparison}We define the \emph{Lelong comparison pseudodistance} $\delta$ and the \emph{Lelong orbit pseudodistance} $\rho$ by
\[
 \delta(u,v)=\inf_h\nu(h,0),\qquad
 \rho(u,v)=\inf_{F\in\Bih(\C^n,0)}\delta(u,v\circ F),
\]
where $h$ runs over all common corrections for $u$ and $v$.
\end{definition}

\begin{definition}\label{def:Z0}
\leavevmode\phantomsection\label{not:zero}Let $\varphi,\psi\in\PSH(\C^n,0)$. We say that $\varphi$ and $\psi$ are $Z_0$-equivalent and write $\varphi\sim_{Z_0}\psi$ if there exist $F\in\Bih(\C^n,0)$ and a nonpositive psh germ $h$ such that $\nu(h,0)=0$ and
\begin{equation}\label{eq:Z0}
 \psi\circ F+h\leq\varphi,\qquad \varphi+h\leq\psi\circ F.
\end{equation}
\end{definition}

Thus, for arbitrary psh germs,
\[
 \varphi\simeq\psi\circ F\text{ for some }F\in\Bih(\C^n,0)
 \quad\Longrightarrow\quad\varphi\sim_{Z_0}\psi
 \quad\Longrightarrow\quad\rho(\varphi,\psi)=0.
\]
For $Z_0$-equivalence a single pair $(F,h)$ satisfies \eqref{eq:Z0} with $\nu(h,0)=0$, whereas for $\rho(\varphi,\psi)=0$ the choice of $F$ in $\delta(\varphi,\psi\circ F)<\epsilon$ may depend on $\epsilon>0$.

We call a psh germ which is locally bounded outside $0$ an \emph{isolated weight}. We say that it has an \emph{isolated pole} if, in addition, it tends to $-\infty$ at $0$.

\smallskip\noindent \textit{The Lelong closure of analytic singularities.} \leavevmode\phantomsection\label{not:ring}Let $R_n=\mathcal O_{\C^n,0}$ be the ring of germs of holomorphic functions at $0$ and $\m=(z_1,\ldots,z_n)$ its maximal ideal. For each nonzero ideal $I=(f_1,\ldots,f_l)$ of $R_n$, we put
\[
 \varphi_I=\frac{1}{2}\log\sum_{j=1}^l|f_j|^2.
\]
Up to a bounded term, $\varphi_I$ is independent of the generators. We say that $u$ has analytic singularities if $u\simeq a\varphi_I$ for some $a>0$ and some nonzero ideal $I$. For $F\in\Bih(\C^n,0)$ and an ideal $I$ of $R_n$ put $F^*I=\{f\circ F:f\in I\}$.

\leavevmode\phantomsection\label{not:closure}We denote by $\mathcal B_n$ the closure of the germs with analytic singularities with respect to $\delta$. For germs with analytic singularities both implications above are equivalences by Theorem~\ref{thm:complete} and Corollary~\ref{cor:rho-analytic}.

\smallskip\noindent \textit{Radial masses.}\phantomsection\label{not:log} For $c>0$ let
\[
 \mathcal L_c=\{u\in\PSH(\C^n,0):u\geq cg-O(1)\},\qquad
 \mathcal L=\bigcup_{c>0}\mathcal L_c.
\]
We call the germs in $\mathcal L$ \emph{logarithmically bounded}. \leavevmode\phantomsection\label{not:ce}Let $\mathcal E_{\mathrm{loc}}$ be the class of psh germs which, after subtraction of a constant, belong to Cegrell's class $\mathcal E$ on some ball centered at $0$ (see page~\pageref{not:cegrell}). We have $\mathcal L\subseteq\mathcal E_{\mathrm{loc}}$ by Section~\ref{sec:jet-invariants}. For $w_1,\ldots,w_n\in\mathcal E_{\mathrm{loc}}$, the mixed Monge--Amp\`ere measure $dd^cw_1\wedge\cdots\wedge dd^cw_n$ is well defined near $0$ (see \cite[Theorem~4.2 and Definition~4.3]{Ce04}). For $u\in\mathcal E_{\mathrm{loc}}$ and $1\leq k\leq n$ we put
\[
 e_k(u)=\int_{\{0\}}(dd^cu)^k\wedge(dd^cg)^{n-k}.
\]
We also put $e_0(u)=1$.

\begin{definition}\label{def:system}
For a psh germ $u$ and $a>0$, the \emph{logarithmic truncation} $\max(u,ag)$ belongs to $\mathcal L_a$. \leavevmode\phantomsection\label{not:trunc}We define the \emph{radial Monge--Amp\`ere invariant} by
\begin{equation}\label{eq:E}
 e^{(a)}(u)=e_n(\max(u,ag)).
\end{equation}
For $1\leq k\leq n$ we put
\begin{equation}\label{eq:hat-e-def}
 \hat e_k(u)=\lim_{a\to\infty}e_k(\max(u,ag)).
\end{equation}
By comparison, these limits exist in $[0,+\infty]$. If $u\in\mathcal E_{\mathrm{loc}}$, then $\hat e_k(u)\leq e_k(u)$.

\smallskip\noindent \textit{Jet masses.}\phantomsection\label{not:jets} For each integer $\ell\geq2$, let $H_\ell=\m/\m^\ell$ be the vector space of $(\ell-1)$-jets of holomorphic functions vanishing at $0$. We denote by $\Gr(k,H_\ell)$ the Grassmannian of $k$-dimensional subspaces of $H_\ell$, $0\leq k\leq\dim H_\ell$. For $V\in\Gr(k,H_\ell)$, let $I_\ell(V)$ be the ideal of $R_n$ generated by the inverse image of $V$ under the quotient map $\m\to H_\ell$. Thus $\m^\ell\subseteq I_\ell(V)\subseteq\m$ and $I_\ell(\{0\})=\m^\ell$.

\leavevmode\phantomsection\label{not:open}Let $(U_{\ell,k,j})_{j\geq1}$ be a countable basis of nonempty open sets for the usual topology of $\Gr(k,H_\ell)$. We fix the same basis for all germs and put $U_{\ell,k,0}=\Gr(k,H_\ell)$. For a psh germ $u$, we define the \emph{jet Monge--Amp\`ere invariant} by
\[
 e^{(\ell,k,j)}(u)=\sup\bigl\{e_n\bigl(\max(u,\varphi_{I_\ell(V)}\circ F)\bigr):
 V\in U_{\ell,k,j},\ F\in\Bih(\C^n,0)\bigr\}.
\]
Since $\m^\ell\subseteq I_\ell(V)$, the mass on the right-hand side depends only on the $(\ell-1)$-jet of $F$. Taking the supremum over all $F$, we get
\[
 e^{(\ell,k,j)}(u\circ G)=e^{(\ell,k,j)}(u)
\]
for every biholomorphic germ $G$ at $0$.

\leavevmode\phantomsection\label{not:numbers}\label{not:system}%
We call the countable family
\[
 \mathscr M(u)=
 \left(\bigl(e^{(r)}(u)\bigr)_{r\in\Q_{>0}},
 \bigl(e^{(\ell,k,j)}(bu)\bigr)_{\ell,k,j,b}\right)
\]
the \emph{system of Monge--Amp\`ere invariants} of $u$, where $b\in\Q_{>0}$ and $\ell,k,j$ are integers such that $\ell\geq2$, $0\leq k\leq\dim H_\ell$ and $j\geq0$. By Proposition~\ref{prop:properties}, equality of the corresponding invariants for positive rational $r,b$ implies equality for all positive real $r,b$. We endow the space of these systems with the product topology.
\end{definition}

\leavevmode\phantomsection\label{not:binary}For each integer $c\geq2$, we denote by $S_c^{\mathrm M}(u)$ the set of triples $(m,k,j)$ of integers with $m\geq1$, $0\leq k\leq\dim H_{mc}$ and $j\geq0$ for which $e^{(mc,k,j)}(mu)=e^{(mc,k,j)}(mcg)$.

\smallskip\noindent \textit{Germs with prescribed multiplier ideals.}\phantomsection\label{not:mult} For $t>0$ let $\mathcal J(tu)$ be the multiplier ideal of $tu$ at $0$.
\[
 \mathcal J(tu)=\{f\in R_n:|f|^2e^{-2tu}\text{ is integrable near }0\}.
\]
Integrability is with respect to Lebesgue measure $dV_{2n}$ on $\C^n$.

\leavevmode\phantomsection\label{not:meas}Fix a ball $B$ centered at $0$. We endow the space $\PSH(B)$ of psh functions on $B$ with the $L^1_{\mathrm{loc}}(B)$ topology. For each class of germs we consider its representatives in $\PSH(B)$.

\Needspace{8\baselineskip}
\begin{mainresult}[Classification by radial and jet masses]\leavevmode\label{intro:A}
\begin{enumerate}
\item\label{item:main:1} The map $u\mapsto\mathscr M(u)$ is Borel for the product topology. The representatives of $\mathcal B_n$ form a Borel subset of $\PSH(B)$, and $\delta$ and $\rho$ are Borel on $\PSH(B)^2$. For $u,v\in\mathcal B_n$ we have
\[
 \mathscr M(u)=\mathscr M(v)\quad\Longleftrightarrow\quad\rho(u,v)=0.
\]
These conditions are equivalent to $S_c^{\mathrm M}(u)=S_c^{\mathrm M}(v)$ for every integer $c\geq2$.
\item\label{item:main:2} Let $u\in\mathcal B_n$ and let $v$ be a psh germ such that $\lim_{a\to\infty}\delta(v,\max(v,ag))=0$. Then $\mathscr M(u)=\mathscr M(v)$ if and only if $\rho(u,v)=0$. In particular, this holds for every $v\in\mathcal E_{\mathrm{loc}}$.
\end{enumerate}
\end{mainresult}

\Needspace{10\baselineskip}
\smallskip\noindent\textit{Classification by Lelong numbers.}\phantomsection\label{intro:arc-def} For each integer $\ell\geq2$ let $J_\ell=(t\C[t]/(t^\ell))^n$ be the space of $(\ell-1)$-jets of holomorphic curves through $0$ in $\C^n$. For $\gamma\in J_\ell$ put
\[
 \Phi_\gamma(t,z)=\gamma(t)+t^{\ell-1}z,\qquad (t,z)\in\C\times\C^n,
\]
where we take the polynomial representative of $\gamma$ of degree $<\ell$.
For each $a\geq0$ we put
\[
 Z_{\ell,a}(u)=\{\gamma\in J_\ell:\nu(u\circ\Phi_\gamma,0)\geq\ell a\}.
\]
We shall show that $Z_{\ell,a}(u)$ is an algebraic subset of $J_\ell$. For every $F\in\Bih(\C^n,0)$, we have
\[
 Z_{\ell,a}(u\circ F)=\{[F^{-1}\circ\gamma]_\ell:\gamma\in Z_{\ell,a}(u)\},
\]
where $[\gamma]_\ell$ denotes the class of $\gamma$ modulo $t^\ell$. In particular, the algebraic isomorphism class of $Z_{\ell,a}(u)$ is invariant under biholomorphic changes of coordinates.
For each $\ell\geq2$ and $k\geq1$ fix a countable basis $(W_{\ell,k,j})_{j\geq1}$ of nonempty open sets for the usual topology of $J_\ell^k$, the same for all germs. Put $W_{\ell,k,0}=J_\ell^k$. For $j\geq0$ we define the \emph{jet Lelong invariant} of $u$ by
\[
 \nu^{(\ell,k,j)}(u)=\frac1\ell
 \sup\Bigl\{\min_{1\leq i\leq k}\nu(u\circ F\circ\Phi_{\gamma_i},0):
 (\gamma_1,\ldots,\gamma_k)\in W_{\ell,k,j},\ F\in\Bih(\C^n,0)\Bigr\}.
\]
Here $F$ is common to all $k$ jets and $\nu^{(\ell,k,0)}(u)=\nu(u,0)$. We call the countable family
\[
 \mathscr L(u)=\bigl(\nu^{(\ell,k,j)}(u)\bigr)_{\ell\geq2,\,k\geq1,\,j\geq0}
\]
the \emph{system of jet Lelong invariants} of $u$. For each integer $c\geq2$, we denote by $S_c^{\mathrm L}(u)$ the set of triples $(m,k,j)$ of integers with $m\geq1$, $k\geq1$ and $j\geq0$ for which $\nu^{(mc,k,j)}(u)\geq1/m$.

\begin{mainresult}[Classification by jet Lelong numbers]\label{intro:B}
On $\PSH(B)$ the map $\mathscr L$ is Borel for the product topology. For psh germs $u,v$ we have
\[
 \hyperref[eq:arc-invariants]{\|\mathscr L(u)\|_{\ell^\infty}=\nu(u,0)},\qquad
 \|\mathscr L(u)-\mathscr L(v)\|_{\ell^\infty}\leq\rho(u,v).
\]
\Needspace{4\baselineskip}
\noindent The following conditions are equivalent.
\begin{enumerate}[label=\textup{(\alph*)},ref=\textup{(\alph*)}]
\item\label{item:arc-numbers} $\mathscr L(u)=\mathscr L(v)$.
\item\label{item:arc-level} $S_c^{\mathrm L}(u)=S_c^{\mathrm L}(v)$ for every integer $c\geq2$.
\item\label{item:arc-multiplier} For every finite subset $T$ of $(0,\infty)$ there exists $F\in\Bih(\C^n,0)$ such that
\[
 \mathcal J(tu)=F^*\mathcal J(tv)\qquad(t\in T).
\]
\end{enumerate}
For $u,v\in\mathcal B_n$ we have $\rho(u,v)=0\ \Longleftrightarrow\ \mathscr M(u)=\mathscr M(v)\ \Longleftrightarrow\ \mathscr L(u)=\mathscr L(v)$.
\end{mainresult}

By Corollaries~\ref{cor:sat-multiplier} and~\ref{cor:arc-lelong}, each of the conditions \ref{item:arc-numbers}, \ref{item:arc-level} and \ref{item:arc-multiplier} is equivalent to $S_c^{\mathrm M}(u)=S_c^{\mathrm M}(v)$ for every integer $c\geq2$. The last assertion follows from Theorem~\ref{intro:A}\,\ref{item:main:1}.

For arbitrary psh germs, Theorem~\ref{thm:rho} and the definition of $S_c^{\mathrm M}$ give
\[
 \rho(u,v)=0\quad\Longrightarrow\quad
 \mathscr M(u)=\mathscr M(v)\quad\Longrightarrow\quad
 \mathscr L(u)=\mathscr L(v).
\]
For $n=1$, all three conditions are equivalent to $\nu(u,0)=\nu(v,0)$.

\enlargethispage{\baselineskip}
In \ref{item:arc-multiplier} it suffices to take $T=\{m\}$ for each positive integer $m$ by Theorem~\ref{thm:multiplier-simultaneous}. See page~\pageref{proof:A} for the \hyperref[proof:A]{proof of Theorem~\ref*{intro:A}}.

\subsection{Complex space germs}\label{sec:intro-spaces}
In \cite[Sections 6.1--6.2]{Ph23} we used singularity invariants of psh functions to define biholomorphic invariants of complex space germs. An invariant is complete if two germs have the same invariant precisely when they are biholomorphic.

\leavevmode\phantomsection\label{not:embedding}The embedding dimension of $(X,x)$ is the least $n$ for which $(X,x)$ embeds in $(\C^n,0)$. An embedding in this dimension is called minimal. For $n\geq1$ we denote its defining ideal by $I=\ker(R_n\to\OO_{X,x})$.

In each dimension $n\geq1$ we fix the bases $(U_{\ell,k,j})_{j\geq1}$ and $(W_{\ell,k,j})_{j\geq1}$ as above. For a proper ideal $I\subsetneq R_n$, let $\epsilon^{\mathrm M}(I)$ and $\epsilon^{\mathrm L}(I)$ be the two families of zeros and ones given, for integers $\ell\geq2$ and $j\geq0$, by
\[
 \begin{aligned}
 \epsilon^{\mathrm M}_{\ell,k,j}(I)=1 &\quad\Longleftrightarrow\quad
 e^{(\ell,k,j)}(\varphi_I)=e^{(\ell)}(\varphi_I) &&(0\leq k\leq\dim H_\ell),\\
 \epsilon^{\mathrm L}_{\ell,k,j}(I)=1 &\quad\Longleftrightarrow\quad
 \nu^{(\ell,k,j)}(\varphi_{I+\m^\ell})\geq1 &&(k\geq1).
 \end{aligned}
\]
\leavevmode\phantomsection\label{not:zero-ideal}For $I=(0)$ we use $\varphi_{(0)}=-\infty$ only in the maxima defining the masses. In the second test the addition of $\m^\ell$ allows $I=(0)$ and may be omitted if $I\ne(0)$ (see Theorem~\ref{thm:ideal}).

\Needspace{8\baselineskip}
\begin{corollary}[Reduced complex space germs]\label{intro:corA}
Let $(X,x)$ be a reduced complex space germ of embedding dimension $n\geq1$ and let $I\subseteq\m^2$ be its defining ideal in a minimal embedding. Then each of the systems
\[
 (n,\epsilon^{\mathrm M}(I)),\qquad (n,\epsilon^{\mathrm L}(I))
\]
is independent of the minimal embedding and is a complete invariant of $(X,x)$.
\end{corollary}

For nonreduced germs we use the following construction.

\Needspace{8\baselineskip}
\begin{corollary}[Arbitrary complex space germs]\label{intro:nonred}
Let $(X,x)$ be a complex space germ of embedding dimension $n$. If $n=0$, put $k=0$. If $n\geq1$, let $I\subseteq\m^2$ be its defining ideal in a minimal embedding and put $k=\dim_\C(I/\m I)$. If $k\geq2$, choose a minimal system of generators $f_1,\ldots,f_k$ of $I$ and put
\[
 f_I(z,y)=\sum_{i=1}^k y_i f_i(z),\qquad
 K_I=(y_1,\ldots,y_k)(f_I)\subseteq R_{n+k}.
\]
Then each of the systems
\[
 \begin{cases}
 (n,0)&\text{if }k=0,\\
 (n,1,\epsilon^{\mathrm M}(I))&\text{if }k=1,\\
 (n,k,\epsilon^{\mathrm M}(K_I))&\text{if }k\geq2,
 \end{cases}
 \qquad
 \begin{cases}
 (n,0)&\text{if }k=0,\\
 (n,1,\epsilon^{\mathrm L}(I))&\text{if }k=1,\\
 (n,k,\epsilon^{\mathrm L}(K_I))&\text{if }k\geq2
 \end{cases}
\]
is a complete invariant of $(X,x)$, independent of the minimal embedding and the choice of generators.

Moreover, for $k\geq2$, every positive power of $K_I$ is integrally closed, and $K_I$ is independent of the choice of minimal generators up to a holomorphic change of coordinates. For any ideal $J\subseteq\m^2$ in $R_n$ with $k\geq2$ minimal generators, $K_I$ and $K_J$ are equivalent under a holomorphic change of coordinates if and only if $I$ and $J$ are.
\end{corollary}

\subsection{Monge--Amp\`ere and Lelong saturation sets}\label{sec:intro-saturation}
For $u\in\PSH(\C^n,0)$, $\ell\geq2$, $0\leq k\leq\dim H_\ell$ and $a\geq0$, we put
\[
 \mathcal S^{\mathrm M}_{\ell,k}(u;a)=
 \left\{V\in\Gr(k,H_\ell):
 \sup_{F\in\Bih(\C^n,0)}
 e_n\bigl(\max(u,\varphi_{I_\ell(V)}\circ F)\bigr)
 \geq a\right\}.
\]
By comparison, the supremum is at most $e^{(\ell)}(u)$. We put
\[
 \mathcal S^{\mathrm M}_{\ell,k}(u)=\mathcal S^{\mathrm M}_{\ell,k}(u;e^{(\ell)}(u)).
\]
We call $\mathcal S^{\mathrm M}_{\ell,k}(u;a)$ the \emph{Monge--Amp\`ere saturation set at level $a$} and $\mathcal S^{\mathrm M}_{\ell,k}(u)$ the \emph{radial Monge--Amp\`ere saturation set} of $u$.

For integers $\ell\geq2$, $k\geq1$ and a real number $a\geq0$, we put
\[
 \mathcal S^{\mathrm L}_{\ell,k}(u;a)=
 \left\{(\gamma_1,\ldots,\gamma_k)\in J_\ell^k:
 \sup_{F\in\Bih(\C^n,0)}\min_{1\leq i\leq k}
 \nu(u\circ F\circ\Phi_{\gamma_i},0)\geq\ell a\right\}.
\]
Since $\nu(u\circ F\circ\Phi_\gamma,0)\leq\ell\nu(u,0)$ for every $F\in\Bih(\C^n,0)$, we put
\[
 \mathcal S^{\mathrm L}_{\ell,k}(u)=\mathcal S^{\mathrm L}_{\ell,k}(u;\nu(u,0)).
\]
We call $\mathcal S^{\mathrm L}_{\ell,k}(u;a)$ the \emph{Lelong saturation set at level $a$} and $\mathcal S^{\mathrm L}_{\ell,k}(u)$ the \emph{Lelong saturation set} of $u$. The same $F$ is used for all $k$ jets.

By definition, the sets $\mathcal S^{\mathrm M}_{\ell,k}(u;a)$, $\mathcal S^{\mathrm L}_{\ell,k}(u;a)$, $S_c^{\mathrm M}(u)$ and $S_c^{\mathrm L}(u)$ are invariant under biholomorphic changes of coordinates. In particular, so are $\mathcal S^{\mathrm M}_{\ell,k}(u)$ and $\mathcal S^{\mathrm L}_{\ell,k}(u)$.

The saturation sets decrease with $a$. By Theorem~\ref{lem:zariski-mass} and \eqref{eq:siu-orbits}, for every $a\geq0$,
\begin{align*}
 e^{(\ell,k,j)}(u)\geq a&\quad\Longleftrightarrow\quad U_{\ell,k,j}\cap\mathcal S^{\mathrm M}_{\ell,k}(u;a)\ne\varnothing,\\
 \nu^{(\ell,k,j)}(u)\geq a&\quad\Longleftrightarrow\quad W_{\ell,k,j}\cap\mathcal S^{\mathrm L}_{\ell,k}(u;a)\ne\varnothing.
\end{align*}

For $a>0$ let $E_a(u)$ be the germ at $0$ of the analytic set $\{z:\nu(u,z)\geq a\}$, endowed with its reduced structure (see \cite{Si74}).

\Needspace{9\baselineskip}
\begin{theorem}[Lelong saturation sets and Siu sets]\label{thm:siu-saturation}
Let $u,v\in\PSH(\C^n,0)$ and $0<a\leq\min\{\nu(u,0),\nu(v,0)\}$. If
\[
 \mathcal S^{\mathrm L}_{\ell,k}(u;a)=\mathcal S^{\mathrm L}_{\ell,k}(v;a)
 \qquad(\ell\geq2,\ k\geq1),
\]
then there exists $F\in\Bih(\C^n,0)$ such that $F(E_a(u))=E_a(v)$. The same conclusion holds if, for all $\ell\geq2$, $k\geq1$ and $j\geq0$,
\[
 \nu^{(\ell,k,j)}(u)\geq a\quad\Longleftrightarrow\quad
 \nu^{(\ell,k,j)}(v)\geq a.
\]
\end{theorem}

In particular, if $\nu(u,0),\nu(v,0)>0$ and $\mathcal S^{\mathrm L}_{\ell,k}(u)=\mathcal S^{\mathrm L}_{\ell,k}(v)$ for all $\ell,k$, then $E_{\nu(u,0)}(u)$ and $E_{\nu(v,0)}(v)$ are biholomorphically equivalent.

\subsection{Orthogonal decomposition and duality}\label{intro:orth-duality}

Let $u,v\in\mathcal E_{\mathrm{loc}}$. For $1\leq k\leq n$ we define the \emph{mass deficit of order $k$} by
\[
 D_{k,\mathrm{at}}(u,v)=e_k(u)+e_k(v)-2e_k\big(\max(u,v)\big).
\]
For $k=n$ we put
\[
 D_{\mathrm{at}}=D_{n,\mathrm{at}},\qquad
 d_{\mathrm{at}}=D_{\mathrm{at}}^{1/n}.
\]
We call $d_{\mathrm{at}}$ the \emph{residual mass pseudodistance}. In the rest of this subsection assume that $n\geq2$. We write $u\equiv v$ if $d_{\mathrm{at}}(u,v)=0$. Put
\[
 \mathcal R=\{u\in\mathcal E_{\mathrm{loc}}:e_n(u)=\hat e_n(u)\},\qquad \mathcal Z=\{u\in\mathcal E_{\mathrm{loc}}:\nu(u,0)=0\}.
\]
By Theorem~\ref{e5:cap}, $\mathcal R$ is the closure of $\mathcal L$ with respect to $d_{\mathrm{at}}$.

\begin{mainresult}[{\hyperref[e5:split]{Orthogonal decomposition of singularities}}]\label{intro:C}
Let $u\in\mathcal E_{\mathrm{loc}}$. Then there exists a unique decomposition of $u$, modulo $\equiv$, of the form
\[
 u\equiv u_D+u_L,\qquad u_D\in\mathcal R,\quad u_L\in\mathcal Z.
\]
The maps $u\mapsto u_D$ and $u\mapsto u_L$ commute, modulo $\equiv$, with addition, multiplication by positive constants, the maximum and biholomorphic changes of coordinates. Moreover, for $u,v\in\mathcal E_{\mathrm{loc}}$, we have
\begin{align*}
 e_n(u_L)&=e_n(u)-\hat e_n(u),\\
 D_{\mathrm{at}}(u,v)&=D_{\mathrm{at}}(u_D,v_D)
                    +D_{\mathrm{at}}(u_L,v_L).
\end{align*}
Consequently, addition induces an isometry of the product $(\mathcal R/{\equiv})\times(\mathcal Z/{\equiv})$, endowed with the product metric given by the above equality, onto $\mathcal E_{\mathrm{loc}}/{\equiv}$.
\end{mainresult}

\begin{mainresult}[{\hyperref[thm:additive]{Representation of additive functionals}}]\label{intro:D}
Let $\Phi\colon\mathcal E_{\mathrm{loc}}\to\mathbb R$ be additive and suppose that
\[
 u\leq v+O(1)\quad\Longrightarrow\quad \Phi(u)\geq\Phi(v).
\]
Then there exists $w\in\mathcal E_{\mathrm{loc}}$, unique modulo $\equiv$, such that
\[
 \Phi(u)=\mathrm{MA}_0(w^{[n-1]},u)=\int_{\{0\}}(dd^cw)^{n-1}\wedge dd^cu\qquad(u\in\mathcal E_{\mathrm{loc}}).
\]
Conversely, every $w\in\mathcal E_{\mathrm{loc}}$ defines such a functional. Moreover,
\[
 \sup_{e_n(u)\leq1}\Phi(u)=e_n(w)^{(n-1)/n},\qquad
 \max_{u\in\mathcal E_{\mathrm{loc}}}\left(\Phi(u)-\frac{e_n(u)}n\right)
 =\frac{n-1}{n}e_n(w).
\]
The maximum in the second equality is attained precisely when $u\equiv w$.
\end{mainresult}

For $u,v\in\PSH(\C^n,0)$ we put
\[
 \nu^+(v,u)=\inf\{\nu(h,0):h\in\PSH(\C^n,0),\ h\leq0,\ v+h\leq u\}.
\]
Let $\mathcal K$ be the set of all additive real-valued functionals $\Phi$ on $\PSH(\C^n,0)$ satisfying
\[
 u\leq v+O(1)\Longrightarrow\Phi(u)\geq\Phi(v)
 \quad\text{and}\quad
 0\leq\Phi(u)\leq\nu(u,0).
\]
Let $\mathcal W$ be the set of all $w\in\mathcal E_{\mathrm{loc}}$ such that
\[
 \mathrm{MA}_0(w^{[n-1]},\varphi)\leq\nu(\varphi,0)
\]
for every $\varphi\in\mathcal E_{\mathrm{loc}}$.

\begin{mainresult}[Duality for $\nu^+$]\label{intro:E}
For every $u,v\in\PSH(\C^n,0)$ we have
\[
 \nu^+(v,u)=\max_{\Phi\in\mathcal K}\big(\Phi(u)-\Phi(v)\big).
\]
Moreover, if $u,v\in\mathcal E_{\mathrm{loc}}$, then
\[
 \nu^+(v,u)=\max_{w\in\mathcal W}
 \big(\mathrm{MA}_0(w^{[n-1]},u)-\mathrm{MA}_0(w^{[n-1]},v)\big).
\]
For $n=2$ we may replace $\mathcal W$ by $\mathcal L_1$.
\end{mainresult}

Theorem~\ref{intro:E} follows from Theorem~\ref{intro:D} and the Hahn--Banach theorem (see Proposition~\ref{prop:cost-maximum}).

\section{Comparison of plurisubharmonic singularities}\label{sec:main-analytic}

\subsection{Plurisubharmonic germs and residual masses}\label{sec:jet-invariants}
We use the notation of Section~\ref{sec:introduction} and assume $n\geq1$ unless otherwise stated. We write $B_r=B(0,r)$ and $\PSH^-(\Omega)=\{u\in\PSH(\Omega):u\leq0\}$. For a function $f$ locally bounded above, $f^*$ denotes its upper semicontinuous regularization. Since $g\circ F\simeq g$ for every $F\in\Bih(\C^n,0)$, the class $\mathcal L_c$ is invariant under biholomorphic changes of coordinates.

\leavevmode\phantomsection\label{not:V} Let $\pi\colon X\to U$ be a normal modification of a neighborhood $U$ of $0$. We consider prime divisors $E$ on $X$ as germs along $\pi^{-1}(0)$ with $0\in\pi(E)$. Since $X$ is normal, a general point of $E$ is a regular point of both $X$ and $E$. We denote by $\nu_E(u)$ the Lelong number of $u\circ\pi$ at such a point and by $\ord_E$ the order of vanishing along $E$, with $\ord_E(0)=+\infty$. Thus for $0\ne f\in R_n$,
\[
 \nu_E(\log|f|)=\ord_E(f\circ\pi).
\]
We call $\pi(E)$ the center of $E$ and say that $E$ is centered at $0$ if $\pi(E)=\{0\}$. A desingularization of $X$ which is an isomorphism over the regular locus $X_{\mathrm{reg}}$ preserves the germ at a general point of $E$ (see \cite{AHV18}). Thus smooth modifications give the same generic Lelong numbers.

\smallskip\noindent \emph{The Cegrell classes.}\phantomsection\label{not:cegrell} Let $\Omega$ be a bounded hyperconvex domain in $\C^n$. Following \cite[Sections~2 and~4]{Ce04}, we put
\begin{align*}
 \mathcal E_0(\Omega)
 &=\left\{w\in\PSH^-(\Omega)\cap L^\infty(\Omega):
 \ \lim_{z\to\partial\Omega}w(z)=0,\quad
 \int_\Omega(dd^c w)^n<+\infty\right\},\\
 \mathcal F(\Omega)
 &=\left\{w\in\PSH^-(\Omega):
 \ \exists\,\mathcal E_0(\Omega)\ni w_j\searrow w,\quad
 \sup_{j\geq1}\int_\Omega(dd^c w_j)^n<+\infty\right\}.
\end{align*}
We say that $w\in\PSH^-(\Omega)$ belongs to $\mathcal E(\Omega)$ if for each $z\in\Omega$ there exists $\varphi\in\mathcal F(\Omega)$ such that $\varphi=w$ in a neighborhood of $z$.

\smallskip\noindent \emph{Mixed residual masses.} \leavevmode\phantomsection\label{not:mixed}\label{not:prod}We denote the mixed Monge--Amp\`ere mass at $0$ by
\[
 \mathrm{MA}_0(w_1,\ldots,w_n)=\int_{\{0\}}dd^cw_1\wedge\cdots\wedge dd^cw_n.
\]
We write $w^{[k]}$ for $k$ occurrences of $w$ in $\mathrm{MA}_0$, omitting the argument when $k=0$.

With the notation of Section~\ref{sec:introduction}, we have $e_k(u)=\mathrm{MA}_0(u^{[k]},g^{[n-k]})$ for $0\leq k\leq n$.

For the comparison of mixed masses at an isolated pole see \cite[Theorem~5.9]{Dem}. We use the following form of the comparison in the local Cegrell class. If $w_1,v_1,w_2,\ldots,w_n\in\mathcal E_{\mathrm{loc}}$ and $w_1\leq v_1+O(1)$, then
\begin{equation}\label{eq:mixedcomparison}
 \mathrm{MA}_0(w_1,w_2,\ldots,w_n)\geq \mathrm{MA}_0(v_1,w_2,\ldots,w_n).
\end{equation}
After shrinking the ball $B$ about $0$ and subtracting suitable constants, we may assume that all the functions belong to $\mathcal E(B)$ and $w_1\leq v_1$. The inequality follows from the remark following \cite[Lemma~4.1]{ACCP09}, applied to $\{0\}$ with the last $n-1$ factors fixed.

The mixed mass is symmetric, additive and positively homogeneous in each argument. We extend $\mathrm{MA}_0$ to formal differences by multilinearity. It follows from \eqref{eq:mixedcomparison} that a bounded change in any one of the functions leaves the mixed mass unchanged. For an arbitrary psh germ $u$ we can apply this comparison to $\max(u,w)$ with $w\in\mathcal E_{\mathrm{loc}}$.

If $u_{i,j}\in\mathcal E(B)$ and $u_{i,j}\downarrow u_i\in\mathcal E(B)$ for $1\leq i\leq n$, then
\[
 dd^cu_{1,j}\wedge\cdots\wedge dd^cu_{n,j}\longrightarrow dd^cu_1\wedge\cdots\wedge dd^cu_n
\]
weakly on $B$. By polarization it suffices to consider $u_j\downarrow u$ in $\mathcal E(B)$. Given a test function $\chi$, by \cite[Theorem~4.5]{Ce04} we can choose $k_j\uparrow\infty$ so that replacing $u_j$ by $\max(u_j,-k_j)$ changes $\int_B\chi(dd^cu_j)^n$ by less than $1/j$. Since $\max(u_j,-k_j)\downarrow u$, the same theorem gives the desired convergence.

By \cite{De82} (see also \cite[Chapter~III, Definition~5.4 and (5.6)--(5.7)]{De12}), with our normalization,
\[
 \mathrm{MA}_0(w,g^{[n-1]})=\nu(w,0),\qquad w\in\mathcal E_{\mathrm{loc}}.
\]

\subsection{Analytic approximation and comparison of singularities}\label{intro:range}\label{intro:deficit}
\leavevmode\phantomsection\label{not:divisor}By the fundamental result of Boucksom, Favre and Jonsson \cite[Theorem~A]{BFJ08}, two psh germs have the same multiplier ideals at every positive level if and only if their generic Lelong numbers along all divisors centered at $0$ are equal. We give a direct analytic proof of this equivalence in Theorem~\ref{thm:binary-valuative-recovery}.

\leavevmode\phantomsection\label{not:approx}For every positive integer $m$, we denote by
\[
 D_m u=\frac{1}{m}\varphi_{\mathcal J(mu)}
\]
the analytic approximation of $u$ of order $m$ (see Section~\ref{sec:approximation-costs}). \leavevmode\phantomsection\label{not:purely-polar}We say that a psh function $\varphi$ is \emph{purely polar} if the trace measure of $dd^c\varphi$ is carried by $\{\varphi=-\infty\}$. Here one may take $dd^c\varphi\wedge(dd^c\|z\|^2)^{n-1}$ as the trace measure.

We use the mass deficits and the residual mass pseudodistance introduced in Section~\ref{intro:orth-duality}. \leavevmode\phantomsection\label{not:orbit-at}The corresponding orbit pseudodistance on $\mathcal E_{\mathrm{loc}}$ is
\[
 \rho_{\mathrm{at}}(u,v)=
 \inf_{F\in\Bih(\C^n,0)}d_{\mathrm{at}}(u,v\circ F).
\]
\leavevmode\phantomsection\label{not:eI}For an $\m$-primary ideal $I$, let $e(I)$ denote its Hilbert--Samuel multiplicity. We use the normalization $e(I)=\lim_{j\to\infty}(n!/j^n)\dim_\C(R_n/I^j)$.

\leavevmode\phantomsection\label{not:dist}For $u\in\PSH(\C^n,0)$ we define the \emph{Lelong approximation defect} $d(u)$ and the \emph{symmetric Lelong approximation defect} $d_D(u)$ by
\[
 d(u)=\inf_{v\in\mathcal B_n}\delta(u,v),\qquad
 d_D(u)=\inf_{v\in\mathcal B_n}\big(\nu^+(u,v)+\nu^+(v,u)\big).
\]
Here we use the definition of $\nu^+$ in Section~\ref{intro:orth-duality} also for $n=1$. By the comparison inequalities in Section~\ref{sec:correction-costs}, we have $d(u)\leq d_D(u)\leq2d(u)$.

\subsection{Analytic weights and jet spaces}\label{sec:jet-spaces}

\subsubsection{Analytic weights and integral closure}\label{sec:ideal-weights}
We identify $R_n$ with $\C\{z_1,\ldots,z_n\}$ and use the ideal weights of Section~\ref{intro:jet}. For an ideal $I$, we denote by $V(I)$ the germ of the common zero set of its elements.

\leavevmode\phantomsection\label{not:monic}We denote by $\cl{I}$ the integral closure of an ideal $I$ of $R_n$. Thus $f\in\cl{I}$ if and only if for some integer $m\geq1$,
\[
 f^m+\alpha_1f^{m-1}+\cdots+\alpha_m=0,\qquad
 \alpha_i\in I^i\quad(1\leq i\leq m).
\]
For $(0)\ne I\subsetneq R_n$ and $f\in R_n$, applying \cite[Theorem~2.1, (i) and (vi)]{LJT} to $(f)$ gives
\[
 f\in\cl{I}
 \quad\Longleftrightarrow\quad
 |f|=O(e^{\varphi_I})\quad\text{near }0.
\]
This also holds for $I=R_n$ since $\varphi_{R_n}$ is bounded. Clearly $\cl{(0)}=(0)$. For the arc criterion see \cite[Theorem~7.1.3]{HS}. Applying the above estimate to the generators of two nonzero ideals $I$ and $J$, we obtain
\begin{equation}\label{eq:idealweight}
 \varphi_I\simeq\varphi_J\iff\cl{I}=\cl{J},\qquad
 \varphi_J\leq\varphi_I+O(1)\iff J\subseteq\cl{I}.
\end{equation}
For every integer $m\geq1$, the definition of the weights gives
\begin{equation}\label{eq:sum}
 \varphi_{I+J}\simeq\max(\varphi_I,\varphi_J),\qquad
 \varphi_{I^m}\simeq m\varphi_I.
\end{equation}

\phantomsection\label{not:idealorder}%
For a holomorphic germ $f$ at the origin, let $\ord_0(f)$ denote its order of vanishing. In one variable $t$ we also write $\ord_t(f)$. For a jet, we use its polynomial representative. We put $\ord_0(0)=\ord_t(0)=+\infty$ and
\[
 \ord(I)=\min_{f\in I}\ord_0(f)
\]
for every ideal $I$ of $R_n$. If $I=(f_1,\ldots,f_l)\ne(0)$, then
\[
 \nu(\varphi_I,0)
 =\min_{1\leq j\leq l}\ord_0(f_j)
 =\ord(I).
\]

\subsubsection{Finite maps and coordinate weights}\label{sec:finite-maps}

\phantomsection\label{mass:finite-map}%
Let $G\colon(\C^n,0)\to(\C^n,0)$ be a finite holomorphic map of degree $m$ with $G^{-1}(0)=\{0\}$. If $\varphi\simeq\log\|F\|$, where $F$ is a holomorphic tuple with an isolated zero at $0$, then
\[
 e_n(\varphi\circ G)=m\,e_n(\varphi).
\]
By \eqref{eq:mixedcomparison} we may assume that $\varphi=\log\|F\|$. Take a proper representative of $G$ and put
\[
 \varphi_\epsilon=\frac12\log(\|F\|^2+\epsilon),
 \qquad \epsilon>0.
\]
By a change of variables outside the branch locus of $G$ we have
\[
 G_*\big((dd^c(\varphi_\epsilon\circ G))^n\big)
 =m(dd^c\varphi_\epsilon)^n.
\]
Since $\varphi$ and $\varphi\circ G$ are locally bounded outside $0$, letting $\epsilon\downarrow0$ and using the properness of $G$ and \cite[Corollary~2.3]{Dem}, we get
\[
 G_*\big((dd^c(\varphi\circ G))^n\big)
 =m(dd^c\varphi)^n.
\]
The assertion follows from $G^{-1}(0)=\{0\}$.

\phantomsection\label{mass:coordinates}%
In particular, for $a_1,\ldots,a_n>0$ we have
\[
 e_n\!\left(\max_{1\leq i\leq n}a_i\log|z_i|\right)
 =a_1\cdots a_n.
\]
For positive integers $a_i$, apply the preceding formula to $g$ and the map $G(z)=(z_1^{a_1},\ldots,z_n^{a_n})$ of degree $a_1\cdots a_n$, since $g\circ G\simeq\max_i a_i\log|z_i|$. Homogeneity gives the rational case. Approximating the $a_i$ from both sides by positive rationals and applying \eqref{eq:mixedcomparison} gives the general case.

\subsubsection{Ideals and their finite jets}\label{sec:ideal-jets}
\phantomsection\label{eq:jet-closure-series}%
For every ideal $I$ of $R_n$, Krull's intersection theorem applied to $R_n/I$ gives
\[
 I=\bigcap_{k\geq1}(I+\m^k).
\]

\leavevmode\phantomsection\label{not:algebra}For $\ell\geq1$ put $A_\ell=R_n/\m^\ell$. For $f\in R_n$ and an ideal $I$ of $R_n$ we write $[f]_\ell=f\bmod\m^\ell$ and $[I]_\ell=(I+\m^\ell)/\m^\ell$. For $\ell\geq2$ we have $A_\ell=\C\oplus H_\ell$, where $H_\ell$ is the maximal ideal of $A_\ell$. For a holomorphic curve $\gamma$ through $0$ this gives $[\gamma]_\ell=\gamma\bmod t^\ell\in J_\ell$. We identify each jet with its unique Taylor polynomial of degree less than $\ell$, componentwise for maps and matrices.

The classification results hold for any common choice of the bases $(U_{\ell,k,j})_{j\geq1}$ and $(W_{\ell,k,j})_{j\geq1}$, although the individual invariants may depend on these choices.

\leavevmode\phantomsection\label{not:weightV} Let $V\in\Gr(k,H_\ell)$ and let $f_1,\ldots,f_k$ be a basis of $V$. We put
\[
 u_V=\frac12\log\sum_{i=1}^k|f_i|^2
 \quad\text{and}\quad u_{\{0\}}\equiv-\infty.
\]
Since any two bases of $V$ differ by a nonsingular constant matrix, for $k>0$ the function $u_V$ is well defined up to $O(1)$. Choosing other holomorphic representatives of the same jets may change $u_V$ by an unbounded term. By the multinomial formula, $\varphi_{\m^\ell}\simeq\ell g$. It follows from \eqref{eq:sum} that
\begin{equation}\label{eq:reference}
 \max(u_V,\ell g)\simeq\varphi_{I_\ell(V)}.
\end{equation}
Since $g\circ F\simeq g$ and $F^*\m^\ell=\m^\ell$ for $F\in\Bih(\C^n,0)$, we have
\begin{equation}\label{eq:reference-pullback}
 \max(u_V\circ F,\ell g)\simeq\varphi_{F^*I_\ell(V)}.
\end{equation}
\leavevmode\phantomsection\label{not:group}For $\ell\geq2$ let $G_\ell=\Aut_{\C\text{-alg}}(A_\ell)$ be the group of $\C$-algebra automorphisms of $A_\ell$. Each $\sigma\in G_\ell$ preserves $H_\ell$ and acts on $\Gr(k,H_\ell)$ by $V\mapsto\sigma V$. For $F\in\Bih(\C^n,0)$, the substitution $f\mapsto f\circ F$ induces an element of $G_\ell$ depending only on the $(\ell-1)$-jet of $F$. Conversely, the images of the coordinate classes under $\sigma$ have polynomial representatives of degree at most $\ell-1$ with zero constant terms. Their linear parts are independent since $\sigma$ induces an automorphism of $H_\ell/H_\ell^2$. These polynomials therefore define a biholomorphic germ inducing $\sigma$.

\subsubsection{Radial and jet masses}\label{sec:radial-jet-masses}
Let $\varphi$ be a psh germ at $0\in\C^n$ and let $b>0$. By \eqref{eq:reference-pullback}, we can write the jet masses in Definition~\ref{def:system} as
\begin{equation}\label{eq:Lambda}
 e^{(\ell,k,j)}(b\varphi)=
 \sup\bigl\{e_n\bigl(\max(b\varphi,u_V\circ F,\ell g)\bigr):
 V\in U_{\ell,k,j},\ F\in\Bih(\C^n,0)\bigr\}.
\end{equation}\enlargethispage{-\baselineskip}
By the convention in Section~\ref{sec:intro-spaces}, we have
\[
 e^{(a)}(-\infty)=e_n(ag)=a^n.
\]

\begin{proposition}\label{prop:properties}
Let $\varphi$ be a psh germ. Then for all indices as in Definition~\ref{def:system} and all $a,b>0$, the following properties hold.
\begin{enumerate}
\item\label{item:properties:1} We have
\[
 0\leq e^{(\ell,k,j)}(b\varphi)\leq e^{(\ell,0,0)}(b\varphi)
 =b^n e^{(\ell/b)}(\varphi)\leq \ell^n.
\]
\item\label{item:properties:2} The mass in \eqref{eq:Lambda} depends only on the $(\ell-1)$-jet of $F$. Every such jet with invertible linear part is represented by a biholomorphic germ.
\item\label{item:properties:3} For $0<b\leq b'$, we have
\[
 e^{(\ell,k,j)}(b\varphi)\leq e^{(\ell,k,j)}(b'\varphi)
 \leq (b'/b)^n e^{(\ell,k,j)}(b\varphi).
\]
For $0<a\leq a'$, we have
\[
 e^{(a)}(\varphi)\leq e^{(a')}(\varphi)\leq(a'/a)^n e^{(a)}(\varphi).
\]
Consequently, $e^{(a)}(\varphi)$ is continuous in $a>0$ and $e^{(\ell,k,j)}(b\varphi)$ is continuous in $b>0$. All these numbers are determined by $\mathscr M(\varphi)$.
\item\label{item:properties:4} We have
\begin{equation}\label{eq:nu}
 \min(\nu(\varphi,0),a)^n\leq e^{(a)}(\varphi)\leq a^{n-1}\min(\nu(\varphi,0),a).
\end{equation}
Consequently $\nu(\varphi,0)=\sup\{a>0:e^{(a)}(\varphi)=a^n\}$, where the supremum of the empty set is taken to be zero.
\end{enumerate}
\end{proposition}

\begin{proof}
\ref{item:properties:1} For $k=0$ we have $u_V=-\infty$, so \eqref{eq:Lambda} gives $e^{(\ell,0,0)}(b\varphi)=e_n(\max(b\varphi,\ell g))=b^n e^{(\ell/b)}(\varphi)$. The inequalities follow by comparison.

\ref{item:properties:2} By \eqref{eq:reference-pullback} it suffices to determine $F^*I_\ell(V)$. This ideal contains $\m^\ell$ and is therefore determined by its image in $A_\ell$. The assertion now follows from the description of $G_\ell$ given above.

\ref{item:properties:3} By adding constants, we may assume that the functions are nonpositive near $0$. For fixed $V,F$ and $0<b\leq b'$, we have
\[
 \frac{b'}b\max(b\varphi,u_V\circ F,\ell g)
 \leq\max(b'\varphi,u_V\circ F,\ell g)
 \leq\max(b\varphi,u_V\circ F,\ell g).
\]
Comparison and homogeneity give the first estimate on taking the supremum over $V,F$. The second follows from the first with $k=j=0$, $b=\ell/a'$ and $b'=\ell/a$, by \ref{item:properties:1}. The two estimates give continuity, and the last assertion follows by density of the positive rationals.

\ref{item:properties:4} Since
\[
 ag\leq\max(\varphi,ag)\leq\min(\nu(\varphi,0),a)g+O(1),
\]
the lower bound in \eqref{eq:nu} follows from the comparison theorem. Comparing with $ag$ in $n-1$ factors and using $\nu(\max(\varphi,ag),0)=\min(\nu(\varphi,0),a)$, we obtain the upper bound. Thus $e^{(a)}(\varphi)=a^n$ if and only if $a\leq\nu(\varphi,0)$.
\end{proof}

\subsubsection{Comparison with analytic singularities}\label{sec:analytic-comparison}
Let $I=(f_1,\ldots,f_k)\ne(0)$ and choose a ball $U$ centered at $0$ on which the generators are holomorphic. Let $X$ be the normalization of the closure of the graph of
\[
 U\setminus V(I)\ni z\longmapsto[f_1(z):\cdots:f_k(z)]\in\mathbb P^{k-1}.
\]
This closure is the irreducible component of the analytic set defined by $f_i(z)w_j=f_j(z)w_i$, $1\leq i<j\leq k$, in $U\times\mathbb P^{k-1}$ which meets $(U\setminus V(I))\times\mathbb P^{k-1}$. The induced map $\pi\colon X\to U$ is proper since the normalization is finite (see \cite[Chapter~II, Definition~7.9 and Theorem~7.12]{De12}) and the projection is proper. It is an isomorphism over $U\setminus V(I)$. On the chart $\{w_i\ne0\}$ we have $f_j\circ\pi=(f_i\circ\pi)w_j/w_i$, so $I\OO_X$ is locally principal.

\begin{lemma}\label{lem:analytic-domination}
Let $c>0$ and let $I$ be a nonzero ideal of $R_n$. Let $\pi\colon X\to U$ be a normal modification such that $I\OO_X$ is locally principal, for instance the normalized graph constructed above. Then a psh germ $w$ satisfies $w\leq c\varphi_I+O(1)$ if and only if
\[
 \nu_E(w)\geq c\,\nu_E(\varphi_I)
\]
for every prime component $E$ of the divisor of $I\OO_X$ meeting $\pi^{-1}(0)$. The center of $E$ may have positive dimension.
\end{lemma}

\begin{proof}
The necessity follows by composing with $\pi$ and taking generic Lelong numbers along $E$.

Conversely, let $x\in\pi^{-1}(0)$ and let $f$ be a generator of $I\OO_X$ in a neighborhood of $x$. Since
\[
 \varphi_I\circ\pi=\log|f|+O(1),
\]
it follows from Siu's decomposition theorem and the Poincar\'e--Lelong formula (see \cite{Si74} and \cite[formula~(6.19)]{Dem}) that
\[
 dd^c(w\circ\pi)\geq c\,dd^c\log|f|
\]
on the regular part of this neighborhood. Hence $w\circ\pi-c\log|f|$ has a psh representative there.

We show that this function is bounded above near $x$. We may assume that $x$ is a singular point of $X$. Take a finite projection of a neighborhood of $x$ onto a ball in $\C^n$. Since $X$ is normal, the image of the singular locus is an analytic set of codimension at least two. Outside this set, the maximum of the function over the fibers is psh, by properness and removable singularities across the branch locus. At each point of this set, we choose a complex disc whose boundary avoids the set. Applying the maximum principle on almost all sufficiently small parallel translates of the disc, we obtain a uniform upper bound almost everywhere near the point, hence everywhere outside the set by the submean inequality. It follows that
\[
 w\circ\pi\leq c\varphi_I\circ\pi+O(1)
\]
almost everywhere near $\pi^{-1}(0)$. By compactness of $\pi^{-1}(0)$ and properness of $\pi$, we obtain $w\leq c\varphi_I+O(1)$ almost everywhere near $0$, hence everywhere by taking averages over balls.
\end{proof}

\subsection{Lelong pseudodistances}\label{sec:distance}

\subsubsection{Comparison of mixed Monge--Amp\`ere masses}\label{sec:mixed-mass-comparison}
Let $1\leq m\leq n$ and $u_1,\ldots,u_m,w_1,\ldots,w_{n-m}\in\mathcal E_{\mathrm{loc}}$. Then
\begin{equation}\label{eq:holder-cegrell}
\begin{aligned}
 &\mathrm{MA}_0(u_1,\ldots,u_m,w_1,\ldots,w_{n-m})\\
 &\quad\leq
 \prod_{j=1}^m
 \big(\mathrm{MA}_0(u_j^{[m]},w_1,\ldots,w_{n-m})\big)^{1/m}.
\end{aligned}
\end{equation}
Here and below, we omit $w_1,\ldots,w_{n-m}$ if $m=n$. The inequality is clear for $m=1$. Assume that $m\geq2$. Subtracting constants if necessary, we may assume that all the functions belong to $\mathcal E(B)$ for some ball $B$ centered at $0$. For $\epsilon>0$ put
\[
 v_i=\frac{u_i}{\big(\mathrm{MA}_0(u_i^{[m]},w_1,\ldots,w_{n-m})+\epsilon\big)^{1/m}},
 \qquad 1\leq i\leq m.
\]
Keeping $w_1,\ldots,w_{n-m}$ fixed, we choose the first $m$ factors from $v_1,\ldots,v_m$, allowing repetitions, so that the mixed mass is maximal. Among all such choices, take one in which some index $i$ occurs as often as possible. If another index $j$ occurs, consider the two masses obtained by replacing $(v_i,v_j)$ by $(v_i,v_i)$ and $(v_j,v_j)$, respectively. By the reversed Alexandrov--Fenchel inequality (see \cite[Theorem 1.4]{KR21}), the product of these masses is at least the square of the maximum. Hence both masses are maximal. The first replacement increases the number of occurrences of $i$, a contradiction. Thus for some $i$ we have
\[
 \mathrm{MA}_0(v_1,\ldots,v_m,w_1,\ldots,w_{n-m})
 \leq\mathrm{MA}_0(v_i^{[m]},w_1,\ldots,w_{n-m})\leq1.
\]
Substituting the expressions for the $v_i$ and letting $\epsilon\downarrow0$, we get \eqref{eq:holder-cegrell}.

\begin{proposition}\label{lem:mixed-comparison-correction}
Let $u,v,w_1,\ldots,w_{n-1}\in\mathcal E_{\mathrm{loc}}$ and $h$ be a nonpositive psh germ such that $v+h\leq u+O(1)$. Subtracting constants if necessary, we may assume that $u,v\leq0$. Put $\varphi=\max(h,u)$. Then $\varphi\in\mathcal E_{\mathrm{loc}}$, $v+\varphi\leq u+O(1)$ and
\begin{equation}\label{eq:ce-correction}
\begin{aligned}
 \mathrm{MA}_0(u-v,w_1,\ldots,w_{n-1})
 &\leq\mathrm{MA}_0(\varphi,w_1,\ldots,w_{n-1})\\
 &\leq e_n(\varphi)^{1/n}\prod_{j=1}^{n-1}e_n(w_j)^{1/n}.
\end{aligned}
\end{equation}\enlargethispage{-\baselineskip}
For $n=1$, we omit $w_1,\ldots,w_{n-1}$ and set the empty product equal to $1$. If $b_i\geq0$ and $w_i\geq b_i g-O(1)$ for all $i$, then
\begin{equation}\label{eq:ce-log-background}
 \mathrm{MA}_0(u-v,w_1,\ldots,w_{n-1})\leq \left(\prod_{i=1}^{n-1}b_i\right)\nu(h,0).
\end{equation}
If $n\geq2$, then for every $1\leq k<n$ we have
\begin{equation}\label{eq:ce-lower-directed}
 e_k(u)-e_k(v)\leq
 k\,e_n(u)^{(k-1)/(n-1)}\nu(h,0)^{(n-k)/(n-1)}.
\end{equation}
For $k=1$ the right-hand side of \eqref{eq:ce-lower-directed} is understood to be $\nu(h,0)$. If $u\geq ag-O(1)$ for some $a>0$, then for all $1\leq k\leq n$ we have
\begin{equation}\label{eq:ce-log-directed}
 e_k(u)-e_k(v)\leq ka^{k-1}\nu(h,0).
\end{equation}
\end{proposition}

\begin{proof}
Since $u\leq\varphi\leq0$, we have $\varphi\in\mathcal E_{\mathrm{loc}}$. Moreover,
\[
 v+\varphi=\max(v+h,v+u)\leq u+O(1).
\]
Thus \eqref{eq:ce-correction} follows from \eqref{eq:mixedcomparison}, multilinearity and \eqref{eq:holder-cegrell} with $m=n$.

If $w_i\geq b_i g-O(1)$ for $1\leq i\leq n-1$, then by \eqref{eq:mixedcomparison} we have
\[
\begin{aligned}
 \mathrm{MA}_0(\varphi,w_1,\ldots,w_{n-1})
 &\leq b_1\cdots b_{n-1}\nu(\varphi,0)\\
 &\leq b_1\cdots b_{n-1}\nu(h,0),
\end{aligned}
\]
where the last inequality follows from $\varphi\geq h$. This proves \eqref{eq:ce-log-background}.

Fix $1\leq k\leq n$. By \eqref{eq:holder-cegrell} with $m=k$ and the arithmetic--geometric mean inequality, we have
\[
 k\mathrm{MA}_0(v,u^{[k-1]},g^{[n-k]})\leq e_k(v)+(k-1)e_k(u).
\]
Hence, by \eqref{eq:ce-correction},
\begin{equation}\label{eq:ce-telescope}
\begin{aligned}
 e_k(u)-e_k(v)&\leq k\big(e_k(u)-\mathrm{MA}_0(v,u^{[k-1]},g^{[n-k]})\big)\\
 &\leq k\mathrm{MA}_0(\varphi,u^{[k-1]},g^{[n-k]}).
\end{aligned}
\end{equation}
If $u\geq ag-O(1)$, we can replace each of the $k-1$ factors $u$ in the last expression by $ag$ to obtain the upper bound $ka^{k-1}\nu(\varphi,0)\leq ka^{k-1}\nu(h,0)$. This proves \eqref{eq:ce-log-directed}.

For $1<k<n$, applying \eqref{eq:holder-cegrell} with $m=n-1$ and keeping $\varphi$ fixed, we get
\begin{align*}
 \mathrm{MA}_0(\varphi,u^{[k-1]},g^{[n-k]})
 &\leq (\mathrm{MA}_0(\varphi,u^{[n-1]}))^{(k-1)/(n-1)}
       (\nu(\varphi,0))^{(n-k)/(n-1)}\\
 &\leq e_n(u)^{(k-1)/(n-1)}\nu(h,0)^{(n-k)/(n-1)}.
\end{align*}
The last inequality follows from $\varphi\geq u$ and $\varphi\geq h$. Combining this estimate with \eqref{eq:ce-telescope}, we obtain \eqref{eq:ce-lower-directed}. For $k=1$ it suffices to take Lelong numbers in the inequality $v+h\leq u+O(1)$.
\end{proof}

\begin{corollary}\label{lem:witness}
Let $u,v$ be psh germs and let $h$ be a nonpositive psh germ such that $v+h\leq u+O(1)$. For $b>0$ and $w\in\mathcal E_{\mathrm{loc}}$, put
\[
 \varphi=\max(bu,w),\qquad \psi=\max(bv,w).
\]
Then $\varphi,\psi\in\mathcal E_{\mathrm{loc}}$ and
\begin{equation}\label{eq:ce-test}
 e_k(\varphi)-e_k(\psi)
 \leq k\mathrm{MA}_0(\max(bh,w),w^{[k-1]},g^{[n-k]}),
 \qquad 1\leq k\leq n.
\end{equation}
For $1<k<n$, we have
\[
\begin{aligned}
 &\mathrm{MA}_0(\max(bh,w),w^{[k-1]},g^{[n-k]})\\
 &\qquad\leq e_n(w)^{(k-1)/(n-1)}
 \big(b\nu(h,0)\big)^{(n-k)/(n-1)}.
\end{aligned}
\]
If $w\geq ag-O(1)$ for some $a>0$, then
\[
 \mathrm{MA}_0(\max(bh,w),w^{[k-1]},g^{[n-k]})
 \leq a^{k-1}b\nu(h,0),\qquad 1\leq k\leq n.
\]
In particular,
\begin{equation}\label{eq:oneway}
 e_n(\varphi)-e_n(\psi)
 \leq na^{n-1}b\nu(h,0).
\end{equation}
Moreover, if $u\leq v+O(1)$, then $e_k(\varphi)\geq e_k(\psi)$ for $1\leq k\leq n$.
\end{corollary}

\begin{proof}
Subtracting constants, we may assume that $u,v,w\leq0$. Since $\varphi,\psi\geq w$, both belong to $\mathcal E_{\mathrm{loc}}$. We have
\[
 \psi+bh=\max(b(v+h),w+bh)\leq\varphi+O(1).
\]
Applying \eqref{eq:ce-telescope} to $\varphi,\psi$ and $bh$, then using $\varphi\geq w$ and \eqref{eq:mixedcomparison}, we get \eqref{eq:ce-test}. Since $\max(bh,w)\geq w$ and $\nu(\max(bh,w),0)\leq b\nu(h,0)$, the remaining estimates follow as in the proof of Proposition~\ref{lem:mixed-comparison-correction}. Finally, if $u\leq v+O(1)$, then $\varphi\leq \psi+O(1)$, whence $e_k(\varphi)\geq e_k(\psi)$.
\end{proof}

The constant $n$ in \eqref{eq:oneway} is optimal even for radial functions. Indeed, take $a=b=1$, $u=w=g$, $v=(1-\epsilon)g$, $h=\epsilon g$ and let $\epsilon\downarrow0$.

\subsubsection{Continuity and invariance of radial and jet masses}\label{sec:invariance}
\begin{theorem}\label{thm:rho}
The functions $\delta$ and $\rho$ are finite pseudodistances on $\PSH(\C^n,0)$. For all $u,v\in\PSH(\C^n,0)$ we have
\begin{equation}\label{eq:rho-bounds}
 |\nu(u,0)-\nu(v,0)|\leq\rho(u,v)\leq\delta(u,v)\leq\nu(u,0)+\nu(v,0).
\end{equation}
If $a,b>0$ and $\varphi\in\mathcal L_a$, then
\begin{equation}\label{eq:delta-mass}
 \big|e_n\big(\max(bu,\varphi)\big)-e_n\big(\max(bv,\varphi)\big)\big|
 \leq na^{n-1}b\delta(u,v).
\end{equation}
For all admissible parameters we have
\begin{align}
 |e^{(a)}(u)-e^{(a)}(v)|&\leq na^{n-1}\rho(u,v),\label{eq:rho-radial}\\
 |e^{(\ell,k,j)}(bu)-e^{(\ell,k,j)}(bv)|&\leq n\ell^{n-1}b\rho(u,v).\label{eq:rho-jet}
\end{align}
Moreover, $\rho$ induces a pseudodistance on the set of $Z_0$-equivalence classes. If $n\geq2$, $u,v\in\mathcal E_{\mathrm{loc}}$ and $e_n(u),e_n(v)\leq c$ for some $c>0$, then for $1\leq k<n$ we have
\begin{equation}\label{eq:ce-orbit}
 |e_k(u)-e_k(v)|\leq k c^{(k-1)/(n-1)}\rho(u,v)^{(n-k)/(n-1)}.
\end{equation}
The exponent $(n-k)/(n-1)$ is optimal even when $c=1$.
\end{theorem}

\begin{proof}
Let $h$ be a common correction for $u$ and $v$. If $u'\simeq u$ and $v'\simeq v$, then $h-d$ is a common correction for $u'$ and $v'$ for $d$ sufficiently large. Hence
\[
 \delta(u',v')=\delta(u,v),\qquad \rho(u',v')=\rho(u,v).
\]
Since $u+v-d$ is a common correction for $u$ and $v$ for $d$ sufficiently large, we have
\[
 \rho(u,v)\leq\delta(u,v)\leq\nu(u,0)+\nu(v,0).
\]
On the other hand, for every $F\in\Bih(\C^n,0)$ and every common correction $h$ for $u$ and $v\circ F$, we have
\[
 |\nu(u,0)-\nu(v,0)|
 =|\nu(u,0)-\nu(v\circ F,0)|\leq\nu(h,0).
\]
Taking successively the infima over $h$ and $F$, we obtain \eqref{eq:rho-bounds}.

Clearly $\delta(u,u)=0$ and $\delta(u,v)=\delta(v,u)$. If $h_1$ and $h_2$ are common corrections for $u,v$ and $v,w$, respectively, then $h_1+h_2$ is a common correction for $u,w$. Hence $\delta$ satisfies the triangle inequality.

Composing the inequalities in Definition~\ref{def:rho} with $F$ and $F^{-1}$, we get
\[
 \delta(u\circ F,v\circ F)=\delta(u,v).
\]
In particular,
\[
 \delta(u,v\circ F)=\delta(v,u\circ F^{-1}),
\]
which gives $\rho(u,v)=\rho(v,u)$. Moreover, for all $F,G\in\Bih(\C^n,0)$ we have
\[
\begin{aligned}
 \rho(u,w)
 &\leq\delta(u,w\circ G\circ F)\\
 &\leq\delta(u,v\circ F)+\delta(v\circ F,w\circ G\circ F)\\
 &=\delta(u,v\circ F)+\delta(v,w\circ G).
\end{aligned}
\]
Taking the infimum over $F,G$ proves the triangle inequality for $\rho$. The same operations on corrections of Lelong number zero show that $\sim_{Z_0}$ is an equivalence relation. Since $u\sim_{Z_0}v$ implies $\rho(u,v)=0$, $\rho$ is well defined on the $Z_0$-classes.

Recall that $\mathcal E_{\mathrm{loc}}$ is invariant under biholomorphic changes of coordinates. Indeed, subtracting a constant, we may assume that a germ in $\mathcal E_{\mathrm{loc}}$ has a representative in $\mathcal E(B)$ on a small ball $B$. By locality, we can take a function in $\mathcal F(B)$ which coincides with this representative near $0$. Note that $F^{-1}(B)$ is hyperconvex and that the pullbacks of the approximants in $\mathcal E_0(B)$ belong to $\mathcal E_0(F^{-1}(B))$ and have the same total Monge--Amp\`ere masses. Thus the pullback belongs to $\mathcal F(F^{-1}(B))$ and hence, by locality, to $\mathcal E$ on a smaller ball centered at $0$ (see \cite[Theorems~1.1 and~2.4]{Bl06}).

For every $w\in\mathcal E_{\mathrm{loc}}$ we have
\[
 (dd^c(w\circ F))^k\wedge(dd^c(g\circ F))^{n-k}
 =F^*\big((dd^cw)^k\wedge(dd^cg)^{n-k}\big).
\]
Indeed, this follows by a change of variables for bounded approximants and then by decreasing convergence. Since $g\circ F\simeq g$, by \eqref{eq:mixedcomparison} we get
\[
 e_k(w\circ F)=e_k(w).
\]

Let $h$ be a common correction for $u$ and $v$. Applying \eqref{eq:oneway} of Corollary~\ref{lem:witness} to $(u,v)$ and $(v,u)$ and taking the infimum over $h$, we obtain \eqref{eq:delta-mass}.

Since $g\circ F\simeq g$, we have
\[
 e^{(a)}(v\circ F)
 =e_n\big(\max(v,ag)\circ F\big)=e^{(a)}(v).
\]
Applying \eqref{eq:delta-mass} to $u$ and $v\circ F$ with $b=1$ and $\varphi=ag$ and taking the infimum over $F$, \mbox{we obtain~\eqref{eq:rho-radial}}.

Since $\max(u_V\circ F,\ell g)\in\mathcal L_\ell$ for all $V,F$ in \eqref{eq:Lambda}, taking the suprema in \eqref{eq:delta-mass} over the same family of weights gives
\[
 |e^{(\ell,k,j)}(bu)-e^{(\ell,k,j)}(bv)|\leq n\ell^{n-1}b\delta(u,v).
\]
Replacing $v$ by $v\circ F$, using the invariance of the jet masses and taking the infimum over $F$, we obtain \eqref{eq:rho-jet}.

Finally, assume that $n\geq2$ and $u,v\in\mathcal E_{\mathrm{loc}}$. Applying \eqref{eq:ce-lower-directed} to $u,v\circ F$ and $v\circ F,u$ with the same common correction, and taking successively the infima over the common corrections and over $F$, we get \eqref{eq:ce-orbit}. The optimality of the exponent follows from Example~\ref{ex:cegrell-sharp-growth}.
\end{proof}

Let $\pi\colon(Y,p)\to(\C^n,0)$ be a holomorphic map of generic rank $n$, where $(Y,p)$ is a smooth germ of dimension $n$. We compute the Lelong numbers at $p$ in local coordinates centered at $p$. By \cite[Theorem~2]{Favre}, there exists a constant $c>0$ such that
\begin{equation}\label{eq:pullback-lelong-bound}
 \nu(h\circ\pi,p)\leq c\nu(h,0)
\end{equation}
for every psh germ $h$ at $0$.

For psh germs $u,v$ at $0$, we compose the inequalities in Definition~\ref{def:rho} with $\pi$, apply \eqref{eq:pullback-lelong-bound} to the common correction and take the infimum to obtain
\begin{equation}\label{eq:pullback-distance-bound}
 |\nu(u\circ\pi,p)-\nu(v\circ\pi,p)|
 \leq c\delta(u,v).
\end{equation}

Let $\pi\colon X\to U$ be a normal modification as in Section~\ref{sec:jet-invariants} and $E$ a prime divisor on $X$ such that $0\in\pi(E)$. Set
\[
 \kappa_E=1+\ord_E(\det D\pi),
\]
where $D\pi$ denotes the complex differential of $\pi$ in local coordinates near a general point of $E$ in $X_{\mathrm{reg}}$. Then for every psh germ $h$ at $0$ we have
\[
 \nu_E(h)\leq\kappa_E\nu(h,0).
\]
Indeed, let $t>0$ be such that $t\nu(h,0)<1$. By Skoda's integrability theorem \cite{Sk72}, $e^{-2th}$ is integrable near $0$. Let $s$ be a local defining function of $E$ near a general point of $E$ over this neighborhood. By the Siu decomposition, we have
\[
 h\circ\pi\leq\nu_E(h)\log|s|+O(1).
\]
Since $\det D\pi$ is a unit times $s^{\kappa_E-1}$, by a change of variables we obtain that
\[
 |s|^{2(\kappa_E-1-t\nu_E(h))}
\]
is locally integrable. Hence $t\nu_E(h)<\kappa_E$. Letting $t\uparrow1/\nu(h,0)$ if $\nu(h,0)>0$ and $t\to+\infty$ otherwise, we obtain the desired inequality. Applying this inequality to the common corrections, we obtain
\begin{equation}\label{eq:divisorial-distance-bound}
 |\nu_E(u)-\nu_E(v)|\leq\kappa_E\delta(u,v).
\end{equation}

\begin{theorem}\label{thm:invariance}
Let $\varphi,\psi\in\PSH(\C^n,0)$ be such that $\varphi\sim_{Z_0}\psi$. Then
\[
 \mathscr M(\varphi)=\mathscr M(\psi).
\]
Moreover, if \eqref{eq:Z0} holds with $F=\mathrm{id}$, then for every $u\in\mathcal L$ and every $b>0$ we have
\[
 e_n\big(\max(b\varphi,u)\big)
 =e_n\big(\max(b\psi,u)\big).
\]
\end{theorem}

\begin{proof}
The first assertion follows from \eqref{eq:rho-radial} and \eqref{eq:rho-jet} since $\rho(\varphi,\psi)=0$. For $F=\mathrm{id}$ in \eqref{eq:Z0} we have $\delta(\varphi,\psi)=0$, so \eqref{eq:delta-mass} gives the second assertion.
\end{proof}

\smallskip\noindent\emph{Contraction under maxima.} Let $u,v,w$ be psh germs. If $h$ is a common correction for $u$ and $v$, then
\[
 \max(u,w)+h=\max(u+h,w+h)\leq\max(v,w).
\]
Interchanging $u$ and $v$, we see that $h$ is also a common correction for $\max(u,w)$ and $\max(v,w)$. Hence
\begin{equation}\label{eq:maximum-contraction}
 \delta\big(\max(u,w),\max(v,w)\big)\leq\delta(u,v).
\end{equation}
If $0<a\leq b$, then near $0$ we have
\[
 \max(u,ag)+(b-a)g\leq \max(u,bg)\leq \max(u,ag).
\]
Since $\nu(g,0)=1$, we get
\begin{equation}\label{eq:radial-level-contraction}
 \delta(\max(u,ag),\max(u,bg))\leq |a-b|,\qquad a,b>0.
\end{equation}

\subsubsection{Distance to the class of logarithmically bounded germs}\label{sec:distance-to-log-class}

\begin{proposition}\label{prop:radial-projection}
Let $u\in\PSH(\C^n,0)$ and let $c>0$. Then
\begin{equation}\label{eq:radial-projection}
 \inf_{v\in\mathcal L_{c}}\rho(u,v)
 =\inf_{v\in\mathcal L_{c}}\delta(u,v)
 =\rho(u,\max(u,cg))=\delta(u,\max(u,cg)).
\end{equation}
Moreover, for every psh germ $v$ we have
\begin{align*}
 \delta(\max(u,cg),\max(v,cg))&\leq\delta(u,v),\\
 \rho(\max(u,cg),\max(v,cg))&\leq\rho(u,v).
\end{align*}
The image of $\mathcal L_c$ in the quotient space modulo $\rho=0$ is closed. The common value in \eqref{eq:radial-projection} is a $1$-Lipschitz function of $u$ with respect to $\rho$ and satisfies
\begin{equation}\label{eq:radial-projection-profile}
 \delta(u,\max(u,cg))\geq\sup_{b>c}
 \frac{e^{(b)}(u)-e^{(c)}(u)}{nb^{n-1}}.
\end{equation}
\end{proposition}

\begin{proof}
Let $v\in\mathcal L_c$ and let $h$ be a common correction for $u$ and $v$. Since $cg\leq v+O(1)$ and $v+h\leq u$, we get $cg+h\leq u+O(1)$. Consequently,
\[
 \max(u,cg)+h\leq u+O(1),\qquad u+h\leq \max(u,cg).
\]
Subtracting a constant from $h$ and then taking the infimum, we obtain
\[
 \delta(u,\max(u,cg))\leq\delta(u,v).
\]
Equality holds for $v=\max(u,cg)\in\mathcal L_c$. Since $\mathcal L_c$ is invariant under biholomorphic changes of coordinates, the infima of $\rho(u,v)$ and $\delta(u,v)$ over $v\in\mathcal L_c$ coincide. This proves \eqref{eq:radial-projection} since $\rho\leq\delta$.

The estimate for $\delta$ follows from \eqref{eq:maximum-contraction}. Since $\max(v\circ F,cg)\simeq \max(v,cg)\circ F$, taking the infimum over $F$ gives the estimate for $\rho$. By the triangle inequality, the distance to $\mathcal L_c$ is $1$-Lipschitz with respect to $\rho$. If this distance vanishes at $u$, then \eqref{eq:radial-projection} gives $\rho(u,\max(u,cg))=0$. Since $\max(u,cg)\in\mathcal L_c$, the image of $\mathcal L_c$ in the quotient space is closed.

For every $b>c$ we have
\[
 e^{(b)}(\max(u,cg))=e^{(c)}(u).
\]
Hence by \eqref{eq:rho-radial} and \eqref{eq:radial-projection} we get
\[
 \frac{e^{(b)}(u)-e^{(c)}(u)}{nb^{n-1}}
 \leq\rho(u,\max(u,cg))
 =\delta(u,\max(u,cg)).
\]
Taking the supremum over $b>c$, we obtain \eqref{eq:radial-projection-profile}.
\end{proof}

Since $\mathcal L_a\nearrow\mathcal L$ as $a\to+\infty$, it follows from \eqref{eq:radial-projection} that
\[
 \lim_{a\to+\infty}\delta(v,\max(v,ag))
 =\lim_{a\to+\infty}\inf_{w\in\mathcal L_a}\delta(v,w)
 =\inf_{w\in\mathcal L}\delta(v,w)
\]
for every psh germ $v$. Thus the assumption on $v$ in Theorem~\ref{intro:A}\,\ref{item:main:2} is equivalent to $v$ belonging to the $\delta$-closure of $\mathcal L$.

\subsection{Extremal corrections and mixed masses}\label{sec:corrections}\label{subsec:ordered-radial}

\begin{lemma}\label{lem:residual-positive-form}
Let $n\geq2$, $l\geq1$, and $\varphi_1,\ldots,\varphi_{n-2},\psi_1,\ldots,\psi_l\in\mathcal E_{\mathrm{loc}}$. Then the matrix
\[
 \bigl(\mathrm{MA}_0(\psi_i,\psi_j,\varphi_1,\ldots,\varphi_{n-2})\bigr)_{1\leq i,j\leq l}
\]
is positive semidefinite.
\end{lemma}

\begin{proof}
Let $a_1,\ldots,a_l$ be real numbers and put
\[
 v=\sum_{a_i>0}a_i\psi_i,\qquad w=\sum_{a_i<0}(-a_i)\psi_i.
\]
Both $v$ and $w$ belong to $\mathcal E_{\mathrm{loc}}$. By multilinearity, the quadratic form of the above matrix at $(a_1,\ldots,a_l)$ is
\[
 \mathrm{MA}_0(v-w,v-w,\varphi_1,\ldots,\varphi_{n-2}).
\]
By \eqref{eq:holder-cegrell} with $m=2$, this quantity is bounded from below by
\[
 \left(
 \sqrt{\mathrm{MA}_0(v^{[2]},\varphi_1,\ldots,\varphi_{n-2})}
 -\sqrt{\mathrm{MA}_0(w^{[2]},\varphi_1,\ldots,\varphi_{n-2})}
 \right)^2\geq0.
\]
\end{proof}

\subsubsection{Attainment in fixed coordinates}
\label{sec:attainment-fixed-coordinates}

\phantomsection\label{not:corr}%
Let $B$ be a ball centered at $0$. For $u,v\in\PSH^-(B)$ we put
\begin{equation}\label{eq:comparison-envelope}
 \phi_B(u,v)=\left(\sup\{w\in\PSH^-(B):
 v+w\leq u,\ u+w\leq v\}\right)^*.
\end{equation}
Since $u+v$ belongs to the family in \eqref{eq:comparison-envelope}, we have
\[
 \phi_B(u,v)\in\PSH^-(B),\qquad
 u+v\leq\phi_B(u,v)\leq0.
\]
The supremum in \eqref{eq:comparison-envelope} coincides almost everywhere with $\phi_B(u,v)$. Hence
\[
 v+\phi_B(u,v)\leq u,\qquad u+\phi_B(u,v)\leq v
\]
almost everywhere on $B$ and therefore everywhere on $B$ by plurisubharmonicity. Thus $\phi_B(u,v)$ is the largest common correction for $u$ and $v$ on $B$.

\begin{proposition}\label{prop:locally-bounded-attainment}
Let $u,v\in\PSH^-(B)$ be such that $\max(u,v)\in\mathcal E(B)$. Then
\[
\nu(\phi_B(u,v),0)=\delta(u,v).
\]
Moreover,
\begin{enumerate}
\item For every ball $B_s\Subset B$ centered at $0$, there exists $\varphi\in\mathcal E(B)$ such that $(dd^c\varphi)^n=0$ near $0$ and
\begin{equation}\label{eq:ce-local-glue}
w+\varphi\leq\phi_B(u,v)\quad\text{on }B_s
\end{equation}
for every common correction $w$ of $u,v$ on $B_s$.

\item If $u,v\in\mathcal E(B)$, then $\phi_B(u,v)\in\mathcal E(B)$.

\item If $\max(u,v)$ is locally bounded on $B\setminus\{0\}$, then every common correction $w$ of the germs $u,v$ at $0$ satisfies
\[
w\leq\phi_B(u,v)+O(1).
\]
\end{enumerate}
\end{proposition}

\begin{proof}
Fix $s>0$ with $B_s\Subset B$. For every common correction $w$ on $B_s$, we have
\[
 w+2\max(u,v)\leq u+v.
\]
For each integer $j\geq1$, we put
\[
 \varphi_j=\Big(\sup\big\{h\in\PSH^-(B):
 h\leq\max(2u,2v,-j)
 \text{ on }B\setminus\overline B_{s/2}\big\}\Big)^*.
\]
The obstacle $\max(2u,2v,-j)$ is admissible and upper semicontinuous. Thus $\max(2u,2v,-j)\leq\varphi_j\leq0$ on $B$ and $\varphi_j=\max(2u,2v,-j)$ on $B\setminus\overline B_{s/2}$. Since $B_{s/2}\Subset B$, by \cite[Proposition~9.1]{BT82}, there exists a bounded psh function on $B$ which coincides with $\varphi_j$ outside $B_{s/2}$, dominates $\varphi_j$ and whose Monge--Amp\`ere measure vanishes on $B_{s/2}$. By the maximum principle, this function is nonpositive and hence, by the definition of $\varphi_j$, it is equal to $\varphi_j$. Thus
\[
 (dd^c\varphi_j)^n=0\quad\text{on }B_{s/2}.
\]
The sequence $(\varphi_j)$ decreases to a function $\varphi\geq2\max(u,v)$. Thus $\varphi\in\mathcal E(B)$ and, by \cite[Theorem~4.5]{Ce04},
\[
 (dd^c\varphi)^n=0\quad\text{on }B_{s/2},\qquad
 \varphi=2\max(u,v)\quad\text{on }B\setminus\overline B_{s/2}.
\]

Since
\[
 w+\varphi\leq u+v
 \quad\text{on }B_s\setminus\overline B_{s/2},
\]
the function $\max(w+\varphi,u+v)$ on $B_s$ extends to a psh function on $B$ by setting it equal to $u+v$ on $B\setminus B_s$. Since $\varphi\leq0$, both $w+\varphi$ and $u+v$ are common corrections on $B_s$. Thus the extension is a common correction on $B$, which proves \eqref{eq:ce-local-glue}.

By comparison, $\nu(\varphi,0)^n\leq e_n(\varphi)=0$. Taking Lelong numbers in \eqref{eq:ce-local-glue} and then the infimum over all common correction germs $w$ gives $\nu(\phi_B(u,v),0)\leq\delta(u,v)$. The reverse inequality follows by taking $w=\phi_B(u,v)$. If $u,v\in\mathcal E(B)$, then $\phi_B(u,v)\in\mathcal E(B)$ since $u+v\in\mathcal E(B)$ and $u+v\leq\phi_B(u,v)\leq0$.

Assume that $\max(u,v)$ is locally bounded outside $0$. Let $w$ be a common correction for $u,v$ on a ball $B_s\Subset B$ centered at $0$. For $c>0$ sufficiently large we have
\[
 w-c\leq w+2\max(u,v)\leq u+v
 \quad\text{on }B_s\setminus B_{s/2}.
\]
As in the proof of \eqref{eq:ce-local-glue}, we get
\[
 w-c\leq\phi_B(u,v)\quad\text{on }B_s.
\]

Let $B'$ be another ball centered at $0$ and let $u',v'\in\PSH^-(B')$ be such that $u'\simeq u$ and $v'\simeq v$. For $c$ sufficiently large, $\phi_{B'}(u',v')-c$ is a common correction for $u,v$ near $0$. Applying the above estimate in both directions, we obtain
\[
 \phi_{B'}(u',v')\simeq\phi_B(u,v).
\]
\end{proof}

\subsubsection{One-sided comparison of singularities}
\label{sec:correction-costs}

\leavevmode\phantomsection\label{not:direct}%
We use the one-sided Lelong comparison cost $\nu^+$ introduced in Section~\ref{intro:orth-duality}. Since we may subtract a constant from $h$, we have
\[
 \nu^+(u,v)=\inf\{\nu(h,0):h\in\PSH(\C^n,0),\ 
 u+h\leq v+O(1)\}.
\]
Taking $h=v$, we get
\[
 0\leq\nu^+(u,v)\leq\nu(v,0).
\]
If $u+h_1\leq v$ and $v+h_2\leq w$, then $u+h_1+h_2\leq w$. Since $\nu(h_1+h_2,0)=\nu(h_1,0)+\nu(h_2,0)$, taking the infimum over $h_1,h_2$, we obtain
\[
 \nu^+(u,w)\leq\nu^+(u,v)+\nu^+(v,w).
\]
Moreover, $\nu^+(u\circ F,v\circ F)=\nu^+(u,v)$ for $F\in\Bih(\C^n,0)$. Every common correction for $u$ and $v$ is admissible in the definitions of both $\nu^+(u,v)$ and $\nu^+(v,u)$. Conversely, the sum of two germs admissible for $\nu^+(u,v)$ and $\nu^+(v,u)$, respectively, is a common correction for $u,v$ since both germs are nonpositive. Thus we obtain
\[
 \max\big(\nu^+(u,v),\nu^+(v,u)\big)
 \leq\delta(u,v)\leq\nu^+(u,v)+\nu^+(v,u)\leq2\delta(u,v).
\]
If $u\leq v+O(1)$, then $\nu^+(u,v)=0$ and hence
\begin{equation}\label{eq:ordered-comparison-cost}
 \delta(u,v)=\nu^+(v,u).
\end{equation}
For psh germs $u,v,u',v'$ we have
\begin{equation}\label{eq:directed-continuity}
 |\nu^+(u,v)-\nu^+(u',v')|\leq\delta(u,u')+\delta(v,v').
\end{equation}
Indeed, apply the triangle inequality in both directions and use $\nu^+\leq\delta$.

\subsubsection{Extremal corrections in the local Cegrell class}\label{sec:cegrell-corrections}

\begin{proposition}\label{prop:delta-attainment}
Let $u,v\in\mathcal E_{\mathrm{loc}}$. After subtracting a common constant, choose a ball $B$ centered at $0$ on which $u,v\in\mathcal E(B)$. Then $\phi_B(u,v)\in\mathcal E(B)$ and $\nu(\phi_B(u,v),0)=\delta(u,v)$. For $1\leq k\leq n$ and $w_1,\ldots,w_{n-k}\in\mathcal E_{\mathrm{loc}}$, we have
\begin{equation}\label{eq:ce-mixed-minimum}
 \mathrm{MA}_0(\phi_B(u,v)^{[k]},w_1,\ldots,w_{n-k})
 =\min_h\mathrm{MA}_0(h^{[k]},w_1,\ldots,w_{n-k}),
\end{equation}
where $h$ ranges over all common corrections of $u$ and $v$ in $\mathcal E_{\mathrm{loc}}$. The minimum is independent of $B$ and is invariant under addition of bounded terms to $u$ and $v$. If $h$ ranges over all nonpositive germs in $\mathcal E_{\mathrm{loc}}$ such that $v+h\leq u$, the same assertions hold with $\phi_B\big(u,\max(u,v)\big)$ and $\nu^+(v,u)$ in place of $\phi_B(u,v)$ and $\delta(u,v)$, respectively. Moreover, $\phi_B\big(u,\max(u,v)\big)$ is the largest nonpositive psh function $h$ on $B$ such that $v+h\leq u$.
\end{proposition}

\begin{proof}
The first two assertions follow from Proposition~\ref{prop:locally-bounded-attainment}. Let $h$ be a germ as in \eqref{eq:ce-mixed-minimum}. By \eqref{eq:ce-local-glue}, there exists $\varphi\in\mathcal E(B)$ such that $h+\varphi\leq\phi_B(u,v)$ near $0$ and $e_n(\varphi)=0$. By \eqref{eq:holder-cegrell}, all mixed masses with $\varphi$ as an argument are equal to zero. Hence
\[
\begin{aligned}
 &\mathrm{MA}_0(\phi_B(u,v)^{[k]},w_1,\ldots,w_{n-k})\\
 &\quad\leq
 \mathrm{MA}_0((h+\varphi)^{[k]},w_1,\ldots,w_{n-k})\\
 &\quad=
 \mathrm{MA}_0(h^{[k]},w_1,\ldots,w_{n-k}).
\end{aligned}
\]
Equality holds for $h=\phi_B(u,v)$, proving \eqref{eq:ce-mixed-minimum}. The minimum is independent of $B$ since the right-hand side involves only germs. Bounded changes in $u,v$ are absorbed by subtracting a constant from $h$ in either direction, without changing its mixed masses.

For $h\leq0$, note that $v+h\leq u$ if and only if $\max(u,v)+h\leq u$. Since $u+h\leq\max(u,v)$, this is equivalent to saying that $h$ is a common correction for $u$ and $\max(u,v)$. Applying the first assertion to $u$ and $\max(u,v)$ and using the equality
\[
 \delta\big(u,\max(u,v)\big)=\nu^+(v,u),
\]
we get the last assertion.
\end{proof}

\section{Monge--Amp\`ere masses and pseudodistances}\label{sec:residual-mass-distance}

\subsection{Extremal comparison functions and mixed masses}\label{sec:extremal}

\leavevmode\phantomsection\label{def:extremal-comparison}Let $u,v\in\mathcal L$. Choose a ball $B$ centered at $0$ so small that $u$ and $v$ are defined and satisfy their logarithmic lower bounds in a neighborhood of $\overline B$. Subtracting the same constant from $u$ and $v$ if necessary, we may assume that $u,v\leq0$ on $B$. By Proposition~\ref{prop:locally-bounded-attainment}, the germ of $\phi_B(u,v)$ at $0$ is independent of $B$ modulo $O(1)$ and is determined by $u$ and $v$ modulo $O(1)$. We denote this germ modulo $O(1)$ by $\phi(u,v)$ and call it the \emph{extremal comparison function} of $u$ and $v$.

\begin{corollary}\label{thm:extremal-comparison}
Let $u,v\in\mathcal L$. Then $\phi(u,v)\in\mathcal L$ and
\[
 e_k(\phi(u,v))=\min_h e_k(h),
 \qquad 1\leq k\leq n,
\]
where the minimum is taken over all common corrections $h\in\mathcal L$ of $u$ and $v$.
\end{corollary}

\begin{proof}
Since $u+v\leq\phi_B(u,v)\leq0$, we have $\phi(u,v)\in\mathcal L$. By Proposition~\ref{prop:locally-bounded-attainment}, we have $h\leq\phi(u,v)+O(1)$ for every common correction $h$ of $u$ and $v$. Since $\phi_B(u,v)$ is a common correction, the result follows from the comparison theorem.
\end{proof}

We have $\phi(u,v)=O(1)$ if and only if a negative constant is a common correction of $u$ and $v$, that is, $u\simeq v$.

If $u,v\in\mathcal L_c$, then subtracting a sufficiently large constant from $cg$ gives a common correction for $u$ and $v$. It follows that $\phi(u,v)\geq cg-O(1)$. Applying the comparison theorem to $n-1$ factors and using $\nu(\phi(u,v),0)=\delta(u,v)$, we obtain
\[
 e_n(\phi(u,v))\leq c^{n-1}\delta(u,v).
\]

\subsection{The Monge--Amp\`ere mass deficit}
\label{siqs0-1}

Let $B$ be a ball centered at the origin. For a Borel set $A\subset B$, we put
\[
 \operatorname{Cap}_B(A)=
 \sup\left\{\int_A(dd^c h)^n : h\in\PSH(B),\ -1\leq h\leq0\right\}.
\]
A property is said to hold quasi-everywhere if it holds outside a set of capacity zero. A function $u$ on $B$ is said to be quasi-continuous if for every $\epsilon>0$ there exists an open set $U\subset B$ such that $\operatorname{Cap}_B(U)<\epsilon$ and $u$ is continuous on $B\setminus U$.

\leavevmode\phantomsection\label{not:obstacle}For a nonpositive obstacle $\chi$ admitting a psh minorant quasi-everywhere, we put
\[
 \phi_B^{\mathrm{obs}}(\chi)=
 \left(\sup\{h\in\PSH^-(B):h\leq\chi\text{ quasi-everywhere on }B\}\right)^* .
\]
By the Choquet lemma, there exists a countable subfamily whose supremum has the same upper semicontinuous regularization. Since the supremum and its upper semicontinuous regularization coincide outside a pluripolar set, the latter is less than or equal to $\chi$ quasi-everywhere.

\begin{lemma}\label{lem:mixed-maximum}
Let $n\geq2$, $u,v,w_1,\ldots,w_{n-2}\in\mathcal E_{\mathrm{loc}}$ and $w=\max(u,v)$. Then
\begin{equation}\label{eq:mixed-maximum}
 \mathrm{MA}_0(u-w,v-w,w_1,\ldots,w_{n-2})=0.
\end{equation}
\end{lemma}

\begin{proof}
For bounded psh functions $u,v$, it follows from the quadratic case of \cite[Theorem~4]{Bl00} that
\[
 (dd^cw)^2=dd^cw\wedge(dd^cu+dd^cv)-dd^cu\wedge dd^cv.
\] Apply this formula to $\max(u,-j)$ and $\max(v,-j)$, and take the product with $dd^c\max(w_1,-j)\wedge\cdots\wedge dd^c\max(w_{n-2},-j)$. Since $\max(\max(u,-j),\max(v,-j))=\max(w,-j)$, the mixed monotone convergence theorem \cite[Theorems~4.2 and~4.5]{Ce04} gives the same identity of measures for $u,v,w,w_1,\ldots,w_{n-2}$. Taking the mass at $0$ and using multilinearity for formal differences gives \eqref{eq:mixed-maximum}.
\end{proof}

Let $u,v\in\mathcal E_{\mathrm{loc}}$ and put $w=\max(u,v)$. For $1\leq k\leq n$ we have
\begin{equation}\label{eq:deficit-telescope}
 D_{k,\mathrm{at}}(u,v)
 =\sum_{j=0}^{k-1}\mathrm{MA}_0(u+v-2w,u^{[j]},v^{[k-1-j]},g^{[n-k]}).
\end{equation}
By \eqref{eq:mixed-maximum}, we can replace $v$ by $w$ in the terms containing $u-w$. The sum of these terms is $e_k(u)-e_k(w)$. Similarly, the sum of the terms containing $v-w$ is $e_k(v)-e_k(w)$. This proves \eqref{eq:deficit-telescope}. If $h\in\mathcal E_{\mathrm{loc}}$ is a common correction of $u$ and $v$, then $2w+h\leq u+v$. Thus, by comparison, for every $w_1,\ldots,w_{n-1}\in\mathcal E_{\mathrm{loc}}$, we have
\begin{equation}\label{eq:deficit-majorant}
\begin{aligned}
 0&\leq \mathrm{MA}_0(u+v-2w,w_1,\ldots,w_{n-1})\\
 &\leq \mathrm{MA}_0(h,w_1,\ldots,w_{n-1}).
\end{aligned}
\end{equation}

\begin{theorem}\label{siq0:main}
Let $u,v\in\mathcal L_c$. Then we have
\begin{equation}\label{siq0:bounds}
 \delta(u,v)^n\leq e_n(\phi(u,v))\leq D_{\mathrm{at}}(u,v)\leq nc^{n-1}\delta(u,v).
\end{equation}
More generally,
\begin{equation}\label{eq:sharp-order-comparison}
 D_{k,\mathrm{at}}(u,v)\leq k c^{k-1}\delta(u,v),
 \qquad 1\leq k\leq n .
\end{equation}
The constant $1$ in the inequality $e_n(\phi(u,v))\leq D_{\mathrm{at}}(u,v)$ and the factor $k$ in \eqref{eq:sharp-order-comparison} are optimal.
\end{theorem}

\begin{proof}
We follow the proof of \cite[Lemma 3.3]{siq-ACLR}, taking into account the masses of the measures at the origin. Choose a sufficiently small ball $B$ centered at $0$ as above and put $w=\max(u,v)$ and $\phi_B=\phi_B(u,v)$. Fix a positive integer $j$ and put
\[
 u_j=\max(u,w-j),\qquad v_j=\max(v,w-j).
\]
\Needspace{5\baselineskip}\noindent%
Put $h_j=\phi_B^{\mathrm{obs}}\big(-\min(j,|u-v|)\big)$. The obstacle is equal to $\min(u_j-w,v_j-w)$ wherever both differences are defined, and we assign it the value zero at the origin if $w(0)=-\infty$. Since $u$ and $v$ are locally bounded on $B\setminus\{0\}$ and $\{0\}$ has capacity zero, the obstacle is quasi-continuous on $B$. We have $-j\leq h_j\leq0$, $h_j+w\leq u_j$ and $h_j+w\leq v_j$ on $B$. Indeed, these inequalities hold almost everywhere, and both sides of each inequality are psh. Since the obstacles decrease and $\phi_B$ is admissible for every $j$, the sequence $(h_j)$ decreases to a function greater than or equal to $\phi_B$. Passing to the limit in the last two inequalities, we see that this function satisfies the two inequalities defining $\phi_B$. Hence $h_j\downarrow \phi_B$.

By \cite[Theorem 2.7]{siq-ACLR}, the measure $(dd^c h_j)^n$ on $B\setminus\{0\}$ is carried by the union of the sets $\{h_j+w=u_j\}$ and $\{h_j+w=v_j\}$. On the first set, applying \cite[Proposition~4.3(a)]{NP09} to $h_j+w\leq u_j$ locally on $B\setminus\{0\}$, we obtain
\[
 \mathbf{1}_{\{h_j+w=u_j\}}(dd^c h_j)^n
 \leq \mathbf{1}_{\{h_j+w=u_j\}}(dd^c (h_j+w))^n
 \leq \mathbf{1}_{\{h_j+w=u_j\}}(dd^c u_j)^n
\]
on $B\setminus\{0\}$. We obtain the same inequality with $v_j$ in place of $u_j$. Since $h_j$ is bounded, $(dd^c h_j)^n$ has no mass at the origin. On the other hand, $w-j\leq u_j,v_j\leq w$, so that $e_n(u_j)=e_n(v_j)=e_n(w)$. Combining these estimates on the punctured ball with the equalities at the origin, we obtain on $B$
\[
 (dd^c h_j)^n+2e_n(w)\delta_0\leq (dd^c u_j)^n+(dd^c v_j)^n.
\]
The sequences $(h_j)$, $(u_j)$ and $(v_j)$ decrease to $\phi_B$, $u$ and $v$, respectively, and all three limits belong to the local Cegrell class. By the continuity of the Monge--Amp\`ere operator along decreasing sequences, we obtain
\[
 (dd^c \phi_B)^n+2e_n(w)\delta_0\leq (dd^c u)^n+(dd^c v)^n.
\]
Evaluating this inequality on $\{0\}$, we obtain $e_n(\phi(u,v))=e_n(\phi_B)\leq D_{\mathrm{at}}(u,v)$.

By \eqref{eq:deficit-telescope} and \eqref{eq:deficit-majorant} with $h=\phi_B$, we have
\[
\begin{aligned}
 D_{k,\mathrm{at}}(u,v)
 &\leq\sum_{j=0}^{k-1}\mathrm{MA}_0(\phi_B,u^{[j]},v^{[k-1-j]},g^{[n-k]})\\
 &\leq k c^{k-1}\nu(\phi_B,0)
 =k c^{k-1}\delta(u,v).
\end{aligned}
\]
In the second inequality we used $u,v\geq cg-O(1)$ and the comparison theorem. This proves \eqref{eq:sharp-order-comparison} and, for $k=n$, the last inequality in \eqref{siq0:bounds}. The first inequality in \eqref{siq0:bounds} follows from $e_n(\phi_B)\geq\nu(\phi_B,0)^n$ and $\nu(\phi_B,0)=\delta(u,v)$. For $u=cg$ and $v=0$, all three quantities in the first two inequalities are equal to $c^n$. Finally, for $u=cg$ and $v=(c-t)g$, $0<t<c$, we have
\[
 \frac{D_{k,\mathrm{at}}(u,v)}{\delta(u,v)}
 =\frac{c^k-(c-t)^k}{t}\longrightarrow k c^{k-1}
 \qquad\text{as }t\downarrow0.
\]
Hence the factor $k$ is optimal.
\end{proof}

\subsection{Convexity and equality in the Minkowski inequality}\label{siqs0-2}
\begin{theorem}\label{siq0:convex}
Let $2\leq k\leq n$. Then $e_k$ is convex on $\mathcal E_{\mathrm{loc}}$. For $u,v\in\mathcal E_{\mathrm{loc}}$ and $0<s<1$ put
\[
 q(t)=e_k\big((1-t)v+tu\big),\qquad
 J_s=(1-s)q(0)+sq(1)-q(s).
\]
Then
\begin{equation}\label{eq:jensen-weighted}
 D_{k,\mathrm{at}}(u,v)^2
 \leq \frac{2k}{(k-1)s(1-s)}\max(q(0),q(1))J_s.
\end{equation}
For $s=1/2$ and $M=(q(0)+q(1))/2$ we have
\begin{equation}\label{eq:ce-jensen}
 D_{k,\mathrm{at}}(u,v)^2
 \leq \frac{8J_{1/2}}{k-1}\left(kM-\frac{k+1}{3}J_{1/2}\right)
 \leq \frac{8k}{k-1}M J_{1/2}.
\end{equation}
The coefficient $2k/((k-1)s(1-s))$ in \eqref{eq:jensen-weighted} and the coefficient $8k/(k-1)$ of $M J_{1/2}$ in \eqref{eq:ce-jensen} are optimal.

Moreover, for $u,v\in\mathcal E_{\mathrm{loc}}$ we have
\[
 e_n(u+v)^{1/n}\leq e_n(u)^{1/n}+e_n(v)^{1/n}.
\]
If $u,v\in\mathcal L_c$ and $e_n(u),e_n(v)>0$, equality holds if and only if $\delta\bigl(u,(e_n(u)/e_n(v))^{1/n}v\bigr)=0$.
\end{theorem}

\begin{proof}
Put $h_t=(1-t)v+tu$ for $0\leq t\leq1$. By \eqref{eq:mixed-maximum} and Lemma~\ref{lem:residual-positive-form}, we have
\[
 \begin{aligned}
 q''(t)&=k(k-1)\mathrm{MA}_0\big((u-v)^{[2]},h_t^{[k-2]},g^{[n-k]}\big)\\
 &=k(k-1)\mathrm{MA}_0\big((u+v-2\max(u,v))^{[2]},h_t^{[k-2]},g^{[n-k]}\big)\geq0.
 \end{aligned}
\]
This proves the convexity of $e_k$. For $\chi(t)=k\mathrm{MA}_0(u+v-2\max(u,v),h_t^{[k-1]},g^{[n-k]})$ we have
\[
 \int_0^1 \chi(t)\,dt
 =\sum_{j=0}^{k-1}\mathrm{MA}_0(u+v-2\max(u,v),u^{[j]},v^{[k-1-j]},g^{[n-k]})=D_{k,\mathrm{at}}(u,v).
\]
Indeed, the first equality follows by expanding the mixed mass by multilinearity and using $k\binom{k-1}{j}\int_0^1 t^j(1-t)^{k-1-j}\,dt=1$. The second equality is \eqref{eq:deficit-telescope}.

For $0\leq t\leq1$ put
\[
 \theta(t)=2\min\left(\frac{t}{s},\frac{1-t}{1-s}\right).
\]
We have $\int_0^1\theta(t)\,dt=1$ and $\theta-\frac12((t-s)\theta)'=1$ for $t\ne s$. Since $(t-s)\theta(t)$ is continuous and vanishes at the endpoints, integration by parts gives
\[
 \begin{aligned}
 D_{k,\mathrm{at}}(u,v)
 &=\int_0^1 \theta(t)\big(\chi(t)+\frac{t-s}{2}\chi'(t)\big)\,dt\\
 &=k\int_0^1\theta(t)\mathrm{MA}_0(u+v-2\max(u,v),h_t+\frac{(k-1)(t-s)}2(u-v),h_t^{[k-2]},g^{[n-k]})\,dt.
 \end{aligned}
\]
We apply the Cauchy--Schwarz inequality first to the form $\mathrm{MA}_0(\cdot,\cdot,h_t^{[k-2]},g^{[n-k]})$ and then to the integral with respect to $\theta(t)\,dt$. Since $q'(t)=k\mathrm{MA}_0(u-v,h_t^{[k-1]},g^{[n-k]})$, we obtain
\[
 \begin{aligned}
 D_{k,\mathrm{at}}(u,v)^2
 &\leq\left(\int_0^1\theta q''\,dt\right)
  \left(\int_0^1\theta \frac{k}{k-1}\mathrm{MA}_0((h_t+\frac{(k-1)(t-s)}2(u-v))^{[2]},h_t^{[k-2]},g^{[n-k]})\,dt\right)\\
 &=\left(\int_0^1\theta q''\,dt\right)
  \left(\int_0^1\theta\big(\frac{k}{k-1}q+(t-s)q'+\frac{(t-s)^2}{4}q''\big)\,dt\right).
 \end{aligned}
\]
Integrating on $[0,s]$ and $[s,1]$, we obtain
\[
\int_0^1\theta q''\,dt
=2\left(\frac{q(1)-q(s)}{1-s}-\frac{q(s)-q(0)}s\right)
=\frac{2J_s}{s(1-s)}.
\]
Integrating by parts twice on $[0,s]$ and $[s,1]$, we get
\[
\int_0^1\theta\left((t-s)q'+\frac{(t-s)^2}{4}q''\right)\,dt
=\frac{sq(0)+(1-s)q(1)}2-\frac12\int_0^1\theta q\,dt.
\]
Since $q(t)\leq\max(q(0),q(1))$, the second factor in the Cauchy--Schwarz inequality is bounded above by $\frac{k}{k-1}\max(q(0),q(1))$. Hence \eqref{eq:jensen-weighted} holds.

Let $s=1/2$. By the convexity of $q$, we have
\[
q(t)\leq(1-t)q(0)+tq(1)-\frac{J_{1/2}}2\theta(t).
\]
Since $\theta(1-t)=\theta(t)$ and $\int_0^1\theta^2\,dt=4/3$, we get $\int_0^1\theta q\,dt\leq M-2J_{1/2}/3$. Hence the second factor is bounded above by
\[
\left(\frac{k}{k-1}-\frac12\right)\left(M-\frac23J_{1/2}\right)+\frac M2
=\frac{1}{k-1}\left(kM-\frac{k+1}{3}J_{1/2}\right).
\]
This proves \eqref{eq:ce-jensen}.

Let $0<s<1$, $u=g$ and $v=(1-r)g$, where $0<r<1$. Then $q(t)=(1-r+rt)^k$ and
\[
D_{k,\mathrm{at}}(u,v)=kr+O(r^2),\qquad
J_s=\frac{k(k-1)}2s(1-s)r^2+O(r^3)
\]
as $r\downarrow0$. Since $\max(q(0),q(1))=1$ and $M\to1$ as $r\downarrow0$, both constants are optimal.

The Minkowski inequality follows from the binomial expansion of $e_n(u+v)$ and \eqref{eq:holder-cegrell}. Assume that $u,v\in\mathcal L_c$ and $e_n(u),e_n(v)>0$. Put $\lambda=(e_n(u)/e_n(v))^{1/n}$. If equality holds in the Minkowski inequality, then
\[
 e_n\left(\frac{\lambda(u+v)}{1+\lambda}\right)=e_n(u)=e_n(\lambda v).
\]
By \eqref{eq:jensen-weighted} with $k=n$ and $s=\lambda/(1+\lambda)$, we have $D_{\mathrm{at}}(u,\lambda v)=0$. It follows from \eqref{siq0:bounds} that $\delta(u,\lambda v)=0$.

Conversely, assume that $\delta(u,\lambda v)=0$. Since every common correction for $u,\lambda v$ is also one for $u+v,(1+\lambda)v$, we have $\delta(u+v,(1+\lambda)v)=0$. By \eqref{siq0:bounds}, applied with a sufficiently large logarithmic bound, we obtain
\[
 e_n(u+v)=(1+\lambda)^n e_n(v).
\]
\end{proof}

\begin{proposition}\label{prop:triangle-plane}
If $n=2$, then $d_{\mathrm{at}}$ is a pseudodistance on $\mathcal L$.
\end{proposition}

\begin{proof}
Assume first that $n=2$. We use the quadratic form defined by the mixed Monge--Amp\`{e}re mass on formal differences of psh functions. For $u,v,w\in\mathcal L$, put $\varphi=\max(u,v)$, $\psi=\max(v,w)$ and $h=\max(\varphi,\psi)$. Since $v+h\leq \varphi+\psi$, by the comparison theorem we have
\[
 \mathrm{MA}_0(v+h-\varphi-\psi,\varphi+\psi)\geq0.
\]
 By \eqref{eq:mixed-maximum} and the Cauchy--Schwarz inequality, we obtain
\[
\begin{aligned}
 e_2(\varphi)+e_2(\psi)-e_2(h)-e_2(v)
 &=-\mathrm{MA}_0(v+h-\varphi-\psi,\varphi+\psi)\\
 &\quad-\mathrm{MA}_0(v-\varphi,v-\psi)\\
 &\leq \sqrt{\mathrm{MA}_0((v-\varphi)^{[2]})
             \mathrm{MA}_0((v-\psi)^{[2]})}\\
 &\leq\sqrt{(e_2(v)-e_2(\varphi))(e_2(v)-e_2(\psi))}.
\end{aligned}
\]
Indeed, the equality follows from $e_2(h)=\mathrm{MA}_0(h,\varphi+\psi)-\mathrm{MA}_0(\varphi,\psi)$. For the last inequality we use $\mathrm{MA}_0(v-\varphi,\varphi)\geq0$ and $\mathrm{MA}_0(v-\psi,\psi)\geq0$, which imply $\mathrm{MA}_0((v-\varphi)^{[2]})\leq e_2(v)-e_2(\varphi)$ and $\mathrm{MA}_0((v-\psi)^{[2]})\leq e_2(v)-e_2(\psi)$. Since $e_2(\max(u,w))\geq e_2(h)$, we obtain
\[
 D_{\mathrm{at}}(u,w)-D_{\mathrm{at}}(u,v)-D_{\mathrm{at}}(v,w)\leq 2\sqrt{D_{\mathrm{at}}(u,v)D_{\mathrm{at}}(v,w)}.
\]
This proves the triangle inequality for $d_{\mathrm{at}}$.
\end{proof}

\subsection{The residual mass pseudodistance on logarithmically bounded germs}\label{siq0:sec:alltri8}
\subsubsection{An estimate for mixed masses}\label{sec:scaled-masses}
\begin{lemma}\label{siq0:lem:scaled8}
Let $n\geq2$, $v,\psi\in\mathcal L$, $v\leq \psi\leq0$, and $0<a<1$. Then, for every logarithmically bounded psh germ $\varphi$, we have
\begin{equation}\label{siq0:eq:scaled8}
 n\mathrm{MA}_0(v-\psi,\varphi^{[n-1]})\leq\frac{a}{1-a}
 \left[e_n(v)-e_n(\varphi)-n\mathrm{MA}_0(v-\varphi,\varphi^{[n-1]})
 +(a^{-n}-1)(e_n(v)-e_n(\psi))\right].
\end{equation}
\end{lemma}

\begin{proof}
Choose a small ball $B$ on which $v,\psi\in\mathcal E(B)$ and $v\leq\psi\leq0$. Let $h$ be the largest nonpositive psh function on $B$ such that $h+(1-a)\psi\leq v$. It exists by Proposition~\ref{prop:delta-attainment}. Since $v\leq h\leq a\psi$, the function $h$ is logarithmically bounded. We first prove that
\begin{equation}\label{siq0:eq:orderedloss8}
 e_n(h)\leq e_n(v)-(1-a^n)e_n(\psi).
\end{equation}
For each positive integer $j$, let $v_j=\max(v,\psi-j)$ and let $h_j$ be the envelope obtained by replacing $v$ by $v_j$ in the definition of $h$. Since $\psi-j\leq v_j\leq \psi$, we have
\[
 a \psi-j\leq h_j\leq a \psi,\qquad h_j\downarrow h.
\]
Indeed, $h$ is admissible for every $j$, and the decreasing limit of the $h_j$ satisfies the inequality defining $h$.

We have $h_j=\phi_B^{\mathrm{obs}}(v_j-(1-a)\psi)$, where the difference is taken to be zero on $\{\psi=-\infty\}$. Indeed, for $w\in\PSH^-(B)$ the inequality $w+(1-a)\psi\leq v_j$ holds everywhere if it holds quasi-everywhere. By \cite[Corollary~2.10]{siq-ACLR}, we have
\[
 \mathbf{1}_{\{h_j>-\infty\}}(dd^c h_j)^n
 \leq\mathbf{1}_{\{v_j>-\infty\}}(dd^c v_j)^n.
\]
Since $h_j=a\psi+O(1)$ and $v_j=\psi+O(1)$ on $B$, both functions belong to $\mathcal E(B)$. By \cite[Lemma~3.2]{siq-ACLR}, we obtain
\[
 \mathbf{1}_{\{h_j=-\infty\}}(dd^c h_j)^n
 =a^n\mathbf{1}_{\{\psi=-\infty\}}(dd^c\psi)^n
 =a^n\mathbf{1}_{\{v_j=-\infty\}}(dd^c v_j)^n.
\]
As $\mathbf{1}_{\{\psi=-\infty\}}(dd^c\psi)^n\geq e_n(\psi)\delta_0$, it follows that
\[
 (dd^c h_j)^n+(1-a^n)e_n(\psi)\delta_0\leq(dd^c v_j)^n.
\]
Since $h\geq v$, we may pass to the weak limit as $j\to\infty$. Evaluating both measures at $\{0\}$, we obtain \eqref{siq0:eq:orderedloss8}.

By the defining inequality for $h$ and the comparison theorem, we have $\mathrm{MA}_0(a^{-1}h-v,\varphi^{[n-1]})\geq(a^{-1}-1)\mathrm{MA}_0(v-\psi,\varphi^{[n-1]})$. By the convexity of $e_n$ at $\varphi$, we have
\[
 n\mathrm{MA}_0(a^{-1}h-v,\varphi^{[n-1]})
 \leq a^{-n}e_n(h)-e_n(\varphi)-n\mathrm{MA}_0(v-\varphi,\varphi^{[n-1]}).
\]
By \eqref{siq0:eq:orderedloss8}, we have $a^{-n}e_n(h)\leq e_n(v)+(a^{-n}-1)(e_n(v)-e_n(\psi))$. Combining the last three inequalities, we obtain the desired estimate.
\end{proof}

\subsubsection{The triangle inequality and its optimal exponent}\label{sec:triangle-exponent}
\begin{theorem}\label{siq0:thm:alltri8}
Let $u,v,w$ be logarithmically bounded psh germs in dimension $n\geq2$. Then
\[
 D_{\mathrm{at}}(u,w)^{1/n}\leq D_{\mathrm{at}}(u,v)^{1/n}+D_{\mathrm{at}}(v,w)^{1/n}.
\]
The exponent $1/n$ is optimal even for weights of monomial ideals.
\end{theorem}

\begin{proof}
We proved the triangle inequality for $n=2$ in Proposition~\ref{prop:triangle-plane}. To prove it for $n\geq3$, let $a=D_{\mathrm{at}}(u,v)$ and $b=D_{\mathrm{at}}(v,w)$. By symmetry, we may assume that $a\geq b$. If $b=0$, then $\delta(v,w)=0$ by \eqref{siq0:bounds}. Since taking the maximum with $u$ preserves this equality, we have $e_n(v)=e_n(w)$ and $e_n(\max(u,v))=e_n(\max(u,w))$. Thus $D_{\mathrm{at}}(u,w)=a$.

Suppose now that $b>0$ and let $t=(b/a)^{1/n}$. We choose nonpositive representatives of $u$, $v$ and $w$ and set
\[
\begin{gathered}
 \varphi=\max(u,v),\qquad \psi=\max(v,w),\qquad h=\max(\varphi,\psi),\\
 d=e_n(\varphi)+e_n(\psi)-e_n(h)-e_n(v).
\end{gathered}
\]
Since $h\geq\max(u,w)$, comparison gives $D_{\mathrm{at}}(u,w)\leq a+b+2d$. As $b=at^n$, it suffices to prove that $2d\leq a((1+t)^n-1-t^n)$. By the convexity of $e_n$ and the inequality $v+h\leq \varphi+\psi$, we have
\[
 e_n(\varphi)-e_n(h)\leq n\mathrm{MA}_0(\varphi-h,\varphi^{[n-1]})\leq n \mathrm{MA}_0(v-\psi,\varphi^{[n-1]}).
\]
If $t<1$, we apply \eqref{siq0:eq:scaled8} with parameter $t$. Since $e_n(v)-e_n(\varphi)\leq a$, $\mathrm{MA}_0(v-\varphi,\varphi^{[n-1]})\geq0$ and $e_n(v)-e_n(\psi)\leq b$, we obtain
\begin{equation}\label{siq0:eq:orderedbound8}
 n \mathrm{MA}_0(v-\psi,\varphi^{[n-1]})\leq\frac{t}{1-t}\left[a+(t^{-n}-1)b\right]
 =at\frac{2-t^n}{1-t}.
\end{equation}

We first consider the case where $n\geq4$ and $t\leq1/2$. We have
\[
 (1-t)\left(2+3t+2t^2\right)=2+t(1+t)(1-2t)\geq2.
\]
Since $d\leq e_n(\varphi)-e_n(h)$, it follows from \eqref{siq0:eq:orderedbound8} and the binomial formula that
\[
 2d\leq 2(e_n(\varphi)-e_n(h))\leq a(4t+6t^2+4t^3)
 \leq a((1+t)^n-1-t^n).
\]
Suppose next that $n\geq5$ and $1/2\leq t\leq1$. Applying \eqref{siq0:eq:scaled8} with parameter $2/3$ and subtracting $e_n(v)-e_n(\psi)$ from the resulting bound for $e_n(\varphi)-e_n(h)$, we obtain
\[
 d\leq 2a+\big(2(3/2)^n-3\big)b,\qquad
 D_{\mathrm{at}}(u,w)\leq a\big(5+(4(3/2)^n-5)t^n\big).
\]
We claim that $5+(4(3/2)^n-5)t^n\leq(1+t)^n$. Indeed, the derivative of $(1+t)^n-5-(4(3/2)^n-5)t^n$ divided by $t^{n-1}$ is decreasing on $[1/2,1]$. Thus the derivative can change sign only from positive to negative, and the minimum of the difference is attained at an endpoint. For $n\geq5$, the inequalities $(4/3)^n\geq4$ and $(3/2)^n-4(3/4)^n\geq5$ give the desired inequality at $t=1$ and $t=1/2$, respectively. This proves the claim.

It remains to consider $n=3$ with $0<t\leq1$ and $n=4$ with $1/2<t\leq1$. For nonnegative integers $i,j$ with $i+j\leq n-1$ we put
\[
\begin{aligned}
a_{ij}&=\mathrm{MA}_0(v-\varphi,\varphi^{[i]},\psi^{[j]},v^{[n-1-i-j]}),\\
b_{ij}&=\mathrm{MA}_0(v-\psi,\varphi^{[i]},\psi^{[j]},v^{[n-1-i-j]}).
\end{aligned}
\]
For $i+j\leq n-2$ we put
\[
c_{ij}=-\mathrm{MA}_0(v-\varphi,v-\psi,\varphi^{[i]},\psi^{[j]},v^{[n-2-i-j]}).
\]
By comparison, $a_{ij},b_{ij}\geq0$ and
\[
 \sum_{i=0}^{n-1}a_{i0}=e_n(v)-e_n(\varphi)\leq a,\qquad
 \sum_{j=0}^{n-1}b_{0j}=e_n(v)-e_n(\psi)\leq b.
\]
For $i+j\leq n-2$, multilinearity gives
\[
 a_{i,j+1}=a_{ij}+c_{ij},\qquad b_{i+1,j}=b_{ij}+c_{ij}.
\]
By Lemma~\ref{lem:residual-positive-form}, the differences $a_{ij}-a_{i+1,j}$ and $b_{ij}-b_{i,j+1}$ are nonnegative. By the Cauchy--Schwarz inequality,
\[
 c_{ij}^2\leq(a_{ij}-a_{i+1,j})(b_{ij}-b_{i,j+1})\leq a_{ij}b_{ij}.
\]
By \eqref{eq:mixed-maximum}, we may replace $h$ by $\psi$ in any mixed mass containing $\varphi-h$. Since $v+h\leq\varphi+\psi$, we have
\[
 e_n(\varphi)-e_n(h)
 =\sum_{i+j=n-1}\mathrm{MA}_0(\varphi-h,\varphi^{[i]},\psi^{[j]})
 \leq\sum_{i+j=n-1}b_{ij}.
\]
Subtracting $e_n(v)-e_n(\psi)$, we obtain
\[
 d\leq\sum_{j=0}^{n-1}(b_{n-1-j,j}-b_{0j})
 =\sum_{i+j\leq n-2}c_{ij}.
\]

Suppose that $n=3$ and $t\leq1/4$. Since $c_{00}+c_{10}=b_{20}-b_{00}$ and $a_{01}=a_{00}+c_{00}\leq a+\sqrt{ab}$, we get
\[
 d\leq b_{20}+\sqrt{a_{01}b_{01}}
 \leq\frac{at(2-t^3)}{3(1-t)}+\sqrt{(a+\sqrt{ab})b},
\]
where we used \eqref{siq0:eq:orderedbound8} to estimate $3b_{20}$. Since $b=at^3$, we have
\[
 \frac{d}{at}\leq\frac{2-t^3}{3(1-t)}
      +\sqrt{t(1+t^{3/2})}
 \leq\frac{8}{9}+\sqrt{\frac{9}{32}}<\frac{3}{2}.
\]
Consequently $2d\leq3at\leq a((1+t)^n-1-t^n)$.

Suppose now that $n=3$ with $t>1/4$ or $n=4$ with $t>1/2$. By the preceding estimates and the arithmetic--geometric mean inequality, we have
\[
c_{00}\leq\sqrt{(a-2a_{10})(b-2b_{01})}
\leq\sqrt{ab}-a_{10}\sqrt{b/a}-b_{01}\sqrt{a/b}.
\]
Since $b_{10}=b_{00}+c_{00}$ and $a_{01}=a_{00}+c_{00}$, we get similarly
\[
\begin{aligned}
c_{10}&\leq\sqrt{a_{10}(b+\sqrt{ab})}
\leq a_{10}\sqrt{b/a}+\frac{a+\sqrt{ab}}4,\\
c_{01}&\leq\sqrt{b_{01}(a+\sqrt{ab})}
\leq b_{01}\sqrt{a/b}+\frac{b+\sqrt{ab}}4.
\end{aligned}
\]
Adding these inequalities, we obtain
\[
a+b+2(c_{00}+c_{10}+c_{01})
\leq\frac32(\sqrt a+\sqrt b)^2.
\]
If $n=3$, since $d\leq c_{00}+c_{10}+c_{01}$, we obtain
\[
D_{\mathrm{at}}(u,w)\leq\frac32(\sqrt a+\sqrt b)^2.
\]
If $n=4$, summing the equality $a_{i,j+1}=a_{ij}+c_{ij}$ first over $j$ and then over $i$, we obtain $\sum_{i+j=2}a_{ij}=\sum_{i=0}^2 a_{i0}+\sum_{i+j\leq1}c_{ij}$. Summing the second relation with $j$ fixed gives the corresponding identity for $b_{ij}$. Since $2c_{ij}\leq a_{ij}+b_{ij}$, we obtain
\[
 \begin{aligned}
 2\sum_{i+j=2}c_{ij}
 &\leq\sum_{i+j=2}(a_{ij}+b_{ij})\\
 &\leq a+b+2(c_{00}+c_{10}+c_{01})
 \leq\tfrac{3}{2}(\sqrt a+\sqrt b)^2.
 \end{aligned}
\]
Thus $D_{\mathrm{at}}(u,w)\leq3(\sqrt a+\sqrt b)^2$ for $n=4$. In both cases we have
\[
 D_{\mathrm{at}}(u,w)\leq 3\cdot 2^{n-4} a(1+t^{n/2})^2\leq a(1+t)^n.
\]
Since the function $(1+t)^n/(1+t^{n/2})^2$ is nondecreasing on $[0,1]$, it suffices to check the last inequality for $t=1/4$ if $n=3$ and for $t=1/2$ if $n=4$. We have
\[
\frac{(1+1/4)^3}{(1+(1/4)^{3/2})^2}
=\frac{125}{81}>\frac32,\qquad
\frac{(1+1/2)^4}{(1+(1/2)^2)^2}
=\frac{81}{25}>3.
\]
Since $b=at^n$, the triangle inequality follows.

Let us show that the exponent $1/n$ is optimal. Let $c>1$ be a rational number and put
\[
u=\max(c\log|z_1|,\log\|z'\|),\qquad
w=\max(\log|z_1|,2\log\|z'\|),
\]
where $z=(z_1,z')\in\C\times\C^{n-1}$. Then $\max(u,w)\simeq g$. By the \hyperref[mass:coordinates]{formula for coordinate weights}, $e_n(u)=c$ and $e_n(w)=2^{n-1}$. For $1\leq j<n$, we have
\[
 e_j(u)=1,\qquad e_j(w)=2^{j-1}.
\]
Indeed, on almost every $j$-plane $L$ the projection onto the $z'$-space is injective. Thus $u|_L\simeq g|_L$, and \eqref{eq:fiber-crofton} gives $e_j(u)=1$. Since $w\geq2g-O(1)$, by comparison we have
\[
 e_{j+1}(w)\leq2e_j(w),\qquad 1\leq j<n.
\]
Since $e_1(w)=1$ and $e_n(w)=2^{n-1}$, all these inequalities are equalities.

For $1\leq j<n$, by \eqref{eq:mixed-maximum} and $\max(u,w)\simeq g$, the mixed mass containing $u-g$ and $w-g$ vanishes for any choice of the remaining $n-2$ factors. Hence, by multilinearity,
\[
 \mathrm{MA}_0(u^{[j]},w^{[n-j]})=e_j(u)+e_{n-j}(w)-1=2^{n-j-1}.
\]
Put
\[
 v=\frac{2(c-1)u+cw}{2c-1}.
\]
Since $cw\leq u$ and $2u\leq w$ near $0$, we have $v\leq u$ and $v\leq w$. Expanding the mixed masses, we obtain
\[
 e_n(v)=2^{n-1}\left(1+\frac{(c-1)^n}{(2c-1)^{n-1}}\right).
\]
Hence, as $c\downarrow1$, we have
\begin{align*}
D_{\mathrm{at}}(v,w)&=e_n(v)-e_n(w)=O((c-1)^n),\\
D_{\mathrm{at}}(u,v)&=e_n(v)-e_n(u)\longrightarrow2^{n-1}-1>0,\\
D_{\mathrm{at}}(u,w)-D_{\mathrm{at}}(u,v)
&=2(c-1)-D_{\mathrm{at}}(v,w)=2(c-1)+o(c-1).
\end{align*}
Let $r>1/n$. By the mean value theorem, we have
\[
D_{\mathrm{at}}(u,w)^r-D_{\mathrm{at}}(u,v)^r
=2r(2^{n-1}-1)^{r-1}(c-1)+o(c-1).
\]
Since $D_{\mathrm{at}}(v,w)^r=o(c-1)$, for $c>1$ sufficiently close to $1$ we get
\[
D_{\mathrm{at}}(u,w)^r>D_{\mathrm{at}}(u,v)^r+D_{\mathrm{at}}(v,w)^r.
\]
Note that $\log\|z'\|=\max_{2\leq i\leq n}\log|z_i|+O(1)$. The three weights are then maxima of finitely many rational linear combinations of the $\log|z_i|$ with nonnegative coefficients. Clearing their denominators gives, up to bounded terms, logarithmic weights of $\m$-primary monomial ideals. All three deficits are multiplied by the $n$-th power of the common denominator, so the strict inequality persists.
\end{proof}

\subsubsection{Multiplicities of \texorpdfstring{$\m$}{m}-primary ideals}\label{sec:primary-ideals}
\phantomsection\label{mass:primary}%
An ideal $I$ is $\m$-primary if $\m^\ell\subseteq I\subseteq\m$ for some positive integer $\ell$. For $I\ne(0)$, $\varphi_I$ has an isolated pole if and only if $I$ is $\m$-primary.

Let $I=(f_1,\ldots,f_m)$ be an $\m$-primary ideal of $R_n$ and set $F=(f_1,\ldots,f_m)$. With the multiplicity normalization of Section~\ref{intro:deficit}, we have (see \cite[Lemma~2.1]{De09} and \cite[Proposition~4.3]{Ph23})
\[
 e_n(\varphi_I)=e(I).
\]

We first choose $n$ linear combinations $g_1,\ldots,g_n$ of the $f_i$ such that $G=(g_1,\ldots,g_n)$ satisfies
\[
\log\|G\|\simeq\varphi_I.
\]
Indeed, for $\xi\in\C^m\setminus\{0\}$ we denote by $[\xi]$ its image in $\mathbb P^{m-1}$. The closure of the graph of $z\mapsto[F(z)]$ on a punctured ball is an analytic set of dimension $n$. It is the irreducible component of the analytic set
\[
\{(z,[\xi]):F(z)\wedge\xi=0\}
\]
which meets $\{z\ne0\}$. Its fiber over $0$ is of dimension at most $n-1$. Hence we can choose successively $n$ linear forms on $\C^m$ whose kernels have no common point on this fiber. Indeed, at each step we choose a hyperplane which contains no irreducible component of the preceding intersection. Let $g_1,\ldots,g_n$ be the compositions of these linear forms with $F$. If $\|G(z)\|/\|F(z)\|\to0$ along a sequence tending to $0$, then any cluster point of $[F(z)]$ along this sequence is a common zero of the linear forms on the fiber over $0$, a contradiction.

Since $0$ is an isolated zero of $G$, for a sufficiently small ball $B$ centered at $0$ we have $\inf_{\partial B}\|G\|>0$. Let $B'$ be a ball centered at $0$ of radius less than $\inf_{\partial B}\|G\|$. Then
\[
G:B\cap G^{-1}(B')\longrightarrow B'
\]
is proper and has finite fibers, since every compact analytic subset of $B$ is finite. By Remmert's proper mapping theorem (see \cite[Chapter~II, Theorem~8.8]{De12}), its image is an analytic subset of $B'$ of dimension $n$. Hence $G$ is surjective. Let $d$ be the number of points in a regular fiber of $G$. By the comparison principle and the \hyperref[mass:finite-map]{change of variables formula}, we have
\[
 e_n(\varphi_I)=e_n(\log\|G\|)=d.
\]
Put $Q=(g_1,\ldots,g_n)$. Since $G$ is a finite holomorphic map between complex manifolds of the same dimension, it is flat. As $G^{-1}(0)\cap B=\{0\}$, $R_n$ is a free module of rank $d$ over $\C\{g_1,\ldots,g_n\}$. Hence
\[
 \dim_\C(R_n/Q^j)=d\binom{n+j-1}{n},\qquad j\geq1.
\]
On the other hand, by \eqref{eq:idealweight}, $Q\subseteq I\subseteq\cl Q$. By \cite[Corollary~1.2.5]{HS}, we have $I^{r+1}=QI^r$ for some integer $r\geq0$. Thus $Q^j\subseteq I^j\subseteq Q^{j-r}$ for $j>r$. It follows that $e(I)=e(Q)=\dim_\C(R_n/Q)=d$.

\phantomsection\label{mass:finite-trace}%
Let $\psi=c\varphi_I$, $c>0$, and let $G$ be as above. For $w\in\mathcal L$ and regular values $y$ of $G$, put
\[
 (G_*w)(y)=\sum_{G(z)=y}w(z).
\]
Since $G_*w$ is psh and locally bounded above, it extends as a psh function across the set of critical values. We have
\[
 e_n(\psi)=dc^n,\qquad
 \mathrm{MA}_0(w,\psi^{[n-1]})=c^{n-1}\nu(G_*w,0).
\]
Indeed, we may assume that $\psi=c\log\|G\|$. By the change of variables formula, we have
\[
 G_*\big(w(dd^c\psi)^{n-1}\big)
 =c^{n-1}(G_*w)(dd^cg)^{n-1}
\]
outside the set of critical values and $0$. Since the forms are smooth outside $0$, the critical values and their inverse image have measure zero with respect to the corresponding trace measures. By the monotonicity of the normalized trace masses, both trace measures have mass $O(r^2)$ on $B_r$. The logarithmic lower bound for $w$ and the inequality $\log\|G(z)\|\leq g(z)+O(1)$ give a logarithmic lower bound for $G_*w$. Thus $w$ and $G_*w$ are locally integrable with respect to the corresponding trace measures and neither side charges $0$. Applying $dd^c$ and taking the mass at $0$ gives the second equality.

\phantomsection\label{mass:finite-comparison}%
Let $u$ be any psh germ and put $h=\max(u,\psi)$. For $0<b\leq1$ we claim that
\[
 e_n(\psi)-\mathrm{MA}_0(h,\psi^{[n-1]})\leq(1-b)c^n
 \quad\Longrightarrow\quad u\leq b\psi+O(1).
\]
We may again take $\psi=c\log\|G\|$. The preceding formula gives $\nu(G_*h,0)\geq(d-1+b)c$. Since $h\geq\psi$, for every nonzero regular value $y$ of $G$ and every $z\in G^{-1}(y)$ we have
\[
 h(z)+(d-1)\psi(z)\leq (G_*h)(y)\leq(d-1+b)\psi(z)+O(1).
\]
The claim follows by taking averages over balls and letting the radii tend to zero.

For two $\m$-primary ideals $I,J$ we put
\[
D_{\mathrm{at}}(I,J)=D_{\mathrm{at}}(\varphi_I,\varphi_J)
=e(I)+e(J)-2e(I+J).
\]

\begin{corollary}\label{siq0:adic6}
$D_{\mathrm{at}}^{1/n}$ defines a distance on the set of $\m$-primary ideals of $R_n$ modulo equality of their integral closures.
\end{corollary}

\begin{proof}
For $n=1$, the assertion follows from the equality
\[
D_{\mathrm{at}}(I,J)=|\ord(I)-\ord(J)|.
\]
Assume that $n\geq2$. By \eqref{eq:idealweight} and the comparison theorem, $D_{\mathrm{at}}(I,J)$ depends only on $\cl I$ and $\cl J$. If it vanishes, then
\[
 e_n(\varphi_I)=e_n(\varphi_J)=e_n\big(\max(\varphi_I,\varphi_J)\big),
\]
since the last mass does not exceed either of the first two. By comparison all the intermediate mixed masses are equal. Applying the \hyperref[mass:finite-comparison]{preceding estimate} with $b=c=1$ in both directions, we get $\varphi_I\simeq\varphi_J$. Hence $\cl I=\cl J$ by \eqref{eq:idealweight}. The triangle inequality follows from Theorem~\ref{siq0:thm:alltri8}.
\end{proof}

\subsection{Residual masses in the local Cegrell class}\label{siq0:sec:actual8}\label{sec:correction-distance}
\subsubsection{The residual mass deficit}\label{sec:top-mass-deficit}
\begin{theorem}\label{siq0:thm:actual8}
Let $n\geq2$. Then $d_{\mathrm{at}}$ is a pseudodistance on $\mathcal E_{\mathrm{loc}}$. Let $B$ be a sufficiently small ball about the origin, let $u,v\in\mathcal E(B)$ represent two germs in this class. Then
\begin{equation}\label{eq:ce-sandwich}
 \delta(u,v)^n=\nu(\phi_B(u,v),0)^n\leq e_n(\phi_B(u,v))\leq D_{\mathrm{at}}(u,v).
\end{equation}
Moreover, $e_n(\phi_B(u,v))$ is the minimum of $e_n(h)$ over all common corrections $h\in\mathcal E_{\mathrm{loc}}$ of $u$ and $v$.
\end{theorem}

\begin{proof}
For the triangle inequality we use \eqref{eq:mixedcomparison}, Lemmas~\ref{lem:residual-positive-form} and~\ref{lem:mixed-maximum}, and the convexity of $e_n$ on $\mathcal E_{\mathrm{loc}}$ (Theorem~\ref{siq0:convex}).

To verify \eqref{siq0:eq:scaled8}, take a small ball $B$ and $v,\psi,\varphi\in\mathcal E(B)$ with $v\leq\psi\leq0$. For $0<a<1$, let $h,h_j,v_j$ be as in the proof of Lemma~\ref{siq0:lem:scaled8}. Since $h_j\geq a\psi-j$, $v_j\geq\psi-j$ and $h\geq v$, all three functions belong to $\mathcal E(B)$. Thus the same proof gives \eqref{siq0:eq:orderedloss8} by continuity under decreasing sequences (see Section~\ref{sec:jet-invariants}). By convexity, we obtain \eqref{siq0:eq:scaled8}.

Let $u,v,w\in\mathcal E_{\mathrm{loc}}$. For $n=2$, we argue as in the proof of Proposition~\ref{prop:triangle-plane}. For $n\geq3$, if $D_{\mathrm{at}}(u,v)$ and $D_{\mathrm{at}}(v,w)$ are both positive, we repeat the proof of Theorem~\ref{siq0:thm:alltri8} using \eqref{siq0:eq:scaled8} in $\mathcal E_{\mathrm{loc}}$. Otherwise, by symmetry we may assume that $D_{\mathrm{at}}(v,w)=0$. We may also assume that $u,v,w\leq0$. Put $\varphi=\max(u,v)$ and $\psi=\max(v,w)$. Since $e_n(v)=e_n(\psi)=e_n(w)$, letting $a\downarrow0$ in \eqref{siq0:eq:scaled8} and using comparison, we obtain
\[
n\mathrm{MA}_0(v-\psi,\varphi^{[n-1]})=0.
\]
Since $v+\max(u,w)\leq\varphi+\psi$, by convexity and comparison we have
\[
 \begin{aligned}
 e_n(\varphi)-e_n(\max(u,w))
 &\leq n\mathrm{MA}_0(\varphi-\max(u,w),\varphi^{[n-1]})\\
 &\leq n\mathrm{MA}_0(v-\psi,\varphi^{[n-1]})=0.
 \end{aligned}
\]
Hence $D_{\mathrm{at}}(u,w)\leq D_{\mathrm{at}}(u,v)$.

We now prove \eqref{eq:ce-sandwich}. Let $u,v\in\mathcal E(B)$ and put $w=\max(u,v)$ and $\phi_B=\phi_B(u,v)$. For each integer $j\geq1$ put
\[
u_j=\max(u,w-j),\qquad v_j=\max(v,w-j)
\]
and let $h_j$ be the largest nonpositive psh function on $B$ such that $h_j+w\leq u_j$ and $h_j+w\leq v_j$. As in the proof of Lemma~\ref{siq0:lem:scaled8}, we have
\[
 h_j=\phi_B^{\mathrm{obs}}\big(\min(\phi_B^{\mathrm{obs}}(u_j-w),\phi_B^{\mathrm{obs}}(v_j-w))\big),
\]
where we put $u_j-w=v_j-w=0$ on $\{w=-\infty\}$. Both inner envelopes and $h_j$ lie between $-j$ and $0$. Applying successively \cite[Corollaries~2.9 and~2.10]{siq-ACLR}, we obtain
\[
 (dd^ch_j)^n\leq\mathbf{1}_{\{u_j>-\infty\}}(dd^cu_j)^n
              +\mathbf{1}_{\{v_j>-\infty\}}(dd^cv_j)^n.
\]
Since $w-j\leq u_j,v_j\leq w$, by \eqref{eq:mixedcomparison} we have $e_n(u_j)=e_n(v_j)=e_n(w)$. The measures on the right do not charge pluripolar sets. Hence
\[
(dd^ch_j)^n+2e_n(w)\delta_0\leq(dd^cu_j)^n+(dd^cv_j)^n.
\]
By the definition of $h_j$, the sequence $(h_j)$ decreases to $\phi_B$. Indeed, $\phi_B\leq h_j$ for every $j\geq1$, and the limit satisfies $\lim_{j\to\infty}h_j+w\leq u,v$. Since $u+v\leq\phi_B\leq0$, we have $\phi_B\in\mathcal E(B)$. Letting $j\to\infty$, we obtain
\[
(dd^c\phi_B)^n+2e_n(w)\delta_0\leq(dd^cu)^n+(dd^cv)^n.
\]
In particular, $e_n(\phi_B)\leq D_{\mathrm{at}}(u,v)$. Since $\phi_B\leq\nu(\phi_B,0)g+O(1)$, by comparison we have $e_n(\phi_B)\geq\nu(\phi_B,0)^n$. By Proposition~\ref{prop:delta-attainment}, we have $\nu(\phi_B,0)=\delta(u,v)$ and $e_n(\phi_B)\leq e_n(h)$ for every common correction $h\in\mathcal E_{\mathrm{loc}}$ of $u$ and $v$. Since $\phi_B$ is a common correction of $u$ and $v$, the minimum is attained at $\phi_B$.
\end{proof}

\subsubsection{Mixed masses of truncations}\label{sec:mixed-truncation}
\begin{proposition}\label{prop:radial-sparse-recovery}
Let $u,w\in\mathcal E_{\mathrm{loc}}$, $a>0$ and $\varphi=\max(u,aw)$. Let $j,k\geq1$ be integers such that $m=j+k\leq n$. For $w_1,\ldots,w_{n-m}\in\mathcal E_{\mathrm{loc}}$ (with no additional factors if $m=n$), we have
\begin{equation}\label{eq:relative-truncation-cegrell}
\begin{aligned}
0\leq{}&a^k\big(\mathrm{MA}_0(u^{[j]},w^{[k]},w_1,\ldots,w_{n-m})
 -\mathrm{MA}_0(\varphi^{[j]},w^{[k]},w_1,\ldots,w_{n-m})\big)\\
={}&\mathrm{MA}_0(u^{[j]},\varphi^{[k]},w_1,\ldots,w_{n-m})\\ &-\mathrm{MA}_0(\varphi^{[m]},w_1,\ldots,w_{n-m})\\
\leq{}&\frac jm\big(\mathrm{MA}_0(u^{[m]},w_1,\ldots,w_{n-m})\\ &\qquad-\mathrm{MA}_0(\varphi^{[m]},w_1,\ldots,w_{n-m})\big).
\end{aligned}
\end{equation}
The constant $j/m$ is optimal. In particular, for $1\leq j<n$, we have
\begin{equation}\label{eq:radial-recovery-cegrell}
 0\leq e_j(u)-e_j(\max(u,ag))
 \leq \frac{j}{n a^{n-j}}\big(e_n(u)-e^{(a)}(u)\big).
\end{equation}
Hence
\[
e_j(u)=\hat e_j(u),\qquad 1\leq j<n.
\]
\end{proposition}

\begin{proof}
Since $u\leq\varphi$, the first inequality follows from the comparison principle. By \eqref{eq:mixed-maximum},
\[
\mathrm{MA}_0(u-\varphi,aw-\varphi,w_1,\ldots,w_{n-2})=0
\]
for all $w_1,\ldots,w_{n-2}\in\mathcal E_{\mathrm{loc}}$. Hence, by multilinearity, the equality in \eqref{eq:relative-truncation-cegrell} holds. By \eqref{eq:holder-cegrell} and the arithmetic--geometric mean inequality,
\[
\begin{aligned}
&\mathrm{MA}_0(u^{[j]},\varphi^{[k]},w_1,\ldots,w_{n-m})\\
&\quad\leq \mathrm{MA}_0(u^{[m]},w_1,\ldots,w_{n-m})^{j/m}\\ &\qquad\cdot\mathrm{MA}_0(\varphi^{[m]},w_1,\ldots,w_{n-m})^{k/m}\\
&\quad\leq \frac jm\mathrm{MA}_0(u^{[m]},w_1,\ldots,w_{n-m})\\ &\qquad+\frac km\mathrm{MA}_0(\varphi^{[m]},w_1,\ldots,w_{n-m}).
\end{aligned}
\]
Subtracting $\mathrm{MA}_0(\varphi^{[m]},w_1,\ldots,w_{n-m})$ gives the last inequality in \eqref{eq:relative-truncation-cegrell}.

Let $w=g$, $w_1=\cdots=w_{n-m}=g$ (if $m<n$) and $u=tg$ with $t>a$. Then $\varphi=ag$, and the ratio $a^k(t^j-a^j)/(t^m-a^m)$ tends to $j/m$ as $t\downarrow a$. Hence the constant $j/m$ is optimal. Taking $k=n-j$ and $w=g$, we obtain \eqref{eq:radial-recovery-cegrell}. Since $e_n(u)<+\infty$ and $j<n$, the right-hand side tends to zero as $a\to+\infty$.
\end{proof}

\begin{example}\label{ex:cegrell-sharp-growth}
Let $n\geq2$ and $a\geq2$ be an integer. For $z=(z_1,z')$, put
\[
 \psi_a=\max(a^{1-n}\log|z_1|,a\log\|z'\|).
\]
By \eqref{eq:rho-bounds} and the \hyperref[mass:coordinates]{formula for coordinate weights}, we have
\[
 \delta(\psi_a,0)=\rho(\psi_a,0)=e_1(\psi_a)=a^{1-n},
 \qquad e_n(\psi_a)=1.
\]
Since $\psi_a\geq ag-O(1)$, by the comparison theorem we have $e_{j+1}(\psi_a)\leq ae_j(\psi_a)$ for $1\leq j<n$. Since $e_n(\psi_a)=a^{n-1}e_1(\psi_a)$, we obtain
\[
 e_j(\psi_a)=a^{j-n},\qquad 1\leq j\leq n.
\]
Hence
\[
 e_j(\psi_a)=a^{j-n}=\delta(\psi_a,0)^{(n-j)/(n-1)}=\rho(\psi_a,0)^{(n-j)/(n-1)},\qquad 1\leq j<n.
\]
Thus the exponent in \eqref{eq:ce-orbit} is optimal for both $\delta$ and $\rho$, even when $c=1$. Moreover, $e_n$ is discontinuous at $0$ with respect to both $\delta$ and $\rho$, even on germs with analytic singularities.
\end{example}

\subsubsection{Linear sections}\label{sec:lower-order-distances}\label{e5:sect-crofton}

\begin{proposition}\label{prop:crofton}
Let $1\leq k<n$ and let $dL$ be the unitary invariant probability measure on the Grassmannian $\Gr(k,\C^n)$ of complex $k$-planes through the origin. If $w_1,\ldots,w_k\in\mathcal E_{\mathrm{loc}}$, then for almost every such plane $L$ the restrictions $w_1|_L,\ldots,w_k|_L$ belong to the local Cegrell class on $L$. Denoting by $\mathrm{MA}_{0,L}$ the mixed Monge--Amp\`ere mass at the origin on $L$, we have
\begin{equation}\label{eq:fiber-crofton}
 \mathrm{MA}_0(w_1,\ldots,w_k,g^{[n-k]})=
 \int_{\Gr(k,\C^n)} \mathrm{MA}_{0,L}(w_1|_L,\ldots,w_k|_L)\,dL.
\end{equation}
\end{proposition}

\begin{proof}
We first consider the case $w_1=\cdots=w_k=w$. After adding a constant to $w$ if necessary, choose a ball $B=B_r$ centered at $0$ and a sequence $(w_j)$ in $\mathcal E_0(B)$ decreasing to a function in $\mathcal F(B)$ which coincides with $w$ near the origin. We may assume that
\[
 \sup_j\int_B(dd^c w_j)^n<\infty.
\]
For $L\in\Gr(k,\C^n)$, let $[L]$ denote the current of integration over $B\cap L$ and let $\iota_L:B\cap L\hookrightarrow B$ be the inclusion. We have the following identity of currents
\[
 (dd^c g)^{n-k}=\int_{\Gr(k,\C^n)} [L]\,dL.
\]
This is Crofton's formula \cite[Corollary~5.12]{Dem}.

For each $j$ we obtain the following identity of measures
\[
 (dd^c g)^{n-k}\wedge(dd^c w_j)^k
 =\int_{\Gr(k,\C^n)}(\iota_L)_*(dd^c(w_j|_L))^k\,dL,
\]
on $B$. For smooth $w_j$, the formula follows from the identity of currents. In general, we approximate $w_j$ by decreasing sequences of smooth psh functions on smaller balls. For each $j$ and each ball relatively compact in $B$, by the local mass estimate for bounded psh functions, the masses of the restrictions are uniformly bounded with respect to the approximating functions and $L$. Indeed, in the proof of this estimate by integration by parts, the radial cutoff functions can be chosen independently of $L$. By smooth approximation and continuity under decreasing sequences, the integrals against continuous functions with compact support are measurable with respect to $L$. Hence the formula follows from the dominated convergence theorem and the continuity of the mixed Monge--Amp\`ere operator under decreasing sequences with $g$ fixed.

For $j\geq1$ put
\[
a_j(L)=\int_{B\cap L}(dd^c(w_j|_L))^k.
\]
By exhaustion and \cite[Corollary~5.6]{Ce04}, we have
\[
\int_{\Gr(k,\C^n)}a_j(L)\,dL
=\int_B(dd^cg)^{n-k}\wedge(dd^cw_j)^k
\leq\left(\int_B(dd^c w_j)^n\right)^{k/n},
\]
since $g-\log r\in\mathcal F(B)$, $dd^c(g-\log r)=dd^cg$ and $\int_B(dd^cg)^n=1$. Hence $a_j(L)<+\infty$ for every $j\geq1$ and almost every $L$.

The functions $w_j|_L$ are bounded on $B\cap L$ and have zero boundary values. Since $w_{j+1}|_L\leq w_j|_L$, by \cite[Corollary~4.3]{BT82} we have $a_j(L)\leq a_{j+1}(L)$.

By the monotone convergence theorem, we have
\[
\int_{\Gr(k,\C^n)}\sup_{j\geq1}a_j(L)\,dL
\leq\left(\sup_j\int_B(dd^c w_j)^n\right)^{k/n}<\infty.
\]
Moreover, by polar coordinates and Fubini's theorem, $w|_L\not\equiv-\infty$ for almost every $L$. Hence $w|_L$ belongs to the local Cegrell class for almost every $L$. By the continuity of the mixed Monge--Amp\`ere operator under decreasing sequences (see Section~\ref{sec:jet-invariants}) and the dominated convergence theorem, the identity of measures holds on the neighborhood where $w_j\downarrow w$. Taking continuous cutoff functions decreasing to $\mathbf{1}_{\{0\}}$, we obtain the formula for $k$ equal factors. Applying this formula to the finitely many sums of subfamilies of $w_1,\ldots,w_k$ and using polarization on a common set of full measure, we obtain \eqref{eq:fiber-crofton}.
\end{proof}

\subsubsection{Continuity of mixed masses}\label{sec:mixed-atom-continuity}
\begin{proposition}\label{thm:ce-mixed}
Let $u,v,w_2,\ldots,w_n\in\mathcal E_{\mathrm{loc}}$. Then
\[
 \big|\mathrm{MA}_0(u-v,w_2,\ldots,w_n)\big|
 \leq d_{\mathrm{at}}(u,v)\prod_{j=2}^n e_n(w_j)^{1/n}.
\]
\end{proposition}
\begin{proof}
For $n=1$ the assertion is immediate. For $n\geq2$, apply \eqref{eq:ce-correction} in both directions with $h=\phi_B(u,v)$. The result follows from \eqref{eq:mixedcomparison} and \eqref{eq:ce-sandwich}.
\end{proof}
In particular, mixed masses are continuous in all variables with respect to $d_{\mathrm{at}}$.

Addition and the maximum are continuous for $d_{\mathrm{at}}$. For $n=1$ this follows from the additivity of the Lelong number and the formula for the Lelong number of the maximum. Let $n\geq2$. For $(u_j,u)$ and $(v_j,v)$ choose common corrections in $\mathcal E_{\mathrm{loc}}$ of minimum mass as in Theorem~\ref{siq0:thm:actual8}. The sum of these corrections is a common correction for both $(u_j+v_j,u+v)$ and $(\max(u_j,v_j),\max(u,v))$. If $u_j\to u$ and $v_j\to v$ with respect to $d_{\mathrm{at}}$, then by \eqref{eq:ce-sandwich} and Minkowski's inequality the masses of these corrections tend to zero. For every common correction $h\in\mathcal E_{\mathrm{loc}}$ of $u,v$, by comparison, multilinearity and \eqref{eq:holder-cegrell}, we have
\[
 D_{\mathrm{at}}(u,v)\leq e_n(h)^{1/n}\sum_{j=0}^{n-1}e_n(u)^{j/n}e_n(v)^{(n-1-j)/n}
\]
(see \eqref{eq:deficit-telescope} and \eqref{eq:deficit-majorant}). By comparison and Minkowski's inequality, the masses of the sums and maxima are uniformly bounded. This proves continuity. In particular, both operations are well defined modulo $\equiv$. Also, $u+h\equiv v+h$ implies $u\equiv v$: common corrections of $u+h,v+h$ are common corrections of $u,v$, by cancellation almost everywhere, and the preceding estimate and \eqref{eq:ce-sandwich} apply.

\subsection{Orthogonality and mixed mass duality}
\label{siqs0-55} \label{siq0:sec:orth7} Let $n\geq2$ and $u,v\in\mathcal E_{\mathrm{loc}}$. We choose a sufficiently small ball $B=B_R$ centered at the origin and nonpositive representatives of $u$ and $v$ belonging to the Cegrell class on a neighborhood of $\overline B$. Since every $h\in\PSH^-(B)$ satisfies $h+u\leq u$, the function
\[
 \psi=\phi_B\big(u,\max(u,v)\big)
\]
is the largest nonpositive psh function on $B$ satisfying $\psi+v\leq u$. By Proposition~\ref{prop:delta-attainment}, we have $\psi\in\mathcal E(B)$ and $\nu(\psi,0)=\nu^+(v,u)$. Moreover, the mixed masses of $\psi$ at the origin are independent of the choice of $B$ and of the representatives of $u$ and $v$. \leavevmode\phantomsection\label{not:current}Juxtaposition of currents denotes their exterior product, and we set $(dd^c w)^0=1$. We call $\mathbf{1}_{\{w>-\infty\}}(dd^c w)^n$ the \emph{regular part} of $(dd^c w)^n$. This measure does not charge pluripolar sets and is local in the plurifine topology, the coarsest topology making all psh functions continuous. Indeed, this restriction is the nonpluripolar Monge--Amp\`ere measure by \cite[Section~2]{siq-ACLR}, so that \cite[Proposition~1.4]{siq-BEGZ} applies. 

For $t\in\mathbb R$ we put $t_+=\max(t,0)$.
\begin{theorem}\label{siq0:thm:orth7}
Let $\psi$ be the one-sided envelope defined above. Then
\begin{equation}\label{siq0:eq:orth7}
 \mathrm{MA}_0(\psi^{[n-1]},u)=\mathrm{MA}_0(\psi^{[n-1]},v)+e_n(\psi).
\end{equation}
Consequently, we have
\begin{equation}\label{siq0:eq:dual7}
 e_n(\psi)^{1/n}=\sup\Big\{\big(\mathrm{MA}_0(w^{[n-1]},u)-\mathrm{MA}_0(w^{[n-1]},v)\big)_+
 : w\in\mathcal E_{\mathrm{loc}},\ e_n(w)=1\Big\}.
\end{equation}
If $u\in\mathcal L$, the supremum is unchanged when we restrict $w$ to $\mathcal L$. In this case $\nu^+(v,u)=0$ if and only if $\mathrm{MA}_0(w^{[n-1]},u)\leq \mathrm{MA}_0(w^{[n-1]},v)$ for every $w\in\mathcal L$.
\end{theorem}

\begin{proof}
Since $\psi+v\leq u$, it follows from the comparison principle that $\mathrm{MA}_0(\psi^{[n-1]},u)\leq \mathrm{MA}_0(\psi^{[n-1]},v)+e_n(\psi)$. If $\psi$ is identically zero on $B$, both sides of \eqref{siq0:eq:orth7} are zero since $n\geq2$. To prove the reverse inequality, we may assume that $\psi<0$ on $B$.

For each integer $j\geq1$ put $\eta_j=\max(-j,\min(0,u-v))$ where $u-v$ is defined and $\eta_j=0$ elsewhere. Put
\[
h_j=\phi_B^{\mathrm{obs}}(\eta_j),\qquad \psi_j=\max(\psi,-j).
\]
By the quasi-continuity of $u$ and $v$, the function $\eta_j$ is bounded and quasi-continuous. Since $\psi+v\leq u$ and $\psi\leq0$, we have $-j\leq\psi_j\leq h_j\leq0$. By the definition of $h_j$, we have $h_j+v\leq\max(u,v-j)$ almost everywhere. Since both sides are psh, this inequality holds everywhere on $B$. Since $(\eta_j)$ is decreasing, so is $(h_j)$. Moreover,
\[
\lim_{j\to\infty}h_j\geq\psi,\qquad
\lim_{j\to\infty}h_j+v\leq u.
\]
Hence $h_j\downarrow\psi$. By the maximum principle, $h_j<0$ on $B$ for all sufficiently large $j$. It follows from \cite[Theorems~2.2 and~2.7]{siq-ACLR} that
\begin{equation}\label{siq0:eq:contact7}
h_j+v=\max(u,v-j)\quad (dd^ch_j)^n\text{-a.e.},\qquad
\mathbf{1}_{\{h_j>-j\}}(dd^ch_j)^n\leq\mathbf{1}_{\{u>-\infty\}}(dd^cu)^n.
\end{equation}
Indeed, $(dd^ch_j)^n$ vanishes on pluripolar sets and is carried by $\{h_j=\eta_j\}$. Since $h_j<0$, we have
\[
h_j=\max(-j,u-v)\quad (dd^ch_j)^n\text{-a.e.}
\]
Hence $h_j+v=\max(u,v-j)$ $(dd^ch_j)^n$-a.e. Moreover, on $\{h_j=\eta_j\}\cap\{h_j>-j\}\cap\{u,v>-\infty\}$ we have
\[
h_j+v=u=\max(u,v-j),\qquad u>v-j.
\]
On this set, the regular part of $(dd^c(h_j+v))^n$ dominates $(dd^ch_j)^n$ and, by the contact inequality, is bounded above by the regular part of $(dd^c\max(u,v-j))^n$. By plurifine locality, the latter equals the regular part of $(dd^cu)^n$ on $\{u>v-j\}$. Hence \eqref{siq0:eq:contact7} holds.

\smallskip
\noindent\emph{Cutoff estimates.} Let $(\phi_j)$ be one of a finite family of decreasing sequences of bounded negative psh functions on $B$ whose limits belong to $\mathcal E(B)$. Assume that $\phi_j\geq-aj$ for all these sequences, where $a>0$. Let $S_j$ be a product of $n-1$ currents of the form $dd^c w_j$, where the sequences $(w_j)$ are chosen from this family, possibly with repetitions. Put $\omega=dd^c\|z\|^2$. We prove that, for a sufficiently small compact neighborhood $A$ of the origin,
\begin{equation}\label{e5:dualcut}
 \int_A \phi_j^2\,\omega\wedge S_j=o(j),\qquad
 \int_A d\phi_j\wedge d^c\phi_j\wedge S_j=O(j).
\end{equation}

We first show that the given sequences can be replaced by decreasing sequences in $\mathcal E_0(B)$ with uniformly bounded total masses which coincide with the given sequences near $A$. Since the sum of the limits belongs to $\mathcal E(B)$, we can choose a compact neighborhood $A\Subset B_{R/2}$ of $0$ and $\varphi\in\mathcal F(B)$ equal to this sum near $A$. We replace each $\phi_j$ by
\[
 \max\left(\phi_j,\varphi,2aj\left(\frac{\|z\|^2}{R^2}-1\right)\right).
\]
Since $\varphi\leq\phi_j$ and $2aj(\|z\|^2/R^2-1)\leq-aj\leq\phi_j$ near $A$, the functions are unchanged near $A$. The new sequences are decreasing and consist of bounded psh functions with zero boundary values. We keep the notation $\phi_j,S_j$.

Let $(\varphi_\ell)\subset\mathcal E_0(B)$ decrease to $\varphi$ with
\[
 \sup_\ell\int_B(dd^c\varphi_\ell)^n<+\infty.
\]
Since $\phi_j\geq\varphi$, we have $\max(\phi_j,\varphi_\ell)\downarrow\phi_j$ as $\ell\to+\infty$. By the comparison principle and weak convergence, we obtain
\[
 \int_B(dd^c\phi_j)^n
 \leq\liminf_{\ell\to+\infty}\int_B(dd^c\max(\phi_j,\varphi_\ell))^n
 \leq\sup_\ell\int_B(dd^c\varphi_\ell)^n.
\]
Hence $\phi_j\in\mathcal E_0(B)$. Since the sum of any $n$ such functions, possibly repeated, is bounded below by $n\varphi$, its total Monge--Amp\`{e}re mass is bounded above by
\[
 n^n\sup_\ell\int_B(dd^c\varphi_\ell)^n.
\]
By multilinearity and positivity, the mixed total masses are uniformly bounded.

\Needspace{6\baselineskip}%
For $j\geq1$ put
\[
 \widetilde\phi_j=\phi_j+\frac{\phi_j^2}{2aj}.
\]
Since $t\mapsto t+t^2/(2aj)$ is increasing and convex on $[-aj,0]$ and decreases with $j$ for fixed $t$, the sequence $(\widetilde\phi_j)$ is decreasing and consists of psh functions. Since $\phi_j\leq \widetilde\phi_j\leq \phi_j/2$, we have $\widetilde\phi_j\in\mathcal E_0(B)$ and $\widetilde\phi_j$ has the same limit as $\phi_j$, even at the poles. By integration by parts in $\mathcal E_0(B)$ and continuity along decreasing sequences \cite[Corollary~3.4 and Theorem~4.2]{Ce04}, we obtain
\[
 \frac{1}{2aj}\int_B \phi_j^2\,\omega\wedge S_j
 =\int_B(\|z\|^2-R^2)\,dd^c(\widetilde\phi_j-\phi_j)\wedge S_j\longrightarrow0.
\]
Indeed, $dd^c \widetilde\phi_j\wedge S_j$ and $dd^c \phi_j\wedge S_j$ have the same weak limit. Since their total masses are uniformly bounded and $\|z\|^2-R^2$ vanishes on $\partial B$, we may use $\|z\|^2-R^2$ as a test function. This proves the first estimate in \eqref{e5:dualcut}.

For the second estimate, since $aj+\phi_j\geq0$, we have
\[
\begin{aligned}
 d\phi_j\wedge d^c\phi_j\wedge S_j
 &=aj\,dd^c\widetilde\phi_j\wedge S_j
 -(aj+\phi_j)\,dd^c\phi_j\wedge S_j\\
 &\leq aj\,dd^c\widetilde\phi_j\wedge S_j.
\end{aligned}
\]
The estimate follows by integration over $A$, since the total masses of $dd^c\widetilde\phi_j\wedge S_j$ are uniformly bounded.

Let $\chi$ be a fixed smooth function with $0\leq\chi\leq1$ and compact support in the interior of $A$. For any two sequences $(\phi_j)$ and $(w_j)$ in the family, Cauchy--Schwarz gives
\[
\begin{aligned}
 &\left|\int_B w_j\,d\chi\wedge d^c\phi_j\wedge S_j\right|\\
 &\quad\leq\left(\int_A w_j^2\,d\chi\wedge d^c\chi\wedge S_j\right)^{1/2}
           \left(\int_A d\phi_j\wedge d^c\phi_j\wedge S_j\right)^{1/2}
 =o(j).
\end{aligned}
\]
Indeed, since $\chi$ is fixed and $d\chi\wedge d^c\chi=O(\omega)$, the two factors are $o(\sqrt j)$ and $O(\sqrt j)$, respectively, by \eqref{e5:dualcut}. By integration by parts, we therefore have
\[
 \int_B\chi w_j dd^c \phi_j\wedge S_j
 =-\int_B\chi\,dw_j\wedge d^c\phi_j\wedge S_j+o(j)
 =\int_B\chi \phi_j dd^c w_j\wedge S_j+o(j).
\]
By linearity, the same formulas hold for differences of potentials.

To justify these computations for bounded psh functions, we fix $j$ and approximate the potentials from above by smooth psh functions. In the Cauchy--Schwarz estimate we use a smooth cutoff supported in $A$ which is equal to one near $\operatorname{supp}(d\chi)$. The weighted measures converge by the Bedford--Taylor continuity theorem \cite[Chapter~III, Theorem~3.7(a)]{De12}. For a squared weight, we use the identity $\phi_j^2=(\phi_j+aj)^2-2aj\,\phi_j-(aj)^2$ and the fact that $(\phi_j+aj)^2$ is psh. The convergence of the energy integrals now follows from the identity $d\phi_j\wedge d^c\phi_j=\tfrac{1}{2}dd^c(\phi_j^2)-\phi_jdd^c \phi_j$ and polarization. In these estimates, $\chi$ is kept fixed as $j\to\infty$.

\smallskip
\noindent\emph{The mass at the origin.} For each $r>0$ with $\overline B_r$ in the interior of $A$, let $\chi_r$ be a smooth function with compact support in $B_r$ such that $0\leq\chi_r\leq1$ and $\chi_r=1$ near $0$. For a family of real numbers $a_{r,j}$ and a real number $b$ we write $a_{r,j}\rightsquigarrow b$ if
\[
 \lim_{r\downarrow0}\limsup_{j\to\infty}|a_{r,j}-b|=0.
\]
We first prove that
\begin{equation}\label{siq0:eq:energies7}
 \frac1j\int_{B_r}\chi_r(-h_j)(dd^ch_j)^n\rightsquigarrow e_n(\psi).
\end{equation}
Indeed, since $h_j\downarrow\psi$, by weak convergence we have
\[
 \int_{B_r}\chi_r(dd^ch_j)^n\rightsquigarrow e_n(\psi).
\]
Since $-j\leq h_j\leq0$, by \eqref{siq0:eq:contact7} we obtain
\[
\begin{aligned}
 0&\leq\int_{B_r}\chi_r(dd^ch_j)^n
 -\frac1j\int_{B_r}\chi_r(-h_j)(dd^ch_j)^n\\
 &\leq\int_{B_r\cap\{h_j>-j\}}(dd^ch_j)^n
 \leq\int_{B_r\cap\{u>-\infty\}}(dd^cu)^n.
\end{aligned}
\]
The last integral tends to zero as $r\downarrow0$ since $\mathbf{1}_{\{u>-\infty\}}(dd^cu)^n$ does not charge pluripolar sets. This proves \eqref{siq0:eq:energies7}.

Let $w\in\mathcal E(B)$, $w\leq0$ and $a\geq1$. Put $w_j=\max(w,-aj)$. Apply the cutoff estimates to the family $(h_j),(\psi_j),(w_j)$. The neighborhood $A$ can be chosen independently of $a$ since the three limits are independent of $a$. We prove that
\begin{equation}\label{siq0:eq:mutual7}
 \frac{1}{j}\int_{B_r}\chi_r(-w_j)((dd^c h_j)^n-(dd^c \psi_j)^n)\rightsquigarrow0.
\end{equation}
We use the identity
\[
 h_j(dd^ch_j)^n-\psi_j(dd^c\psi_j)^n
 =(h_j-\psi_j)(dd^ch_j)^n
 +\psi_j\,dd^c(h_j-\psi_j)\wedge
 \sum_{i=0}^{n-1}(dd^ch_j)^i\wedge(dd^c\psi_j)^{n-1-i}.
\]
We integrate both sides against $\chi_r$ and apply the integration by parts formula following \eqref{e5:dualcut} to transfer $dd^c$ from $h_j-\psi_j$ to $\psi_j$. For each fixed $r$ we obtain
\[
 \sum_{i=0}^n\int_{B_r}\chi_r(h_j-\psi_j)(dd^ch_j)^i\wedge(dd^c\psi_j)^{n-i}
 =\int_{B_r}\chi_r\big((-\psi_j)(dd^c\psi_j)^n-(-h_j)(dd^ch_j)^n\big)+o(j).
\]
Since $-\psi_j\leq j$ and $\psi_j\downarrow\psi$, we have
\[
 \frac1j\int_{B_r}\chi_r(-\psi_j)(dd^c\psi_j)^n
 \leq\int_{B_r}\chi_r(dd^c\psi_j)^n\rightsquigarrow e_n(\psi).
\]
Since $h_j\geq\psi_j$, each term in the sum is nonnegative. Hence by \eqref{siq0:eq:energies7} each of them divided by $j$ tends to zero in the sense defined above. For $S_j=(dd^ch_j)^i\wedge(dd^c\psi_j)^{n-1-i}$, $0\leq i<n$, another integration by parts gives
\[
 \frac1j\int_{B_r}\chi_r\,d(h_j-\psi_j)\wedge d^c(h_j-\psi_j)\wedge S_j
 =\frac1j\int_{B_r}\chi_r(h_j-\psi_j)(dd^c\psi_j-dd^ch_j)\wedge S_j+o(1)
 \rightsquigarrow0.
\]
We expand $(dd^ch_j)^n-(dd^c\psi_j)^n$ in \eqref{siq0:eq:mutual7} as a sum of terms $dd^c(h_j-\psi_j)\wedge S_j$. Integrating by parts once and using the Cauchy--Schwarz inequality, we see that the absolute value of each resulting term is at most
\[
 \left(\frac1j\int_{B_r}\chi_r\,d(h_j-\psi_j)\wedge d^c(h_j-\psi_j)\wedge S_j\right)^{1/2}
 \left(\frac1j\int_A dw_j\wedge d^cw_j\wedge S_j\right)^{1/2}
 +o(1).
\]
For fixed $a$, the second factor is bounded independently of $r$ by \eqref{e5:dualcut}. The error tends to zero as $j\to\infty$ for each fixed $r$. The estimate for the first factor therefore proves \eqref{siq0:eq:mutual7}.

\smallskip
\noindent\emph{The mixed mass at the origin.} We next show that for $a\geq1$ we have
\begin{equation}\label{siq0:eq:trace7}
 \limsup_{r\downarrow0}\limsup_{j\to\infty}
 \left|\frac{1}{j}\int_{B_r}\chi_r(-w_j)(dd^c \psi_j)^n-\mathrm{MA}_0(\psi^{[n-1]},w)\right|
 =O(a^{1-n}).
\end{equation}
Put $\mu_j=dd^c w_j\wedge (dd^c \psi_j)^{n-1}$. By integration by parts as in \eqref{e5:dualcut}, for each fixed $r$ we have
\[
\frac1j\int_{B_r}\chi_r(-w_j)(dd^c\psi_j)^n
=\frac1j\int_{B_r}\chi_r(-\psi_j)\,d\mu_j+o(1)
\]
as $j\to\infty$. Since $w_j\downarrow w$ and $\psi_j\downarrow\psi$, we have
\[
\mu_j\longrightarrow\mu=dd^cw\wedge(dd^c\psi)^{n-1}
\]
in the weak sense. Since $-\psi_j/j=1$ on $\{\psi\leq-j\}$ and $0\leq-\psi_j/j\leq1$ on $B$, we obtain
\[
0\leq\int_{B_r}\chi_r\,d\mu_j
-\frac1j\int_{B_r}\chi_r(-\psi_j)\,d\mu_j
\leq\mu_j(B_r\cap\{\psi>-j\}).
\]
We have
\[
\begin{aligned}
\mu_j(B_r\cap\{\psi>-j\})
&=\mu_j(B_r\cap\{\psi>-j,\ w>-aj\})\\
&\quad+\mu_j(B_r\cap\{\psi>-j,\ w\leq-aj\}).
\end{aligned}
\]
By plurifine locality, we have $\mu_j=\mu$ on $\{\psi>-j,\ w>-aj\}$. Indeed, on this set $\psi$ and $w$ coincide with their respective bounded truncations. Applying locality to the Monge--Amp\`ere measures of their positive linear combinations on this intersection of two strict superlevel sets, we obtain the assertion by polarization (see \cite[Theorem~1.1]{siq-LP16}). Since mixed measures with bounded psh potentials do not charge points, the contribution of this set is at most $\mu(B_r\setminus\{0\})$.

For the other set we use the compact neighborhood $A$ in \eqref{e5:dualcut}, with $B_r\subset A$ for all sufficiently small $r$. We claim that
\[
 \mu_j(A\cap\{w\leq-aj\})
 \leq 2^n a j^n\,\operatorname{Cap}_B(A\cap\{w\leq-aj\})
 \leq 6^n a^{1-n}\sup_\ell\int_B(dd^c\varphi_\ell)^n.
\]
For the first inequality in this estimate, take $h=(w_j/(aj)+\psi_j/j)/2$ in the definition of the capacity. In the expansion of $(dd^c h)^n$, the term containing one factor $dd^c w_j$ is $n\mu_j/(2^n a j^n)$, and all the remaining terms are nonnegative.

For the second inequality, we use the sequence $(\varphi_\ell)$ from the cutoff estimates. We have $\varphi=2\psi+w\leq w$ near $A$, and $(\varphi_\ell)$ can be chosen independently of $a$. Let $h$ be psh on $B$ with $-1\leq h\leq0$. Since $\{\varphi_\ell<-2aj/3\}\subseteq\{\varphi_\ell<(aj/3)(h-1)\}$, by the comparison principle we have
\[
\left(\frac{aj}{3}\right)^n\int_{\{\varphi_\ell<-2aj/3\}}(dd^ch)^n
\leq\int_B(dd^c\varphi_\ell)^n.
\]
Since the sequence $(\{\varphi_\ell<-2aj/3\})_\ell$ is increasing and
\[
A\cap\{w\leq-aj\}
\subset\bigcup_{\ell\geq1}(A\cap\{\varphi_\ell<-2aj/3\}),
\]
letting $\ell\to\infty$ and taking the supremum over $h$, we obtain
\[
\operatorname{Cap}_B(A\cap\{w\leq-aj\})
\leq 3^n(aj)^{-n}\sup_\ell\int_B(dd^c\varphi_\ell)^n.
\]
This proves the second inequality. By weak convergence, for each fixed $r$ we have
\[
\lim_{j\to\infty}\int_{B_r}\chi_r\,d\mu_j
=\int_{B_r}\chi_r\,d\mu.
\]
Moreover,
\[
\lim_{r\downarrow0}\mu(B_r\setminus\{0\})=0
\]
and
\[
\lim_{r\downarrow0}\int_{B_r}\chi_r\,d\mu
=\mu(\{0\})=\mathrm{MA}_0(\psi^{[n-1]},w).
\] Combining these limits with the two estimates above, we obtain \eqref{siq0:eq:trace7}.

We return to the proof of \eqref{siq0:eq:orth7}. Let $u_j=\max(u,-(a+1)j)$ and $v_j=\max(v,-aj)$. On the contact set in \eqref{siq0:eq:contact7}, we have $u\leq h_j+v\leq h_j+v_j$. Moreover, $h_j\geq-j$ and $v_j\geq-aj$ imply $h_j+v_j\geq-(a+1)j$. Thus $u_j\leq h_j+v_j$ almost everywhere with respect to $(dd^c h_j)^n$, and we obtain
\[
 \frac{1}{j}\int_{B_r}\chi_r(-u_j)(dd^c h_j)^n
 \geq \frac{1}{j}\int_{B_r}\chi_r(-h_j)(dd^c h_j)^n
       +\frac{1}{j}\int_{B_r}\chi_r(-v_j)(dd^c h_j)^n.
\]
By \eqref{siq0:eq:mutual7}, we may replace $(dd^c \psi_j)^n$ by $(dd^c h_j)^n$ in \eqref{siq0:eq:trace7}. We apply this estimate to $u$ with $a+1$ and to $v$ with $a$. We use \eqref{siq0:eq:energies7} for the first term on the right. Taking the upper limit on the left and the lower limit on the right as $j\to\infty$, and then letting $r\downarrow0$, we obtain
\[
 \mathrm{MA}_0(\psi^{[n-1]},u)\geq e_n(\psi)+\mathrm{MA}_0(\psi^{[n-1]},v)-O(a^{1-n}).
\]
Since $n\geq2$, letting $a\to\infty$, we obtain \eqref{siq0:eq:orth7}.

By the comparison theorem and \eqref{eq:holder-cegrell}, we have
\[
\mathrm{MA}_0(w^{[n-1]},u)-\mathrm{MA}_0(w^{[n-1]},v)
\leq\mathrm{MA}_0(w^{[n-1]},\psi)
\leq e_n(w)^{(n-1)/n}e_n(\psi)^{1/n}.
\]
If $e_n(\psi)=0$, the supremum is therefore zero. If $e_n(\psi)>0$, put $w=\psi/e_n(\psi)^{1/n}$. Then $e_n(w)=1$ and, by \eqref{siq0:eq:orth7}, we have
\[
\mathrm{MA}_0(w^{[n-1]},u)-\mathrm{MA}_0(w^{[n-1]},v)
=e_n(\psi)^{1/n}.
\]
Hence \eqref{siq0:eq:dual7} holds.

Assume now that $u\in\mathcal L_c$ for some $c>0$. Since $v\leq0$, we have $\psi\geq u$ by the definition of $\psi$. Hence $\psi\in\mathcal L_c$ and
\[
\nu(\psi,0)^n\leq e_n(\psi)\leq c^{n-1}\nu(\psi,0).
\]
If $e_n(\psi)>0$, then $\psi/e_n(\psi)^{1/n}\in\mathcal L$. If $e_n(\psi)=0$, we may take $w=g$. Hence the supremum over $w\in\mathcal L$ has the same value and is equal to zero if and only if $\nu^+(v,u)=\nu(\psi,0)=0$. The desired inequality follows from homogeneity if $e_n(w)>0$ and from \eqref{eq:holder-cegrell} if $e_n(w)=0$.
\end{proof}

\section{Approximation, completeness and duality}\label{sec:main-approximation}

\subsection{The Lelong closure of analytic singularities}\label{sec:aa}
We denote by \leavevmode\phantomsection\label{not:iso}$\mathcal B_n^{\mathrm{iso}}$ the closure in $\delta$ of the bounded germs and the germs with isolated analytic singularities.

\phantomsection\label{par:analytic-closures}The classes $\mathcal B_n$ and $\mathcal B_n^{\mathrm{iso}}$ are invariant under biholomorphic changes of coordinates. Moreover, if $\delta(u,v)=0$, then $u$ belongs to either class if and only if $v$ belongs to the same class.

For $c>0$, we also put\phantomsection\label{not:Bnc}
\[
 \mathcal B_{n,c}=\mathcal B_n\cap\mathcal L_c.
\]

\subsection{Multiplier ideals and approximation}\label{sec:metric}

\subsubsection{Local stability of multiplier ideals}\label{sec:ideal-stability}
For a psh germ $u$ and $t>0$, we use the multiplier ideal $\mathcal J(tu)$ of Section~\ref{intro:jet}. It is the stalk at $0$ of the multiplier ideal sheaf of $tu$ (see \cite{Na90}). For the coherence of this sheaf with a general psh weight, see \cite[Section~1]{DEL00}. If $F$ is a biholomorphic germ, then its real Jacobian is bounded above and below by positive constants near $0$. Hence, by a change of variables, we have
\[
 \mathcal J(t(u\circ F))=F^*\mathcal J(tu).
\]
Suppose that $u\in\mathcal L_c$ for some $c>0$ and let $k$ be an integer with $k\geq tc$. For every $f\in\m^k$ we have $|f|^2e^{-2tu}=O(\|z\|^{2(k-tc)})$ near the origin. Hence $\m^k\subseteq\mathcal J(tu)$, and $\mathcal J(tu)$ is either $\m$-primary or the unit ideal.

For any psh germ $u$, the ideal $\mathcal J(tu)$ is nonzero by Demailly's local approximation theorem (see Section~\ref{sec:approximation-costs}). It is also integrally closed. Indeed, let $f_1,\ldots,f_l$ be generators of $\mathcal J(tu)$, and suppose that $f$ is integral over $\mathcal J(tu)$. By the analytic criterion for integral dependence, $|f|^2=O(\sum_{j=1}^l|f_j|^2)$ near $0$. Since each $|f_j|^2e^{-2tu}$ is locally integrable, so is $|f|^2e^{-2tu}$. Thus $f\in\mathcal J(tu)$.

\begin{lemma}\label{lem:multiplier-directed-inclusion}
Let $u,v,h$ be psh germs such that $h\leq0$ and $v+h\leq u$. If $0<t<s$ and
\[
 \nu(h,0)<\frac{s-t}{ts},
\]
then $\mathcal J(sv)\subseteq\mathcal J(tu)$.
\end{lemma}

\begin{proof}
Let $f\in\mathcal J(sv)$. Multiplying $f$ by a nonzero constant if necessary, we may assume that $|f|\leq1$ on a small ball $B$ centered at the origin. Since $v+h\leq u$ and $|f|^2\leq|f|^{2t/s}$, it follows from H\"older's inequality that
\begin{align*}
 \int_B|f|^2e^{-2tu}\,dV_{2n}
 &\leq\int_B|f|^2e^{-2tv}e^{-2th}\,dV_{2n}\\
 &\leq\left(\int_B|f|^2e^{-2sv}\,dV_{2n}\right)^{t/s}
 \left(\int_Be^{-2ts h/(s-t)}\,dV_{2n}\right)^{(s-t)/s}<+\infty.
\end{align*}
Since $ts\nu(h,0)/(s-t)<1$, the last integral is finite by Skoda's integrability theorem \cite{Sk72}. Hence $f\in\mathcal J(tu)$.
\end{proof}

\begin{lemma}\label{lem:multiplier-local}
Let $T$ be a finite subset of $(0,+\infty)$ and let $u,v$ be psh germs. Then there exists $\epsilon>0$ such that for every $F\in\Bih(\C^n,0)$ satisfying $\delta(u,v\circ F)<\epsilon$, we have
\[
 \mathcal J(tu)=F^*\mathcal J(tv)\quad(t\in T).
\]
In particular, if $\rho(u,v)=0$, then for each such $T$ there exists a biholomorphism $F$ for which the equalities hold simultaneously for all $t\in T$.
\end{lemma}

\begin{proof}
We may assume that $T$ is nonempty. Since $T$ is finite, we can choose $\lambda>1$ such that $\mathcal J(\lambda tu)=\mathcal J(tu)$ and $\mathcal J(\lambda tv)=\mathcal J(tv)$ for all $t\in T$ (see \cite{GZ15} and \cite{Ph14}). Put
\[
 \epsilon=\frac{\lambda-1}{\lambda\max T}.
\]
Suppose that $\delta(u,v\circ F)<\epsilon$. Then there exists a common correction $h$ of $u$ and $v\circ F$ such that
\[
 \nu(h,0)<\epsilon\leq\frac{\lambda-1}{\lambda t}\qquad(t\in T).
\]
Applying Lemma~\ref{lem:multiplier-directed-inclusion} in both directions with $s=\lambda t$ and using the change of variables formula, we obtain $\mathcal J(tu)=F^*\mathcal J(tv)$ for every $t\in T$.
\end{proof}

\subsubsection{Demailly approximation and one-sided comparison}\label{sec:approximation-costs}
We extend the approximants $D_m u$ of Section~\ref{intro:range} from positive integers to real parameters $t>0$ by
\[
 D_tu=t^{-1}\varphi_{\mathcal J(tu)}.
\]
By Demailly's local approximation theorem \cite[Proposition~3.1]{De92}, we have
\begin{equation}\label{eq:demailly-lower}
 u\leq D_tu+O(1),\qquad \nu(D_tu,0)\leq\nu(u,0).
\end{equation}
Indeed, on a small ball $B$ about $0$ let $K$ be the Bergman kernel for the measure $e^{-2tu}dV_{2n}$. Applying the theorem to $tu$ on $B$ at level one, we obtain $tu\leq\frac{1}{2}\log K(z,z)+O(1)$. Near the origin, $\frac{1}{2}\log K(z,z)$ differs by a bounded term from the logarithm of the norm of a finite family of elements of $\mathcal J(tu)$ \cite[Section 2.4]{Ra13}. In particular, $\mathcal J(tu)\ne(0)$. Expressing these elements in terms of generators of $\mathcal J(tu)$, we obtain $\frac{1}{2}\log K(z,z)\leq tD_tu+O(1)$. This proves the first inequality in \eqref{eq:demailly-lower} for every real $t>0$. The second follows by taking Lelong numbers at the origin. When comparing weights, we choose nonpositive representatives.

Let $\pi\colon X\to U$ be a normal modification of a neighborhood of $0$ and $E$ a prime divisor whose center contains $0$. With $\kappa_E$ as in Section~\ref{sec:invariance}, we have (cf.~\cite[formula~(5.3)]{BFJ08})
\begin{equation}\label{eq:general-divisorial-approximation}
\nu_E(u)-\frac{\kappa_E}{m}
\leq\nu_E(D_m u)\leq\nu_E(u)
\qquad(m\geq1).
\end{equation}
The second inequality follows from \eqref{eq:demailly-lower}. Let $t>0$ and $0\ne f\in\mathcal J(tu)$. Near a general smooth point of $E$, let $s=0$ be a local equation of $E$. Then
\[
\log|f\circ\pi|=\ord_E(f\circ\pi)\log|s|+O(1),\qquad
\log|\det D\pi|=(\kappa_E-1)\log|s|+O(1).
\]
By Siu's decomposition theorem, we have
\[
u\circ\pi\leq\nu_E(u)\log|s|+O(1).
\]
Since $|f|^2e^{-2tu}$ is locally integrable, by the change of variables formula we obtain the local integrability of
\[
|s|^{2(\ord_E(f\circ\pi)+\kappa_E-1-t\nu_E(u))}.
\]
Hence $\ord_E(f\circ\pi)+\kappa_E>t\nu_E(u)$. Taking the minimum over a set of nonzero generators of $\mathcal J(tu)$, we obtain
\begin{equation}\label{eq:strict-divisorial-integrability}
 t\nu_E(D_tu)+\kappa_E>t\nu_E(u),\qquad t>0.
\end{equation}
Taking $t=m$ gives the first inequality in \eqref{eq:general-divisorial-approximation}. If the center has positive dimension, we take representatives of the generators on a small neighborhood of $0$ and make the same calculation over a general point of the center.

Suppose now that $u\simeq\lambda\varphi_I$, where $\lambda>0$ and $I\subseteq R_n$ is a nonzero ideal. Assume that $X$ is smooth and that $I\OO_X$ is locally principal with a simple normal crossings divisor. Let $E_i$ be the components of this divisor whose centers contain $0$. The change of variables formula gives
\begin{equation}\label{eq:analytic-multiplier-resolution}
\mathcal J(tu)=\{f\in R_n:\ord_{E_i}(f\circ\pi)+\kappa_{E_i}>t\nu_{E_i}(u)\text{ for every }i\},\qquad t>0.
\end{equation}
The inclusion $\subseteq$ follows from the proof of \eqref{eq:strict-divisorial-integrability}. Conversely, let $0\ne f\in R_n$ be such that $\ord_{E_i}(f\circ\pi)+\kappa_{E_i}>t\nu_{E_i}(u)$ for every $i$. Near each point of $\pi^{-1}(0)$, let $s_i=0$ be local coordinate equations of the components passing through this point. We have
\[
\begin{aligned}
 \log|f\circ\pi|&\leq\sum_i\ord_{E_i}(f\circ\pi)\log|s_i|+O(1),\\
 \log|\det D\pi|&\leq\sum_i(\kappa_{E_i}-1)\log|s_i|+O(1).
\end{aligned}
\]
Hence the pullback of $|f|^2e^{-2tu}$ times the volume form is bounded above by a constant times
\[
 \prod_i|s_i|^{2(\ord_{E_i}(f\circ\pi)+\kappa_{E_i}-1-t\nu_{E_i}(u))}
\]
times the local volume form. Since all the exponents are greater than $-2$, we have $f\in\mathcal J(tu)$.

We write
\[
 \mathcal C(u)=\{v\in\PSH(\C^n,0):\mathcal J(tv)=\mathcal J(tu)\text{ for all }t>0\}.
\]

\begin{lemma}\label{lem:multiplier-sandwich}
Let $u,v$ be psh germs. Then
\[
 \mathcal J(tu)\subseteq\mathcal J(tv)\ \text{for all }t>0
 \quad\Longleftrightarrow\quad
 e^{2s(u-v)}\ \text{is integrable near }0\ \text{for all }s>0.
\]
In particular, $v\in\mathcal C(u)$ if and only if $e^{2s|u-v|}$ is integrable near $0$ for all $s>0$. In this case $\nu(u,0)=\nu(v,0)$.

For $0<t<s$ and $r\geq ts/(s-t)$ we have
\[
 \mathcal J(su)\subseteq\mathcal J(sD_r u)\subseteq\mathcal J(tu).
\]
Consequently, if $\mathcal J(su)=\mathcal J(tu)$, then $\mathcal J(sD_r u)=\mathcal J(tu)$ for all $r\geq ts/(s-t)$.
\end{lemma}

\begin{proof}
Assume that $\mathcal J(mu)\subseteq\mathcal J(mv)$ for all positive integers $m$. Let $f_1,\ldots,f_k$ generate $\mathcal J(mu)$. By \eqref{eq:demailly-lower} we have
\[
 e^{2m(u-v)}=O\left(\sum_{j=1}^k|f_j|^2e^{-2mv}\right).
\]
The right-hand side is integrable near $0$, so the same holds for $e^{2s(u-v)}$ whenever $0<s\leq m$.

Conversely, let $t>0$ and $f\in\mathcal J(tu)$. Choose $s>t$ such that $f\in\mathcal J(su)$ (see \cite{GZ15} and \cite{Ph14}). Since
\[
 |f|^2e^{-2tv}
 =\bigl(|f|^2e^{-2su}\bigr)^{t/s}
  |f|^{2(1-t/s)}e^{2t(u-v)}
\]
almost everywhere and $f$ is bounded on a small ball, H\"older's inequality with exponents $s/t$ and $s/(s-t)$ gives $f\in\mathcal J(tv)$. Interchanging $u$ and $v$ gives the characterization of $\mathcal C(u)$. If $v\in\mathcal C(u)$, then $D_m u\simeq D_m v$ for every $m$. Applying \eqref{eq:general-divisorial-approximation} to the exceptional divisor of the blow-up of $0$ (to $\{0\}$ itself if $n=1$), we obtain
\[
 \nu(u,0)=\lim_{m\to\infty}\nu(D_m u,0)
 =\lim_{m\to\infty}\nu(D_m v,0)=\nu(v,0).
\]

Finally, $\mathcal J(su)\subseteq\mathcal J(sD_ru)$ by \eqref{eq:demailly-lower}. To obtain $\mathcal J(sD_ru)\subseteq\mathcal J(tu)$, apply H\"older's inequality as above with $D_ru,u$ in place of $u,v$. Indeed, $e^{2r(D_ru-u)}$ is integrable near $0$ by the definition of $D_ru$, and $r\geq ts/(s-t)$ (see also \cite[Corollary~4]{De15}).
\end{proof}

It follows that if $v\in\mathcal C(u)$, then $\max(bv,w)\in\mathcal C(\max(bu,w))$ for every $b>0$ and every psh germ $w$, since
\[
 |\max(bu,w)-\max(bv,w)|\leq b|u-v|
\]
almost everywhere. Likewise, if $v_j\in\mathcal C(u_j)$ and $b_j>0$ for $1\leq j\leq l$, H\"older's inequality gives $\sum_{j=1}^l b_jv_j\in\mathcal C(\sum_{j=1}^l b_ju_j)$. Moreover, $u\leq w\leq v$ implies $w\in\mathcal C(u)$ whenever $v\in\mathcal C(u)$.

For the corresponding estimate for algebraic ideals with rational parameters, see \cite[Proposition~2.1]{Mu02}.

\begin{lemma}\label{lem:truncated-multiplier-jets}
Let $u$ be a psh germ, let $s>t>0$ and let $k\geq1$ be an integer. For every $a>0$ such that $a(s-t)\geq n+k-1$, we have
\begin{equation}\label{siq0:diagjet}
 \mathcal J(s\max(u,ag))\subseteq\mathcal J(tu)+\m^k.
\end{equation}
If, moreover, $\mathcal J(su)=\mathcal J(tu)$, then
\begin{equation}\label{eq:truncated-multiplier-jets}
 \mathcal J(s\max(u,ag))+\m^k=\mathcal J(tu)+\m^k.
\end{equation}
\end{lemma}

\begin{proof}
Adding a constant to $u$, we may assume that $u\leq0$ near $0$. Let $f\in\mathcal J(s\max(u,ag))$. We choose a sufficiently small ball $B\Subset B_1$ centered at $0$ such that $f$ is holomorphic on $B$ and
\[
\int_B|f(z)|^2e^{-2s\max(u(z),ag(z))}\,dV_{2n}(z)<+\infty.
\]
Since $B\times B$ and the successive intersections with the hyperplanes $y_i=z_i$, $1\leq i\leq n$, are bounded and convex in the corresponding linear subspaces, by applying the $L^2$ extension theorem \cite{siq-OT} successively, we obtain a holomorphic function $F$ on $B\times B$ such that $F(z,z)=f(z)$ and
\[
\int_{B\times B}|F(z,y)|^2e^{-2s\max(u(z),ag(y))}\,dV_{2n}(z)dV_{2n}(y)<+\infty.
\]
Write
\[
F(z,y)=\sum_{\alpha\in\mathbb Z_{\geq0}^n}f_\alpha(z)y^\alpha.
\]
For almost every $z\in B$, we have $u(z)>-\infty$ and
\[
\max(u(z),ag(y))=u(z),\qquad y\in e^{u(z)/a}B.
\]
Since the monomials in $y$ are orthogonal on $e^{u(z)/a}B$ and
\[
\int_{e^{u(z)/a}B}|y^\alpha|^2\,dV_{2n}(y)
=e^{2(n+|\alpha|)u(z)/a}\int_B|y^\alpha|^2\,dV_{2n}(y),
\]
by Fubini's theorem we obtain
\[
 \int_B |f_\alpha(z)|^2
 \exp\left(-2\left(s-\frac{n+|\alpha|}{a}\right)u(z)\right)\,dV_{2n}(z)<\infty.
\]
If $|\alpha|<k$, our assumption on $a$ gives $s-(n+|\alpha|)/a\geq t$. Since $u\leq0$, it follows that $f_\alpha\in\mathcal J(tu)$. Restricting the power series to the diagonal, we have $f-\sum_{|\alpha|<k}f_\alpha(z)z^\alpha\in\m^k$, which proves \eqref{siq0:diagjet}.

If $\mathcal J(su)=\mathcal J(tu)$, then \eqref{eq:truncated-multiplier-jets} follows from \eqref{siq0:diagjet} and the inclusion $\mathcal J(tu)=\mathcal J(su)\subseteq\mathcal J(s\max(u,ag))$.
\end{proof}

\phantomsection\label{proof:multiplier-subadditivity}%
By the subadditivity theorem \cite[Theorem~2.6(ii)]{DEL00}, arbitrary psh germs $u,v$ satisfy
\[
 \mathcal J(u+v)\subseteq\mathcal J(u)\mathcal J(v).
\]

\begin{lemma}\label{lem:directed-demailly-error}
Let $\psi\simeq c\varphi_I$, where $c>0$ and $I$ is a nonzero ideal of $R_n$. For every psh germ $u$ and every integer $m\geq1$, we have
\begin{equation}\label{eq:directed-demailly-error}
 0\leq \nu^+(D_m u,\psi)-\nu^+(u,\psi)
 \leq\frac{n\,\ord(I)}{m}.
\end{equation}
Here $\ord(R_n)=0$. Moreover, for every $v\in\mathcal B_n$, we have
\begin{equation}\label{eq:directed-demailly-limit}
 \lim_{m\to+\infty}\sup\bigl\{
 \nu^+(D_m u,v)-\nu^+(u,v):u\in\PSH(\C^n,0)\bigr\}=0.
\end{equation}
\end{lemma}

\begin{proof}
Since $u\leq D_m u+O(1)$, we have $\nu^+(u,D_m u)=0$. By the triangle inequality for $\nu^+$, we obtain the first inequality in \eqref{eq:directed-demailly-error}. If $\psi$ is bounded, both terms are zero. Assume that $I$ is proper. Let $h$ be a negative psh germ such that $u+h\leq\psi$. Choose a ball $B$ centered at $0$ on which $u+h\leq\psi$ and the generators of $\mathcal J(mu)$ are square integrable with respect to $e^{-2mu}dV_{2n}$. Since $e^{\varphi_I}$ is the norm of a tuple of holomorphic generators of $I$, it is Lipschitz on $B$ after shrinking $B$. For $z\notin V(I)$ sufficiently close to $0$, put $r=e^{\varphi_I(z)}$. Then $B(z,r)\subset B$ and $e^{\varphi_I(w)}=O(r)$ for $w\in B(z,r)$. Hence $h(w)\leq c\log r-u(w)+O(1)$ on this ball, with a bound independent of $z,w$. For each generator $f$ of $\mathcal J(mu)$, by the submean inequality for the psh function $|f|^2e^{2mh}$ we have
\[
 |f(z)|^2e^{2mh(z)}
 \leq\frac{\displaystyle\int_{B(z,r)}|f|^2e^{2mh}\,dV_{2n}}
          {\displaystyle\int_{B(z,r)}dV_{2n}}
 =O(r^{2mc-2n}).
\]
Here we used $\int_B|f|^2e^{-2mu}\,dV_{2n}<\infty$. Summing over the generators of $\mathcal J(mu)$ and taking logarithms, we obtain
\[
D_m u+h+\frac nm\varphi_I\leq\psi+O(1).
\]
The inequality also holds on $V(I)$, where the left-hand side is $-\infty$. Subtracting a sufficiently large constant from $h+(n/m)\varphi_I$, we obtain
\[
 \nu^+(D_m u,\psi)\leq\nu\left(h+\frac nm\varphi_I,0\right)
 =\nu(h,0)+\frac nm\ord(I).
\]
Taking the infimum over $h$, we obtain \eqref{eq:directed-demailly-error}.

Let $v\in\mathcal B_n$. Since $u\leq D_m u+O(1)$, by \eqref{eq:directed-continuity} and \eqref{eq:directed-demailly-error} we have, for every analytic weight $\psi\simeq c\varphi_I$,
\[
 0\leq\nu^+(D_m u,v)-\nu^+(u,v)
 \leq 2\delta(v,\psi)+\frac{n\,\ord(I)}m.
\]
Taking the supremum over $u$, then the upper limit as $m\to\infty$ and finally the infimum over $\psi$, we obtain \eqref{eq:directed-demailly-limit}.
\end{proof}

\subsubsection{Distance to the closure of analytic singularities}\label{sec:distance-analytic-closure}
We use the notation $d(u)$ and $d_D(u)$ of Section~\ref{intro:deficit}. By \eqref{eq:directed-continuity}, the two infima can be taken over all analytic weights, including bounded germs.

\begin{theorem}\label{lem:aa-multiplier-approx}
For every psh germ $u$ at $0\in\C^n$, we have
\begin{equation}\label{eq:demailly-exact-distance}
 \lim_{m\to\infty}\delta(u,D_m u)
 =\inf_{m\geq1}\delta(u,D_m u)=d_D(u).
\end{equation}
In particular,
\begin{equation}\label{eq:distance-closure-estimate}
 d(u)\leq d_D(u)\leq\min\bigl(2d(u),\nu(u,0)\bigr).
\end{equation}
More precisely, let $\psi\simeq c\varphi_I$, where $c>0$ and $I\ne(0)$. Then for every $u$ and every integer $m\geq1$ we have
\begin{equation}\label{eq:approx-finite-error}
 \delta(u,D_m u)\leq \nu^+(u,\psi)+\nu^+(\psi,u)+\frac{n\,\ord(I)}{m}
 \leq2\delta(u,\psi)+\frac{n\,\ord(I)}{m}.
\end{equation}
The convergence in \eqref{eq:demailly-exact-distance} is uniform on every set which is totally bounded with respect to $\delta$. Moreover,
\[
 u\in\mathcal B_n\quad\Longleftrightarrow\quad
 d_D(u)=0\quad\Longleftrightarrow\quad \delta(u,D_m u)\longrightarrow0.
\]
\end{theorem}

\begin{proof}
Since $u\leq D_m u+O(1)$ by \eqref{eq:demailly-lower}, it follows from \eqref{eq:ordered-comparison-cost} that
\begin{equation}\label{eq:demailly-ordered-cost}
 \delta(u,D_m u)=\nu^+(D_m u,u).
\end{equation}
Since $D_m u$ has analytic singularities, $d_D(u)\leq\delta(u,D_m u)$ for every $m$. Fix an analytic weight $\psi\simeq c\varphi_I$, possibly bounded. By the triangle inequality for $\nu^+$ and \eqref{eq:directed-demailly-error} of Lemma~\ref{lem:directed-demailly-error}, we have
\[
 \begin{aligned}
 d_D(u)\leq\delta(u,D_m u)
 &\leq \nu^+(D_m u,\psi)+\nu^+(\psi,u)\\
 &\leq \nu^+(u,\psi)+\nu^+(\psi,u)+\frac{n\,\ord(I)}{m}.
 \end{aligned}
\]
Since $\nu^+(u,\psi)+\nu^+(\psi,u)\leq2\delta(u,\psi)$, this proves \eqref{eq:approx-finite-error}. Taking the upper limit as $m\to\infty$ and then the infimum over all analytic weights $\psi$, we obtain
\[
 \limsup_{m\to\infty}\delta(u,D_m u)\leq d_D(u)
 \leq\inf_{m\geq1}\delta(u,D_m u)
 \leq\liminf_{m\to\infty}\delta(u,D_m u).
\]
This proves \eqref{eq:demailly-exact-distance}.

By Section~\ref{intro:deficit}, $d(u)\leq d_D(u)\leq2d(u)$. Since $0\in\mathcal B_n$, by \eqref{eq:ordered-comparison-cost} and \eqref{eq:rho-bounds} we have
\[
 d_D(u)\leq\nu^+(u,0)+\nu^+(0,u)=\delta(u,0)=\nu(u,0).
\]
This proves \eqref{eq:distance-closure-estimate}.

Let $K$ be a nonempty set which is totally bounded with respect to $\delta$ and let $\epsilon>0$. At each point $v$ of a finite $\epsilon$-net in $K$, choose an analytic weight $\psi$ such that
\[
 \nu^+(v,\psi)+\nu^+(\psi,v)\leq d_D(v)+\epsilon.
\]
By \eqref{eq:directed-continuity}, both $d_D$ and $u\mapsto\nu^+(u,\psi)+\nu^+(\psi,u)$ are $2$-Lipschitz with respect to $\delta$. Hence for every $u\in K$, one of these weights satisfies
\[
 \nu^+(u,\psi)+\nu^+(\psi,u)\leq d_D(u)+5\epsilon.
\]
Since there are only finitely many such weights, by \eqref{eq:approx-finite-error} we have, for all sufficiently large $m$,
\[
 0\leq\delta(u,D_m u)-d_D(u)\leq6\epsilon\qquad(u\in K).
\]
This proves uniform convergence on $K$. Finally, $\mathcal B_n$ is closed with respect to $\delta$, and hence $u\in\mathcal B_n$ if and only if $d(u)=0$. The equivalences now follow from \eqref{eq:demailly-exact-distance} and \eqref{eq:distance-closure-estimate}.
\end{proof}

The convergence in \eqref{eq:demailly-exact-distance} need not be uniform on a bounded set, even in $\mathcal B_{2,2}$. For $m\geq1$ put $f_m=z_1^{2m}-z_2^{2m}$ and $u_m=(2m)^{-1}\log\|(f_m,z_2^{4m})\|$. Then $2g-O(1)\leq u_m\leq g+O(1)$, $\delta(u_m,0)=1$ and, by the intersection multiplicity formula, $e_2(u_m)=2$. We have $\frac12\log|f_m|\leq mu_m\leq mg+O(1)$. Integration in polar coordinates gives $\mathcal J(tg)=\m^{\max(\lfloor t\rfloor-1,0)}$ for $t>0$, where $\m^0=R_2$. Blowing up the origin and applying \eqref{eq:analytic-multiplier-resolution}, we get
\[
 \m^{m-1}=\mathcal J(\tfrac12\log|f_m|)\subseteq\mathcal J(mu_m)\subseteq\mathcal J(mg)=\m^{m-1}.
\]
Indeed, the coefficients of the exceptional divisor and the $2m$ strict transforms in the pullback of $\frac12\operatorname{div}(f_m)$ are $m$ and $1/2$, respectively. Hence $D_m u_m\simeq(1-1/m)g$. Since $u_m$ has analytic singularities, $d_D(u_m)=0$. On the other hand, \eqref{siq0:bounds} gives $\delta(u_m,D_m u_m)\geq(2-(1-1/m)^2)/4>1/4$.

\begin{corollary}\label{cor:valuative-representative-minimum}
Let $u$ be a psh germ and suppose that $v\in\mathcal B_n$ satisfies $\mathcal J(tu)=\mathcal J(tv)$ for every $t>0$. Then
\begin{equation}\label{eq:valuative-representative-minimum}
 \delta(u,v)=\nu^+(v,u)=d_D(u),\qquad \delta(\max(u,v),v)=\nu^+(u,v)=0.
\end{equation}
If $v_1,v_2\in\mathcal B_n$ both have the same multiplier ideals as $u$ at every positive level, then $\delta(v_1,v_2)=0$.
\end{corollary}

\begin{proof}
Since $D_m u\simeq D_m v$ and $v\in\mathcal B_n$, Theorem~\ref{lem:aa-multiplier-approx} gives $\delta(D_m u,v)\to0$. Hence, by \eqref{eq:directed-continuity}, \eqref{eq:demailly-exact-distance} and \eqref{eq:demailly-ordered-cost},
\[
 \delta(u,v)=\lim_{m\to\infty}\delta(u,D_m u)
 =\lim_{m\to\infty}\nu^+(D_m u,u)=\nu^+(v,u)=d_D(u).
\]
For $h\leq0$, $u+h\leq v$ if and only if $h$ is a common correction of $\max(u,v)$ and $v$. Since $u\leq D_m u+O(1)$, we get
\[
 \delta(\max(u,v),v)=\nu^+(u,v)\leq\delta(D_m u,v)\longrightarrow0.
\]
The last assertion follows since $D_m u$ converges to both $v_1$ and $v_2$ with respect to $\delta$.
\end{proof}

\begin{corollary}\label{cor:iso-closure}
Let $u\in\mathcal B_n$. Then the following conditions are equivalent.
\begin{enumerate}
\item\label{item:isolated:1} $u\in\mathcal B_n^{\mathrm{iso}}$.
\item\label{item:isolated:2} For every $t>0$, the ideal $\mathcal J(tu)$ is either $\m$-primary or the unit ideal.
\item\label{item:isolated:3} $\lim_{0\ne z\to0}\nu(u,z)=0$.
\item\label{item:isolated:4} $\lim_{a\to+\infty}\delta(u,\max(u,ag))=0$.
\end{enumerate}
\end{corollary}

\begin{proof}
Suppose that \ref{item:isolated:1} holds and let $t>0$. By the definition of $\mathcal B_n^{\mathrm{iso}}$, there exists a germ $\psi$ which is bounded or has isolated analytic singularities, with $\delta(u,\psi)<1/(2t)$. Thus we can choose a common correction $h\leq0$ for $u$ and $\psi$ such that $\nu(h,0)<1/(2t)$. Since $\psi+h\leq u$, Lemma~\ref{lem:multiplier-directed-inclusion} with $s=2t$ gives $\mathcal J(2t\psi)\subseteq\mathcal J(tu)$. As $\mathcal J(2t\psi)$ contains a power of $\m$, so does $\mathcal J(tu)$. This proves \ref{item:isolated:2}.

We prove that \ref{item:isolated:2} implies \ref{item:isolated:3}. Let $t>0$. By \ref{item:isolated:2} and coherence, $e^{-2tu}$ is locally integrable on a punctured neighborhood of $0$. Since
\[
 u(y)\leq\nu(u,z)\log\|y-z\|+O(1)
\]
near $z$, we have $t\nu(u,z)<n$ on this punctured neighborhood. Since $t>0$ is arbitrary, we obtain \ref{item:isolated:3}.

Conversely, assume that \ref{item:isolated:3} holds. For every $t>0$, we have $t\nu(u,z)<1$ on a punctured neighborhood of $0$. By Skoda's integrability theorem \cite{Sk72}, $e^{-2tu}$ is locally integrable there. By coherence, $\mathcal J(tu)$ is either $\m$-primary or the unit ideal. This proves \ref{item:isolated:2}.

To prove the equivalence with \ref{item:isolated:4}, we first show that $\max(u,ag)\in\mathcal B_n^{\mathrm{iso}}$ for every $a>0$. By \eqref{eq:sum}, for each positive integer $m$ we have
\[
 \max\left(D_m u,\frac{\lceil ma\rceil}{m}g\right)
 \simeq\frac{1}{m}\varphi_{\mathcal J(mu)+\m^{\lceil ma\rceil}}.
\]
Since the ideal on the right contains a power of $\m$, the maximum is bounded or has isolated analytic singularities. By \eqref{eq:radial-level-contraction}, \eqref{eq:maximum-contraction} and Theorem~\ref{lem:aa-multiplier-approx},
\[
 \delta\left(\max(u,ag),\max\left(D_m u,\frac{\lceil ma\rceil}{m}g\right)\right)
 \leq\frac{1}{m}+\delta(u,D_m u)\longrightarrow0.
\]
This proves the assertion.

Assume that \ref{item:isolated:2} holds. For each fixed $m$ we have $D_m u\in\mathcal L_a$ for all sufficiently large $a$. Hence, by Proposition~\ref{prop:radial-projection},
\[
 \limsup_{a\to\infty}\delta(u,\max(u,ag))\leq\delta(u,D_m u).
\]
Letting $m\to\infty$ and applying Theorem~\ref{lem:aa-multiplier-approx}, we obtain \ref{item:isolated:4}. Finally, if \ref{item:isolated:4} holds, then $u$ is a limit with respect to $\delta$ of the germs $\max(u,ag)$ in the closed class $\mathcal B_n^{\mathrm{iso}}$. This proves \ref{item:isolated:1}.
\end{proof}

\subsubsection{Determination of multiplier ideals by isolated analytic weights}\label{sec:analytic-references}
Let $v$ be an isolated analytic weight and let $u$ be a psh germ. Since $\max(u,v)\geq v$ and $v$ has a logarithmic lower bound, the mass $e_n\big(\max(u,v)\big)$ is well defined. Put $h=\max(u,v)$. By comparison,
\[
 0\leq e_n(h)\leq\mathrm{MA}_0(h,v^{[n-1]})\leq e_n(v).
\]
We claim that
\begin{equation}\label{eq:binary-reference-saturation}
 e_n\big(\max(u,v)\big)=e_n(v)\quad\Longleftrightarrow\quad u\leq v+O(1).
\end{equation}
If $u\leq v+O(1)$, then $h\simeq v$, so that $e_n(h)=e_n(v)$. Conversely, suppose that $e_n(h)=e_n(v)$. We may assume that $v$ is unbounded and write $v\simeq c\varphi_I$, where $I$ is $\m$-primary. Since $\mathrm{MA}_0(h,v^{[n-1]})=e_n(v)$, the \hyperref[mass:finite-comparison]{estimate in Section~\ref*{sec:primary-ideals}} with $b=1$ gives $u\leq v+O(1)$.

\phantomsection\label{est:analytic-submean}%
Let $v=c\log\|F\|$ with $c>0$ and $F$ a nonzero holomorphic tuple, possibly with nonisolated zeros. If $s>n/c$ and $e^{2s(u-v)}$ is integrable near $0$, then
\[
 u\leq \left(1-\frac{n}{cs}\right)v+O(1).
\]
Indeed, we may assume that $F(0)=0$. For $r=\|F(z)\|>0$ we have $\|F\|=O(r)$ on $B(z,r)$, so the submean inequality gives
\[
 e^{2su(z)}=O\left(r^{2sc-2n}\int_{B(z,r)}e^{2s(u-v)}\,dV_{2n}\right).
\]
Taking averages extends the resulting inequality across $\{F=0\}$. If $v$ has an isolated pole and the integrability holds for every $s>0$, comparison gives
\[
 e_n(\max(u,v))\geq (1-n/(cs))^ne_n(v)
\]
for all $s>n/c$. Letting $s\to\infty$ and applying \eqref{eq:binary-reference-saturation}, we get $u\leq v+O(1)$.

The equivalence of (ii) and (iii) below follows from \cite[Theorem~A]{BFJ08}. We give a direct proof using isolated analytic weights.

\begin{theorem}\label{thm:binary-valuative-recovery}
Let $u,v$ be psh germs in $\C^n$. Then the following conditions are equivalent.
\begin{enumerate}
\item\label{item:binary:1} For every isolated analytic weight $\psi$, we have
\[
 e_n\big(\max(u,\psi)\big)=e_n(\psi)
 \quad\Longleftrightarrow\quad
 e_n\big(\max(v,\psi)\big)=e_n(\psi).
\]
\item\label{item:binary:2} $\nu_E(u)=\nu_E(v)$ for every prime divisor $E$ centered at $0$.
\item\label{item:binary:3} $\mathcal J(tu)=\mathcal J(tv)$ for every $t>0$.
\end{enumerate}
In \ref{item:binary:1} it suffices to consider $\psi=m^{-1}\varphi_I$, where $m$ is a positive integer and $I$ is $\m$-primary. If these conditions hold, then $\nu_E(u)=\nu_E(v)$ also for every divisor $E$ whose center has positive dimension and contains $0$.
\end{theorem}

\begin{proof}
We first show that if $v\leq\psi+O(1)$ implies $u\leq\psi+O(1)$ for all weights $\psi=m^{-1}\varphi_I$ as in the statement, then
\[
 \mathcal J(tu)\subseteq\mathcal J(tv)\qquad(t>0).
\]
Fix $t>0$ and choose $s>t$ such that $\mathcal J((2s-t)u)=\mathcal J(tu)$ (see \cite{GZ15} and \cite{Ph14}). For $k\geq1$ choose a positive integer $m$ such that $m(s-t)\geq\max(ts,n+k-1)$. By \eqref{eq:demailly-lower} and \eqref{eq:sum},
\[
 v\leq\max(D_m v,mg)+O(1),\qquad
 \max(D_m v,mg)\simeq m^{-1}\varphi_{\mathcal J(mv)+\m^{m^2}}.
\]
Hence $u\leq\max(D_m v,mg)+O(1)$, the assertion being clear if $\mathcal J(mv)=R_n$. By Lemmas~\ref{lem:truncated-multiplier-jets} and~\ref{lem:multiplier-sandwich},
\[
 \begin{aligned}
 \mathcal J(tu)&\subseteq\mathcal J\big((2s-t)\max(D_m v,mg)\big)\\
 &\subseteq\mathcal J(sD_m v)+\m^k\subseteq\mathcal J(tv)+\m^k.
 \end{aligned}
\]
Intersecting over $k$ gives the inclusion by \hyperref[eq:jet-closure-series]{Krull's intersection theorem} applied to $R_n/\mathcal J(tv)$ (Section~\ref{sec:ideal-jets}).

Conversely, if $\mathcal J(mu)\subseteq\mathcal J(mv)$ for all positive integers $m$, then $e^{2s(u-v)}$ is integrable near $0$ for every $s>0$ by the proof of Lemma~\ref{lem:multiplier-sandwich}. If $v\leq\psi+O(1)$ for an isolated analytic weight $\psi$, the same holds for $e^{2s(u-\psi)}$. Hence $u\leq\psi+O(1)$ by the \hyperref[est:analytic-submean]{estimate preceding the theorem}. Interchanging $u$ and $v$ and using \eqref{eq:binary-reference-saturation}, we obtain the equivalence of \ref{item:binary:1} and \ref{item:binary:3}.

The inclusions $\mathcal J(mu)\subseteq\mathcal J(mv)$ also give $D_m u\leq D_m v+O(1)$. For every prime divisor $E$ whose center contains $0$, by \eqref{eq:general-divisorial-approximation} we have
\[
 \nu_E(u)=\lim_{m\to\infty}\nu_E(D_m u)
 \geq\lim_{m\to\infty}\nu_E(D_m v)=\nu_E(v).
\] Thus \ref{item:binary:3} implies \ref{item:binary:2} and the last assertion of the theorem.

Conversely, assume that $\nu_E(u)\geq\nu_E(v)$ for every prime divisor $E$ centered at $0$. If $v\leq\psi+O(1)$ for an isolated analytic weight $\psi$, then $\nu_E(u)\geq\nu_E(v)\geq\nu_E(\psi)$ for all such $E$. If $\psi$ is bounded, then $u\leq\psi+O(1)$. Otherwise, on a resolution of the ideal defining $\psi$, all the components of its divisor lie over $0$. Hence $u\leq\psi+O(1)$ by Lemma~\ref{lem:analytic-domination}. By symmetry and \eqref{eq:binary-reference-saturation}, \ref{item:binary:2} implies \ref{item:binary:1}.
\end{proof}

\subsection{Greenification and completeness}
\label{siqs0-3}
Let $\mathbb B=B_1$ be the unit ball in $\C^n$. For $u\in\mathcal L$ we define the greenification of $u$ on $\mathbb B$ by
\[
 G_u=\left(\sup\{v\in\PSH^-(\mathbb B):v\leq u+O(1)\text{ near }0\}\right)^*.
\]
The neighborhood of $0$ and the constant in $O(1)$ may depend on $v$. If $u\in\mathcal L_c$, then $cg$ is admissible. For $n\geq2$ the same definition applies to every $u\in\mathcal E_{\mathrm{loc}}$. Indeed, in the proof of Theorem~\ref{e5:green} we construct an admissible function in $\mathcal F(\mathbb B)$.

\subsubsection{Greenification in the local Cegrell class}\label{sec:cegrell-greenification}

We use $d_{\mathrm{at}}$ and $\rho_{\mathrm{at}}$ as in Section~\ref{intro:deficit}.

\begin{theorem}\label{e5:green}
Let $n\geq2$ and $u,v\in\mathcal E_{\mathrm{loc}}$. Then
\[
 G_u\in\mathcal F(\mathbb B),\qquad
 (dd^c G_u)^n=e_n(u)\delta_0,\qquad d_{\mathrm{at}}(u,G_u)=0.
\]
Moreover, we have
\[
 G_u=G_v\ \Longleftrightarrow\ d_{\mathrm{at}}(u,v)=0,\qquad
 \|G_u-G_v\|_{L^1(\mathbb B)}\leq c_n d_{\mathrm{at}}(u,v).
\]
The metric quotients of $\mathcal E_{\mathrm{loc}}$ for $d_{\mathrm{at}}$ and $\rho_{\mathrm{at}}$ are complete. Let $(w_j)$ be an increasing sequence of psh functions on a common neighborhood of $0$. If $(w_j)$ is locally uniformly bounded above and $w_1\in\mathcal E_{\mathrm{loc}}$, then
\[
 d_{\mathrm{at}}(w_j,w)\longrightarrow0,\qquad w=(\lim_j w_j)^*.
\]
\end{theorem}

\begin{proof}
\emph{Increasing sequences.} Subtracting a common constant, we may assume that $w_1\in\mathcal E(B)$ and $w\leq0$ on a small ball $B$ centered at $0$. Since $w_1\leq w_j\leq w$, we have $w_j,w\in\mathcal E(B)$.

Let $K\Subset B$ be compact and $\epsilon>0$. Outside a pluripolar set we have $w_1>-\infty$ and $w_j\uparrow w$. By quasi-continuity and countable subadditivity of capacity we can choose an open set $U\subset B$ with $\operatorname{Cap}_B(U)<\epsilon$ such that $w_j,w$ are finite and continuous on $K\setminus U$ and $w_j\uparrow w$ there. By Dini's theorem, $w_j\to w$ uniformly on $K\setminus U$. Hence $w_j\to w$ in Bedford--Taylor capacity on $K$.

The Monge--Amp\`ere measure of the arithmetic mean of the $n$ functions occurring in the definition of $C_{n-1}$ (see \cite[p.~243]{Ce12}) dominates $n!/n^n$ times their mixed Monge--Amp\`ere measure. Hence $C_{n-1}\leq(n^n/n!)\operatorname{Cap}_B$ and $w_j\to w$ in $C_{n-1}$-capacity on compact subsets of $B$. As $w_j\geq w_1\in\mathcal E$, it follows from \cite[p.~242]{Ce12} that $(dd^c w_j)^n$ converges weakly to $(dd^c w)^n$. By weak convergence and \eqref{eq:mixedcomparison}, we have
\[
 \limsup_j e_n(w_j)\leq e_n(w)\leq\inf_j e_n(w_j).
\]
Consequently, $D_{\mathrm{at}}(w_j,w)=e_n(w_j)-e_n(w)\to0$.

\smallskip\noindent \emph{Construction of a global minorant.} On any ball $\Omega$, if $\varphi\in\mathcal F(\Omega)$ and $w\in\PSH(\Omega)$ satisfies $\varphi\leq w\leq0$, then $w\in\mathcal F(\Omega)$. Indeed, if $\varphi_j\in\mathcal E_0(\Omega)$ decreases to $\varphi$ with uniformly bounded total masses, then $\max(\varphi_j,w)\in\mathcal E_0(\Omega)$ decreases to $w$ with the same bound by \cite[Corollary~4.3]{BT82}.

Since $u\in\mathcal E_{\mathrm{loc}}$, after subtracting a constant we may take a representative of $u$ in $\mathcal F(B)$ on a ball $B\Subset\mathbb B$ centered at $0$. Choose $u_j\in\mathcal E_0(B)$ decreasing to $u$ with uniformly bounded total masses. Extend $u_j$ by zero to $\mathbb B$. Since $u_j$ has zero boundary values, the extension is quasi-continuous. Put $h_j=\phi_{\mathbb B}^{\mathrm{obs}}(u_j)$ (see \cite{Ph08}). Then $h_j\leq u_j$ quasi-everywhere on $\mathbb B$, hence everywhere on $B$ since both functions are psh there. Since $B\Subset\mathbb B$, a sufficiently large positive multiple of $\|z\|^2-1$ is a minorant of $u_j$. Thus $h_j$ is bounded and has zero boundary values.

If $h_j\not\equiv0$, then $h_j<0$ on $\mathbb B$, so that $\{h_j=u_j\}\subset B$. By \cite[Theorems~2.7 and~2.2]{siq-ACLR},
\[
 (dd^ch_j)^n=\mathbf{1}_{B\cap\{h_j=u_j\}}(dd^ch_j)^n\leq\mathbf{1}_B(dd^cu_j)^n.
\]
The same holds if $h_j\equiv0$. Thus $h_j\in\mathcal E_0(\mathbb B)$. Put $\psi=\|z\|^2-1$. By \cite[Proposition~3.4]{NP09}, we have
\[
 \int_{\mathbb B}(-h_j)^n(dd^c\psi)^n
 \leq n!\int_{\mathbb B}(-\psi)(dd^ch_j)^n
 \leq n!\sup_k\int_B(dd^cu_k)^n<+\infty.
\]
Since $(h_j)$ is decreasing and $(dd^c\psi)^n$ is a positive constant multiple of the Lebesgue measure, $h=\lim_j h_j\not\equiv-\infty$. Hence $h\in\mathcal F(\mathbb B)$. Passing to the limit against nonnegative test functions in $C^\infty_c(B)$, we get
\[
 (dd^ch)^n\leq(dd^cu)^n\quad\text{on }B.
\]
In particular, $e_n(h)\leq e_n(u)$. The reverse inequality follows from $h\leq u$ on $B$ and \eqref{eq:mixedcomparison}. Thus $e_n(h)=e_n(u)$ and $d_{\mathrm{at}}(h,u)=0$.

\smallskip\noindent \emph{Envelopes on shrinking balls.} For $j\geq1$, let
\[
 \psi_j=\left(\sup\{v\in\PSH^-(\mathbb B):
                         v\leq u+j\text{ on }2^{-j}B\}\right)^*.
\]
Since $u$ is upper semicontinuous and $2^{-j}B$ is open, the inequality $\psi_j\leq u+j$ still holds on $2^{-j}B$ after upper semicontinuous regularization. Thus $h\leq \psi_j\leq G_u\leq0$ on $\mathbb B$ and $\psi_j,G_u\in\mathcal F(\mathbb B)$. By the comparison theorem, we have
\[
e_n(u)\leq e_n(\psi_j)\leq e_n(h)=e_n(u).
\]
Since $(\psi_j)$ is increasing and every function $v$ admissible in the definition of $G_u$ satisfies $v\leq u+j$ on $2^{-j}B$ for all sufficiently large $j$, we have $(\lim_{j\to\infty}\psi_j)^*=G_u$.

We claim that $(dd^c\psi_j)^n=0$ on $\mathbb B\setminus 2^{-j}\overline B$. For each $k\geq1$, let $\psi_{j,k}$ be defined as $\psi_j$ with $u+j$ replaced by $\max(u+j,-k)$. Then $-k\leq\psi_{j,k}\leq0$. By the definition of $\psi_{j,k}$, it is maximal on $\mathbb B\setminus 2^{-j}\overline B$. Indeed, any local maximal psh replacement outside $2^{-j}\overline B$ is admissible in the definition of $\psi_{j,k}$. Hence
\[
(dd^c\psi_{j,k})^n=0
\quad\text{on }\mathbb B\setminus 2^{-j}\overline B.
\]
We have $\psi_{j,k}\downarrow\psi_j$ as $k\to\infty$. Indeed, $\psi_{j,k}\geq\psi_j$ and $\lim_{k\to\infty}\psi_{j,k}\leq u+j$ on $2^{-j}B$. By the continuity of the Monge--Amp\`ere operator under decreasing sequences, we obtain
\[
(dd^c\psi_j)^n=0
\quad\text{on }\mathbb B\setminus 2^{-j}\overline B.
\]

Since $h\leq\psi_j$ for every $j\geq1$ and $h\in\mathcal F(\mathbb B)$, by \cite[p.~242]{Ce12} and the first part of the proof, we have
\[
(dd^c\psi_j)^n\longrightarrow(dd^cG_u)^n,\qquad
e_n(G_u)=\lim_{j\to\infty}e_n(\psi_j)=e_n(u).
\]
Since $2^{-j}\overline B\downarrow\{0\}$, we obtain
\[
(dd^cG_u)^n=e_n(u)\delta_0.
\]
Moreover, since $h\leq G_u$ and $e_n(h)=e_n(G_u)$, we have $d_{\mathrm{at}}(h,G_u)=0$. The triangle inequality now gives $d_{\mathrm{at}}(u,G_u)=0$.

\smallskip\noindent \emph{An estimate for the difference of two Green functions.} For $\varphi\in\mathcal F(\mathbb B)$, we denote by $N_{\mathbb B}(\varphi)$ the $n$-th root of $\int_{\mathbb B}(dd^c \varphi)^n$. For $\varphi,w\in\mathcal F(\mathbb B)$, the following estimates hold with a constant $c_n>0$ depending only on $n$:
\[
 \|\varphi\|_{L^1(\mathbb B)}\leq c_nN_{\mathbb B}(\varphi),\qquad
 N_{\mathbb B}(\varphi+w)\leq N_{\mathbb B}(\varphi)+N_{\mathbb B}(w).
\]
Indeed, for $\psi=\|z\|^2-1$, applying \cite[Proposition~3.4]{NP09} to $\varphi,0$ with $w_1=\cdots=w_n=\psi$, we obtain
\[
 \int_{\mathbb B}(-\varphi)^n(dd^c\psi)^n
 \leq n!\int_{\mathbb B}(-\psi)(dd^c \varphi)^n
 \leq n!\,N_{\mathbb B}(\varphi)^n.
\]
Since $(dd^c\psi)^n$ is a positive constant multiple of the Lebesgue measure, the first inequality follows from H\"older's inequality. The second follows from the binomial formula and \cite[Corollary~5.6]{Ce04}.

Let $(\varphi_j)\subset\mathcal F(\mathbb B)$ be such that $\sum_jN_{\mathbb B}(\varphi_j)<+\infty$. By the first inequality, $\sum_j\varphi_j$ converges in $L^1(\mathbb B)$. We claim that $\sum_j\varphi_j\in\mathcal F(\mathbb B)$ and
\[
 N_{\mathbb B}\left(\sum_j\varphi_j\right)
 \leq\sum_jN_{\mathbb B}(\varphi_j).
\] For each $j$, let $(\varphi_{j,k})_k\subset\mathcal E_0(\mathbb B)$ decrease to $\varphi_j$ with $\sup_k N_{\mathbb B}(\varphi_{j,k})^n<\infty$, as in the definition of $\mathcal F(\mathbb B)$. By comparison, these masses increase with $k$. Applying \cite[Proposition 5.1]{Ce04} with the constant test function $-1$, we see that these masses converge to the total mass of $\varphi_j$. In particular, $N_{\mathbb B}(\varphi_{j,k})\leq N_{\mathbb B}(\varphi_j)$. For each $j$, we have $-\mathbf{1}_{\{j\leq k\}}\varphi_{j,k}\uparrow-\varphi_j$ as $k\to\infty$. By monotone convergence, $\sum_{j=1}^k\varphi_{j,k}\downarrow\sum_j\varphi_j$. By the second inequality, the total masses of these sums are bounded above by $(\sum_jN_{\mathbb B}(\varphi_j))^n$. Hence their limit belongs to $\mathcal F(\mathbb B)$ and satisfies the same estimate.

Choose a ball $B$ centered at $0$ such that $u,v\in\mathcal E(B)$ and put $\varphi=\phi_B(u,v)$. By Proposition~\ref{prop:locally-bounded-attainment}, we have $\varphi\in\mathcal E(B)$. We claim that
\[
G_u+G_\varphi\leq G_v,\qquad G_v+G_\varphi\leq G_u.
\]
Indeed, for any $w,h\in\PSH^-(\mathbb B)$ such that $w\leq u+O(1)$ and $h\leq\varphi+O(1)$ near $0$, we have
\[
w+h\leq u+\varphi+O(1)\leq v+O(1).
\]
Hence $w+h\leq G_v$. Since the families defining $G_u$ and $G_\varphi$ are stable under finite maxima, by the Choquet lemma we obtain $G_u+G_\varphi\leq G_v$ almost everywhere and hence everywhere. The second inequality follows by symmetry. Hence $|G_u-G_v|\leq-G_\varphi$ almost everywhere. Since
\[
N_{\mathbb B}(G_\varphi)=e_n(\varphi)^{1/n}\leq d_{\mathrm{at}}(u,v)
\]
by \eqref{eq:ce-sandwich}, we obtain
\[
\|G_u-G_v\|_{L^1(\mathbb B)}\leq c_n d_{\mathrm{at}}(u,v).
\]
In particular, if $d_{\mathrm{at}}(u,v)=0$, then $G_u=G_v$. Conversely, if $G_u=G_v$, then
\[
d_{\mathrm{at}}(u,v)\leq d_{\mathrm{at}}(u,G_u)+d_{\mathrm{at}}(v,G_v)=0.
\]

\smallskip\noindent
\emph{Completeness.} Let $(u_j)$ be a $d_{\mathrm{at}}$-Cauchy sequence. Passing to a subsequence, we may assume that $d_{\mathrm{at}}(u_j,u_{j+1})\leq2^{-j}$. Since $d_{\mathrm{at}}(u_j,G_{u_j})=0$ and $G_{G_{u_j}}=G_{u_j}$, replacing $u_j$ by $G_{u_j}$ we may assume that $u_j=G_{u_j}\in\mathcal F(\mathbb B)$. Fix a ball $B\Subset\mathbb B$ centered at $0$ and put
\[
 \varphi_j=G_{\phi_B(u_j,u_{j+1})}.
\]
By the preceding inequalities, $(u_j)$ converges in $L^1(\mathbb B)$ to a psh function $v$ and $N_{\mathbb B}(\varphi_j)\leq2^{-j}$. Thus $\sum_{k\geq j}\varphi_k\in\mathcal F(\mathbb B)$ and
\[
 e_n\left(\sum_{k\geq j}\varphi_k\right)^{1/n}\leq N_{\mathbb B}\left(\sum_{k\geq j}\varphi_k\right)\leq\sum_{k\geq j}2^{-k}=2^{1-j}.
\]
For $l>j$, we have
\[
u_j+\sum_{k=j}^{l-1}\varphi_k\leq u_l,\qquad u_l+\sum_{k=j}^{l-1}\varphi_k\leq u_j.
\]
Choose a subsequence of $(u_l)$ converging to $v$ almost everywhere. Passing to the limit along this subsequence, we obtain
\[
 u_j+\sum_{k\geq j}\varphi_k\leq v,\qquad
 v+\sum_{k\geq j}\varphi_k\leq u_j
\]
almost everywhere and hence everywhere. In particular, $u_1+\sum_{k\geq1}\varphi_k\leq v\leq0$, whence $v\in\mathcal F(\mathbb B)$. Applying the estimate following Proposition~\ref{thm:ce-mixed} to the common correction $\sum_{k\geq j}\varphi_k$ of $u_j,v$, we obtain
\[
 D_{\mathrm{at}}(u_j,v)\leq2^{1-j}\sum_{i=0}^{n-1}e_n(u_j)^{i/n}e_n(v)^{(n-1-i)/n}.
\]
Since $(u_j)$ is Cauchy, $e_n(u_j)^{1/n}=d_{\mathrm{at}}(u_j,0)$ is bounded. Hence $d_{\mathrm{at}}(u_j,v)\to0$ and, by the triangle inequality, the original sequence converges to $v$.

Finally, if the sequence is $\rho_{\mathrm{at}}$-Cauchy, we may pass to a subsequence $(u_j)$ such that $\rho_{\mathrm{at}}(u_j,u_{j+1})<2^{-j}$. Put $F_1=\mathrm{id}$. By invariance under simultaneous pullback, we can choose successively $F_{j+1}\in\Bih(\C^n,0)$ such that
\[
 d_{\mathrm{at}}(u_j\circ F_j,u_{j+1}\circ F_{j+1})<2^{-j}.
\]
Thus $(u_j\circ F_j)$ is $d_{\mathrm{at}}$-Cauchy. Its limit is also a limit of the original sequence with respect to $\rho_{\mathrm{at}}$.
\end{proof}

\subsubsection{Logarithmically bounded germs}\label{sec:green-log}
\begin{theorem}\label{siq0:green}
Let $u,v\in\mathcal L_c$. Then $\delta(u,G_u)=0$ and
\[
 \delta(u,v)=0\quad\Longleftrightarrow\quad G_u=G_v.
\]
The metric spaces $\mathcal L_c/\{\delta=0\}$ and $\mathcal L_c/\{\rho=0\}$ are complete. Moreover, let $(w_j)$ be an increasing sequence of psh functions on a common neighborhood of $0$. If $(w_j)$ is locally uniformly bounded above and $w_1\in\mathcal L_c$, then
\[
 \delta(w_j,w)\longrightarrow0,\qquad w=(\lim_j w_j)^*.
\]
\end{theorem}

\begin{proof}
Suppose first that $n\geq2$. On $\mathcal L_c$, by \eqref{siq0:bounds}, we have
\[
 \delta\leq d_{\mathrm{at}}\leq (nc^{n-1}\delta)^{1/n}.
\]
Since $cg\leq G_u\leq0$, Theorem~\ref{e5:green} gives $\delta(u,G_u)=0$ and the equivalence in the statement. For germs with positive Lelong number, see also \cite[Section~5]{Ra06}. For an increasing sequence as above, since $w_1\leq w_j\leq w$, we have $w_j,w\in\mathcal L_c$. By the same theorem, $d_{\mathrm{at}}(w_j,w)\to0$ and hence $\delta(w_j,w)\to0$.

Let $(u_j)$ be a $\delta$-Cauchy sequence in $\mathcal L_c$. Then $(u_j)$ is a $d_{\mathrm{at}}$-Cauchy sequence. By Theorem~\ref{e5:green}, there exists $v\in\mathcal E_{\mathrm{loc}}$ such that
\[
d_{\mathrm{at}}(u_j,v)\to0,\qquad G_{u_j}\to G_v\quad\text{in }L^1(\mathbb B).
\]
Since $cg\leq G_{u_j}\leq0$, we have $cg\leq G_v\leq0$ almost everywhere and hence everywhere. Since $d_{\mathrm{at}}(v,G_v)=0$, we obtain $\delta(u_j,G_v)\to0$.

As at the end of the proof of Theorem~\ref{e5:green}, from any $\rho$-Cauchy sequence in $\mathcal L_c$ we can extract a subsequence which, after changes of coordinates, is $\delta$-Cauchy. Since $g\circ F\simeq g$ for every $F\in\Bih(\C^n,0)$, the new sequence is still in $\mathcal L_c$. Its limit with respect to $\delta$ is a limit of the original sequence with respect to $\rho$.

Let $n=1$. We claim that $G_u=\nu(u,0)g$. Indeed, for every $v$ admissible in the definition of $G_u$, we have $v\leq\nu(u,0)g+O(1)$ near $0$. Hence $v-\nu(u,0)g$ extends subharmonically across $0$ and, by the maximum principle, $v\leq\nu(u,0)g$. Conversely, put $\mu=dd^cu$. For $r>0$ small enough, the function
\[
 z\longmapsto\int_{B_r}\log\left|\frac{z-\xi}{1-\overline{\xi}z}\right|\,d\mu(\xi)
\]
is nonpositive on $\mathbb B$ and differs from $u$ by a harmonic function on $B_r$. Hence it is admissible in the definition of $G_u$. For each $z\ne0$, letting $r\downarrow0$, we get
\[
 G_u(z)\geq\mu(\{0\})\log|z|=\nu(u,0)g(z).
\]
Thus $G_u=\nu(u,0)g$. By \eqref{siq0:bounds} and the invariance of the Lelong number under biholomorphic changes of coordinates,
\[
 \rho(u,v)=\delta(u,v)=|\nu(u,0)-\nu(v,0)|.
\]
Hence $u\mapsto\nu(u,0)$ induces an isometry of each quotient onto $[0,c]$.

Finally, $w_j\to w$ in $L^1_{\mathrm{loc}}$, so that $dd^cw_j\to dd^cw$ weakly. Hence $\limsup_j\nu(w_j,0)\leq\nu(w,0)$. Since $w_j\leq w$, we have $\nu(w_j,0)\geq\nu(w,0)$ for every $j$. Thus $\delta(w_j,w)\to0$.
\end{proof}

\subsection{Masses of logarithmic truncations and analytic approximants}\label{intro:split}\label{siqs0-4}
For a psh germ $u$ and $1\leq k\leq n$, put
\begin{equation}\label{eq:terminal-def}
 \tilde e_k(u)=\lim_{m\to\infty}\hat e_k(D_m u).
\end{equation}
The limit exists in $[0,+\infty]$ by the subadditivity of multiplier ideals, as shown below.

If $\tilde e_n(u)<\infty$, Theorem~\ref{siq0:directed6} shows that $D_m u\in\mathcal L$ for every $m\geq1$. In this case $\hat e_k(D_m u)=e_k(D_m u)$ for all $1\leq k\leq n$. For the approximation of isolated singularities we refer to \cite{Ra13,Ra16,Li24}. Kim and Rashkovskii \cite[Theorem~1.5]{KR23} proved the convergence of the residual masses of the Demailly approximations of the Green and Siu functions associated to a graded system of $\m$-primary ideals.

Let $u$ be a psh germ. For each integer $m\geq1$ and each prime divisor $E$ whose center contains $0$, we recall from \eqref{eq:demailly-lower} and \eqref{eq:general-divisorial-approximation} that
\begin{equation}\label{siq0:app}
 u\leq D_m u+O(1),\qquad
 \nu_E(u)-\kappa_E/m\leq\nu_E(D_m u)\leq\nu_E(u).
\end{equation}

We show that, for $1\leq k\leq n$, the limits in \eqref{eq:hat-e-def} and \eqref{eq:terminal-def} exist in $[0,+\infty]$ and satisfy
\begin{equation}\label{eq:terminal-suprema}
 \hat e_k(u)=\sup_{a>0}e_k(\max(u,ag)),\qquad
 \tilde e_k(u)=\sup_{m\geq1}\hat e_k(D_m u).
\end{equation}
Near $0$, the function $\max(u,ag)$ decreases as $a$ increases, so the first formula follows from comparison. For fixed $a>0$, the map $u\mapsto \max(u,ag)$ is $1$-Lipschitz with respect to $\delta$ and takes values in $\mathcal L_a$. By Proposition~\ref{lem:mixed-comparison-correction}, $e_k$ is continuous on $\mathcal L_a$. Thus $\hat e_k$ is lower semicontinuous with respect to $\delta$.

For $b>0$ we have $\max(bu,ag)=b\max(u,(a/b)g)$, whence $\hat e_k(bu)=b^k\hat e_k(u)$. Also, $u\leq v+O(1)$ implies $\hat e_k(u)\geq\hat e_k(v)$ by comparison of the truncations. Fix a positive integer $l$. For every integer $m>l$, by the \hyperref[proof:multiplier-subadditivity]{subadditivity of multiplier ideals}, we have
\[
\mathcal J(mu)\subseteq\mathcal J(lu)^{\lfloor m/l\rfloor},\qquad
D_m u\leq\frac{l\lfloor m/l\rfloor}{m}D_l u+O(1).
\]
By comparison and homogeneity,
\[
 \hat e_k(D_m u)\geq
 \left(\frac{l\lfloor m/l\rfloor}{m}\right)^k\hat e_k(D_l u)
 \geq\left(1-\frac{l}{m}\right)^k\hat e_k(D_l u).
\]
Letting $m\to\infty$ and then taking the supremum over $l$, we get
\[
 \liminf_{m\to\infty}\hat e_k(D_m u)\geq\sup_{l\geq1}\hat e_k(D_l u).
\]
This proves the second equality in \eqref{eq:terminal-suprema}.

By \eqref{siq0:app} and comparison, $\tilde e_k(u)\leq\hat e_k(u)$. For $u\in\mathcal L_c$ and $a\geq c$, we have $\max(u,ag)\simeq u$, so $\hat e_k(u)=e_k(u)$. For $u\in\mathcal E_{\mathrm{loc}}$ and $1\leq k<n$, \eqref{eq:radial-recovery-cegrell} gives $\hat e_k(u)=e_k(u)$ without a logarithmic lower bound.

\begin{lemma}\label{siq0:green6}
Let $(v_j)$ be a sequence in $\mathcal L$. If $\sup_{k\geq j}D_{\mathrm{at}}(v_j,v_k)\to0$, then $(v_j)$ converges with respect to $\delta$ to a psh germ $v$ satisfying $\hat e_n(v)\leq\liminf_j e_n(v_j)$. If $n\geq2$, one can choose $v\in\mathcal F(\mathbb B)$ such that
\[
 d_{\mathrm{at}}(v_j,v)\longrightarrow0,\qquad
 (dd^c v)^n=e_n(v)\delta_0,\qquad e_n(v)=\lim_j e_n(v_j).
\]
\end{lemma}

\begin{proof}
Suppose that $n\geq2$. Then $(v_j)$ is Cauchy with respect to $d_{\mathrm{at}}$. By Theorem~\ref{e5:green}, it converges in $\mathcal E_{\mathrm{loc}}$ with respect to this pseudodistance. Taking $v$ to be the Green function of such a limit, we have $v\in\mathcal F(\mathbb B)$, $d_{\mathrm{at}}(v_j,v)\to0$ and $(dd^c v)^n=e_n(v)\delta_0$. By \eqref{eq:ce-sandwich} and the comparison theorem, we have
\[
\delta(v_j,v)^n\leq D_{\mathrm{at}}(v_j,v),\qquad
|e_n(v_j)-e_n(v)|\leq D_{\mathrm{at}}(v_j,v).
\]
For $n=1$, since
\[
D_{\mathrm{at}}(v_j,v_k)=|\nu(v_j,0)-\nu(v_k,0)|,
\]
the sequence $(\nu(v_j,0))$ converges. Put $v=(\lim_j\nu(v_j,0))g$. By \eqref{siq0:bounds}, we have
\[
\delta(v_j,v)\leq D_{\mathrm{at}}(v_j,v)\to0.
\]
In both cases, by lower semicontinuity, we obtain
\[
\hat e_n(v)\leq\liminf_{j\to\infty}\hat e_n(v_j)
=\liminf_{j\to\infty}e_n(v_j).
\]
\end{proof}

\subsection{Orthogonal decomposition of singularities}\label{e5:split-section}
Throughout this subsection we assume that $n\geq2$ and use the classes $\mathcal R$ and $\mathcal Z$ introduced in Section~\ref{intro:orth-duality}. If $w\in\mathcal Z$, then $\nu(\max(w,ag),0)=0$, and hence $e^{(a)}(w)=0$ for every $a>0$.

\begin{theorem}\label{e5:cap}
Let $u$ be a psh germ such that $\hat e_n(u)<\infty$. Then there exists $u_D\in\mathcal R$, unique modulo $\equiv$, such that for every $a>0$,
\[
 \delta\bigl(\max(u_D,ag),\max(u,ag)\bigr)=0.
\]
Moreover, $e_n(u_D)=\hat e_n(u)$ and
\begin{equation}\label{e5:cap-identity}
 D_{\mathrm{at}}(u_D,\max(u,ag))=\hat e_n(u)-e^{(a)}(u).
\end{equation}
If $u\in\mathcal E_{\mathrm{loc}}$, then $\delta(u,u_D)=0$ and for every $v\in\mathcal R$ we have
\begin{equation}\label{e5:nearest}
 D_{\mathrm{at}}(u,v)=e_n(u)-\hat e_n(u)+D_{\mathrm{at}}(u_D,v).
\end{equation}
In particular, $\mathcal R$ is the closure of $\mathcal L$ in $\mathcal E_{\mathrm{loc}}$ with respect to $d_{\mathrm{at}}$. For every $u\in\mathcal E_{\mathrm{loc}}$, the class of $u_D$ is the unique class in $\mathcal R$ nearest to $u$.
\end{theorem}
\begin{proof}
For $b\geq a>0$, we have $\max(u,bg)\leq \max(u,ag)$. Hence
\[
 D_{\mathrm{at}}(\max(u,bg),\max(u,ag))=e^{(b)}(u)-e^{(a)}(u)\leq \hat e_n(u)-e^{(a)}(u).
\]
Since $e^{(a)}(u)\to \hat e_n(u)<\infty$, the sequence $(\max(u,jg))$ of truncations at integer levels is Cauchy for $d_{\mathrm{at}}$. By Theorem~\ref{e5:green}, there exists $u_D\in\mathcal E_{\mathrm{loc}}$ such that $d_{\mathrm{at}}(\max(u,jg),u_D)\to0$. The same estimate, with $b$ an integer greater than $a$, shows that $d_{\mathrm{at}}(\max(u,ag),u_D)\to0$ as $a\to\infty$ through real values. Since $|e^{(a)}(u)-e_n(u_D)|\leq D_{\mathrm{at}}(\max(u,ag),u_D)$, we obtain $e_n(u_D)=\hat e_n(u)$. For fixed $a$, letting $b\to\infty$ in the equality above, we obtain \eqref{e5:cap-identity}.

For $b\geq a$, we have $\max(\max(u,bg),ag)=\max(u,ag)$. Hence, by \eqref{eq:maximum-contraction},
\[
 \delta\bigl(\max(u_D,ag),\max(u,ag)\bigr)
 \leq\delta(u_D,\max(u,bg))\leq d_{\mathrm{at}}(u_D,\max(u,bg)).
\]
Letting $b\to\infty$, we obtain $\delta(\max(u_D,ag),\max(u,ag))=0$. Since both $\max(u_D,ag)$ and $\max(u,ag)$ belong to $\mathcal L_a$, it follows from \eqref{siq0:bounds} that $\max(u_D,ag)\equiv \max(u,ag)$. Thus $e^{(a)}(u_D)=e^{(a)}(u)$ for every $a>0$, and consequently $\hat e_n(u_D)=\hat e_n(u)=e_n(u_D)$. This proves that $u_D\in\mathcal R$.

For every $v\in\mathcal R$, we have $D_{\mathrm{at}}(v,\max(v,ag))=e_n(v)-e^{(a)}(v)\to0$. If in addition $\delta(\max(v,ag),\max(u,ag))=0$ for all $a>0$, then $\max(v,ag)\equiv \max(u,ag)$ by the same argument as above. Passing to the limit gives $v\equiv u_D$. This proves uniqueness.

Now let $u\in\mathcal E_{\mathrm{loc}}$. Choose a sufficiently small ball $B$ centered at $0$ such that $u\in\mathcal E(B)$ and $g\leq0$ on $B$. For every integer $j\geq1$ put
\[
 \psi_j=\phi_B(u,\max(u,jg))
       =\sup\{h\in\PSH^-(B):h+jg\leq u\}.
\]
Then $u\leq\psi_j\leq\psi_{j+1}\leq0$ and $\psi_j\in\mathcal E(B)$. For $h\in\PSH^-(B)$ we have $h+(j+1)g\leq u$ if and only if $h+g\leq\psi_j$. Hence
\[
 \psi_{j+1}=\phi_B(\psi_j,\max(\psi_j,g)).
\]
Applying \eqref{eq:ce-sandwich} to $\psi_j$ and $\max(\psi_j,g)$, we obtain
\[
 0\leq\min\bigl(\nu(\psi_j,0),1\bigr)^n\leq e^{(1)}(\psi_j)
 \leq e_n(\psi_j)-e_n(\psi_{j+1}).
\]
Since $e_n(\psi_j)$ decreases to a finite limit, the difference on the right tends to zero. Thus, by Proposition~\ref{prop:locally-bounded-attainment},
\[
 \delta(u,\max(u,jg))=\nu(\psi_j,0)\longrightarrow0.
\]
By \eqref{eq:radial-projection}, $\delta(u,\max(u,ag))$ decreases to zero as $a\to\infty$. Hence
\[
 \delta(u,u_D)\leq\delta(u,\max(u,ag))+d_{\mathrm{at}}(\max(u,ag),u_D)\longrightarrow0.
\]

\Needspace{5\baselineskip}%
Let $v\in\mathcal R$. Since $\max(\max(u,ag),\max(v,ag))=\max(u,v,ag)$, we have
\[
 D_{\mathrm{at}}(u,\max(v,ag))=e_n(u)-e^{(a)}(u)
 +D_{\mathrm{at}}(\max(u,ag),\max(v,ag)).
\]
As $a\to\infty$, $\max(u,ag)$ and $\max(v,ag)$ converge to $u_D$ and $v$, respectively, with respect to $d_{\mathrm{at}}$. Thus we obtain \eqref{e5:nearest}. Hence $D_{\mathrm{at}}(u,v)$ attains its minimum on $\mathcal R$ if and only if $v\equiv u_D$. In particular, if $u$ belongs to the $d_{\mathrm{at}}$-closure of $\mathcal L$, then $e_n(u)=\hat e_n(u)$ and hence $u\in\mathcal R$. Conversely, if $u\in\mathcal R$, then $d_{\mathrm{at}}(\max(u,ag),u)\to0$ as $a\to\infty$. Thus $\mathcal R$ is the $d_{\mathrm{at}}$-closure of $\mathcal L$.
\end{proof}

Let $u,v\in\mathcal R$. If $\delta(u,v)=0$, then $\delta(\max(u,ag),\max(v,ag))=0$ for every $a>0$. By \eqref{siq0:bounds} and Theorem~\ref{e5:cap}, we have $u\equiv v$. The converse follows from $\delta\leq d_{\mathrm{at}}$.

Moreover, for $v\in\mathcal R$, $w\in\mathcal Z$ and $u_1,\ldots,u_{n-2}\in\mathcal E_{\mathrm{loc}}$, we have
\begin{equation}\label{e5:orthcones}
\mathrm{MA}_0(v,w,u_1,\ldots,u_{n-2})=0.
\end{equation}
Indeed, by comparison, for every $a>0$ we have
\[
\begin{aligned}
0&\leq\mathrm{MA}_0(\max(v,ag),w,u_1,\ldots,u_{n-2})\\
&\leq a\mathrm{MA}_0(g,w,u_1,\ldots,u_{n-2})=0,
\end{aligned}
\]
where the last equality follows from \eqref{eq:holder-cegrell} with $w$ fixed and $\mathrm{MA}_0(w,g^{[n-1]})=\nu(w,0)=0$. Letting $a\to\infty$, by Proposition~\ref{thm:ce-mixed} we obtain \eqref{e5:orthcones}.

Since $\mathcal L$ is closed under addition and the maximum, by Section~\ref{sec:mixed-atom-continuity} so is $\mathcal R$. Since
\[
\nu(u+v,0)=\nu(u,0)+\nu(v,0),\qquad
\nu(\max(u,v),0)=\min(\nu(u,0),\nu(v,0)),
\]
$\mathcal Z$ is also closed under addition and the maximum. Moreover, $\mathcal R$ and $\mathcal Z$ are invariant under multiplication by positive constants and biholomorphic changes of coordinates.

\begin{theorem}\label{e5:split}
Let $u\in\mathcal E_{\mathrm{loc}}$. Then there exists a unique decomposition of $u$, modulo $\equiv$, of the form
\[
 u\equiv u_D+u_L,\qquad u_D\in\mathcal R,\quad u_L\in\mathcal Z.
\]
The maps $u\mapsto u_D$ and $u\mapsto u_L$ commute, modulo $\equiv$, with addition, multiplication by positive constants, the maximum and biholomorphic changes of coordinates. Moreover, for $u,v\in\mathcal E_{\mathrm{loc}}$, we have
\begin{align}
 e_n(u_L)&=e_n(u)-\hat e_n(u),\label{e5:loss}\\
 D_{\mathrm{at}}(u,v)&=D_{\mathrm{at}}(u_D,v_D)
                    +D_{\mathrm{at}}(u_L,v_L).\label{e5:splitmetric}
\end{align}
Consequently, addition induces an isometry of the product $(\mathcal R/{\equiv})\times(\mathcal Z/{\equiv})$, endowed with the product metric given by the above equality, onto $\mathcal E_{\mathrm{loc}}/{\equiv}$.
\end{theorem}
\begin{proof}
On a fixed sufficiently small ball $B$ centered at $0$, let $\psi_j=\phi_B(u,\max(u,jg))$ as in the proof of Theorem~\ref{e5:cap}. Let $u_L=(\lim_j\psi_j)^*$. Applying Theorem~\ref{e5:green} to the increasing sequence $(\psi_j)$, we obtain $d_{\mathrm{at}}(\psi_j,u_L)\to0$. Since $\psi_j\leq u_L$, it follows from the proof of Theorem~\ref{e5:cap} that
\[
 0\leq\nu(u_L,0)\leq\nu(\psi_j,0)=\delta(u,\max(u,jg))\longrightarrow0.
\]
Hence $u_L\in\mathcal Z$. By \eqref{eq:ce-sandwich} and the continuity of $e_n$ with respect to $d_{\mathrm{at}}$, we have
\[
 e_n(\psi_j)\leq e_n(u)-e^{(j)}(u),\qquad
 e_n(u_L)\leq e_n(u)-\hat e_n(u).
\]
On the other hand, by Theorem~\ref{e5:cap} and the continuity of addition, $\max(u,jg)+\psi_j$ converges to $u_D+u_L$ in $d_{\mathrm{at}}$. Since $\max(u,jg)+\psi_j\leq u$, we have $e_n(u)\leq e_n(\max(u,jg)+\psi_j)$. Moreover, by \eqref{e5:orthcones}, all mixed terms in the expansion of $e_n(u_D+u_L)$ vanish. Consequently,
\[
 e_n(u)\leq\lim_j e_n(\max(u,jg)+\psi_j)=e_n(u_D+u_L)
 =\hat e_n(u)+e_n(u_L)\leq e_n(u).
\]
Thus equality holds throughout, proving \eqref{e5:loss}. To show that $u\equiv u_D+u_L$, we again use the inequality $\max(u,jg)+\psi_j\leq u$. It follows that
\[
 D_{\mathrm{at}}(u,u_D+u_L)
 =\lim_j D_{\mathrm{at}}(u,\max(u,jg)+\psi_j)
 =\lim_j\big(e_n(\max(u,jg)+\psi_j)-e_n(u)\big)=0.
\]

To prove uniqueness, suppose that $u\equiv \varphi+\psi$, where $\varphi\in\mathcal R$ and $\psi\in\mathcal Z$. We may assume that $\psi\leq0$. Then $\psi$ is a common correction for $\varphi+\psi$ and $\varphi$, and hence $\delta(\varphi,\varphi+\psi)\leq\nu(\psi,0)=0$. Therefore,
\[
 \delta(\varphi,u_D)\leq\delta(\varphi,\varphi+\psi)+d_{\mathrm{at}}(\varphi+\psi,u)
                      +\delta(u,u_D)=0.
\]
Since $\varphi,u_D\in\mathcal R$, this gives $\varphi\equiv u_D$. Hence $\varphi+\psi\equiv u\equiv\varphi+u_L$. By cancellation modulo $\equiv$, proved in Section~\ref{sec:mixed-atom-continuity}, we have $\psi\equiv u_L$. By uniqueness, the classes of $u_D$ and $u_L$ are independent of the choice of $B$ and of the representatives of $u$. Since addition, multiplication by positive constants and biholomorphic changes of coordinates preserve $\equiv$, $\mathcal R$ and $\mathcal Z$, the two maps commute with these operations by uniqueness.

Let $w=\max(u,v)$. By continuity of the maximum applied to the truncations of $u$ and $v$, we have $w_D\equiv\max(u_D,v_D)$. We consider the envelopes defining $u_L,v_L,w_L$ on the same ball. Since $u,v\leq w$, we have $u_L,v_L\leq w_L$. Moreover, since $u\leq u_L$ and $v\leq v_L$, we obtain
\[
 w\leq\max(u_L,v_L)\leq w_L.
\]
Hence $e_n(w_L)\leq e_n(\max(u_L,v_L))$. By comparison, Proposition~\ref{thm:ce-mixed}, \eqref{e5:orthcones} and \eqref{eq:holder-cegrell}, we have
\[
\begin{aligned}
 e_n(\max(u_L,v_L))
 &\leq\mathrm{MA}_0(w,\max(u_L,v_L)^{[n-1]})\\
 &=\mathrm{MA}_0(w_L,\max(u_L,v_L)^{[n-1]})\\
 &\leq e_n(w_L)^{1/n}e_n(\max(u_L,v_L))^{1-1/n},
\end{aligned}
\]
since $w\equiv w_D+w_L$, $w_D\in\mathcal R$ and $\max(u_L,v_L)\in\mathcal Z$. Hence $e_n(w_L)=e_n(\max(u_L,v_L))$. Since $\max(u_L,v_L)\leq w_L$, we obtain $w_L\equiv\max(u_L,v_L)$.

Applying \eqref{e5:loss} to $u,v$ and $w$ in the identity $D_{\mathrm{at}}(u,v)=e_n(u)+e_n(v)-2e_n(w)$, we obtain \eqref{e5:splitmetric}. By existence and uniqueness, addition induces a bijection on the quotients, which is an isometry by \eqref{e5:splitmetric}.
\end{proof}

\subsection{Convergence and the retraction defined by multiplier ideals}\label{sec:ideal-retraction}
\begin{theorem}\label{siq0:directed6}
Let $u$ be a psh germ such that $\tilde e_n(u)<\infty$. Then $D_m u\in\mathcal L$ for every integer $m\geq1$ and there exists a germ $A(u)\in\mathcal B_n$, unique modulo $\delta=0$, such that $\mathcal J(tA(u))=\mathcal J(tu)$ for every $t>0$. Moreover,
\[
 \delta(D_m u,A(u))\longrightarrow0,\qquad
 \delta(u,A(u))=d_D(u),
\]
\[
 \hat e_n(A(u))=\tilde e_n(u)
 =\lim_{m\to\infty}e_n(D_m u).
\]
If $n\geq2$, the class $A(u)$ has a representative $\psi\in\mathcal F(\mathbb B)$ satisfying
\[
 (dd^c \psi)^n=\tilde e_n(u)\delta_0,\qquad
 D_{\mathrm{at}}(\psi,D_m u)=\tilde e_n(u)-e_n(D_m u)\quad(m\geq1).
\]
In particular, $D_m u\to \psi$ in $d_{\mathrm{at}}$. 
\end{theorem}

\leavevmode\phantomsection\label{not:A}We call $A$ the \emph{multiplier-ideal retraction}.

\begin{proof}
Fix an integer $m\geq1$ and put $I=\mathcal J(mu)\ne(0)$. Suppose that $I$ is proper and $\dim_0 V(I)>0$. By \eqref{eq:sum} and the \hyperref[mass:primary]{multiplicity formula}, $e^{(k)}(\varphi_I)=e(I+\m^k)$ is a positive integer for every integer $k\geq1$. These numbers are nondecreasing by comparison. If two consecutive terms were equal, \eqref{eq:binary-reference-saturation} applied to $kg$ and the isolated analytic weight $\max(\varphi_I,(k+1)g)$ would give
\[
 kg\leq\max(\varphi_I,(k+1)g)+O(1).
\]
On $V(I)\setminus\{0\}$ this gives $kg\leq(k+1)g+O(1)$, which is impossible as $z\to0$. Thus $e^{(k)}(\varphi_I)\geq k$. By \eqref{eq:terminal-suprema},
\[
 \tilde e_n(u)\geq\hat e_n(D_m u)\geq e^{(k/m)}(D_m u)
 =m^{-n}e^{(k)}(\varphi_I)\geq\frac{k}{m^n},
\]
a contradiction as $k\to\infty$. By the local analytic Nullstellensatz, $I$ is either $\m$-primary or the unit ideal. Thus $D_m u\in\mathcal L$ for every $m$. By \eqref{eq:terminal-def} and \eqref{eq:terminal-suprema}, we have
\[
 \tilde e_k(u)=\lim_{m\to\infty}\hat e_k(D_m u)
              =\lim_{m\to\infty}e_k(D_m u)
              =\sup_{m\geq1}e_k(D_m u)\qquad(1\leq k\leq n).
\]

For positive integers $j,m$, the \hyperref[proof:multiplier-subadditivity]{subadditivity of multiplier ideals} gives $\mathcal J(jmu)\subseteq\mathcal J(mu)^j$, whence $D_{jm}u\leq D_m u+O(1)$. Thus
\[
 D_{\mathrm{at}}(D_{jm}u,D_m u)=e_n(D_{jm}u)-e_n(D_m u)
 \leq\tilde e_n(u)-e_n(D_m u).
\]
The right-hand side tends to zero as $m\to\infty$, uniformly in $j$. Interchanging $j$ and $m$ and applying the triangle inequality through $D_{jm}u$, we see that $(D_m u)$ is Cauchy for $d_{\mathrm{at}}$. Here we use Theorem~\ref{siq0:thm:actual8} if $n\geq2$ and $d_{\mathrm{at}}(u,v)=|\nu(u,0)-\nu(v,0)|$ if $n=1$.

By Lemma~\ref{siq0:green6}, there exists a psh germ $\psi$ such that $\delta(D_m u,\psi)\to0$ and $\hat e_n(\psi)\leq\tilde e_n(u)$. For $n\geq2$ we may take $\psi\in\mathcal F(\mathbb B)$ with $(dd^c\psi)^n=\tilde e_n(u)\delta_0$ and $d_{\mathrm{at}}(D_m u,\psi)\to0$. Then for fixed $m$,
\[
 D_{\mathrm{at}}(\psi,D_m u)
 =\lim_{j\to\infty}D_{\mathrm{at}}(D_{jm}u,D_m u)
 =\tilde e_n(u)-e_n(D_m u).
\]

Since each $D_m u$ is bounded or has isolated analytic singularities, $\psi\in\mathcal B_n^{\mathrm{iso}}$. For every prime divisor $E$ centered at $0$, by \eqref{eq:divisorial-distance-bound} and \eqref{eq:general-divisorial-approximation} we have
\[
 |\nu_E(\psi)-\nu_E(u)|
 \leq\kappa_E\left(\delta(\psi,D_m u)+\frac1m\right)\longrightarrow0.
\]
Hence $\psi\in\mathcal C(u)$ by Theorem~\ref{thm:binary-valuative-recovery}. By Corollary~\ref{cor:valuative-representative-minimum}, $\psi$ determines a unique class $A(u)$ in $\mathcal B_n$ modulo $\delta=0$, and $\delta(u,\psi)=d_D(u)$.

Finally, since $D_m\psi\simeq D_m u$ for all $m$, we have
\[
 \tilde e_n(u)=\tilde e_n(\psi)\leq\hat e_n(\psi)\leq\tilde e_n(u).
\]
If $u\in\mathcal E_{\mathrm{loc}}$, then $\tilde e_n(u)\leq\hat e_n(u)\leq e_n(u)<\infty$, so the preceding conclusions apply to $u$.
\end{proof}

\begin{corollary}\label{siq0:proj2}
Let $u\in\mathcal L_c$. Then there exists a unique class $A(u)$ in $\mathcal B_{n,c}$ modulo $\delta=0$ such that $\mathcal J(tA(u))=\mathcal J(tu)$ for every $t>0$. Moreover, $D_m u$ converges to $A(u)$ in $\delta$, and $\delta(u,A(u))=d_D(u)$. We also have
\[
 u\in\mathcal B_n\quad\Longleftrightarrow\quad
 e_n(D_m u)\to e_n(u)\quad\Longleftrightarrow\quad
 \delta(u,D_m u)\to0.
\]
In the middle condition, it suffices to assume that $\limsup_m e_n(D_m u)=e_n(u)$.
\end{corollary}

\begin{proof}
Since $\tilde e_n(u)\leq e_n(u)\leq c^n$, the preceding theorem gives the existence and uniqueness of $A(u)$ in $\mathcal B_n$. It remains to show that this class has a representative in $\mathcal L_c$. By \eqref{siq0:app}, we have $D_m u\in\mathcal L_c$ for every $m$, and thus $\max(D_m u,cg)\simeq D_m u$. Since truncation at $cg$ is $1$-Lipschitz for $\delta$, passing to the limit gives $\delta(A(u),\max(A(u),cg))=0$. Hence $\max(A(u),cg)$ is the desired representative.

By Theorem~\ref{siq0:main} and Proposition~\ref{lem:mixed-comparison-correction}, we have
\[
 \delta(u,D_m u)^n\leq e_n(u)-e_n(D_m u)
 \leq nc^{n-1}\delta(u,D_m u).
\]
These inequalities show that the two convergence conditions are equivalent. By Theorem~\ref{lem:aa-multiplier-approx}, they are also equivalent to $u\in\mathcal B_n$. Finally, the sequence $e_n(D_m u)$ has a limit by the preceding theorem, so it suffices to assume the stated equality for the upper limit.
\end{proof}

For $u\in\mathcal L_c$, we shall always choose a representative of $A(u)$ in $\mathcal B_{n,c}$. By \eqref{siq0:bounds}, any two such representatives have zero $d_{\mathrm{at}}$-distance.

\subsection{Additive functionals and duality}
\subsubsection{Representation of additive functionals}
Let $n\geq2$.
\begin{theorem}\label{thm:additive}
Let $\Phi\colon\mathcal E_{\mathrm{loc}}\to\mathbb R$ be additive and suppose that
\begin{equation}\label{eq:additive-order}
 u\leq v+O(1)\quad\Longrightarrow\quad \Phi(u)\geq\Phi(v).
\end{equation}
Then there exists $w\in\mathcal E_{\mathrm{loc}}$, unique modulo $\equiv$, such that
\begin{equation}\label{eq:additive-mass}
 \Phi(u)=\mathrm{MA}_0(w^{[n-1]},u)\qquad(u\in\mathcal E_{\mathrm{loc}}).
\end{equation}
Conversely, every $w\in\mathcal E_{\mathrm{loc}}$ defines such a functional. Moreover,
\[
 \sup_{e_n(u)\leq1}\Phi(u)=e_n(w)^{(n-1)/n},\qquad
 \max_{u\in\mathcal E_{\mathrm{loc}}}\left(\Phi(u)-\frac{e_n(u)}n\right)
 =\frac{n-1}{n}e_n(w).
\]
The maximum in the second equality is attained if and only if $u\equiv w$.
\end{theorem}
\begin{proof}
By \eqref{eq:additive-order}, $\Phi(u)=\Phi(v)$ if $u\simeq v$. We may take nonpositive representatives. Since $\Phi(0)=0$, we have $\Phi(u)\geq0$. Since the function $t\mapsto\Phi(tu)$ is additive and increasing on $[0,+\infty)$, we have $\Phi(tu)=t\Phi(u)$ for $t\geq0$.

We first prove that
\[
 e_n(u)=\inf\left\{\int_{\mathbb B}(dd^ch)^n:
 h\in\mathcal F(\mathbb B),\ h\leq u+O(1)\text{ near }0\right\}.
\]
The inequality $\leq$ follows by comparison. Conversely, the envelopes $\psi_j$ in the proof of Theorem~\ref{e5:green} satisfy $\psi_j\leq u+j$ near $0$. Since the measures $(dd^c\psi_j)^n$ are supported on a fixed compact subset of $\mathbb B$ and converge weakly to $e_n(u)\delta_0$, their total masses tend to $e_n(u)$.

We claim that there exists $c>0$ such that $\Phi(u)\leq ce_n(u)^{1/n}$ for every $u\in\mathcal E_{\mathrm{loc}}$. Otherwise, by homogeneity, \eqref{eq:additive-order} and the preceding formula, for each $j\geq1$ we can choose $h_j\in\mathcal F(\mathbb B)$ such that
\[
 \Phi(h_j)\geq1,\qquad N_{\mathbb B}(h_j)<2^{-j}.
\]
By the proof of Theorem~\ref{e5:green}, $\sum_{j\geq1}h_j\in\mathcal F(\mathbb B)$. Since $h_j\leq0$, for every $k\geq1$ we have
\[
 \Phi\left(\sum_{j\geq1}h_j\right)\geq\sum_{j=1}^k\Phi(h_j)\geq k,
\]
a contradiction.

On a sufficiently small ball $B$, taking $\phi_B(u,v)$ as a common correction of $u,v$ and using \eqref{eq:ce-sandwich}, we obtain
\[
 |\Phi(u)-\Phi(v)|\leq\Phi(\phi_B(u,v))\leq c\,d_{\mathrm{at}}(u,v).
\]
Put $J(u)=\Phi(u)-e_n(u)/n$. Since $e_n(u)^{1/n}=d_{\mathrm{at}}(u,0)$, the function $J$ is continuous for $d_{\mathrm{at}}$. Also $J(u)\leq ce_n(u)^{1/n}-e_n(u)/n$. Hence $\sup J<+\infty$ and $(e_n(u_j))$ is bounded for every maximizing sequence $(u_j)$. By the additivity and homogeneity of $\Phi$,
\[
\begin{aligned}
 \frac{e_n(u)+e_n(v)}2-e_n\left(\frac{u+v}2\right)
 &=n\left(J\left(\frac{u+v}2\right)-\frac{J(u)+J(v)}2\right)\\
 &\leq n\left(\sup J-\frac{J(u)+J(v)}2\right).
\end{aligned}
\]
Taking $u=u_j$, $v=u_l$ and applying \eqref{eq:ce-jensen} with $k=n$, we get $d_{\mathrm{at}}(u_j,u_l)\to0$ as $j,l\to\infty$. By Theorem~\ref{e5:green}, $(u_j)$ converges with respect to $d_{\mathrm{at}}$ to some $w\in\mathcal E_{\mathrm{loc}}$. By continuity, $J(w)=\sup J$. The same estimate gives $u\equiv v$ whenever $J(u)=J(v)=\sup J$.

Since $J(w+tu)\leq J(w)$ for $t>0$, we have
\[
 \Phi(u)\leq\lim_{t\downarrow0}\frac{e_n(w+tu)-e_n(w)}{nt}
 =\mathrm{MA}_0(w^{[n-1]},u).
\]
To prove the reverse inequality, take a small ball $B$ centered at $0$ and nonpositive representatives of $u,w$ in Cegrell's class on a neighborhood of $\overline B$. For $t>0$ put
\[
 \psi_t=\phi_B\big(w,\max(w,tu)\big).
\]
Then $w\leq\psi_t\leq0$ and $\psi_t+tu\leq w$. By \eqref{eq:additive-order} and the inequality $J(\psi_t)\leq J(w)$,
\[
 t\Phi(u)\geq\Phi(w)-\Phi(\psi_t)\geq\frac{e_n(w)-e_n(\psi_t)}n.
\]
By the convexity of $e_n$ and \eqref{siq0:eq:orth7},
\[
 \frac{e_n(w)-e_n(\psi_t)}n
 \geq\mathrm{MA}_0(\psi_t^{[n-1]},w)-e_n(\psi_t)
 =t\,\mathrm{MA}_0(\psi_t^{[n-1]},u).
\]
Thus $\Phi(u)\geq\mathrm{MA}_0(\psi_t^{[n-1]},u)$ and
\[
 D_{\mathrm{at}}(w,\psi_t)=e_n(w)-e_n(\psi_t)\leq nt\Phi(u).
\]
Letting $t\downarrow0$ and applying Proposition~\ref{thm:ce-mixed}, we obtain $\Phi(u)\geq\mathrm{MA}_0(w^{[n-1]},u)$.

Conversely, let $w\in\mathcal E_{\mathrm{loc}}$ and define $\Phi$ by \eqref{eq:additive-mass}. By multilinearity and comparison, $\Phi$ is additive and satisfies \eqref{eq:additive-order}. It follows from \eqref{eq:holder-cegrell} that
\[
 \Phi(u)\leq e_n(w)^{(n-1)/n}e_n(u)^{1/n}.
\]
If $e_n(w)>0$, equality holds for $u=w/e_n(w)^{1/n}$. If $e_n(w)=0$, then $\Phi=0$. This proves the first formula. Moreover,
\[
 J(u)\leq e_n(w)^{(n-1)/n}e_n(u)^{1/n}-\frac{e_n(u)}n
 \leq\frac{n-1}{n}e_n(w)=J(w).
\]
Thus every $w$ satisfying \eqref{eq:additive-mass} maximizes $J$, and any two such germs are equivalent. By Proposition~\ref{thm:ce-mixed}, equivalent germs define the same functional.
\end{proof}

\subsubsection{Duality for the one-sided Lelong comparison cost}\label{sec:cost-maximum}
Let $\mathcal K$ and $\mathcal W$ be as in Section~\ref{intro:orth-duality}.

\begin{proposition}\label{prop:cost-maximum}
For any two psh germs $u,v$ we have
\begin{equation}\label{eq:cost-maximum}
 \nu^+(v,u)=\max_{\Phi\in\mathcal K}\big(\Phi(u)-\Phi(v)\big).
\end{equation}
If $n\geq2$ and $u,v\in\mathcal E_{\mathrm{loc}}$, then
\[
 \nu^+(v,u)=\max_{w\in\mathcal W}
 \big(\mathrm{MA}_0(w^{[n-1]},u)-\mathrm{MA}_0(w^{[n-1]},v)\big).
\]
For $n=2$ one can replace $\mathcal W$ by $\mathcal L_1$.
\end{proposition}

\begin{proof}
Let $\Phi\in\mathcal K$. For every nonpositive psh germ $h$ such that $v+h\leq u$, we have
\[
 \Phi(u)-\Phi(v)\leq\Phi(h)\leq\nu(h,0).
\]
Hence $\Phi(u)-\Phi(v)\leq\nu^+(v,u)$.

On the real vector space of differences of psh germs modulo essentially bounded functions, put
\[
 p(u-v)=\inf\{\nu(h,0):h\in\PSH(\C^n,0),\ h\leq u-v+O(1)\text{ almost everywhere}\}.
\]
We may take $h=u$, since $v$ is bounded above. Thus $p$ is finite. By the additivity and homogeneity of the Lelong number, $p$ is sublinear. If $h\leq u-v+O(1)$ almost everywhere, then $v+h\leq u+O(1)$ everywhere. Subtracting a constant from $h$ if necessary, we obtain
\[
 p(u-v)=\nu^+(v,u),\qquad p(u)=\nu(u,0),\qquad p(-u)=0.
\]
By the Hahn--Banach theorem there exists a linear functional $\Phi\leq p$ such that $\Phi(u-v)=p(u-v)$. For every psh germ $\varphi$ we have
\[
 0=-p(-\varphi)\leq\Phi(\varphi)\leq p(\varphi)=\nu(\varphi,0).
\]
Moreover, if $\varphi\leq\psi+O(1)$, then $\Phi(\psi)-\Phi(\varphi)\leq p(\psi-\varphi)=0$. Thus $\Phi$ restricted to psh germs belongs to $\mathcal K$ and $\Phi(u)-\Phi(v)=\nu^+(v,u)$. This proves \eqref{eq:cost-maximum}.

Let $n\geq2$ and $u,v\in\mathcal E_{\mathrm{loc}}$. By Theorem~\ref{thm:additive}, the restriction of this $\Phi$ to $\mathcal E_{\mathrm{loc}}$ is given by \eqref{eq:additive-mass} for some $w\in\mathcal W$, since $\Phi(\varphi)\leq\nu(\varphi,0)$. Hence
\[
 \nu^+(v,u)=\mathrm{MA}_0(w^{[n-1]},u)-\mathrm{MA}_0(w^{[n-1]},v).
\]
Conversely, let $w\in\mathcal W$ and take $u,v\leq0$. If $h\leq0$ is a psh germ such that $v+h\leq u$, then $\max(h,u)\in\mathcal E_{\mathrm{loc}}$ and $v+\max(h,u)\leq u$. By Proposition~\ref{lem:mixed-comparison-correction} and the definition of $\mathcal W$,
\[
 \mathrm{MA}_0(w^{[n-1]},u)-\mathrm{MA}_0(w^{[n-1]},v)
 \leq\nu(\max(h,u),0)\leq\nu(h,0).
\]
Taking the infimum over $h$ gives the second formula.

Finally, let $n=2$ and $w\in\mathcal W$. On a small ball $B$ centered at $0$ put $\psi=\phi_B(w,\max(w,g))$. By \eqref{siq0:eq:orth7} and the definition of $\mathcal W$,
\[
 0\leq e_2(\psi)=\mathrm{MA}_0(\psi,w)-\mathrm{MA}_0(\psi,g)
 =\mathrm{MA}_0(\psi,w)-\nu(\psi,0)\leq0.
\]
Since $\psi+\max(w,g)\leq w\leq\max(w,g)$, comparison and \eqref{eq:holder-cegrell} give
\[
 e^{(1)}(w)\leq e_2(w)\leq e_2(\psi+\max(w,g))=e^{(1)}(w).
\]
Hence $w\equiv\max(w,g)$. By Proposition~\ref{thm:ce-mixed}, we may therefore replace $w$ by $\max(w,g)\in\mathcal L_1$. Conversely, $\mathcal L_1\subseteq\mathcal W$ by comparison.
\end{proof}

\begin{example}\label{ex:cost-higher}
For $n\geq3$ one cannot replace $\mathcal W$ by $\mathcal L_1$ in Proposition~\ref{prop:cost-maximum}, even with $n-1$ possibly distinct weights in $\mathcal L_1$. For $t\geq1$ put $\varphi_t(z)=\max\bigl(\log\|(z_1,\ldots,z_{n-1})\|,t\log|z_n|\bigr)$, where $z=(z_1,\ldots,z_n)$. Since $\varphi_t\geq tg-O(1)$ and $\varphi_t|_H\simeq g|_H$ on almost every hyperplane through $0$, by comparison and Proposition~\ref{prop:crofton}, for every $v\in\mathcal E_{\mathrm{loc}}$ we have
\[
 \mathrm{MA}_0(\varphi_t^{[n-1]},v)\leq t\mathrm{MA}_0(g,\varphi_t^{[n-2]},v)=t\nu(v,0).
\]
Hence $t^{-1/(n-1)}\varphi_t\in\mathcal W$ and the maximum formula gives $\nu^+(g,\varphi_t)\geq(e_n(\varphi_t)-e_{n-1}(\varphi_t))/t=1-1/t$. For $t>1$, since $g\leq\varphi_t/t+O(1)$, equality follows by taking $(1-1/t)\varphi_t$ minus a constant as a correction. For $t=1$ we have $\varphi_1\simeq g$.

Let $w_1,\ldots,w_{n-1}\in\mathcal L_1$. We may assume that $a=\nu(w_{n-1},0)=\max_j\nu(w_j,0)$. Again by comparison and Proposition~\ref{prop:crofton},
\[
 \mathrm{MA}_0(\varphi_2-g,w_1,\ldots,w_{n-1})\leq(1-a)\mathrm{MA}_0(g^{[2]},w_1,\ldots,w_{n-2})\leq(1-a)a\leq\tfrac14<\nu^+(g,\varphi_2).
\]
Since $n\geq3$, by comparison we have $\mathrm{MA}_0(g^{[2]},w_1,\ldots,w_{n-2})\leq\mathrm{MA}_0(g^{[n-1]},w_1)=\nu(w_1,0)\leq a$.
\end{example}

\section{Multiplier ideals and residual masses}\label{sec:mass}

\subsection{The minimum mass and its equality case}\label{sec:minimum-equality}
For $c>0$ we write $\mathcal C_c(u)=\mathcal C(u)\cap\mathcal L_c$.

\begin{proposition}\label{prop:minimum-rigidity}
Let $u\in\mathcal L_c$ and $v\in\mathcal C_c(u)$. Then
\begin{equation}\label{eq:min-rigidity}
 \delta(v,A(u))^n\leq D_{\mathrm{at}}(v,A(u))=e_n(v)-\tilde e_n(v)
 \leq nc^{n-1}\delta(v,A(u)).
\end{equation}
In particular, $v$ minimizes $e_n$ on $\mathcal C_c(u)$ if and only if $\delta(v,A(u))=0$. The set of all minimizers is $\mathcal B_n\cap\mathcal C_c(u)$.
\end{proposition}

\Needspace{8\baselineskip}%
\begin{proof}
Since $v$ and $A(u)$ have the same multiplier ideals at every positive level, \eqref{eq:valuative-representative-minimum} gives $\delta(\max(v,A(u)),A(u))=0$. Hence, by \eqref{siq0:bounds} and Theorem~\ref{siq0:directed6},
\[
 e_n(\max(v,A(u)))=e_n(A(u))=\tilde e_n(u)=\tilde e_n(v).
\]
Thus $D_{\mathrm{at}}(v,A(u))=e_n(v)-\tilde e_n(v)$, and \eqref{eq:min-rigidity} follows from \eqref{siq0:bounds}.

Since $A(u)\in\mathcal C_c(u)$, the minimum is $e_n(A(u))$, and $v$ attains it if and only if $\delta(v,A(u))=0$. The last assertion follows from the closedness of $\mathcal B_n$ with respect to $\delta$ and the uniqueness in Corollary~\ref{siq0:proj2}.
\end{proof}

\subsection{Polar currents and truncated masses}
\label{siqs0-37}\label{siq0:polar5}\leavevmode\phantomsection\label{not:polar}For a psh germ $u$, we denote the polar part of $dd^c u$ by
\[
 T_u=\mathbf{1}_{\{u=-\infty\}}dd^c u.
\]
The definition of a \hyperref[not:purely-polar]{purely polar germ} is equivalent to the equality $T_u=dd^c u$. We recall that $\mathbf{1}_{\{u>-\infty\}}dd^c u$ is the nonpluripolar product of degree one. It is closed, is local in the plurifine topology and gives no mass to pluripolar sets (see \cite[Proposition~1.4 and Theorem~1.8]{siq-BEGZ}). It follows that $T_u$ is a positive closed current.

\begin{theorem}\label{siq0:polarlimit5}
Let $n\geq2$ and let $u$ be a psh germ. Then
\begin{equation}\label{siq0:polarslope5}
 \lim_{a\to\infty}\frac{e_2(\max(u,ag))}{a}=\nu(T_u,0).
\end{equation}
In particular, if $d=\nu(u,0)$, then
\[
 \nu(T_u,0)=d\quad\Longleftrightarrow\quad
 e_2(\max(u,ag))=ad\quad\text{for all }a>0,\ a\geq d.
\]
\end{theorem}

\begin{proof}
Let $B$ be a small ball centered at $0$ on which $g<0$. Subtracting a constant from $u$, we may assume that $u\leq0$ on $B$. Put $S=(dd^cg)^{n-2}$, where $S=1$ if $n=2$.

For a positive closed $(1,1)$-current $T$, we define $T\wedge S$ by applying the operation $R\mapsto dd^c(gR)$ successively $n-2$ times (see \cite[Corollary~2.10]{Dem}). Indeed, at each step the positive closed current $R$ of bidegree $(k,k)$, $k<n$, has trace mass $O(r^{2(n-k)})$ on $B_r$. Its trace measure has no atom at the origin and $g$ is integrable with respect to this measure.

Since $u\leq\max(u,ag)\leq0$, by integration by parts with a smooth cutoff function, the trace masses of $dd^c\max(u,ag)$ are uniformly bounded on compact subsets of $B$. By the monotonicity of the Lelong quotients, the trace mass of $dd^c \max(u,ag)$ on $B_r$ is $O(r^{2n-2})$, uniformly in $a$. The same estimate holds for $dd^c u$ and $T_u\leq dd^c u$. On $B_r\setminus B_{r/2}$ the coefficients of $S$ are $O(r^{-2n+4})$. Summing over the annuli $B_{2^{-k}r}\setminus B_{2^{-k-1}r}$, $k\geq0$, we obtain, for each of these currents $T$,
\[
 \int_{B_r\setminus\{0\}} |g|\,T\wedge S\wedge dd^c\|z\|^2
 =O\bigl(r^2(1+|\log r|)\bigr)
\]
uniformly in $a$. By plurifine locality on $\{u>ag\}$ and since the trace measures of $T\wedge S$ have no atom at $0$, we have
\[
 \frac{\max(u,ag)}a\,dd^c\max(u,ag)\wedge S
 =g\,dd^c\max(u,ag)\wedge S
 +\left(\frac ua-g\right)_+dd^cu\wedge S.
\]
The first term on the right converges weakly to $g\,dd^cu\wedge S$, since $\max(u,ag)\downarrow u$, $gS$ is smooth outside $0$ and the above estimate is uniform in $a$. Off $0$ we have
\[
 0\leq\left(\frac ua-g\right)_+\leq |g|,\qquad
 \left(\frac ua-g\right)_+\longrightarrow -g\mathbf1_{\{u>-\infty\}}.
\]
Thus, by dominated convergence,
\[
 \frac{\max(u,ag)}a\,dd^c\max(u,ag)\wedge S
 \longrightarrow gT_u\wedge S
\]
weakly on $B$.

Applying $dd^c$, we obtain the weak convergence of the positive measures $a^{-1}(dd^c \max(u,ag))^2\wedge S$ to $dd^c(gT_u\wedge S)$. Since $\{0\}$ is compact, we get
\[
 \limsup_{a\to\infty}\frac{e_2(\max(u,ag))}{a}
 \leq\int_{\{0\}}dd^c(gT_u\wedge S)
 =\nu(T_u,0),
\]
where the last equality follows from the formula for the Lelong number of a positive closed current (see \cite[Section~3]{Dem}).

Conversely, shrinking $B$ if necessary, take $\varphi\in\PSH^-(B)$ such that
\[
 dd^c\varphi=T_u.
\]
Since $dd^c(u-\varphi)\geq0$, $u-\varphi$ has a psh representative and hence $u\leq\varphi+O(1)$. Moreover, $dd^c\varphi$ is carried by the pluripolar set $\{u=-\infty\}$. Thus its nonpluripolar part vanishes and $\varphi$ is purely polar.

Applying the above identity to $\varphi$ in place of $u$ and using
\[
 \mathbf1_{\{\varphi>-\infty\}}dd^c\varphi=0,
\]
we obtain
\[
 \max(\varphi,ag)\,dd^c\max(\varphi,ag)\wedge S
 =ag\,dd^c\max(\varphi,ag)\wedge S.
\]
Applying $dd^c$ and taking the masses at $0$, we get
\[
 e_2(\max(\varphi,ag))
 =a\nu(\max(\varphi,ag),0)
 =a\min(a,\nu(T_u,0)).
\]
Since
\[
 ag\leq\max(u,ag)\leq\max(\varphi,ag)+O(1),
\]
by comparison we have
\[
 a\min(a,\nu(T_u,0))
 \leq e_2(\max(u,ag))
 \leq a\nu(\max(u,ag),0)=a\min(a,d).
\]
In particular,
\[
 \liminf_{a\to\infty}\frac{e_2(\max(u,ag))}{a}
 \geq\nu(T_u,0).
\]
This proves \eqref{siq0:polarslope5}. If $\nu(T_u,0)=d$, both bounds for $e_2(\max(u,ag))$ are equal to $ad$ for $a\geq d$, $a>0$. The converse follows from \eqref{siq0:polarslope5}.
\end{proof}

\begin{lemma}\label{siq0:purejet5}
Let $u$ be a purely polar psh germ and $\psi$ an isolated analytic weight. Let $\pi\colon X\to U$ be the normalized graph of a system of generators of the ideal defining $\psi$ on a neighborhood $U$ of $0$. Then there exist constants $c_E\geq0$, where $E$ runs over the prime divisors in $\pi^{-1}(0)$, such that for every $b>0$ and $w=\max(bu,\psi)$ we have
\[
 e_n(w)=\mathrm{MA}_0(w,\psi^{[n-1]})
       =\sum_E c_E\min(b\nu_E(u),\nu_E(\psi)).
\]
Moreover,
\[
 \mathrm{MA}_0(v,\psi^{[n-1]})=\sum_E c_E\nu_E(v),\qquad v\in\mathcal L.
\]
The same assertions hold for any normal modification $\pi$ which is an isomorphism outside $0$ and on which the ideal defining $\psi$ is locally principal.
\end{lemma}

\begin{proof}
For $n=1$ the assertion follows from
\[
 e_1(w)=\min(b\nu(u,0),\nu(\psi,0)),
 \qquad \mathrm{MA}_0(v)=\nu(v,0).
\]
Assume that $n\geq2$. If $\psi$ is bounded, we take $c_E=0$ for every $E$.

Suppose that $\psi$ has an isolated pole. We may assume that $\psi=c\log\|F\|$, where $c>0$ and $F$ is a system of generators of the ideal defining $\psi$. Since $u$ is purely polar, by plurifine locality $dd^cw$ vanishes on $\{bu>\psi\}$ outside $0$. On $\{bu\leq\psi\}$ we have $w=\psi$. By the estimate in the preceding proof, the trace measure of $dd^cw$ has no mass at $0$ and $w,\psi$ are locally integrable with respect to this measure. Thus
\[
 w\,dd^cw=\psi\,dd^cw,\qquad (dd^cw)^2=dd^c\psi\wedge dd^cw,
\]
where the second equality follows by applying $dd^c$ to the first. Since $w$ and $\psi$ have logarithmic lower bounds, they are locally integrable with respect to the trace measures of the mixed currents of bidegree $(k,k)$, $k<n$. Successive application of the second equality gives
\[
 (dd^cw)^n=dd^cw\wedge(dd^c\psi)^{n-1},\qquad
 e_n(w)=\mathrm{MA}_0(w,\psi^{[n-1]}).
\]

Let $v\in\mathcal L$. Since the pullback ideal is locally principal on $X$, the mapping $[F\circ\pi]$ extends to a holomorphic mapping $\Phi$ on $X$. Put $\Theta=c^{n-1}\Phi^*(\omega_{\mathrm{FS}}^{n-1})$, where $\omega_{\mathrm{FS}}$ has local potential $\log\|y\|$ in homogeneous coordinates. Let $\pi_1\colon Y\to X$ be a desingularization of $X$ which is an isomorphism over $X_{\mathrm{reg}}$ (see \cite{AHV18}). Put $\tau=\pi\circ\pi_1$. Since the currents $(dd^c\psi)^{n-1}$ and $\tau_*(\pi_1^*\Theta)$ coincide outside $0$ and neither has mass at $0$, we have
\[
 (dd^c\psi)^{n-1}
 =\tau_*\big(\pi_1^*\Theta\big).
\]
Since $v\circ\tau$ is locally integrable on $Y$, multiplying both sides by $v$ and applying $dd^c$, we obtain
\[
 dd^cv\wedge(dd^c\psi)^{n-1}
 =\tau_*\bigl(dd^c(v\circ\tau)\wedge\pi_1^*\Theta\bigr).
\]
By Siu's decomposition theorem \cite{Si74} and \cite[Proposition~6.18]{Dem}, for every prime component $D$ of $\tau^{-1}(0)$ we have
\[
 \mathbf{1}_Ddd^c(v\circ\tau)=\nu_D(v)[D].
\]
Moreover, $dd^c(v\circ\tau)$ gives no mass to the intersections of distinct components, since these intersections have codimension at least two. Taking the mass at $0$, we get
\[
 \mathrm{MA}_0(v,\psi^{[n-1]})
 =\sum_D\nu_D(v)\int_D\pi_1^*\Theta
\]
(see also \cite[Theorem~B and the proof of Proposition~4.9]{BFJ08}).

If $\pi_1$ contracts $D$, then $\dim\pi_1(D)\leq n-2$ and the integral is zero. Otherwise $D$ is the strict transform of a prime divisor $E$ in $\pi^{-1}(0)$ and $\nu_D(v)=\nu_E(v)$. By the projection formula,
\[
 \mathrm{MA}_0(v,\psi^{[n-1]})=\sum_E c_E\nu_E(v),\qquad
 c_E=\int_E\Theta\geq0.
\]
Taking $v=w$ and observing that $\nu_E(w)=\min(b\nu_E(u),\nu_E(\psi))$, we obtain the first formula.
\end{proof}

\subsection{Purely polar representatives}
\label{siqs0-96}\label{siq0:sec:universal11}

\begin{theorem}\label{siq0:thm:universal11}
Let $u$ be a psh germ with $\tilde e_n(u)<\infty$. Then there exists a purely polar psh germ $\varphi$ such that
\begin{equation}\label{siq0:eq:universal11}
 \nu_E(\varphi)=\nu_E(u)\qquad\text{for every divisor $E$ centered at $0$}.
\end{equation}
In particular, $\mathcal J(t\varphi)=\mathcal J(tu)$ for all $t>0$.

More precisely, let $B$ be a sufficiently small ball centered at $0$ on which $u$ is defined. Put
\[
 \mathcal X=\{\psi\in\PSH(B):\nu_E(\psi)\geq\nu_E(u)
                     \text{ for every divisor $E$ centered at $0$}\}.
\]
Then $\mathcal X$, endowed with the $L^1_{\mathrm{loc}}(B)$ topology, contains a dense $G_\delta$ subset consisting of purely polar functions satisfying \eqref{siq0:eq:universal11}.
\end{theorem}

\begin{lemma}\label{lem:polar-generic-orders}
For every $u\in\PSH(B)$, $\mathcal X$ is completely metrizable and \eqref{siq0:eq:universal11} holds on a dense $G_\delta$ subset of $\mathcal X$.
\end{lemma}

\begin{proof}
Let $\Delta$ be the unit disc. We first show that
\[
 (v,\pi)\longmapsto\nu(v\circ\pi,0)
\]
is upper semicontinuous for $v\in\PSH(B)$ and holomorphic mappings $\pi\colon\Delta^n\to B$ with $\pi(0)=0$ and $\det D\pi\not\equiv0$. The topology on the mappings is that of locally uniform convergence.

Suppose that $v_j\to v$ in $L^1_{\mathrm{loc}}(B)$ and $\pi_j\to\pi$ locally uniformly on $\Delta^n$. Near each point of $\{\det D\pi\ne0\}$, we can choose a ball on which, for all sufficiently large $j$, $\pi_j$ is injective and $|\det D\pi_j|$ is bounded below by a positive constant independent of $j$. By a change of variables, we have $(v_j-v)\circ\pi_j\to0$ in $L^1$ on compact subsets of this ball. Approximating $v$ in $L^1$ by continuous functions and using the same change of variables, we obtain $v\circ\pi_j\to v\circ\pi$ in $L^1$ on these compact subsets. Thus $v_j\circ\pi_j\to v\circ\pi$ in $L^1_{\mathrm{loc}}$ outside $\{\det D\pi=0\}$. Since the functions $v_j\circ\pi_j$ are locally uniformly bounded above and $\{\det D\pi=0\}$ has measure zero, by the compactness theorem for psh functions we obtain
\[
 v_j\circ\pi_j\to v\circ\pi
 \quad\text{in }L^1_{\mathrm{loc}}(\Delta^n).
\]
The assertion follows from the upper semicontinuity of Lelong numbers.

For each divisor $E$ centered at $0$, $\nu_E(v)$ is the infimum of the Lelong numbers of the pullback of $v$ at the common regular points of $E$ and the ambient space. By taking local coordinates at these points and applying the preceding assertion, we see that $v\mapsto\nu_E(v)$ is upper semicontinuous. Thus $\mathcal X$ is closed in the completely metrizable space $\PSH(B)$.

For each integer $l\geq1$, let $\mathcal P_l$ be the family of holomorphic mappings $\pi\colon\Delta^n\to B$ such that $\pi(0)=0$ and
\[
 \pi(\Delta^n)\subseteq\tfrac12\overline B,\qquad
 \sup\bigl\{|\det D\pi(z)|:z\in\tfrac12\Delta^n\bigr\}\geq\frac1l.
\]
By Montel's theorem, $\mathcal P_l$ is compact. After shrinking and rescaling the above coordinate charts, the corresponding mappings belong to $\bigcup_{l\geq1}\mathcal P_l$.

For each rational number $a>0$, the set
\[
 \{(v,\pi)\in\mathcal X\times \mathcal P_l:
           \nu(u\circ\pi,0)<a\leq\nu(v\circ\pi,0)\}
\]
is the intersection of an open set and a closed set, hence a countable union of closed sets. Its projection onto $\mathcal X$ is also a countable union of closed sets by compactness of $\mathcal P_l$. Outside the union of these projections over $l$ and $a$, we have
\[
 \nu(v\circ\pi,0)\leq\nu(u\circ\pi,0)\qquad(\pi\in\bigcup_l \mathcal P_l).
\]
Taking a chart at a general point of each $E$ gives $\nu_E(v)\leq\nu_E(u)$, hence \eqref{siq0:eq:universal11} by the definition of $\mathcal X$. Finally, for every $v\in\mathcal X$, $\max(v,u-j)$ belongs to $\mathcal X$ and satisfies the displayed inequality since it is at least $u-j$. As $\max(v,u-j)\downarrow v$ in $L^1_{\mathrm{loc}}(B)$, the resulting $G_\delta$ set is dense in $\mathcal X$.
\end{proof}

\begin{lemma}\label{lem:polar-small-corrections}
If $\tilde e_n(u)<\infty$, there exist functions $h_m\in\PSH^-(B)$ such that
\begin{equation}\label{siq0:eq:correct11}
 \|h_m\|_{L^1(B)}\longrightarrow0,\qquad
 \nu_E(D_m u)+\nu_E(h_m)\geq\nu_E(u)
                 \quad\text{for all $E$ centered at the origin}.
\end{equation}
\end{lemma}

\begin{proof}
If $n=1$ and $B=B_r$, we take
\[
 h_m(z)=\frac1m\log(|z|/r).
\]
Indeed, by \eqref{siq0:app}, $0\leq\nu(u,0)-\nu(D_m u,0)\leq1/m$.

Let $n\geq2$. By Theorem~\ref{siq0:directed6}, there exists $v\in\mathcal F(\mathbb B)$ such that $\mathcal J(tv)=\mathcal J(tu)$ for every $t>0$ and $D_{\mathrm{at}}(D_m u,v)\to0$. Let $w_m$ be a common correction for $D_m u$ and $v$ as in Theorem~\ref{siq0:thm:actual8}. By \eqref{eq:ce-sandwich}, we have
\[
 e_n(w_m)\leq D_{\mathrm{at}}(D_m u,v)\longrightarrow0.
\]
Let $h_m$ be the greenification of $w_m$ on $B$. Applying Theorem~\ref{e5:green} to $w_m$ and $0$ after rescaling the ball, we obtain
\[
 \|h_m\|_{L^1(B)}\longrightarrow0,\qquad
 d_{\mathrm{at}}(h_m,w_m)=0.
\]
By \eqref{eq:ce-sandwich}, $\delta(h_m,w_m)=0$. Let $E$ be a divisor centered at $0$. By \eqref{eq:divisorial-distance-bound} and Theorem~\ref{thm:binary-valuative-recovery}, we have
\[
 \nu_E(h_m)=\nu_E(w_m),\qquad \nu_E(v)=\nu_E(u).
\]
Since $D_m u+w_m\leq v+O(1)$, we get
\[
 \nu_E(D_m u)+\nu_E(h_m)
 =\nu_E(D_m u+w_m)\geq\nu_E(v)=\nu_E(u).
\]
This proves \eqref{siq0:eq:correct11}.
\end{proof}

\begin{proof}[Proof of Theorem~\ref{siq0:thm:universal11}]
Put $\omega=dd^c\|z\|^2$. For $\psi\in\PSH(B)$ and $0\leq\chi\in C^\infty_c(B)$, let
\[
 I_\chi(\psi)=\int_B\chi e^\psi\,dd^c\psi\wedge\omega^{n-1}.
\]
We first show that $I_\chi$ is upper semicontinuous with respect to the $L^1_{\mathrm{loc}}(B)$ topology.

Let $\psi_j\in\PSH(B)$ converge to $\psi$ in $L^1_{\mathrm{loc}}(B)$ and let $\eta\in C(B)$ be such that $\eta>e^\psi$ on $\operatorname{supp}\chi$. By Hartogs' lemma, $e^{\psi_j}\leq\eta$ on $\operatorname{supp}\chi$ for all $j$ sufficiently large. Hence
\[
 \limsup_{j\to\infty}I_\chi(\psi_j)
 \leq\lim_{j\to\infty}
 \int_B\chi\eta\,dd^c\psi_j\wedge\omega^{n-1}
 =\int_B\chi\eta\,dd^c\psi\wedge\omega^{n-1}.
\]
Since $e^\psi$ is upper semicontinuous, taking the infimum over all such $\eta$, we obtain
\[
 \limsup_{j\to\infty}I_\chi(\psi_j)\leq I_\chi(\psi).
\]

Choose nonnegative functions $\chi_k\in C^\infty_c(B)$ increasing to $1$ on $B$. Since $e^\psi$ vanishes precisely on $\{\psi=-\infty\}$, $\psi$ is purely polar if and only if $I_{\chi_k}(\psi)=0$ for every $k$. As $I_{\chi_k}(\psi)$ is nondecreasing in $k$, the purely polar functions in $\mathcal X$ form the intersection of the open sets $\{\psi\in\mathcal X:I_{\chi_k}(\psi)<1/k\}$, $k\geq1$.

It remains to prove that each of these open sets is dense in $\mathcal X$. By the proof of Theorem~\ref{thm:binary-valuative-recovery}, $\psi\in\mathcal X$ if and only if
\begin{equation}\label{siq0:eq:inclusion11}
 \mathcal J(m\psi)\subseteq\mathcal J(mu)\qquad\text{for every positive integer }m.
\end{equation}

We next construct holomorphic functions $f_m$ on $B$ such that $f_m\in\mathcal J(m\psi)$ at $0$ and $m^{-1}\log|f_m|$ tends to $\psi$ in $L^1_{\mathrm{loc}}(B)$. For each positive integer $m$, let $(g_{m,i})_i$ be an orthonormal basis of the Hilbert space of holomorphic functions on $B$ which are square integrable with respect to $e^{-2m\psi}dV_{2n}$. By Demailly's approximation theorem \cite[Proposition~3.1]{De92}, we have
\[
 \varphi_m=\frac{1}{2m}\log\sum_i |g_{m,i}|^2\longrightarrow \psi
 \quad\text{in } L^1_{\mathrm{loc}}(B).
\]

For $m\geq1$ put $K_m=\frac{m}{m+1}\overline B$. Since
\[
 \log\sum_{i=1}^k|g_{m,i}|^2\geq2\log|g_{m,1}|
\]
and $\log|g_{m,1}|$ is locally integrable, by monotone convergence we can choose $k_m$ such that
\[
 \left\|\varphi_m-\frac{1}{2m}\log\sum_{i=1}^{k_m}|g_{m,i}|^2\right\|_{L^1(K_m)}<\frac1m.
\]
Let $\xi_1,\ldots,\xi_{k_m}$ be independent complex Gaussian random variables with density $\pi^{-1}e^{-|y|^2}$ with respect to Lebesgue measure on $\C$. Put
\[
 f_m=\sum_{i=1}^{k_m}\xi_i g_{m,i}.
\]
For every $z$ such that $\sum_{i=1}^{k_m}|g_{m,i}(z)|^2>0$, the random variable
\[
 \frac{f_m(z)}{\big(\sum_{i=1}^{k_m}|g_{m,i}(z)|^2\big)^{1/2}}
\]
has the same distribution as $\xi_1$. Since the common zero set of $g_{m,1},\ldots,g_{m,k_m}$ has Lebesgue measure zero, by Fubini's theorem we have
\[
 \textstyle \mathbb E\left\|
 \log|f_m|-\tfrac12\log\sum\nolimits_{i=1}^{k_m}|g_{m,i}|^2
 \right\|_{L^1(K_m)}
 =\operatorname{Vol}(K_m)\,\mathbb E\big|\log|\xi_1|\big|
 <+\infty,
\]
where $\mathbb E$ denotes expectation. By the choice of $k_m$ and the triangle inequality, we can choose the coefficients of $f_m$ such that $f_m\not\equiv0$ and $\left\|\frac1m\log|f_m|-\varphi_m\right\|_{L^1(K_m)}=O(1/m)$. Moreover, by orthonormality, $\int_B|f_m|^2e^{-2m\psi}\,dV_{2n} =\sum_{i=1}^{k_m}|\xi_i|^2<+\infty$. By the preceding estimate, we have
\[
 f_m\in\mathcal J(m\psi),\qquad
 \frac1m\log|f_m|\to\psi
 \quad\text{in }L^1_{\mathrm{loc}}(B).
\]
Let $h_m$ be as in Lemma~\ref{lem:polar-small-corrections} and put $\psi_m=\frac1m\log|f_m|+h_m$. By \eqref{siq0:eq:inclusion11}, we have $f_m\in\mathcal J(mu)$ and hence $\psi_m\leq D_m u+h_m+O(1)$. It follows from \eqref{siq0:eq:correct11} that
\[
 \nu_E(\psi_m)\geq\nu_E(D_m u)+\nu_E(h_m)
 \geq\nu_E(u)
\]
for every divisor $E$ centered at $0$. Thus $\psi_m\in\mathcal X$. Since $\|h_m\|_{L^1(B)}\to0$, we have $\psi_m\to\psi$ in $L^1_{\mathrm{loc}}(B)$. Moreover, $dd^c\log|f_m|$ is carried by $\{f_m=0\}$, on which $e^{\psi_m}=0$. Since the functions $\psi_m$ are locally uniformly bounded from above and $dd^c h_m\to0$ weakly by \eqref{siq0:eq:correct11}, we obtain
\[
 I_\chi(\psi_m)=\int_B\chi e^{\psi_m}\,dd^c h_m\wedge\omega^{n-1}
 \longrightarrow0.
\]
For each fixed $k$ we have $I_{\chi_k}(\psi_m)<1/k$ for all $m$ sufficiently large. Since $\psi_m\to \psi$ in $L^1_{\mathrm{loc}}(B)$, each of the open sets in question is dense in $\mathcal X$.

By Lemma~\ref{lem:polar-generic-orders} and Baire's theorem, the intersection of these open sets with the dense $G_\delta$ set of that lemma is dense in $\mathcal X$. Its elements are purely polar and satisfy \eqref{siq0:eq:universal11}. By Theorem~\ref{thm:binary-valuative-recovery}, we have $\mathcal J(t\varphi)=\mathcal J(tu)$ for every $t>0$.
\end{proof}

\subsection{Ranges of residual, mixed and jet masses}\label{sec:full-interval}
\begin{corollary}\label{siq0:cor:polarinterval11}
Let $u\in\mathcal L_c$ and $d=\nu(u,0)$. Then
\[
 \{e_n(v):v\in\mathcal C_c(u)\}
 =[\tilde e_n(u),dc^{n-1}].
\]
Moreover,
\[
 \{\hat e_n(v):v\in\mathcal C(u)\}
 =
 \begin{cases}
 \{d\} & \text{if } n=1,\\
 [\tilde e_n(u),+\infty] & \text{if } n\geq2,\ d>0,\\
 \{0\} & \text{if } n\geq2,\ d=0.
 \end{cases}
\]
More generally, for every $b>0$ and $1\leq j\leq n$, we have
\[
 \{e_j(\max(v,bg)):v\in\mathcal C_c(u)\}
 =\big[e_j(\max(A(u),bg)),\min(d,r)r^{j-1}\big],
\]
where $r=\min(b,c)$. The same equality holds for $\mathcal C(u)$ in place of $\mathcal C_c(u)$ with $r=b$. In each class, all the lower endpoints are attained by the same germ and all the upper endpoints by the same germ. The intermediate values are attained for each pair $(j,b)$ separately.
\end{corollary}

\begin{proof}
By Lemma~\ref{lem:multiplier-sandwich}, we have $\nu(v,0)=d$ for every $v\in\mathcal C(u)$. For $n=1$, we have
\[
 e_1(\max(v,bg))=\min(d,b),\qquad
 \hat e_1(v)=d.
\]
Assume that $n\geq2$. By \eqref{eq:valuative-representative-minimum}, we have $\delta(\max(v,A(u)),A(u))=0$. By comparison, \eqref{eq:maximum-contraction} and \eqref{eq:ce-log-directed}, for every $b>0$ and $1\leq j\leq n$ we obtain
\[
 e_j(\max(v,bg))\geq e_j(\max(v,A(u),bg))=e_j(\max(A(u),bg)).
\]
For $v\in\mathcal C_c(u)$ and $r=\min(b,c)$, we have $\max(v,bg)\geq rg-O(1)$ and $\nu(\max(v,bg),0)=\min(d,r)$. Comparison with $rg$ in $j-1$ factors therefore gives $e_j(\max(v,bg))\leq\min(d,r)r^{j-1}$.

Since $\tilde e_n(u)\leq e_n(u)\leq c^n$, Theorem~\ref{siq0:thm:universal11} gives a purely polar germ $\varphi\in\mathcal C(u)$. Since $\max(u,cg)\simeq u$, by Lemma~\ref{lem:multiplier-sandwich} we have $\max(\varphi,cg)\in\mathcal C_c(u)$. By Lemma~\ref{siq0:purejet5} and comparison, we obtain
\[
 \min(d,r)r^{n-1}
 =e^{(r)}(\varphi)
 \leq r^{n-j}e_j(\max(\varphi,rg))
 \leq\min(d,r)r^{n-1}.
\]
Hence $\max(\varphi,cg)$ attains all the upper endpoints, since $\max(\varphi,cg,bg)=\max(\varphi,rg)$. For $0\leq s\leq1$ put
\[
 v_s=(1-s)A(u)+s\max(\varphi,cg).
\]
By Lemma~\ref{lem:multiplier-sandwich}, we have $v_s\in\mathcal C_c(u)$. We may assume that $v_0,v_1\leq0$. For $s,t\in[0,1]$, $|s-t|(v_0+v_1)$ is a common correction for $v_s$ and $v_t$. Consequently, by \eqref{eq:maximum-contraction} and \eqref{eq:ce-log-directed},
\[
 |e_j\big(\max(v_s,bg)\big)-e_j\big(\max(v_t,bg)\big)|
 \leq j b^{j-1}\delta(v_s,v_t)
 \leq 2j b^{j-1}d\,|s-t|.
\]
Hence the function $s\mapsto e_j(\max(v_s,bg))$ is continuous and takes all intermediate values. Taking $j=n$ and $b=c$, we obtain the assertion for $e_n$ on $\mathcal C_c(u)$.

For $v\in\mathcal C(u)$ and $a\geq c$, we have $\max(v,ag)\in\mathcal C_a(u)$ by Lemma~\ref{lem:multiplier-sandwich}. If $a\geq\max(b,c)$, then $\max(v,ag,bg)=\max(v,bg)$. Applying the preceding result with $a$ in place of $c$, we obtain the asserted interval on $\mathcal C(u)$, with endpoints attained by $A(u)$ and $\varphi$.

Finally, $\hat e_n(v)\geq e^{(c)}(v)\geq \tilde e_n(u)$. Since $\hat e_n=e_n$ on $\mathcal L_a$, all values in $[\tilde e_n(u),da^{n-1}]$ are attained on $\mathcal C_a(u)$. If $d>0$, letting $a\to+\infty$ we obtain all finite values in $[\tilde e_n(u),+\infty)$. Moreover,
\[
 \hat e_n(\varphi)=\lim_{a\to+\infty}da^{n-1}=+\infty.
\]
If $d=0$, then $e^{(b)}(v)=0$ for every $b>0$, so $\hat e_n(v)=0$.
\end{proof}

\begin{lemma}\label{lem:mixed-divisorial-tests}
Let $u,v\in\mathcal L$ be such that $v\in\mathcal C(u)$ or, equivalently, $\nu_E(u)=\nu_E(v)$ for every divisor $E$ centered at $0$. Then for every $w_1,\ldots,w_{n-1}\in\mathcal B_n\cap\mathcal L$, we have
\[
 \mathrm{MA}_0(u,w_1,\ldots,w_{n-1})
 =\mathrm{MA}_0(v,w_1,\ldots,w_{n-1}).
\]
Moreover, $\max(\varphi,ag)\in\mathcal B_{n,a}$ for every $\varphi\in\mathcal B_n$ and $a>0$.
\end{lemma}

\begin{proof}
The equivalence of the two assumptions follows from Theorem~\ref{thm:binary-valuative-recovery}. For $n=1$ the first assertion follows from $\nu(u,0)=\nu(v,0)$. For $n\geq2$ let $\psi$ be an analytic weight with an isolated pole. By the second formula of Lemma~\ref{siq0:purejet5}, we have
\[
 \mathrm{MA}_0(u,\psi^{[n-1]})=\sum_E c_E\nu_E(u)
 =\sum_E c_E\nu_E(v)=\mathrm{MA}_0(v,\psi^{[n-1]}).
\]

Choose $c>0$ such that $u,v,w_1,\ldots,w_{n-1}\in\mathcal L_c$. By \eqref{siq0:app} and Theorem~\ref{lem:aa-multiplier-approx}, $D_m w_j\in\mathcal L_c$ and $\delta(D_m w_j,w_j)\to0$ for every $j$. Up to a bounded term, the sum of any nonempty subfamily of the $D_m w_j$ is $1/m$ times the weight of the product of the corresponding multiplier ideals. Since $\m^{\lceil mc\rceil}\subseteq\mathcal J(mw_j)$ for each $j$, the product is either $\m$-primary or the unit ideal. When the last $n-1$ factors are all equal to such a sum, the two mixed masses coincide by the preceding equality in the first case and both vanish in the second, since the weight is bounded. By polarization we get
\[
 \mathrm{MA}_0(u,D_m w_1,\ldots,D_m w_{n-1})
 =\mathrm{MA}_0(v,D_m w_1,\ldots,D_m w_{n-1}).
\]
Replacing $D_m w_j$ by $w_j$ changes either side by at most $c^{n-1}\delta(D_m w_j,w_j)$, in view of \eqref{eq:ce-log-background}. Letting $m\to\infty$ proves the equality.

The second assertion follows from the proof of Corollary~\ref{cor:iso-closure} and the definition of $\mathcal L_a$.
\end{proof}

\begin{lemma}\label{lem:stability-mixed}
Let $n\geq2$, $m=n-1$ and $w,\psi\in\mathcal L_1$. Put
\[
 \epsilon=\nu(w,0)-e_n(w),\qquad a=\mathrm{MA}_0(w,g-w,\psi^{[m-1]}),
 \qquad b=\mathrm{MA}_0(w,\psi^{[m]}).
\]
Then $a=\epsilon$ if $m=1$ and
\begin{equation}\label{eq:truncation-weight-stability}
 a^m\leq b^{m-1}\epsilon\qquad(m\geq2).
\end{equation}
In particular, if $c>0$, $v\in\mathcal L_c$ and $e_n(v)=c^{n-1}\nu(v,0)$, then
\begin{equation}\label{eq:maximal-mixed-vanishing}
 \mathrm{MA}_0(v,cg-v,S)=0
\end{equation}
for every list $S$ of $n-2$ germs in $\mathcal L$.
\end{lemma}

\begin{proof}
By comparison, we have $a,\epsilon\geq0$ and $b\leq\min(\nu(w,0),\nu(\psi,0))$. For $m=1$ we have $a=\epsilon$. Assume that $m\geq2$. If $b=0$, by \eqref{eq:holder-cegrell} with $w$ fixed, we obtain
\[
 0\leq a\leq\mathrm{MA}_0(w,g,\psi^{[m-1]})
 \leq\nu(w,0)^{1/m}b^{(m-1)/m}=0.
\]

Assume that $b>0$. Then $\nu(\psi,0)>0$. Since $w,\psi\in\mathcal L_1$, after subtracting constants and taking their maxima with $g$, we may assume that $g\leq w,\psi\leq0$ near $0$. For $t\geq0$ put
\[
 \varphi_t=\max(g,w+t\psi),\qquad
 \chi(t)=\mathrm{MA}_0(w,\varphi_t-w,\psi^{[m-1]}).
\]
Choose $t_0>1/\nu(\psi,0)$. Since $w+t_0\psi\leq t_0\nu(\psi,0)g+O(1)$, we have $\varphi_{t_0}=g$ near $0$. Thus $\varphi_0=w$, $\chi(0)=0$ and $\chi(t_0)=a$. For $0\leq s<t\leq t_0$, we have
\[
 \varphi_s+(t-s)\psi\leq\varphi_t\leq\varphi_s.
\]
By comparison, we obtain
\[
 0\leq \chi(t)-\chi(s)\leq b(t-s).
\]

Put $\xi=\varphi_t-\varphi_s$. Since $\varphi_s=\max(\varphi_t,w+s\psi)$, by \eqref{eq:mixed-maximum} we have
\[
 \mathrm{MA}_0(\xi,\varphi_s-w-s\psi,S)=0
\]
for every list $S$ of $n-2$ germs in $\mathcal L$. Moreover, by Lemma~\ref{lem:residual-positive-form}, $\mathrm{MA}_0(\xi,\xi,S)\geq0$. Thus
\[
 \begin{aligned}
 &\mathrm{MA}_0(w,\varphi_t^{[m]})-\mathrm{MA}_0(w,\varphi_s^{[m]})\\
 &\quad=\sum_{i=0}^{m-1}\mathrm{MA}_0(w,\xi,\varphi_t^{[i]},\varphi_s^{[m-1-i]})\\
 &\quad\geq m\,\mathrm{MA}_0(w,\xi,\varphi_s^{[m-1]})
\\
 &\quad=m\,\mathrm{MA}_0(w,\xi,(w+s\psi)^{[m-1]})\\
 &\quad\geq m s^{m-1}\mathrm{MA}_0(w,\xi,\psi^{[m-1]})
\\
 &\quad=m s^{m-1}\big(\chi(t)-\chi(s)\big).
 \end{aligned}
\]
The last inequality follows from multilinearity and comparison, since $\varphi_t\leq\varphi_s$. 

Summing over the intervals $[s,t]$ of a partition of $[0,t_0]$ and letting the mesh tend to zero, we obtain
\[
 \epsilon\geq m\int_0^{t_0}t^{m-1}\,d\chi(t)
 \geq\frac{m}{b^{m-1}}\int_0^{t_0}\chi(t)^{m-1}\,d\chi(t)
 =\frac{a^m}{b^{m-1}},
\]
where we used $\chi(t)\leq bt$, the absolute continuity of $\chi$ and the equalities $\chi(0)=0$, $\chi(t_0)=a$. This proves \eqref{eq:truncation-weight-stability}.

To prove \eqref{eq:maximal-mixed-vanishing}, put $w=v/c$. By hypothesis, $\epsilon=0$. Hence $a=0$ for every $\psi\in\mathcal L_1$ and, by homogeneity, for every $\psi\in\mathcal L$. For $m=1$ the assertion follows. For $m\geq2$ we obtain \eqref{eq:maximal-mixed-vanishing} by polarization and homogeneity.
\end{proof}

\begin{theorem}\label{thm:test-interval}
Let $n\geq2$, $c>0$, $u\in\mathcal L_c$ and $d=\nu(u,0)$. Let $v_0\in\mathcal B_n\cap\mathcal C_c(u)$ be a representative of $A(u)$. For $b>0$ and $\eta\in\mathcal B_n$ put
\[
 \eta_{bc}=\max(\eta,bcg),\qquad h_v=\max(bv,\eta_{bc})
 ,\quad v\in\PSH(\C^n,0).
\]
For $1\leq j\leq n$ let $T=(w_1,\ldots,w_{n-j})$, where $w_i\in\mathcal B_n\cap\mathcal L$. We omit $T$ if $j=n$. Then
\begin{equation}\label{eq:test-interval}
 \big\{\mathrm{MA}_0(h_v^{[j]},T):v\in\mathcal C_c(u)\big\}
 =\big[\mathrm{MA}_0(h_{v_0}^{[j]},T),\,\mathrm{MA}_0(h_{v_0},\eta_{bc}^{[j-1]},T)\big].
\end{equation}
In particular, for $j=n$ we have
\[
 \big\{e_n\big(\max(bv,\eta)\big):v\in\mathcal C_c(u)\big\}
 =\big[e_n(h_{v_0}),\,\mathrm{MA}_0(h_{v_0},\eta_{bc}^{[n-1]})\big].
\]
Let $v_1\in\mathcal C_c(u)$ satisfy $e_n(v_1)=dc^{n-1}$. Then $v_0$ and $v_1$ attain the lower and upper endpoints, respectively, for all choices of $b,\eta,j$ and $T$. For each jet invariant we have
\[
 \big\{e^{(\ell,k,i)}(bv):v\in\mathcal C_c(u)\big\}
 =\big[e^{(\ell,k,i)}(bv_0),\,e^{(\ell,k,i)}(bv_1)\big].
\]

For $v\in\mathcal C_c(u)$ put
\[
 m=n-1,\qquad \epsilon=\frac{dc^{n-1}-e_n(v)}{c^n},
 \qquad a_0=\frac{\mathrm{MA}_0(bv_0,\eta_{bc}^{[m]})}{(bc)^n}.
\]
We have
\begin{equation}\label{eq:test-stability}
 \begin{aligned}
 0&\leq\frac{\mathrm{MA}_0(h_{v_0},\eta_{bc}^{[m]})-e_n(h_v)}{(bc)^n}\\
 &\leq a_0-\big(a_0^{1/m}-\epsilon^{1/m}\big)_+^m
 \leq m\left(\frac{d}{c}\right)^{(m-1)/m}\epsilon^{1/m}.
 \end{aligned}
\end{equation}
For $m=1$ the last bound is $\epsilon$.
\end{theorem}

\begin{proof}
Let $v\in\mathcal C_c(u)$. Since $v\geq cg-O(1)$, we have $h_v\simeq\max(bv,\eta)$. Since $h_\varphi\in\mathcal L_{bc}$ for every psh germ $\varphi$ and the factors of $T$ have fixed logarithmic lower bounds, by applying \eqref{eq:ce-log-background} to each factor in both directions and using \eqref{eq:maximum-contraction}, we see that the function
\[
 \varphi\longmapsto\mathrm{MA}_0(h_\varphi^{[j]},T)
\]
is Lipschitz with respect to $\delta$. By \eqref{eq:valuative-representative-minimum}, we have $\delta(\max(v,v_0),v_0)=0$. Hence, by comparison and continuity,
\[
 \mathrm{MA}_0(h_v^{[j]},T)
 \geq\mathrm{MA}_0(h_{\max(v,v_0)}^{[j]},T)
 =\mathrm{MA}_0(h_{v_0}^{[j]},T).
\]

Since $v\in\mathcal C(v_0)$ and $|h_v-h_{v_0}|\leq b|v-v_0|$ a.e., by Lemma~\ref{lem:multiplier-sandwich}, we have $h_v\in\mathcal C(h_{v_0})$. Since $h_v\geq\eta_{bc}$, by comparison and Lemma~\ref{lem:mixed-divisorial-tests}, we obtain
\begin{equation}\label{eq:test-mixed-endpoint}
 \mathrm{MA}_0(h_v^{[j]},T)
 \leq\mathrm{MA}_0(h_v,\eta_{bc}^{[j-1]},T)
 =\mathrm{MA}_0(h_{v_0},\eta_{bc}^{[j-1]},T).
\end{equation}

Put $w=v/c$, $\psi=\eta_{bc}/(bc)$ and $h=h_v/(bc)=\max(w,\psi)$. Then $\nu(w,0)=d/c$ and $\epsilon=\nu(w,0)-e_n(w)$. Since $w,\psi\in\mathcal L_1$, we have $h+g\leq w+\psi+O(1)$. Hence, by \eqref{eq:mixed-maximum} and comparison,
\[
 0\leq\mathrm{MA}_0(h,\psi-h,S)
 =\mathrm{MA}_0(w,\psi-h,S)
 \leq\mathrm{MA}_0(w,g-w,S)
\]
for every list $S$ of $n-2$ germs in $\mathcal L$. For $v=v_1$, the last term vanishes by \eqref{eq:maximal-mixed-vanishing}. Thus, by homogeneity, $\mathrm{MA}_0(h_{v_1},\eta_{bc},S) =\mathrm{MA}_0(h_{v_1}^{[2]},S)$. Applying this equality successively, we get
\[
 \mathrm{MA}_0(h_{v_1},\eta_{bc}^{[j-1]},T)
 =\mathrm{MA}_0(h_{v_1}^{[j]},T).
\]
For $j=1$ the equality in \eqref{eq:test-mixed-endpoint} holds for every $v$. Thus $v_1$ attains all the upper endpoints in \eqref{eq:test-interval}.

We now prove \eqref{eq:test-stability}. By Lemma~\ref{lem:mixed-divisorial-tests}, we have $a_0=\mathrm{MA}_0(w,\psi^{[m]})$. Put $b_0=\mathrm{MA}_0(w,h^{[m]})$. By \eqref{eq:test-mixed-endpoint} with $j=n$ and multilinearity, we obtain
\[
 \begin{aligned}
 \frac{\mathrm{MA}_0(h_{v_0},\eta_{bc}^{[m]})-e_n(h_v)}{(bc)^n}
 &=\mathrm{MA}_0(h,\psi^{[m]})-e_n(h)\\
 &=\mathrm{MA}_0(w,\psi^{[m]})
 -\mathrm{MA}_0(w,h^{[m]})\\
 &=a_0-b_0.
 \end{aligned}
\]
Here the second equality follows from $\mathrm{MA}_0(h,\psi-h,S)=\mathrm{MA}_0(w,\psi-h,S)$. By comparison, we have
\[
 0\leq b_0\leq a_0\leq\nu(w,0)=d/c.
\]
If $a_0=0$, the assertion is clear. For $m=1$, the preceding inequalities give $0\leq a_0-b_0\leq\min(a_0,\epsilon)$. Assume that $a_0>0$ and $m\geq2$. By \eqref{eq:holder-cegrell} with $w$ fixed and \eqref{eq:truncation-weight-stability}, we have
\[
 \begin{aligned}
 a_0-a_0^{(m-1)/m}b_0^{1/m}
 &\leq a_0-\mathrm{MA}_0(w,h,\psi^{[m-1]})\\
 &\leq\mathrm{MA}_0(w,g-w,\psi^{[m-1]})\\
 &\leq a_0^{(m-1)/m}\epsilon^{1/m}.
 \end{aligned}
\]
Hence
\[
 a_0-b_0\leq a_0-\big(a_0^{1/m}-\epsilon^{1/m}\big)_+^m
 \leq m a_0^{(m-1)/m}\epsilon^{1/m}.
\]
Since $a_0\leq d/c$, we obtain \eqref{eq:test-stability}.

By Corollary~\ref{siq0:cor:polarinterval11}, we can choose $v_1\in\mathcal C_c(u)$ such that $e_n(v_1)=dc^{n-1}$. Put
\[
 v_t=(1-t)v_0+tv_1,\qquad 0\leq t\leq1.
\]
As in the proof of that corollary, we have $v_t\in\mathcal C_c(u)$ and $\delta(v_s,v_t)\leq2d|s-t|$. Thus the function $t\mapsto\mathrm{MA}_0(h_{v_t}^{[j]},T)$ is continuous and takes both endpoint values. This proves \eqref{eq:test-interval}.

Finally, applying the preceding inequalities with $j=n$ and $\eta=\varphi_{I_\ell(V)}\circ F$ and taking the supremum over $V\in U_{\ell,k,i}$ and $F\in\Bih(\C^n,0)$, we obtain
\[
 e^{(\ell,k,i)}(bv_0)
 \leq e^{(\ell,k,i)}(bv)
 \leq e^{(\ell,k,i)}(bv_1).
\]
By \eqref{eq:rho-jet}, the function $t\mapsto e^{(\ell,k,i)}(bv_t)$ is continuous and hence takes all intermediate values.
\end{proof}

\section{Classification by radial and jet masses}\label{sec:jet-classification}

Let $c\geq2$ be an integer and let $u\in\mathcal B_{n,c}$. We shall prove that for each positive integer $t$, the set $S_c^{\mathrm M}(u)$ determines the $G_{ct}$-orbit of $[\mathcal J(tu)]_{ct}$. To remove the truncation we shall use Theorem~\ref{thm:finite-lift} on holomorphic changes of coordinates.

\subsection{Finite jets and holomorphic changes of coordinates}\label{sec:analytic-classification}\label{sec:prescribed-log-criterion}

\subsubsection{Two saturation conditions on jet masses}\label{sec:two-saturations}
For $b>0$ recall the sets $\mathcal S^{\mathrm M}_{\ell,k}(bu)$ of Section~\ref{sec:intro-saturation}. By comparison and Theorem~\ref{lem:zariski-mass}, which gives the attainment of the supremum,
\[
 e^{(\ell,k,j)}(bu)=e^{(\ell)}(bu)
 \quad\Longleftrightarrow\quad
 U_{\ell,k,j}\cap\mathcal S^{\mathrm M}_{\ell,k}(bu)\ne\varnothing .
\]
For $b=1$ and $u=\varphi_I$, where $I$ is a nonzero proper ideal of $R_n$, the equality on the left is precisely the condition $\epsilon^{\mathrm M}_{\ell,k,j}(I)=1$ in Section~\ref{sec:intro-spaces}. If $I=(0)$, the same conclusion follows from \eqref{eq:idealE} and \eqref{eq:idealLambda}, since the multiplicities are integers bounded by $\ell^n$.

Since $\varphi_{I_\ell(V)}\circ F\geq\ell g-O(1)$, we have
\[
 e^{(\ell,k,j)}(\ell g)=
 \sup_{V\in U_{\ell,k,j}}e_n(\varphi_{I_\ell(V)}).
\]
Fix integers $c\geq2$ and $m\geq1$. \leavevmode\phantomsection\label{not:normalized}For $i=(m,k,j)$, where $0\leq k\leq\dim H_{mc}$ and $j\geq0$, we put
\[
 \Lambda_{c,i}(u)=\frac{1}{m^n}e^{(mc,k,j)}(mu).
\]
Thus, by comparison,
\[
 \Lambda_{c,i}(u)\leq\min\big(e^{(c)}(u),\Lambda_{c,i}(cg)\big).
\]
The two equality conditions are
\begin{align*}
 \Lambda_{c,i}(u)=e^{(c)}(u)
 &\quad\Longleftrightarrow\quad
 U_{mc,k,j}\cap\mathcal S^{\mathrm M}_{mc,k}(mu)\ne\varnothing,\\
 \Lambda_{c,i}(u)=\Lambda_{c,i}(cg)
 &\quad\Longleftrightarrow\quad i\in S_c^{\mathrm M}(u),
\end{align*}
where $S_c^{\mathrm M}(u)$ was defined in Section~\ref{intro:jet}. \leavevmode\phantomsection\label{not:saturated}We say that the corresponding index is \emph{saturated} in this second case (see Theorem~\ref{siq0:classification}).

We use the convention $e((1))=0$.

\subsubsection{Multiplicities and integral closure}\label{sec:ideals}

Let $I$ be an $\m$-primary ideal of $R_n$. We have $e_n(\varphi_I)=e(I)$ by the \hyperref[mass:primary]{multiplicity formula}. For every ideal $J$ of $R_n$ we have
\begin{equation}\label{eq:Rees}
 e(I+J)=e(I)
 \quad\Longleftrightarrow\quad J\subseteq\cl{I}.
\end{equation}
If $J$ is proper, \eqref{eq:Rees} follows from Corollary~\ref{siq0:adic6} since $D_{\mathrm{at}}(I,I+J)=e(I)-e(I+J)$. If $J=R_n$, neither condition holds. For the multiplicity theorem in formally equidimensional local rings see \cite[Theorem 11.3.1]{HS}.

Let $I$ be a proper ideal of $R_n$. By \eqref{eq:sum} and \eqref{eq:reference-pullback}, we have
\begin{align}
 e^{(\ell)}(\varphi_I)&=e(I+\m^\ell),\label{eq:idealE}\\
 e^{(\ell,k,j)}(\varphi_I)&=\max\bigl\{e(I+F^*I_\ell(V)):V\in U_{\ell,k,j},\ F\in\Bih(\C^n,0)\bigr\}.\label{eq:idealLambda}
\end{align}
The maximum in \eqref{eq:idealLambda} exists since the multiplicities are integers between $1$ and $\ell^n$. For $I=(0)$ both equalities hold with the \hyperref[not:zero-ideal]{convention for the zero ideal}.

\subsubsection{Determination of the finite jet orbit}
\label{sec:finite-jet-orbit}

Recall that $G_\ell$ consists of substitutions by polynomial jets fixing the origin and having invertible linear part. Their entries on $A_\ell$ are polynomial in the jet coefficients. For a family $\mathcal U$ of subspaces of $H_\ell$ we write $G_\ell\mathcal U=\bigcup_{V\in\mathcal U}G_\ell V$.

\begin{proposition}\label{prop:finite-ranks}
The projection onto $\C^k$ of a subset of $\C^{k+m}$ given by finitely many polynomial equations and nonvanishing conditions is a finite union of sets of the same form. For $k=1$ it is finite or has finite complement.
\end{proposition}

\begin{proof}
It suffices to eliminate one variable $z$. Multiplying the polynomials required to be nonzero, we may write the conditions as
\[
 f_1(x,z)=\cdots=f_l(x,z)=0,\qquad f_0(x,z)\ne0,
\]
where $f_0=1$ if there is no nonvanishing condition. We first fix the degrees in $z$, allowing the zero polynomial. If all $f_1,\ldots,f_l$ vanish identically in $z$, we only need $f_0(x,\cdot)\not\equiv0$.

Otherwise, we apply the Euclidean algorithm to $f_1,\ldots,f_l$ in $z$. At each division we separate the cases according to the degree of the remainder, including the case of zero remainder. This gives a finite partition by polynomial equations and nonvanishing conditions in $x$. Indeed, on each piece we divide only by nonzero leading coefficients and the degrees of successive nonzero remainders decrease. Thus the monic greatest common divisor has fixed degree $d$ and coefficients rational in $x$ with nonvanishing denominators.

If $d=0$ there is no common zero. If $d>0$, factorization into linear factors shows that there is a common zero at which $f_0$ does not vanish if and only if the greatest common divisor does not divide $f_0^d$. The last division gives conditions of the required form after clearing denominators. The assertion for $k=1$ follows immediately.
\end{proof}

\leavevmode\phantomsection\label{proof:rank-images}%
Suppose that $G_\ell$ acts linearly on a finite dimensional complex vector space by matrices with polynomial entries in the jet coefficients. In a Grassmannian chart a subspace of dimension $\dim V$ belongs to the orbit of $V$ if and only if, for some invertible jet, adjoining the transformed basis of $V$ to the chart basis does not increase its rank. These conditions are given by minors and the nonvanishing of the determinant of the linear part of the jet. By Proposition~\ref{prop:finite-ranks} each orbit in the chart is a finite union of locally closed sets.

It follows that two orbits with the same Euclidean closure coincide. Indeed, in any chart meeting this closure, one of the finitely many pieces of the first orbit has closure with nonempty relative interior. The piece is open and dense in its own closure. Hence it contains a nonempty relatively open subset of the common closure and meets the second orbit.

\Needspace{8\baselineskip}
\begin{proposition}\label{prop:recover-K}
Let $I$ be a proper ideal of $R_n$ and $\ell\geq2$. The pairs $(k,j)$ for which $\epsilon^{\mathrm M}_{\ell,k,j}(I)=1$ determine the $G_\ell$-orbit of
\[
 K_\ell(I)=[\cl{I+\m^\ell}]_\ell\subseteq H_\ell .
\]
\end{proposition}

\begin{proof}
For $V\in\Gr(k,H_\ell)$, $0\leq k\leq\dim H_\ell$, the ideal $I_\ell(V)$ contains $\m^\ell$ and its image in $A_\ell$ is generated by $V$. Hence by \eqref{eq:Rees},
\begin{equation}\label{eq:pointwise-saturation}
 e(I+I_\ell(V))=e(I+\m^\ell)
 \quad\Longleftrightarrow\quad V\subseteq K_\ell(I).
\end{equation}
Since every element of $G_\ell$ is induced by a biholomorphic germ, in \eqref{eq:idealLambda} we can take $F=\mathrm{id}$ and let $V$ vary in $G_\ell U_{\ell,k,j}$. As $e(I+I_\ell(V))\leq e(I+\m^\ell)$, it follows from \eqref{eq:idealE} and \eqref{eq:pointwise-saturation} that
\begin{equation}\label{eq:containment}
 \epsilon^{\mathrm M}_{\ell,k,j}(I)=1
 \quad\Longleftrightarrow\quad
 G_\ell U_{\ell,k,j}\cap\Gr(k,K_\ell(I))\ne\varnothing.
\end{equation}
Since $U_{\ell,k,0}=\Gr(k,H_\ell)$ and $\Gr(k,K_\ell(I))\ne\varnothing$ if and only if $0\leq k\leq\dim K_\ell(I)$, we get
\begin{equation}\label{eq:dimension}
 \dim K_\ell(I)=\max\{k:\epsilon^{\mathrm M}_{\ell,k,0}(I)=1\}.
\end{equation}
For this $k$, $\Gr(k,K_\ell(I))=\{K_\ell(I)\}$. By \eqref{eq:containment}, $\epsilon^{\mathrm M}_{\ell,k,j}(I)=1$ if and only if $U_{\ell,k,j}$ meets $G_\ell K_\ell(I)$. Thus we know the Euclidean closure of the orbit and hence the orbit itself by the \hyperref[proof:rank-images]{rank argument} above.
\end{proof}

\subsubsection{Convergent changes of coordinates}\label{sec:jet-to-analytic}

In this subsection $f$ and $g$ denote columns of holomorphic germs. For $f=\sum_\alpha c_\alpha z^\alpha\in R_n^m$, $c_\alpha\in\C^m$, and $\lambda=(\lambda_1,\ldots,\lambda_n)$ with $\lambda_i>0$, put
\[
 \|f\|_r=\sum_\alpha |c_\alpha|\lambda^\alpha r^{|\alpha|},\qquad
 \ord f=\min\{|\alpha|:c_\alpha\ne0\},
\]
where $|c_\alpha|$ is the sum of the absolute values of its entries and $\ord 0=+\infty$. For matrices and pairs we likewise take the sum of the norms and the least order of the entries. The series of finite norm form a Banach space.

We use Hironaka's division theorem for vectors in the form given by Galligo (see also \cite[pp.~284--285]{Ph14} for the scalar case).

\begin{proposition}\label{prop:linear-division}
Let $L\colon R_n^k\to R_n^m$ be a matrix of holomorphic germs. We can choose $\lambda$, a $\C$-linear map $T\colon R_n^m\to R_n^k$, an integer $d\geq0$ and a constant $c>0$ such that
\begin{equation}\label{eq:linear-division}
 L\circ T\circ L=L,\qquad
 \ord T(f)\geq\ord f-d,\qquad
 \|T(f)\|_r\leq cr^{-d}\|f\|_r
\end{equation}
for $f\in R_n^m$. The last estimate holds for $0<r\leq1$ whenever $\|f\|_r<\infty$. The first equality is equivalent to $L(T(f))=f$ for $f\in\operatorname{Im}L$.
\end{proposition}

\begin{proof}
If $L=0$ take $T=0$ and $d=0$. Otherwise choose $g_1,\ldots,g_l\in R_n^k$ such that $L(g_1),\ldots,L(g_l)$ form a monic standard basis of $\operatorname{Im}L$ for the direction $(1,\ldots,1)$ (see \cite[Theorem~1.2.5]{Ga79}). Put $d=\max_i\ord L(g_i)$.

Let $h_1,\ldots,h_l\in R_n$ be the quotients in the division of $f$ by this basis (see \cite[Theorem~1.2.2]{Ga79}). Put
\[
 T(f)=\sum_{i=1}^l h_i g_i.
\]
The support conditions determine the quotients uniquely, so they depend linearly on $f$. If $f\in\operatorname{Im}L$, the remainder vanishes and $L(T(f))=\sum_i h_i L(g_i)=f$.

The initial monomials of the nonzero products $h_i L(g_i)$ and of the remainder, if nonzero, are distinct. Since the order gives priority to total degree, $\ord h_i+\ord L(g_i)\geq\ord f$. Hence $\ord T(f)\geq\ord f-d$.

Fix a polyradius $\lambda$ as in \cite[Theorem~1.2.2(2)]{Ga79}, small enough that $\|g_i\|_1<\infty$ for all $i$. The estimate for the quotients gives $\|T(f)\|_1\leq c\|f\|_1$, since the maximum and the sum of the component norms are equivalent. If $f$ is homogeneous of degree $j$, then
\[
 \|T(f)\|_r\leq r^{j-d}\|T(f)\|_1
 \leq cr^{j-d}\|f\|_1=cr^{-d}\|f\|_r,\qquad 0<r\leq1.
\]
By the order estimate the terms of degree $j$ of $T(f)$ depend only on the terms of $f$ of degree at most $j+d$. Summing over the homogeneous parts of $f$ gives \eqref{eq:linear-division}.
\end{proof}

\begin{proposition}\label{prop:normal-solution}
Let $f\in R_n^m$ and fix a partition of $\{1,\ldots,m\}$ into blocks. We consider block diagonal matrices $A=(a_{ij})_{1\leq i,j\leq m}$ with entries in $R_n$, where $a_{ij}=0$ whenever $i$ and $j$ belong to different blocks.

There exists an integer $d\geq0$, depending only on $f$ and the partition, with the following property.

Let $g\in R_n^m$ vary in a family whose Taylor coefficients are polynomials in the same finite set of complex parameters. We can choose an integer $s_0\geq2d+3$, independent of the values of the parameters, such that if $s\geq s_0$ is an integer and $h=(h_1,\ldots,h_n)\in R_n^n$ and $A$ as above satisfy
\[
 \ord(h,A)\geq2d+3,\qquad
 (\mathrm{Id}+A)f(z+h)\equiv g(z)\pmod{\m^s},
\]
then there exist $\widetilde h\in R_n^n$ and a matrix $\widetilde A$ of the same block form over $R_n$ such that
\[
 (\mathrm{Id}+\widetilde A)f(z+\widetilde h)=g(z),\qquad
 (\widetilde h,\widetilde A)\equiv(h,A)\pmod{\m^{s-d}}.
\]
\end{proposition}

\begin{proof}
The part of $(\mathrm{Id}+A)f(z+h)$ linear in $h,A$ is
\[
 L(h,A)=\sum_{k=1}^n h_k\frac{\partial f}{\partial z_k}+Af.
\]
Let $T,d$ be given by Proposition~\ref{prop:linear-division} for $L$, where the variables are the entries of $h$ and of the diagonal blocks of $A$. By the assumption on $h,A$ we need only consider the values of the parameters for which $g\equiv f\bmod\m^{2d+3}$.

Consider the auxiliary equation
\[
 (h,A)=T\bigl(g-(\mathrm{Id}+A)f(z+h)+L(h,A)\bigr).
\]
The Taylor expansion of the argument of $T$ in $h,A$ has constant term $g-f$ and no terms of degree one. By \eqref{eq:linear-division}, $\ord T(g-f)\geq d+3$ and $\|T(g-f)\|_r=O(r^{d+3})$.

On the closed ball
\[
 \ord(h,A)\geq d+2,\qquad \|(h,A)\|_r\leq r^{d+2},
\]
the sum of the terms of degree at least two has order at least $2d+4$ in $z$ and norm $O(r^{2d+4})$. Since the Taylor series converges absolutely on a fixed smaller polydisc, taking differences of products gives a Lipschitz constant $O(r^{d+2})$ for this sum. By \eqref{eq:linear-division}, the right hand side has norm $O(r^{d+3})$ and Lipschitz constant $O(r^2)$. Hence for $r>0$ sufficiently small, depending on $g$, it is a contraction of the ball into itself. Denote its fixed point by $(h_*,A_*)$.

If two pairs of order at least $d+2$ agree modulo $\m^j$, the arguments of $T$ agree modulo $\m^{j+d+2}$, since each nonconstant term contains at least two factors from the entries of the pair. By \eqref{eq:linear-division} the right hand sides agree modulo $\m^{j+2}$.

It follows from \eqref{eq:linear-division} that the terms of degree $k$ in $z$ on the right hand side depend polynomially on the coefficients of $g$ of degrees at most $k+d$ and on those of $h,A$ of degrees at most $k-2$. By induction on $k$ the Taylor coefficients of $h_*,A_*$ and hence those of
\[
 (\mathrm{Id}+A_*)f(z+h_*)-g
\]
are restrictions of polynomials in the parameters.

Homogenize the polynomials representing the coefficients of this difference, each to its own degree, using the same additional variable. By \cite[Theorem~1.2.5]{Ga79}, finitely many of them generate the ideal of these homogeneous polynomials in the ring of holomorphic germs at $0$. Write each homogeneous polynomial as a linear combination of these generators and take the homogeneous part of the same degree as the polynomial on the left. Putting the additional variable equal to one, we obtain polynomial identities valid for all values of the parameters.

Choose $s_0\geq2d+3$ such that the terms in $z$ corresponding to the finitely many coefficients so chosen have degrees less than $s_0-d$. Then $s_0$ is independent of the values of the parameters and
\[
 (\mathrm{Id}+A_*)f(z+h_*)\equiv g\pmod{\m^{s_0-d}}
 \quad\Longrightarrow\quad
 (\mathrm{Id}+A_*)f(z+h_*)=g.
\]

Let $s\geq s_0$ and let $h,A$ be as in the statement. We shall modify $h,A$ successively, keeping $(\mathrm{Id}+A)f(z+h)$ unchanged, so that
\[
 (h,A)\equiv(h_*,A_*)\pmod{\m^j},\qquad d+2\leq j\leq s-d.
\]
This holds for $j=d+2$. Suppose that it holds for some $j<s-d$. Put
\[
 (X,B)=(T\circ L)(h,A)-(h,A),
\]
where $X=(X_1,\ldots,X_n)$ is a holomorphic vector field and $B$ is a block diagonal matrix of the same form as $A$. Since $j+1\leq s-d$, we have
\[
 (T\circ L)(h,A)\equiv T\bigl(g-(\mathrm{Id}+A)f(z+h)+L(h,A)\bigr)
 \equiv(h_*,A_*)\pmod{\m^{j+1}}.
\]
Indeed, by \eqref{eq:linear-division} the first congruence holds modulo $\m^{s-d}$. By the induction hypothesis and the estimate for the difference of the right hand sides of the auxiliary equation, the second holds modulo $\m^{j+2}$. Hence
\[
 (X,B)\equiv(h_*-h,A_*-A)\pmod{\m^{j+1}},\qquad \ord(X,B)\geq j.
\]
Since $L\circ T\circ L=L$, we have
\[
 \sum_{k=1}^n X_k\frac{\partial f}{\partial z_k}+Bf=L(X,B)=0.
\]
With $X,B$ fixed, let the column $h(t,z)$ and the $m\times m$ matrix $A(t,z)$ satisfy
\[
 \left\{\begin{aligned}
  \frac{\partial h}{\partial t}(t,z)&=X(z+h(t,z)),\\[4pt]
  \frac{\partial A}{\partial t}(t,z)&=(\mathrm{Id}+A(t,z))B(z+h(t,z)),
 \end{aligned}\right.
\]
with $h(0,z)=h(z)$ and $A(0,z)=A(z)$. We write $h(t)=h(t,z)$ and $A(t)=A(t,z)$.
Since $j\geq2$, the solutions are holomorphic near $0$ for $-1\leq t\leq1$ and have order at least two. The matrices $A(t)$ remain block diagonal. We have
\[
 \frac{d}{dt}\bigl((\mathrm{Id}+A(t))f(z+h(t))\bigr)
 =(\mathrm{Id}+A(t))\left(\sum_{k=1}^n X_k\frac{\partial f}{\partial z_k}+Bf\right)(z+h(t))=0.
\]
Substitution of $z+h(t)$ in $X,B$ leaves their terms of degree $j$ unchanged. Thus $(\dot h(t),\dot A(t))\equiv(X,B)\bmod\m^{j+1}$. Integrating gives
\[
 (h(1),A(1))\equiv(h,A)+(X,B)\equiv(h_*,A_*)\pmod{\m^{j+1}}.
\]
Replacing $h,A$ by $h(1),A(1)$, respectively, we obtain the required congruence for $j+1$. The new pair still has order at least $d+2$.

For $j=s-d$ we get
\[
 (\mathrm{Id}+A_*)f(z+h_*)\equiv g\pmod{\m^{s-d}}.
\]
By the choice of $s_0$ we have $(\mathrm{Id}+A_*)f(z+h_*)=g$. Starting with $(h_*,A_*)$, we solve the same differential equations from $t=1$ to $t=0$ in the reverse order, using at each step the same $X,B$ as before. Each flow preserves the product and, by holomorphic dependence on the initial values, congruences modulo $\m^{s-d}$. This gives the required pair $(\widetilde h,\widetilde A)$.
\end{proof}

\Needspace{12\baselineskip}
We shall deduce from Proposition~\ref{prop:normal-solution} that two finite families of ideals in $R_n$ are biholomorphically equivalent if they are equivalent modulo a sufficiently high power of $\m$. The estimate below will allow us to preserve a prescribed jet of the change of coordinates in the proof of Theorem~\ref{thm:siu-saturation}. For a related result on formal equivalences of families of ideals, see Zaitsev~\cite[Theorem~5.1~\mbox{(iii)}]{Za11}.

\begin{theorem}\label{thm:finite-lift}
Let $I_i,J_i\subseteq R_n$, $1\leq i\leq l$, be two finite families of ideals. There exist integers $d\geq0$ and $s_0\geq d+2$, depending only on these families, such that for every integer $s\geq s_0$ and every $F_s\in\Bih(\C^n,0)$ satisfying
\[
 I_i+\m^s=F_s^*J_i+\m^s\qquad(1\leq i\leq l)
\]
there exists $F\in\Bih(\C^n,0)$ such that
\[
 I_i=F^*J_i\quad(1\leq i\leq l),\qquad
 F\equiv F_s\pmod{\m^{s-d}}.
\]
In particular, for any integer $r\geq2$, taking $s=\max\{s_0,r+d\}$ gives $F\equiv F_s\bmod\m^r$.
\end{theorem}

\begin{proof}
Choose columns $f,g\in R_n^m$ with a common partition into $l$ blocks. In the $i$-th block take zeros followed by generators of $J_i$ for $f$ and generators of $I_i$ followed by zeros for $g$, using disjoint positions for the two sets of generators. For the zero ideal take the generator $0$.

Take $d$ as in Proposition~\ref{prop:normal-solution} for $f$. Let $K,H$ be a polynomial map fixing $0$ and a block diagonal polynomial matrix, both of degree at most $2d+2$. The Taylor coefficients of $H(g\circ K)$ are polynomials in those of $K,H$. Take $s_0$ as in Proposition~\ref{prop:normal-solution} for this family.

Let $s\geq s_0$ and $F_s$ be as above. For some invertible block diagonal matrix $B$ over $R_n$ we have
\[
 g\equiv B(f\circ F_s)\pmod{\m^s}.
\]
Indeed, modulo $\m^s$, in each block of $f\circ F_s$ we add linear combinations of the last entries to the zero entries to obtain the generators of $I_i$. We then subtract linear combinations of these generators from the last entries to make them zero. Both operations are invertible.

Take for $K$ the Taylor polynomial of $F_s^{-1}$ through degree $2d+2$ and for $H$ that of the pointwise inverse of $B\circ K$ through the same degree. Then $K$ is biholomorphic at $0$, $H(0)$ is invertible and
\[
 \begin{gathered}
 F_s\circ K\equiv\mathrm{id},\qquad H(B\circ K)\equiv\mathrm{Id}
 \pmod{\m^{2d+3}},\\
 H(B\circ K)(f\circ F_s\circ K)\equiv H(g\circ K)\pmod{\m^s}.
 \end{gathered}
\]
By Proposition~\ref{prop:normal-solution} there exist $\widetilde h,\widetilde A$, with $\widetilde A$ of the same block form as $B$, such that
\[
 \begin{gathered}
 (\mathrm{Id}+\widetilde A)f(z+\widetilde h)=H(g\circ K),\\
 \mathrm{id}+\widetilde h\equiv F_s\circ K,\qquad
 \mathrm{Id}+\widetilde A\equiv H(B\circ K)\pmod{\m^{s-d}}.
 \end{gathered}
\]
Put
\[
 F=(\mathrm{id}+\widetilde h)\circ K^{-1}.
\]
Since $K^{-1}(0)=0$ and $H^{-1}$ is holomorphic, we get
\[
 g\circ K=H^{-1}(\mathrm{Id}+\widetilde A)(f\circ F\circ K),\qquad
 F\equiv F_s\pmod{\m^{s-d}}.
\]
As $s-d\geq2$, $F$ is biholomorphic at $0$ and $\mathrm{Id}+\widetilde A$ is invertible. Hence $I_i=F^*J_i$ for $1\leq i\leq l$.
\end{proof}

\subsection{Variation of the reference ideal and Borel measurability}\label{sec:reference-variation}

\begin{lemma}\label{lem:zariski-extrema}
Let $\chi$ be a bounded real-valued function on a nonempty complex Grassmannian, upper semicontinuous in the Zariski topology. Then $\chi$ takes at most countably many values and attains its supremum on every nonempty subset of the Grassmannian. Moreover, $\chi$ assumes its minimum outside a countable union of proper Zariski closed subsets.
\end{lemma}

\begin{proof}
Let $S$ be a nonempty subset of the Grassmannian and put $s=\sup_{V\in S}\chi(V)$. On the compact Grassmannian each analytic set has finitely many irreducible components. A proper analytic subset of an irreducible component has smaller dimension. Thus by induction on dimension the decreasing sequence of closed sets
\[
 \{V:\chi(V)\geq s-1/k\},\qquad k\geq1,
\]
is stationary. Each of these sets meets $S$. Hence their intersection $\{V:\chi(V)\geq s\}$ also meets $S$.

For each value $a$ of $\chi$ with $a>\inf\chi$, apply the above assertion to $\{V:\chi(V)<a\}$. We obtain a largest value of $\chi$ strictly less than $a$. The open intervals between these two values are pairwise disjoint as $a$ varies. Since each contains a rational number, $\chi$ takes at most countably many values.

Finally, each of the sets
\[
 \{V:\chi(V)\geq\inf\chi+1/k\},\qquad k\geq1,
\]
is a proper Zariski closed subset of the Grassmannian. Since the Grassmannian is connected, each of these analytic sets has measure zero in local coordinates. Outside their union we have $\chi=\inf\chi$.
\end{proof}

\begin{lemma}\label{siq0:atomenergy5}
Let $Y$ be a coordinate ball in $\C^d$ and $B$ the ball of radius $R>0$ centered at $0$ in $\C^n$. Let $\psi$ be psh on a neighborhood of $\overline B\times Y$, nonpositive on $B\times Y$, and suppose that
\[
 \psi(z,y)=c\log(\|z\|/R)
\]
on an inner collar of $\partial B$ for all $y\in Y$, where $c>0$. Assume that $\psi_y=\psi(\cdot,y)$ is locally bounded on $B\setminus\{0\}$ for each $y\in Y$ and that $e^\psi$ is locally Lipschitz in $y$, uniformly in $z\in B$. For $t<0$ put
\[
 \psi_{y,t}=\max(\psi_y,t),\qquad
 E(y,t)=\int_B \psi_{y,t}(dd^c \psi_{y,t})^n.
\]
Then the function $\varphi(y,x)=E(y,\log|x|)$, defined on $Y\times\{0<|x|<1\}$, extends to a psh function in a neighborhood of $Y\times\{0\}$ and
\begin{equation}\label{siq0:atomLelong5}
 \nu(\varphi,(y,0))=e_n(\psi_y).
\end{equation}
\end{lemma}

\begin{proof}
For $t<-1$, the functions $\psi_{y,t}$ coincide with $c\log(\|z\|/R)$ on a fixed neighborhood of $\partial B$ in $B$. By Stokes' formula, replacing each potential in a mixed Monge--Amp\`{e}re product by a bounded truncation of $c\log(\|z\|/R)$ agreeing with it near $\partial B$ does not change the total mass. Since the truncated logarithm has total mass $c^n$, every mixed Monge--Amp\`{e}re product of $n$ such functions has total mass $c^n$.

Since $\psi_{y,t}\in\mathcal E_0(B)$ and $\psi_{y,t}\downarrow \psi_y$ as $t\to-\infty$, it follows that $\psi_y\in\mathcal F(B)$. All the measures $(dd^c\psi_{y,t})^n$, $t<-1$, vanish on the same collar. Hence by the convergence theorem in \cite[Theorem~4.5]{Ce04} the total mass of $\psi_y$ is also $c^n$. By locality on the plurifine open set $\{\psi_y>t\}$ \cite[Theorem 1.1]{siq-LP16}, we obtain
\begin{equation}\label{siq0:energyid5}
 E(y,t)=\int_B \psi_{y,t}(dd^c \psi_y)^n.
\end{equation}
Indeed, the two measures agree on $\{\psi_y>t\}$ and have the same total mass. They therefore have the same mass on the complement, where $\psi_{y,t}=t$. It follows that $E(y,t)$ is increasing in $t$. Since $0\leq\psi_{y,t}/t\leq1$ and
\[
 \lim_{t\to-\infty}\frac{\psi_{y,t}}{t}=\mathbf 1_{\{\psi_y=-\infty\}},
\]
by the dominated convergence theorem we have
\[
 \lim_{t\to-\infty}\frac{E(y,t)}{t}=e_n(\psi_y).
\]
Here we use the fact that $\{\psi_y=-\infty\}\subseteq\{0\}$ and that, if $\psi_y(0)>-\infty$, then $e_n(\psi_y)=0$ by plurifine locality and \cite[Theorem~6.9]{BT82}.

Let $u,v$ be bounded psh functions which coincide with $c\log(\|z\|/R)$ near $\partial B$. Since $u-v$ has compact support in $B$, by integration by parts we have
\[
 \int_B u(dd^c u)^n-\int_B v(dd^c v)^n
 =\sum_{j=0}^n\int_B(u-v)(dd^c u)^j\wedge(dd^c v)^{n-j}.
\]
The identity follows from the smooth case by regularizing $u$ and $v$ with the same smooth radial kernel at radii decreasing to zero. Since the regularizations coincide on a fixed collar of $\partial B$ (where they are defined), we may pass to the limit on a fixed compact subset of $B$ by \cite[Theorem~2.1]{BT82} and \cite[Chapter~III, Theorem~3.7(a)]{De12}.

On each relatively compact ball in $Y$, let $c_1$ be a Lipschitz constant for $e^\psi$ in $y$, uniform in $z\in B$. Since $s\mapsto\log\max(s,e^t)$ is $e^{-t}$-Lipschitz on $[0,\infty)$, we have
\[
 |\psi_{y,t}-\psi_{y',t}|\leq c_1 e^{-t}\|y-y'\|.
\]
Applying the preceding identity to $\psi_{y,t}$ and $\psi_{y',t}$ and using the fact that each mixed measure has total mass $c^n$, we obtain
\begin{equation}\label{siq0:ELip5}
 |E(y,t)-E(y',t)|\leq(n+1)c^nc_1 e^{-t}\|y-y'\|.
\end{equation}
Also, by \eqref{siq0:energyid5}, $|E(y,t)-E(y,t')|\leq c^n|t-t'|$.

On $0<|x|<e^{-1}$ the function $\widetilde\psi(z,y,x)=\max(\psi(z,y),\log|x|)$ is locally bounded and psh. Let $\pi(z,y,x)=(y,x)$ and denote integration over the $z$-fibers by $\pi_*$. Let $\chi$ be a smooth function with compact support in $B$ which equals one outside the collar. The integral involving $1-\chi$ is independent of $y,x$. If $\widetilde\psi$ is smooth, then
\[
 dd^c\varphi
 =dd^c\pi_*\bigl(\chi \widetilde\psi(dd^c \widetilde\psi)^n\bigr)
 =\pi_*\bigl(\chi(dd^c \widetilde\psi)^{n+1}\bigr)
 =\pi_*\bigl((dd^c \widetilde\psi)^{n+1}\bigr)\geq0.
\]
Indeed, near $\partial B$ the function $\widetilde\psi$ depends only on $z$. Hence the terms containing derivatives of $\chi$ vanish, as does $(dd^c \widetilde\psi)^{n+1}$ there.

For the general case, we regularize $\widetilde\psi$ by radial convolution on relatively compact subsets of $B\times Y\times\{0<|x|<e^{-1}\}$. The regularizations decrease to $\widetilde\psi$ and depend only on $z$ on a smaller collar containing the support of $d\chi$. By \cite[Chapter~III, Theorem~3.7]{De12}, the corresponding products converge on the product domain and on each fiber. By the Chern--Levine--Nirenberg inequality, the fiber integrals involving $\chi$ are locally uniformly bounded. Hence, by the dominated convergence theorem, the above equality holds in the sense of distributions.

By \eqref{siq0:energyid5} and \eqref{siq0:ELip5}, $\varphi$ is continuous on $Y\times\{0<|x|<e^{-1}\}$. Thus $\varphi$ is psh there. Since $\varphi\leq0$, it extends as a psh function across $x=0$.

Fix $y_0\in Y$. By the maximum principle in $x$ and \eqref{siq0:ELip5}, for $r>0$ sufficiently small we have
\[
 \begin{aligned}
 E(y_0,\log r)
 &\leq\sup\{\varphi(y,x):\|y-y_0\|\leq r,\ |x|\leq r\}\\
 &=\sup\{E(y,\log r):\|y-y_0\|\leq r\}\\
 &\leq E(y_0,\log r)+(n+1)c^nc_1.
 \end{aligned}
\]
Hence, by the equivalence of norms,
\[
 \nu(\varphi,(y_0,0))
 =\lim_{r\to0}\frac{E(y_0,\log r)}{\log r}
 =e_n(\psi_{y_0}).
\]
\end{proof}

\begin{theorem}\label{lem:zariski-mass}
Let $u$ be a psh germ at $0\in\C^n$ and let $b>0$. For all integers $\ell\geq2$ and $0\leq k\leq\dim H_\ell$, the function
\[
 V\longmapsto e_n\bigl(\max(bu,\varphi_{I_\ell(V)})\bigr),
 \qquad V\in\Gr(k,H_\ell),
\]
is upper semicontinuous in the Zariski topology. It takes at most countably many values and attains its supremum on every nonempty subset of $\Gr(k,H_\ell)$. Moreover, it attains its minimum outside a countable union of proper Zariski closed subsets.

In particular, the supremum defining $e^{(\ell,k,j)}(bu)$ is attained.
\end{theorem}

\begin{proof}
For $k=0$ or $k=\dim H_\ell$, the assertion follows from \eqref{eq:reference-pullback}. Assume that $0<k<\dim H_\ell$.

Let $Y$ be a relatively compact ball in a standard affine chart of $\Gr(k,H_\ell)$ and let $V_y$ be the subspace corresponding to $y\in Y$. We can choose a basis of $V_y$ depending holomorphically on $y$ near $\overline Y$. Denote by $f_y$ the tuple of its polynomial representatives of degree at most $\ell-1$.

After subtracting a constant from $u$, we may assume that $bu\leq-1$ near $0$. Let $B$ be the ball of radius $R>0$ centered at $0$ and put
\[
 \psi(z,y)=\max\bigl(bu(z),\log\|f_y(z)\|,
 \ell\log\|z\|,(\ell+1)\log(\|z\|/R)\bigr).
\]
Since $f_y(0)=0$ for every $y\in\overline Y$, we may choose $R$ so that the first three terms are at most $-1$ on $\overline B\times Y$. Thus $\psi$ is psh near $\overline B\times Y$ and coincides with $(\ell+1)\log(\|z\|/R)$ on a fixed collar of $\partial B$. Near $0$ we have
\[
 (\ell+1)\log(\|z\|/R)\leq\ell\log\|z\|.
\]
Moreover, $e^\psi$ is uniformly Lipschitz in $y$ on $B$, since $\|f_y(z)\|$ has this property. By \eqref{eq:reference} and Lemma~\ref{siq0:atomenergy5}, the function $\varphi$ constructed from $\psi$ satisfies $e_n\bigl(\max(bu,\varphi_{I_\ell(V_y)})\bigr)=\nu(\varphi,(y,0))$. By Siu's theorem (see \cite{Si74} and \cite[Corollary~6.5]{Dem}), the restriction of each upper level set of the Lelong number to $x=0$ is analytic. The mass is independent of the choice of lifts, so these sets define analytic subsets of the projective Grassmannian. By Chow's theorem \cite[Chapter~II, Theorem~8.10]{De12}, these subsets are algebraic.

As the mass takes values in $[0,\ell^n]$, the assertions about its range and extrema follow from Lemma~\ref{lem:zariski-extrema}. If $F^*$ induces $\sigma\in G_\ell$, then $F^*I_\ell(V)=I_\ell(\sigma V)$ by the definition of $I_\ell(V)$. Since every $\sigma\in G_\ell$ is induced by a biholomorphic germ, by \eqref{eq:reference-pullback} we have
\[
 e^{(\ell,k,j)}(bu)=\sup_{V\in G_\ell U_{\ell,k,j}}
 e_n\bigl(\max(bu,\varphi_{I_\ell(V)})\bigr).
\]
By the preceding assertion, this supremum is attained, and hence so is the supremum in \eqref{eq:Lambda}.
\end{proof}

\begin{theorem}\label{thm:borel-invariants}
Let $B$ be a ball centered at $0$ in $\C^n$. We endow $\PSH(B)$ with the $L^1_{\mathrm{loc}}(B)$ topology. For all admissible parameters, the functions
\[
 u\longmapsto e^{(a)}(u),\qquad
 u\longmapsto e^{(\ell,k,j)}(bu)
\]
are Borel. In particular, $u\mapsto\mathscr M(u)$ is Borel for the product topology.

The set of functions in $\PSH(B)$ whose germs belong to $\mathcal B_n$ is Borel. For $n\geq2$, $c>1$ and $M\in\mathbb R$, the same holds for the set of functions whose germs belong to $\mathcal C_c(g)$ and satisfy $e_n(u)=M$.
\end{theorem}

\begin{proof}
Since $\PSH(B)$ is a closed subset of $L^1_{\mathrm{loc}}(B)$, it is a Polish space.

Let $a>0$. We first prove that $w\mapsto e_n(w)$ is Borel on $\{w\in\PSH(B):w\geq ag\}$. Let $B'\Subset B$ be a concentric ball and let $w_m$ be the regularizations of $w$ by convolution with a fixed nonnegative smooth radial kernel of integral one at radii decreasing to zero. Then $w_m\downarrow w$ on $B'$ and $w\mapsto w_m$ is continuous from $L^1_{\mathrm{loc}}(B)$ to $C^\infty(B')$.

Choose $\chi_p\in C^\infty_c(B')$ such that $0\leq\chi_p\leq1$ and $\chi_p\downarrow\mathbf 1_{\{0\}}$. Since $w\geq ag$, after subtracting a common constant from $w$ and $w_m$, by \cite[Theorem~4.5]{Ce04}, we have
\[
 e_n(w)=\lim_{p\to\infty}\lim_{m\to\infty}
 \int_{B'}\chi_p(dd^c w_m)^n.
\]
Thus $w\mapsto e_n(w)$ is Borel. Taking $w=\max(u,ag)$, we obtain the assertion for $e^{(a)}$.

Fix a Hermitian inner product on $H_\ell$ and take an orthonormal basis of $V$ in the definition of $u_V$. Then
\[
 e^{u_V(z)}
 =\max\{|f(z)|:f\in V,\ \|f\|_{H_\ell}\leq1\}
\]
is continuous in $(V,z)$. Hence, by the dominated convergence theorem, the map $V\longmapsto\max(u_V,\ell g)$ is continuous in $L^1_{\mathrm{loc}}(B)$. Thus $(u,V)\mapsto\max(bu,u_V,\ell g)$ is continuous. By \eqref{eq:reference} and comparison, we have
\[
 e_n\bigl(\max(bu,\varphi_{I_\ell(V)})\bigr)
 =e_n\bigl(\max(bu,u_V,\ell g)\bigr).
\]
Consequently, the function $(u,V)\longmapsto e_n\bigl(\max(bu,\varphi_{I_\ell(V)})\bigr)$ is Borel on $\PSH(B)\times\Gr(k,H_\ell)$.

Choose the $\chi_p$ above equal to one near $0$. For $w_V=\max(bu,u_V,\ell g)$ put
\[
 M_p(u,V)=\int_{B'}\chi_p(dd^c w_V)^n .
\]
These functions are Borel in $u$ by the same regularization argument. For fixed $u$ they are continuous in $V$. Indeed, if $V_s\to V$, then $w_{V_s}\to w_V$ uniformly on compact subsets of $B'\setminus\{0\}$. Integration by parts gives
\[
 M_p(u,V_s)-M_p(u,V)=
 \int_{B'}(w_{V_s}-w_V)\,dd^c\chi_p\wedge
 \sum_{i=0}^{n-1}(dd^cw_{V_s})^i\wedge(dd^cw_V)^{n-1-i}.
\]
One may first truncate both weights from below at $-q$ and then let $q\to\infty$. On a neighborhood of $\operatorname{supp}dd^c\chi_p$ the weights are uniformly bounded and the truncations agree with the weights for large $q$. The right hand side tends to zero by the Chern--Levine--Nirenberg inequality.

Exhaust the nonempty open set $G_\ell U_{\ell,k,j}$ by increasing nonempty compact sets $K_i$ and choose a countable dense set $D_i$ in each $K_i$. Since $M_p(u,V)\downarrow e_n(w_V)$, we have
\[
 e^{(\ell,k,j)}(bu)=\sup_i\lim_{p\to\infty}\sup_{V\in D_i}M_p(u,V).
\]
Indeed, by continuity, $\sup_{V\in D_i}M_p(u,V)=\max_{V\in K_i}M_p(u,V)$. For a decreasing sequence of continuous functions on a compact set the maxima decrease to the maximum of the limit, by intersection of nested compact upper level sets. This proves the Borel assertion.

For $t>0$ we show that $\{u\in\PSH(B):d(u)<t\}$ is a countable union of closed sets. Since $\mathcal B_n$ is the closure of the germs with analytic singularities with respect to $\delta$, we have $d(u)<t$ if and only if $\delta(u,a\log\|f\|)<t$ for some $a>0$ and some nonzero tuple $f$ of holomorphic germs. Let $B_r\Subset B$ be a concentric ball of positive rational radius and let $m$ be a positive integer. Consider all triples $(a,f,h)$ such that
\[
 \begin{gathered}
 m^{-1}\leq a\leq m,\qquad
 f\in\mathcal O(B_r,\C^m),\qquad
 \sup_{B_r}\|f\|\leq m,\qquad \sup_{B_{r/2}}\|f\|\geq m^{-1},\\
 h\in\PSH^-(B_r),\qquad \int_{B_r}|h|\,dV_{2n}\leq m .
 \end{gathered}
\]
By Montel's theorem, the compactness theorem for psh functions and Fatou's lemma, these triples form a compact space for the usual topology in $a$, locally uniform convergence in $f$ and $L^1_{\mathrm{loc}}$ convergence in $h$. Moreover, $f\mapsto\log\|f\|$ is continuous in $L^1_{\mathrm{loc}}(B_r)$. Indeed, if $f_j\to f$ locally uniformly, then $\log\|f_j\|\leq\log m$ and $\log\|f_j\|\to\log\|f\|$ locally uniformly outside $\{f=0\}$. Since $f\not\equiv0$, the assertion follows from the compactness theorem for psh functions.

By the upper semicontinuity of the Lelong number, the triples $(a,f,h)$ satisfying $\nu(h,0)<t$ form an open subset of the above compact metric space and hence a $\sigma$-compact set. The conditions
\[
 u+h\leq a\log\|f\|,\qquad
 a\log\|f\|+h\leq u\quad\text{on }B_r
\]
are closed in $(u,a,f,h)$, since the inequalities may be checked almost everywhere. Writing the set of such triples as a countable union of compact sets and projecting onto $\PSH(B)$, we obtain a countable union of closed sets. Taking the union over $r,m$, we obtain $\{u\in\PSH(B):d(u)<t\}$. Indeed, it suffices to shrink the ball, increase $m$ and adjoin zero components to $f$ if necessary. Thus the set of functions whose germs belong to $\mathcal B_n$ is Borel since
\[
 u\in\mathcal B_n\quad\Longleftrightarrow\quad d(u)=0.
\]

Similarly, the set of functions whose germs belong to $\mathcal L_c$ is the countable union of the closed sets
\[
 \{u\in\PSH(B):u\geq cg-m\text{ on }B_r\}.
\]
For $u\in\mathcal L_c$ we have $e_n(u)=e^{(c)}(u)$. Moreover, for $n\geq2$, by Theorem~\ref{thm:jet-multiplier-g} below,
\[
 u\in\mathcal C(g)\quad\Longleftrightarrow\quad
 \nu(u,0)\geq1\quad\text{and}\quad e^{(2,n-1,0)}(u)=1.
\]
This proves the last assertion.
\end{proof}

\begin{theorem}\label{thm:jet-multiplier-g}
Let $n\geq2$. For every psh germ $u$ we have
\[
 u\in\mathcal C(g)
 \quad\Longleftrightarrow\quad
 \nu(u,0)\geq1\quad\text{and}\quad
 e^{(2,n-1,0)}(u)=1.
\]
\end{theorem}

\begin{proof}
For $V\in\Gr(n-1,H_2)$ put $w_V=\max(u,\varphi_{I_2(V)})$. By \eqref{eq:reference-pullback}, a change of coordinates replaces $V$ by a subspace of the same dimension. As $U_{2,n-1,0}=\Gr(n-1,H_2)$, we have
\[
 e^{(2,n-1,0)}(u)=\sup_{V\in\Gr(n-1,H_2)}e_n(w_V).
\]
On almost every hyperplane through $0$ the restrictions of a basis of $V$ are linearly independent. Hence the restrictions of $\varphi_{I_2(V)}$ and $g$ to such a hyperplane are equivalent. By \eqref{eq:fiber-crofton}, $e_{n-1}(\varphi_{I_2(V)})=1$.

For every $V$ we have $w_V\in\mathcal L_2$. If $\nu(u,0)\geq1$, then $u\leq w_V\leq g+O(1)$. Let $u\in\mathcal C(g)$. By Lemma~\ref{lem:multiplier-sandwich}, $\nu(u,0)=1$. Hence $w_V\in\mathcal C(g)$. By comparison and Lemma~\ref{lem:mixed-divisorial-tests}, we have
\[
 1\leq e_n(w_V)
 \leq\mathrm{MA}_0(w_V,\varphi_{I_2(V)}^{[n-1]})
 =e_{n-1}(\varphi_{I_2(V)})=1.
\]
Thus $e^{(2,n-1,0)}(u)=1$.

Conversely, assume that $\nu(u,0)\geq1$ and $e^{(2,n-1,0)}(u)=1$. Since $\max(w_V,g)\simeq g$, by \eqref{siq0:bounds} we get $\delta(w_V,g)^n\leq e_n(w_V)-1\leq0$.

Let $\pi$ be the blowup of $0$. For each point $\xi$ of the exceptional divisor, let $V$ be the space of linear forms vanishing in the direction $\xi$. Choose coordinates so that $\xi$ corresponds to the last coordinate axis. Then $I_2(V)=(z_1,\ldots,z_{n-1})+\m^2$. In local coordinates $y$ centered at $\xi$ we have $\pi(y)=(y_ny_1,\ldots,y_ny_{n-1},y_n)$. Hence the pullback ideal $(y_ny_1,\ldots,y_ny_{n-1},y_n^2)$ has order two at $\xi$. By \eqref{eq:pullback-distance-bound},
\[
 1=\nu(g\circ\pi,\xi)=\nu(w_V\circ\pi,\xi)=\min\bigl(\nu(u\circ\pi,\xi),2\bigr).
\]
Thus $\nu(u\circ\pi,\xi)=1$ at every point of the exceptional divisor. Since $u\leq g+O(1)$ and $g\circ\pi=\log|y_n|+O(1)$, the function $u\circ\pi-\log|y_n|$ extends as a psh function across $\{y_n=0\}$ and has Lelong number zero at each point of this set. By Skoda's integrability theorem \cite{Sk72}, for every $s>0$ the function $e^{2s(g-u)\circ\pi}$ is locally integrable near the exceptional divisor. By compactness of $\pi^{-1}(0)$ and a change of variables, $e^{2s(g-u)}$ is integrable near $0$. Since $u\leq g+O(1)$, Lemma~\ref{lem:multiplier-sandwich} gives $u\in\mathcal C(g)$.
\end{proof}

\begin{proposition}\label{prop:borel-pair-distance}
Let $B$ be a ball centered at $0$ in $\C^n$. For every $t>0$, the sets
\[
 \{(u,v)\in\PSH(B)^2:\delta(u,v)<t\},\qquad
 \{(u,v)\in\PSH(B)^2:\rho(u,v)<t\}
\]
are countable unions of closed sets for the $L^1_{\mathrm{loc}}$ topology. In particular, the relations $\delta=0$ and $\rho=0$ are Borel.
\end{proposition}

\begin{proof}
Let $r>0$ be rational with $B_r\Subset\tfrac12 B$ and let $m$ be a positive integer. Consider all pairs $(F,h)$ such that
\[
 \begin{gathered}
 F\in\mathcal O(B_r,\C^n),\qquad F(0)=0,\qquad
 F(B_r)\subseteq\tfrac12\overline B,\qquad
 |\det DF(0)|\geq m^{-1},\\
 h\in\PSH^-(B_r),\qquad
 \int_{B_r}|h|\,dV_{2n}\leq m.
 \end{gathered}
\]
As in the proof of Theorem~\ref{thm:borel-invariants}, these pairs form a compact space and those satisfying $\nu(h,0)<t$ form a $\sigma$-compact subset. By the proof of Lemma~\ref{lem:polar-generic-orders}, $(v,F)\mapsto v\circ F$ is continuous in $L^1_{\mathrm{loc}}(B_r)$. Thus the conditions
\[
 u+h\leq v\circ F,\qquad
 v\circ F+h\leq u\quad\text{on }B_r
\]
are closed in $(u,v,F,h)$. Hence the projection onto $\PSH(B)^2$ corresponding to $\nu(h,0)<t$ is a countable union of closed sets. Taking the union over $r,m$, we obtain $\{\rho<t\}$. Taking $F=\mathrm{id}$, we obtain $\{\delta<t\}$.
\end{proof}

\subsection{Approximation defects and jet masses}
\label{intro:plane}\label{sec:minimum-jet-tests}

Let $n\geq2$ and let $c\geq2$ be an integer. For a psh germ $w$ put $w_c=\max(w,cg)$. For $u\in\mathcal L_c$ put
\[
 R_c(u)=\inf_{v\in\mathcal B_{n,c}}D_{\mathrm{at}}(u,v).
\]
Thus $R_c(u)^{1/n}$ is the $d_{\mathrm{at}}$-distance from $u$ to $\mathcal B_{n,c}$.

\leavevmode\phantomsection\label{proof:reference-bound}%
Since $\m^\ell\subseteq I_\ell(V)$, we have
\[
 e(I_\ell(V))=e_n\bigl(\max(\ell g,\varphi_{I_\ell(V)})\bigr).
\]
By Theorem~\ref{lem:zariski-mass}, this is an integer-valued upper semicontinuous function of $V$. Thus for each $V_0\in\Gr(k,H_\ell)$ we have
\[
 e(I_\ell(V))\leq e(I_\ell(V_0))
 \qquad\text{for all }V\text{ sufficiently close to }V_0.
\]

For $i=(m,k,j)$, $m\geq1$, we use the normalization of Section~\ref{sec:two-saturations}. Put $h_V=m^{-1}\varphi_{I_{mc}(V)}$ for $V\in\Gr(k,H_{mc})$. The reference weights for $i$ are $h_V\circ F$, where $V\in U_{mc,k,j}$ and $F\in\Bih(\C^n,0)$. We have $m^{-n}\leq\Lambda_{c,i}(cg)\leq c^n$. We shall prove that
\begin{equation}\label{eq:jet-defect}
 R_c(u)=\inf_i\big(e^{(c)}(u)+\Lambda_{c,i}(cg)-2\Lambda_{c,i}(u)\big).
\end{equation}
We also denote by $R_c$ the function defined by \eqref{eq:jet-defect} on $\mathscr M(\mathcal L_c)$, endowed with the product topology.

\begin{proposition}\label{prop:jet-defect}
Let $u\in\mathcal L_c$. Then \eqref{eq:jet-defect} holds and
\begin{equation}\label{eq:jet-defect-distance}
 d(u)^n\leq R_c(u)\leq nc^{n-1}d(u),
\end{equation}
where $d$ is the approximation defect of Section~\ref{intro:deficit}. Moreover, $R_c$ is upper semicontinuous on $\mathscr M(\mathcal L_c)$ and
\[
 R_c(u)=0\quad\Longleftrightarrow\quad u\in\mathcal B_n
 \quad\Longleftrightarrow\quad e_n(u)=\tilde e_n(u).
\]
\end{proposition}

\begin{proof}
Every germ $h_V\circ F$ belongs to $\mathcal B_{n,c}$. We first show that the germs $h_V$ are dense in $\mathcal B_{n,c}$ with respect to $\delta$. Let $v\in\mathcal B_{n,c}$. By Theorem~\ref{lem:aa-multiplier-approx}, $\delta(D_mv,v)\to0$. Since $v\geq cg-O(1)$, we have $\m^{mc}\subseteq\mathcal J(mv)$. If $\mathcal J(mv)$ is proper, then $D_mv\simeq h_V$ for $V=[\mathcal J(mv)]_{mc}$. Otherwise we replace $D_mv$ by $g/m$, corresponding to $V=H_{mc}$. Since $\delta(0,g/m)=1/m$, the density follows.

By \eqref{siq0:bounds} and the triangle inequality for $d_{\mathrm{at}}$, $D_{\mathrm{at}}(u,\cdot)$ is continuous on $\mathcal L_c$ with respect to $\delta$. Hence
\[
 R_c(u)=\inf_{m,V}D_{\mathrm{at}}(u,h_V),
\]
where $m\geq1$ and $V$ runs through the subspaces of $H_{mc}$.

Fix $i=(m,k,j)$. By \eqref{eq:reference-pullback} and Theorem~\ref{lem:zariski-mass}, choose $V\in U_{mc,k,j}$ and $F\in\Bih(\C^n,0)$ such that $\Lambda_{c,i}(u)=e_n(\max(u,h_V\circ F))$. Since $e_n(h_V\circ F)\leq\Lambda_{c,i}(cg)$ and $e_n(u)=e^{(c)}(u)$, we have
\[
 R_c(u)\leq D_{\mathrm{at}}(u,h_V\circ F)
 \leq e^{(c)}(u)+\Lambda_{c,i}(cg)-2\Lambda_{c,i}(u).
\]

Conversely, let $m\geq1$ and $V_0\in\Gr(k,H_{mc})$. Choose a basic neighborhood $U_{mc,k,j}$ of $V_0$ on which $e(I_{mc}(V))\leq e(I_{mc}(V_0))$. For $i=(m,k,j)$ we then have $\Lambda_{c,i}(cg)=e_n(h_{V_0})$. Taking $V=V_0$ and $F=\mathrm{id}$ in the definition of $\Lambda_{c,i}(u)$, we obtain
\[
 e^{(c)}(u)+\Lambda_{c,i}(cg)-2\Lambda_{c,i}(u)
 \leq D_{\mathrm{at}}(u,h_{V_0}).
\]
Taking the infimum over $i$ on the left and then over $m,V_0$ on the right proves \eqref{eq:jet-defect}.

By Lemma~\ref{lem:mixed-divisorial-tests}, $w_c\in\mathcal B_{n,c}$ for every $w\in\mathcal B_n$. Since $u_c\simeq u$, \eqref{eq:maximum-contraction} gives $\delta(u,w_c)=\delta(u_c,w_c)\leq\delta(u,w)$. Thus the infimum defining $d(u)$ may be taken over $\mathcal B_{n,c}$, and \eqref{eq:jet-defect-distance} follows from \eqref{siq0:bounds}.

By \eqref{eq:jet-defect}, $R_c$ is the infimum of continuous functions and hence is upper semicontinuous. By \eqref{eq:jet-defect-distance} and the closedness of $\mathcal B_n$, we have $R_c(u)=0$ if and only if $u\in\mathcal B_n$. The last equivalence follows from Proposition~\ref{prop:minimum-rigidity}.
\end{proof}

\begin{proposition}\label{prop:sharp-defect}
Let $n\geq2$ and $u\in\mathcal L_c$, where $c\geq2$ is an integer. Then
\begin{equation}\label{eq:sharp-defect}
 \frac{e_n(u)-\tilde e_n(u)}{n-1}\leq R_c(u)\leq e_n(u)-\tilde e_n(u).
\end{equation}
For each fixed $c$ both constants are optimal. Moreover,
\begin{equation}\label{eq:add-defect}
 R_c(u)\geq e_n(u)-\frac{2^n(n-1)^{n-1}}{n^n}\tilde e_n(u).
\end{equation}
\end{proposition}

\begin{proof}
Choose a representative of $A(u)$ in $\mathcal B_{n,c}$ as in Corollary~\ref{siq0:proj2} and let $v\in\mathcal B_{n,c}$. By the comparison principle, Lemma~\ref{lem:mixed-divisorial-tests} and \eqref{eq:holder-cegrell}, we have
\begin{equation}\label{eq:mixed-defect}
 e_n\big(\max(u,v)\big)\leq \mathrm{MA}_0(u,v^{[n-1]})=\mathrm{MA}_0(A(u),v^{[n-1]})
 \leq \tilde e_n(u)^{1/n}e_n(v)^{(n-1)/n}.
\end{equation}

By \eqref{eq:mixed-defect} and the arithmetic--geometric mean inequality, $n e_n\big(\max(u,v)\big)\leq \tilde e_n(u)+(n-1)e_n(v)$. Hence
\[
 (n-1)D_{\mathrm{at}}(u,v)\geq e_n(u)-\tilde e_n(u)+(n-2)\big(e_n(u)-e_n\big(\max(u,v)\big)\big)\geq e_n(u)-\tilde e_n(u).
\]
Taking the infimum over $v\in\mathcal B_{n,c}$, we obtain the lower bound in \eqref{eq:sharp-defect}. By \eqref{eq:min-rigidity}, $R_c(u)\leq D_{\mathrm{at}}(u,A(u))=e_n(u)-\tilde e_n(u)$. By the weighted arithmetic--geometric mean inequality
\[
 2\tilde e_n(u)^{1/n}e_n(v)^{(n-1)/n}
 \leq\frac{2^n(n-1)^{n-1}}{n^n}\tilde e_n(u)+e_n(v).
\]
Combining this with \eqref{eq:mixed-defect} and taking the infimum over $v\in\mathcal B_{n,c}$ gives \eqref{eq:add-defect}.

We now prove the optimality of the constants in \eqref{eq:sharp-defect}. For $0<d<c$, Corollary~\ref{siq0:cor:polarinterval11} gives a germ $w\in\mathcal C_c(dg)$ such that $e_n(w)=dc^{n-1}$. Since $\delta(A(w),dg)=0$, we have $\tilde e_n(w)=d^n$. Moreover, $\max(w,cg)\simeq w$ and hence $D_{\mathrm{at}}(w,cg)=c^n-dc^{n-1}$. Taking $v=cg$, we obtain
\[
 \frac{R_c(w)}{e_n(w)-\tilde e_n(w)}
 \leq \frac{c^n-dc^{n-1}}{dc^{n-1}-d^n}
 \longrightarrow \frac{1}{n-1}\qquad(d\uparrow c).
\]
On the other hand, by \eqref{eq:add-defect} this ratio is bounded below by $(dc^{n-1}-2^n(n-1)^{n-1}d^n/n^n)/(dc^{n-1}-d^n)$, which tends to one as $d\downarrow0$. These two limits and \eqref{eq:sharp-defect} show that both constants are optimal.
\end{proof}

\begin{corollary}\label{cor:jet-minimum}
Let $u\in\mathcal L_c$. With the notation of Section~\ref{sec:two-saturations}, we have
\begin{equation}\label{eq:jet-minimum}
 \tilde e_n(u)=\sup_i\frac{\Lambda_{c,i}(u)^n}{\Lambda_{c,i}(cg)^{n-1}}
          =\sup_{i\in S_c^{\mathrm M}(u)}\Lambda_{c,i}(cg),
\end{equation}
where $\sup\varnothing=0$. In particular, the minimum mass is lower semicontinuous and $e_n(u)-\tilde e_n(u)$ is upper semicontinuous on $\mathscr M(\mathcal L_c)$.
\end{corollary}

\begin{proof}
Applying \eqref{eq:mixed-defect} to the reference weights $h_V\circ F$ for $i=(m,k,j)$ and taking the supremum over $V,F$, we obtain
\[
 \frac{\Lambda_{c,i}(u)^n}
 {\Lambda_{c,i}(cg)^{n-1}}\leq \tilde e_n(u).
\]
Since $\Lambda_{c,i}(u)=\Lambda_{c,i}(cg)$ for $i\in S_c^{\mathrm M}(u)$, both suprema in \eqref{eq:jet-minimum} are bounded above by $\tilde e_n(u)$.

We may assume that $\nu(u,0)>0$ since $0\leq \tilde e_n(u)\leq e_n(u)\leq c^{n-1}\nu(u,0)$. For $m\nu(u,0)\geq n$ we have $mcg-O(1)\leq mu\leq ng+O(1)$. Hence $\m^{mc}\subseteq\mathcal J(mu)\subseteq\m$. Put
\[
 V_0=[\mathcal J(mu)]_{mc},\qquad k=\dim V_0.
\]
As in the proof of Proposition~\ref{prop:jet-defect}, choose a basic neighborhood $U_{mc,k,j}$ of $V_0$ on which $e(I_{mc}(V))\leq e(I_{mc}(V_0))$. For $i=(m,k,j)$ we have $\Lambda_{c,i}(cg)=e_n(D_m u)$. Since $u\leq D_m u+O(1)$ and $h_{V_0}\simeq D_m u$, we obtain
\[
 e_n(D_m u)\leq\Lambda_{c,i}(u)\leq\Lambda_{c,i}(cg)=e_n(D_m u).
\]
Thus $i\in S_c^{\mathrm M}(u)$ and both expressions under the suprema in \eqref{eq:jet-minimum} are equal to $e_n(D_m u)$. By Corollary~\ref{siq0:proj2} and \eqref{eq:delta-mass} with reference $cg$, we have $e_n(D_m u)\to \tilde e_n(u)$. This proves \eqref{eq:jet-minimum}.

The first supremum in \eqref{eq:jet-minimum} is lower semicontinuous as a supremum of continuous functions. The last assertion follows from $e_n(u)-\tilde e_n(u)=e^{(c)}(u)-\tilde e_n(u)$.
\end{proof}

\subsection{Classification by multiplier ideals}\label{sec:classification-by-ideals}

\begin{theorem}\label{thm:multiplier-simultaneous}
Let $u,v\in\PSH(\C^n,0)$, neither identically $-\infty$. Then the following conditions are equivalent.
\begin{enumerate}
\item\label{item:simultaneous:1} There exists an unbounded subset $S$ of $(0,\infty)$ such that for every $r\in S$ there exists $F_r\in\Bih(\C^n,0)$ satisfying $\mathcal J(ru)=F_r^*\mathcal J(rv)$.
\item\label{item:simultaneous:2} For every finite subset $T$ of $(0,\infty)$ there exists $F\in\Bih(\C^n,0)$ such that $\mathcal J(tu)=F^*\mathcal J(tv)$ for all $t\in T$.
\end{enumerate}
In \ref{item:simultaneous:1}, the unbounded subset $S$ may be prescribed arbitrarily.
\end{theorem}

\begin{proof}
Suppose that \ref{item:simultaneous:1} holds and let $T$ be a nonempty finite subset of $(0,\infty)$. Since $rt/(r-t)\downarrow t$ as $r\to\infty$ and $T$ is finite, by \cite{GZ15} and \cite{Ph14} we can choose $r>\max T$ in the unbounded set in \ref{item:simultaneous:1} such that
\[
 \mathcal J\left(\frac{rt}{r-t}u\right)=\mathcal J(tu),\qquad
 \mathcal J\left(\frac{rt}{r-t}v\right)=\mathcal J(tv)
 \qquad(t\in T).
\]
Since $D_r u\simeq(D_r v)\circ F_r$, by Lemma~\ref{lem:multiplier-sandwich} and a change of variables we obtain
\[
 \mathcal J(tu)=\mathcal J\left(\frac{rt}{r-t}D_r u\right)
 =F_r^*\mathcal J\left(\frac{rt}{r-t}D_r v\right)=F_r^*\mathcal J(tv)
 \qquad(t\in T).
\]

Conversely, taking $T=\{r\}$ in \ref{item:simultaneous:2} gives \ref{item:simultaneous:1} for any prescribed unbounded subset of $(0,\infty)$.
\end{proof}

\begin{theorem}\label{thm:rho-multiplier}
Let $u,v\in\mathcal B_n$. The following conditions are equivalent.
\begin{enumerate}
\item\label{item:rho:1} $\rho(u,v)=0$.
\item\label{item:rho:2} For each positive integer $m$, there exists a biholomorphism $F_m$ such that $\mathcal J(mu)=F_m^*\mathcal J(mv)$.
\item\label{item:rho:3} For each positive integer $l$, there exists a biholomorphism $F_l$ such that $\mathcal J(mu)=F_l^*\mathcal J(mv)$ simultaneously for $1\leq m\leq l$.
\end{enumerate}
In \ref{item:rho:2} it suffices to require the equality for $m$ in any unbounded subset of the positive integers.
\end{theorem}

\begin{proof}
Applying Theorem~\ref{thm:multiplier-simultaneous} with $T=\{1,\ldots,l\}$, we see that \ref{item:rho:2} implies \ref{item:rho:3} even if the equality in \ref{item:rho:2} is assumed only on an unbounded set of positive integers. The converse is clear.

It remains to prove the equivalence of \ref{item:rho:1} and \ref{item:rho:2}. The implication from \ref{item:rho:1} to \ref{item:rho:2} follows from Lemma~\ref{lem:multiplier-local}. Conversely, the equality in \ref{item:rho:2} gives $D_m u\simeq(D_mv)\circ F_m$, so that $\rho(D_m u,D_mv)=0$. By the triangle inequality we have
\[
 \rho(u,v)\leq\delta(u,D_m u)+\delta(v,D_mv)\longrightarrow0
\]
as $m$ tends to infinity through these integers, by Theorem~\ref{lem:aa-multiplier-approx}. Hence $\rho(u,v)=0$.
\end{proof}

In fixed coordinates, Lemma~\ref{lem:multiplier-local} and Theorem~\ref{lem:aa-multiplier-approx} give, for $u,v\in\mathcal B_n$,
\begin{equation}\label{eq:fixed-multiplier-classification}
 \delta(u,v)=0\quad\Longleftrightarrow\quad
 \mathcal J(mu)=\mathcal J(mv)\quad\text{for every positive integer }m.
\end{equation}

\subsection{Classification on the Lelong closure}
\label{siqs0-5}

\begin{proposition}\label{prop:dimensionone}
Let $u,v$ be subharmonic germs at the origin in $\C$. Then $\rho(u,v)=\delta(u,v)=|\nu(u,0)-\nu(v,0)|$. Moreover, $\mathscr M(u)=\mathscr M(v)$ if and only if $u\sim_{Z_0}v$.
\end{proposition}

\begin{proof}
Let $a=\nu(u,0)$ and $b=\nu(v,0)$. By the Riesz decomposition we can write $u=ag+\varphi$ and $v=bg+\psi$, where $\varphi,\psi$ are subharmonic germs with zero Lelong number at the origin. After subtracting the same constant from $u$ and $v$, we may assume that $\varphi,\psi\leq0$ near the origin. Put
\[
 h=|a-b|g+\varphi+\psi,
\]
where we omit the first term if $a=b$. Since $g\leq0$, $b+|a-b|\geq a$ and $a+|a-b|\geq b$, we have $v+h\leq u$ and $u+h\leq v$. Hence, by \eqref{eq:rho-bounds},
\[
 |a-b|\leq\rho(u,v)\leq\delta(u,v)\leq\nu(h,0)=|a-b|.
\]
If $\mathscr M(u)=\mathscr M(v)$, then $a=b$ by Proposition~\ref{prop:properties}\,\ref{item:properties:4}. Thus $\nu(h,0)=0$ and $u\sim_{Z_0}v$. The converse follows from Theorem~\ref{thm:invariance}.
\end{proof}

\leavevmode\phantomsection\label{eqref:normalized-truncation}Fix an integer $c\geq2$ and let $i=(m,k,j)$ and $h_V$ be as in Section~\ref{sec:minimum-jet-tests}. Since $h_V\geq cg-O(1)$, by \eqref{eq:reference-pullback} and Theorem~\ref{lem:zariski-mass}, for every psh germ $u$ we have
\[
 \Lambda_{c,i}(u)=\max_{V\in G_{mc}U_{mc,k,j}}
 e_n\bigl(\max(u_c,h_V)\bigr)\leq\Lambda_{c,i}(cg).
\]
Thus truncation does not change the \hyperref[not:saturated]{saturated indices}. In the notation of Section~\ref{intro:jet},
\[
 S_c^{\mathrm M}(u)=S_c^{\mathrm M}(u_c).
\]
For $n\geq2$ we shall prove that $S_c^{\mathrm M}(u)$ determines $u\in\mathcal B_{n,c}$ modulo $\rho=0$. We first compare the jets of the multiplier ideals of a sequence of psh functions with those of its limit.

\begin{lemma}\label{siq0:spec}
Let $\varphi_j,\varphi$ be nonpositive psh functions on a ball $B$ centered at $0$ in $\C^n$, locally bounded on $B\setminus\{0\}$. Suppose that $\varphi_j\to\varphi$ uniformly on compact subsets of $B\setminus\{0\}$. Fix $b>0$ and an integer $m\geq1$. If
\[
 W_j=[\mathcal J(b\varphi_j)]_m
\]
converges to $W$ in the usual topology of a Grassmannian of subspaces of $A_m$, then
\[
 [\mathcal J(b\varphi)]_m\subseteq W.
\]
\end{lemma}

\begin{proof}
Let $f\in\mathcal J(b\varphi)$. Shrinking $B$, we may assume that its radius is less than $1$, that $f$ is holomorphic on $B$ and that $\int_B|f|^2e^{-2b\varphi}\,dV_{2n}<\infty$. Choose a smooth function $\chi\colon\mathbb R\to[0,1]$ which is zero on $(-\infty,-2]$ and one on $[-1,\infty)$. Choose a smooth convex nondecreasing function $\tau$ on $\mathbb R$ which is constant near $-\infty$ and satisfies $\tau''\geq1$ on $[-2,-1]$. For $l$ sufficiently large put
\[
 \mathcal D_l=\{z\in B:-2l\leq g(z)\leq-l\}\Subset B.
\]
Both $\chi(g/l)$ and $\tau(g/l)$ are constant near $0$ and thus extend smoothly across $0$. The form $\alpha_l=f\bar\partial\chi(g/l)$ is $\bar\partial$-closed and supported in $\mathcal D_l$. Since $\tau''\geq1$ on $[-2,-1]$, we have on $B$
\[
 i\overline{\alpha_l}\wedge\alpha_l
 \leq \|\chi'\|_\infty^2\mathbf{1}_{\mathcal D_l}|f|^2
       i\partial\bar\partial\tau(g/l).
\]
Since $\varphi_j\to\varphi$ uniformly on each fixed annulus $\mathcal D_l$, we can choose a strictly increasing sequence $(j_l)$ such that
\[
 \int_{\mathcal D_l}|f|^2e^{-2b\varphi_{j_l}}\,dV_{2n}
 \leq\int_{\mathcal D_l}|f|^2e^{-2b\varphi}\,dV_{2n}+\frac1l.
\]
Applying H\"ormander's $L^2$ estimate on $B$ with weight $2b\varphi_{j_l}+\tau(g/l)+\|z\|^2$ (see \cite{Ho65}), we obtain a constant $c_0>0$ independent of $l$ and a solution of $\bar\partial U_l=\alpha_l$ such that
\begin{equation}\label{eq:jet-cutoff-estimate}
 \int_B |U_l|^2e^{-2b\varphi_{j_l}}\,dV_{2n}
 \leq c_0\left(\int_{\mathcal D_l}|f|^2e^{-2b\varphi}\,dV_{2n}+\frac1l\right)
 \longrightarrow0.
\end{equation}
For an unbounded psh weight we use \cite[pp.~87--88, (H) and (2)]{Bl04}. The constant $c_0$ is independent of $l$ by the above estimate for $i\overline{\alpha_l}\wedge\alpha_l$ and the uniform boundedness of $\tau(g/l)+\|z\|^2$. The limit in \eqref{eq:jet-cutoff-estimate} follows from the integrability of $|f|^2e^{-2b\varphi}$ on $B$.

Since $\varphi_{j_l}\leq0$, we have $\|U_l\|_{L^2(B)}\to0$. Put
\[
 f_l=\chi(g/l)f-U_l.
\]
Then $\bar\partial f_l=0$ on $B$ and $f_l=-U_l$ near $0$. Hence $f_l$ is holomorphic on $B$ and belongs to $\mathcal J(b\varphi_{j_l})$ at $0$ by \eqref{eq:jet-cutoff-estimate}. Since $\chi(g/l)f\to f$ in $L^2(B)$, we have $f_l\to f$ in $L^2(B)$ and hence locally uniformly by the submean inequality. By Cauchy's inequalities, $[f_l]_m\to [f]_m$.

Since $[f_l]_m\in W_{j_l}$ and $W_{j_l}\to W$, we have $[f]_m\in W$.
\end{proof}

\Needspace{10\baselineskip}
\begin{theorem}\label{siq0:classification}
Let $u,v\in\mathcal B_n$. Then the following conditions are equivalent.
\[
 \rho(u,v)=0
 \quad\Longleftrightarrow\quad\mathscr M(u)=\mathscr M(v)
 \quad\Longleftrightarrow\quad
 S_c^{\mathrm M}(u)=S_c^{\mathrm M}(v)\quad(c=2,3,\ldots).
\]
In particular it suffices to compare $e^{(mc,k,j)}(mu)$ and $e^{(mc,k,j)}(mv)$ for all integers $m\geq1$, $c\geq2$ and all admissible $k,j$.
\end{theorem}

\begin{proof}
The forward implications follow from Theorem~\ref{thm:rho} and the definitions. Suppose the saturated indices agree. If $n=1$, the largest order of $I_{mc}(V)$ for $\dim V=k$ is $mc-k$, attained on the span of $z^{mc-k},\ldots,z^{mc-1}$ with the empty span allowed. Thus $(m,k,0)\in S_c^{\mathrm M}(u)$ if and only if $\nu(u,0)\geq c-k/m$. For fixed $c$ these thresholds exhaust $\Q\cap(0,c]$. Thus $\nu(u,0)=\nu(v,0)$ on letting $c\to\infty$. Apply Proposition~\ref{prop:dimensionone}.

\emph{Fixed truncation.}
Let $n,c\geq2$ be integers and let $\varphi,\psi\in\mathcal B_{n,c}$ be such that $S_c^{\mathrm M}(\varphi)=S_c^{\mathrm M}(\psi)$. We first prove that $\rho(\varphi,\psi)=0$. By Proposition~\ref{prop:jet-defect} and \eqref{eq:jet-minimum}, for every $w\in\mathcal B_{n,c}$ we have
\[
 e_n(w)=\sup_{i\in S_c^{\mathrm M}(w)}\Lambda_{c,i}(cg).
\]
Thus $E=e_n(\varphi)=e_n(\psi)$. If $E=0$, then $\delta(\varphi,\psi)=0$ by \eqref{siq0:bounds}.

Suppose that $E>0$. Then $\nu(\varphi,0)>0$. For $m\nu(\varphi,0)\geq n$ put
\[
 V_0=[\mathcal J(m\varphi)]_{mc},\qquad k=\dim V_0,\qquad
 E_m=e_n(D_m\varphi).
\]
Since $\m^{mc}\subseteq\mathcal J(m\varphi)\subseteq\m$, we have $h_{V_0}\simeq D_m\varphi$. By Corollary~\ref{siq0:proj2}, $E_m\to E$. As in the proof of Corollary~\ref{cor:jet-minimum}, on every sufficiently small basic neighborhood $U_{mc,k,j}$ of $V_0$ we have $e_n(h_V)\leq E_m$ and
\[
 \Lambda_{c,(m,k,j)}(\varphi)=\Lambda_{c,(m,k,j)}(cg)=E_m.
\]
The same equality holds for $\psi$. Fix $m$ and take a sequence of such neighborhoods shrinking to $V_0$. By Theorem~\ref{lem:zariski-mass} and a change of variables we obtain $V_l\to V_0$ and $F_l\in\Bih(\C^n,0)$ such that
\[
 E_m=e_n(\max(h_{V_l},\psi\circ F_l))\leq e_n(h_{V_l})\leq E_m .
\]
Thus by \eqref{siq0:bounds}
\begin{equation}\label{siq0:sand}
 \delta(\varphi,h_{V_0})^n\leq E-E_m,\qquad
 \delta(h_{V_l},\psi\circ F_l)^n\leq E-E_m .
\end{equation}

\emph{The multiplier ideals of a truncation.}
Fix an integer $t\geq1$. We can choose $s>t$ so close to $t$ (see \cite{GZ15} and \cite{Ph14}) that $\mathcal J((2s-t)w)=\mathcal J(tw)$ for both $w=\varphi,\psi$. By Lemma~\ref{lem:multiplier-directed-inclusion} applied twice, if $\delta(h,w\circ F)<(s-t)/(s(2s-t))$, then
\[
 F^*\mathcal J((2s-t)w)\subseteq\mathcal J(sh)\subseteq F^*\mathcal J(tw).
\]
Choose $m$ so large that $(E-E_m)^{1/n}<(s-t)/(s(2s-t))$. By \eqref{siq0:sand} we obtain
\[
 \mathcal J(sh_{V_0})=\mathcal J(t\varphi),\qquad
 \mathcal J(sh_{V_l})=F_l^*\mathcal J(t\psi).
\]
Put $X=[\mathcal J(t\varphi)]_{ct}$ and $Y=[\mathcal J(t\psi)]_{ct}$. Passing to a subsequence we may assume that $F_l^*Y\to W$ in $\Gr(\dim Y,A_{ct})$. With the orthonormal bases of the proof of Theorem~\ref{thm:borel-invariants}, the functions
\[
 m^{-1}\max(u_{V_l},mc g)\longrightarrow m^{-1}\max(u_{V_0},mc g)
\]
converge uniformly on compact subsets of a punctured ball. They are nonpositive on a common small ball and represent the weights $h_{V_l}$ and $h_{V_0}$ up to bounded terms. Lemma~\ref{siq0:spec} yields $X\subseteq W$. Thus $\dim X\leq\dim Y$. Interchanging $\varphi,\psi$ gives equality of dimensions and
\[
 X\in\overline{G_{ct}Y},\qquad Y\in\overline{G_{ct}X}.
\]
The two closures coincide by composition. The \hyperref[proof:rank-images]{rank argument} following Proposition~\ref{prop:finite-ranks} gives $X=F^*Y$ in $A_{ct}$ for some $F\in\Bih(\C^n,0)$. Both ideals contain $\m^{ct}$, so $\mathcal J(t\varphi)=F^*\mathcal J(t\psi)$. Since this holds for every positive integer $t$, Theorem~\ref{thm:rho-multiplier} gives $\rho(\varphi,\psi)=0$.

\leavevmode\phantomsection\label{proof:remove-truncation}%
\emph{Removal of the truncation.}
For every integer $c\geq2$, $u_c\in\mathcal B_{n,c}$ since
\[
 \max(D_m u,cg)\simeq m^{-1}\varphi_{\mathcal J(mu)+\m^{mc}},
 \qquad \delta(u_c,\max(D_mu,cg))\leq\delta(u,D_m u)\to0 .
\]
The same holds for $v_c$. Since truncation preserves the saturated indices at $c$, we have $\rho(u_c,v_c)=0$.

Fix an integer $t\geq1$. Let $s_0$ be given by Theorem~\ref{thm:finite-lift} for the ideals $\mathcal J(tu)$ and $\mathcal J(tv)$. We can choose $b>t$ so close to $t$ (see \cite{GZ15} and \cite{Ph14}) that $\mathcal J(bw)=\mathcal J(tw)$ for $w=u,v$. Take an integer $c\geq2$ such that $c(b-t)\geq n+s_0-1$. Since $\rho(u_c,v_c)=0$, by Lemma~\ref{lem:multiplier-local} there exists $F\in\Bih(\C^n,0)$ such that $\mathcal J(bu_c)=F^*\mathcal J(bv_c)$. By \eqref{eq:truncated-multiplier-jets}, we have
\[
 \mathcal J(tu)+\m^{s_0}=\mathcal J(bu_c)+\m^{s_0}
 =F^*\mathcal J(bv_c)+\m^{s_0}=F^*\mathcal J(tv)+\m^{s_0}.
\]
Applying Theorem~\ref{thm:finite-lift}, we obtain $F_t\in\Bih(\C^n,0)$ such that $\mathcal J(tu)=F_t^*\mathcal J(tv)$. Hence $\rho(u,v)=0$ by Theorem~\ref{thm:rho-multiplier}.
\end{proof}

\begin{corollary}\label{cor:one-sided-classification}
Let $u\in\mathcal B_n$ and $v\in\PSH(\C^n,0)$ be such that $\delta(v,\max(v,ag))\to0$ as $a\to\infty$. Then
\[
 \mathscr M(u)=\mathscr M(v)\quad\Longleftrightarrow\quad \rho(u,v)=0.
\]
In either case $v\in\mathcal B_n$. In particular, the assertion holds for every $v\in\mathcal E_{\mathrm{loc}}$.
\end{corollary}

\begin{proof}
By Theorem~\ref{thm:rho}, $\rho(u,v)=0$ implies $\mathscr M(u)=\mathscr M(v)$. Conversely, suppose that $\mathscr M(u)=\mathscr M(v)$. In view of Theorem~\ref{siq0:classification}, it suffices to show that $v\in\mathcal B_n$.

If $n=1$, then $\delta(v,\nu(v,0)g)=0$ by Proposition~\ref{prop:dimensionone}, where we take $\nu(v,0)g=0$ if $\nu(v,0)=0$. Thus $v\in\mathcal B_1$ and $\delta(v,\max(v,ag))=0$ for $a>0$, $a\geq\nu(v,0)$.

Let $n\geq2$ and let $c\geq2$ be an integer. We have $e_n(u_c)=e_n(v_c)$ and
\[
 \Lambda_{c,i}(u_c)=\Lambda_{c,i}(u)=\Lambda_{c,i}(v)=\Lambda_{c,i}(v_c)
 \qquad\text{for every }i.
\]
Since $u_c\in\mathcal B_{n,c}$, by \eqref{eq:jet-defect} we have $R_c(v_c)=R_c(u_c)=0$. Thus $v_c\in\mathcal B_n$ by Proposition~\ref{prop:jet-defect}. Since $\delta(v,v_c)\to0$, we obtain $v\in\mathcal B_n$. For $v\in\mathcal E_{\mathrm{loc}}$ the required convergence follows from the proof of Theorem~\ref{e5:cap}.
\end{proof}

\begin{proof}[Proof of Theorem~\ref{intro:A}]
\leavevmode\phantomsection\label{proof:A}%
\pdfbookmark[2]{Proof of Theorem A}{proofA}%
\ref{item:main:1} The Borel assertions follow from Theorem~\ref{thm:borel-invariants} and Proposition~\ref{prop:borel-pair-distance}. The three equivalent conditions on $\mathcal B_n$ are precisely those of Theorem~\ref{siq0:classification}.

\ref{item:main:2} This is Corollary~\ref{cor:one-sided-classification}.
\end{proof}

\subsection{Saturation of jet masses and multiplier ideals}\label{sec:saturated-tests}

\begin{lemma}\label{lem:saturated-retraction}
Assume that $n\geq2$. Let $u$ be a psh germ, $I$ an $\m$-primary ideal and $m$ a positive integer. Put $\psi=m^{-1}\varphi_I$, $h=\max(u,\psi)$ and
\[
 r=\frac{\sum_E c_E(\nu_E(\psi)-\nu_E(u))_+}{e_n(\psi)},
\]
where $c_E$ are the coefficients in Lemma~\ref{siq0:purejet5} for the normalized graph of $I$. Then
\[
 r\leq1-\frac{e_n(h)}{e_n(\psi)}\leq1-(1-r)^n\leq nr.
\]
The first two inequalities are sharp.

For an integer $c\geq2$ and $i=(m,k,j)$ put $d=\Lambda_{c,i}(cg)-\Lambda_{c,i}(u)$. If $d<m^{-n}$, then for every reference weight $\psi=h_V\circ F$ attaining the maximum in the definition of $\Lambda_{c,i}(u)$, we have
\[
 e_n(\psi)=\Lambda_{c,i}(cg),\qquad u\leq(1-m^nd)\psi+O(1).
\]
The factor $m^n$ is optimal. Moreover, if $u\in\mathcal L_c$ and $A(u)$ is represented by a germ in $\mathcal B_{n,c}$, then $S_c^{\mathrm M}(u)=S_c^{\mathrm M}(A(u))$.
\end{lemma}

\begin{proof}
By the comparison principle, Lemma~\ref{siq0:purejet5} and the mixed mass inequality, we have
\[
 e_n(h)\leq\mathrm{MA}_0(h,\psi^{[n-1]})=(1-r)e_n(\psi)
 \leq e_n(h)^{1/n}e_n(\psi)^{(n-1)/n}.
\]
Since $0\leq r\leq1$, the required inequalities follow. By Lemma~\ref{siq0:purejet5}, equality holds in the first inequality when $u$ is purely polar. For $u=t\psi$, $0\leq t\leq1$, equality holds in the second.

Let $(V,F)$ be any maximizing pair, which exists by Theorem~\ref{lem:zariski-mass}. Take $\psi=h_V\circ F$, so that $I=F^*I_{mc}(V)$. Since $\psi\geq cg-O(1)$,
\[
 \Lambda_{c,i}(u)=e_n(h)\leq e_n(\psi)\leq\Lambda_{c,i}(cg).
\]
Since $e_n(\psi)$ and $\Lambda_{c,i}(cg)$ are multiples of $m^{-n}$ and $0\leq\Lambda_{c,i}(cg)-e_n(\psi)\leq d<m^{-n}$, we have $e_n(\psi)=\Lambda_{c,i}(cg)$. Hence
\[
 e_n(\psi)-\mathrm{MA}_0(h,\psi^{[n-1]})
 \leq e_n(\psi)-e_n(h)=d.
\]
By the \hyperref[mass:finite-comparison]{estimate in Section~\ref*{sec:primary-ideals}} with $1/m$ in place of $c$ and $b=1-m^nd$, we obtain
\[
 u\leq(1-m^nd)\psi+O(1).
\]

For $k=\dim H_{mc}$ we have $\psi\simeq g/m$. Take $u=m^{-1}\max(t\log|z_1|,g)$ with $0<t<1$. By the \hyperref[mass:coordinates]{formula for coordinate weights}, $e_n(h)=t/m^n$. Hence $d=(1-t)/m^n$ and
\[
 \nu(u,0)=\frac{t}{m}
 =(1-m^nd)\nu(\psi,0).
\]
Thus the factor $m^n$ is optimal.

Taking $d=0$, we see that $i\in S_c^{\mathrm M}(u)$ if and only if some corresponding reference weight $\psi$ satisfies $e_n(\psi)=\Lambda_{c,i}(cg)$ and $u\leq \psi+O(1)$. Indeed, these two conditions give $\max(u,\psi)\simeq \psi$. For $u\in\mathcal L_c$, the germs $u$ and $A(u)$ have the same multiplier ideals by Corollary~\ref{siq0:proj2}. By Theorem~\ref{thm:binary-valuative-recovery} and the attainment of the maxima, $S_c^{\mathrm M}(u)=S_c^{\mathrm M}(A(u))$.
\end{proof}

\begin{corollary}\label{cor:sat-multiplier}
Let $u,v\in\PSH(\C^n,0)$. Then $S_c^{\mathrm M}(u)=S_c^{\mathrm M}(v)$ for every integer $c\geq2$ if and only if for every finite subset $T$ of $(0,\infty)$ there exists $F\in\Bih(\C^n,0)$ such that
\[
 \mathcal J(tu)=F^*\mathcal J(tv)\qquad(t\in T).
\]
In particular, this holds if $\mathscr M(u)=\mathscr M(v)$.
\end{corollary}

\begin{proof}
For $n=1$, the sets $S_c^{\mathrm M}(u)$, $c\geq2$, determine $\nu(u,0)$ as in the proof of Theorem~\ref{siq0:classification}. The converse follows from Proposition~\ref{prop:dimensionone} and Theorem~\ref{thm:rho}. Since $\mathcal J(tu)=\m^{\lfloor t\nu(u,0)\rfloor}$ by Lemma~\ref{lem:multiplier-local} and Proposition~\ref{prop:dimensionone}, both conditions are equivalent to $\nu(u,0)=\nu(v,0)$.

Let $n\geq2$ and suppose that $S_c^{\mathrm M}(u)=S_c^{\mathrm M}(v)$ for every integer $c\geq2$. By Lemma~\ref{lem:saturated-retraction},
\[
 S_c^{\mathrm M}(A(u_c))=S_c^{\mathrm M}(u_c)=S_c^{\mathrm M}(v_c)=S_c^{\mathrm M}(A(v_c)).
\]
Since $A(u_c),A(v_c)\in\mathcal B_{n,c}$, the first part of the proof of Theorem~\ref{siq0:classification} gives $\rho(A(u_c),A(v_c))=0$. By Lemma~\ref{lem:multiplier-local} and Corollary~\ref{siq0:proj2}, for every $b>0$ there exists $F\in\Bih(\C^n,0)$ such that $\mathcal J(bu_c)=F^*\mathcal J(bv_c)$. Applying Lemma~\ref{lem:truncated-multiplier-jets} and Theorem~\ref{thm:finite-lift} as in the \hyperref[proof:remove-truncation]{proof of Theorem~\ref*{siq0:classification}}, for each positive integer $t$ we obtain $F_t\in\Bih(\C^n,0)$ such that $\mathcal J(tu)=F_t^*\mathcal J(tv)$. The assertion follows from Theorem~\ref{thm:multiplier-simultaneous}.

\Needspace{6\baselineskip}
Conversely, for each positive integer $m$ take $F_m\in\Bih(\C^n,0)$ such that $\mathcal J(mu)=F_m^*\mathcal J(mv)$. Let $c\geq2$ and $i=(p,k,j)\in S_c^{\mathrm M}(u)$. By the proof of Lemma~\ref{lem:saturated-retraction}, there is a reference weight $\psi$ for $i$ such that
\[
 u\leq\psi+O(1),\qquad e_n(\psi)=\Lambda_{c,i}(cg).
\]
Since $F_m^*\mathcal J(mv)=\mathcal J(mu)\subseteq\mathcal J(m\psi)$, by \eqref{eq:demailly-lower} we have
\[
 v\circ F_m\leq (D_mv)\circ F_m+O(1)\leq D_m\psi+O(1).
\]
As $\psi\leq D_m\psi+O(1)$ and $\psi\circ F_m^{-1}$ is a reference weight for $i$, by comparison we get
\[
 \Lambda_{c,i}(cg)\geq\Lambda_{c,i}(v)
 \geq e_n\bigl(\max(v\circ F_m,\psi)\bigr)
 \geq e_n(D_m\psi).
\]
Since $\psi\in\mathcal B_{n,c}$, Theorem~\ref{lem:aa-multiplier-approx} and \eqref{eq:delta-mass} with reference $cg$ give $e_n(D_m\psi)\to e_n(\psi)$. Thus $i\in S_c^{\mathrm M}(v)$. Interchanging $u$ and $v$ proves the converse.
\end{proof}

\subsection{Classification by Lelong numbers}\label{sec:arc-lelong}

We use the \hyperref[intro:arc-def]{notation preceding Theorem~\ref*{intro:B}} and put $\Delta_r=\{t\in\C:|t|<r\}$. For $\gamma\in J_\ell$ we have
\begin{equation}\label{eq:arc-ordinary}
 \nu(u\circ\Phi_\gamma,0)=\lim_{r\to0^+}
 \frac{\sup\{u(\gamma(t)+z):|t|\leq r,\ z\in\overline{\Delta}_{r^\ell}^{\,n}\}}{\log r}.
\end{equation}
Indeed, for fixed $z$ we may take $|t|=r$ on the right by the maximum principle. For $|t|=r$, multiplication by $t^{\ell-1}$ maps the polydisc of radius $r$ onto that of radius $r^\ell$.

The right-hand side of \eqref{eq:arc-ordinary} is Kiselman's directional Lelong number of $(t,z)\mapsto u(\gamma(t)+z)$ with weight $(1,\ell,\ldots,\ell)$ (see \cite{Ki87} and \cite[Definition~5.1, pp.~185--187]{Ki94}).

Let $F\in\Bih(\C^n,0)$ and let $\eta$ be any representative of $[F\circ\gamma]_\ell$. We have
\[
 F(\gamma(t)+t^{\ell-1}z)
 =\eta(t)+t^{\ell-1}H(t,z),
\]
where $H$ is holomorphic and $H(0,z)=DF(0)z$. Since $(t,z)\mapsto(t,H(t,z))$ is biholomorphic at $0$,
\begin{equation}\label{eq:arc-equivariance}
 \nu(u\circ F\circ\Phi_\gamma,0)
 =\nu(u\circ\Phi_{[F\circ\gamma]_\ell},0).
\end{equation}
For $F=\mathrm{id}$ this factorization shows that $\nu(u\circ\Phi_\gamma,0)$ is independent of the representative of~$\gamma$. The element $\sigma\in G_\ell$ induced by $F^*$ acts on $J_\ell$ by $\sigma\gamma=[F^{-1}\circ\gamma]_\ell$.

Thus, for the diagonal action of $G_\ell$ on $J_\ell^k$, \eqref{eq:arc-equivariance} gives
\begin{equation}\label{eq:arc-invariants}
 \nu^{(\ell,k,j)}(u)=\frac1{\ell}
 \sup\Bigl\{\min_{1\leq i\leq k}\nu(u\circ\Phi_{\gamma_i},0):
 (\gamma_1,\ldots,\gamma_k)\in G_\ell W_{\ell,k,j}\Bigr\}.
\end{equation}
Taking $t=0$ in the supremum in \eqref{eq:arc-ordinary} gives $\nu(u\circ\Phi_\gamma,0)\leq \ell\nu(u,0)$, with equality for the zero jet. Hence $0\leq\nu^{(\ell,k,j)}(u)\leq\nu^{(\ell,k,0)}(u)=\nu(u,0)$, so $\|\mathscr L(u)\|_{\ell^\infty}=\nu(u,0)$.

\begin{corollary}\label{cor:arc-lelong}
The map $u\mapsto\mathscr L(u)$ is Borel on $\PSH(B)$ for the product topology and $1$-Lipschitz from $(\PSH(\C^n,0),\rho)$ to $\ell^\infty$. For any psh germs $u,v$, each of the conditions \ref{item:arc-numbers} and \ref{item:arc-level} of Theorem~\ref{intro:B} is equivalent to $S_c^{\mathrm M}(u)=S_c^{\mathrm M}(v)$ for every integer $c\geq2$.
\end{corollary}

\begin{proof}
Let $F\in\Bih(\C^n,0)$ and let $h$ be a common correction for $u,v\circ F$. By the additivity of Lelong numbers and the preceding estimate, we have
\[
 \big|\nu(u\circ\Phi_\gamma,0)
 -\nu(v\circ F\circ\Phi_\gamma,0)\big|
 \leq\nu(h\circ\Phi_\gamma,0)\leq\ell\nu(h,0).
\]
Since $\mathscr L(v\circ F)=\mathscr L(v)$, \eqref{eq:arc-invariants} gives $\|\mathscr L(u)-\mathscr L(v)\|_{\ell^\infty}\leq\nu(h,0)$. Taking the infimum over $F,h$ proves the $1$-Lipschitz property.

For $\gamma$ in a relatively compact subset of $J_\ell$, the maps $(t,z)\mapsto(t,\Phi_\gamma(t,z))$ send a common polydisc into a fixed ball in $\C\times B$ and have Jacobian $t^{n(\ell-1)}$. By the proof of Lemma~\ref{lem:polar-generic-orders} applied to $(t,z)\mapsto u(z)$, $(u,\gamma)\mapsto\nu(u\circ\Phi_\gamma,0)$ is upper semicontinuous. Exhausting the open set $G_\ell W_{\ell,k,j}$ by compact sets expresses \eqref{eq:arc-invariants} as a countable supremum of upper semicontinuous functions. Since $\mathscr L$ has countably many Borel coordinates, it is Borel for the product topology.

For every positive integer $m$ we have
\begin{equation}\label{eq:arc-demailly}
 0\leq\nu(u\circ\Phi_\gamma,0)-\nu((D_m u)\circ\Phi_\gamma,0)
 <\frac{n\ell}{m}.
\end{equation}
The first inequality follows from \eqref{eq:demailly-lower}. Let $0\ne f\in\mathcal J(mu)$ and put $i=\ord_0(f\circ\Phi_\gamma)$ and $\lambda=\nu(u\circ\Phi_\gamma,0)$. Since $u\circ\Phi_\gamma\leq\lambda\log r+O(1)$ on $\Delta_r^{n+1}$, by the orthogonality of monomials and a change of variables in $z$ for fixed $t\ne0$, we have
\[
 c_1 r^{2(i+n\ell+1)}
 \leq\int_{\Delta_r^{n+1}}|t|^{2n(\ell-1)}
 |f\circ\Phi_\gamma|^2\,dV_{2n+2}
 \leq c_2 r^{2m\lambda+2}
 \int_{B_{c_2r}}|f|^2e^{-2mu}\,dV_{2n}
 =o(r^{2m\lambda+2}).
\]
Here $c_1,c_2>0$ are independent of $r$ and we have used the inclusion $\gamma(t)+t^{\ell-1}\Delta_r^n\subset B_{c_2r}$ for $|t|<r$. Hence $m\lambda<i+n\ell$. Taking the minimum over the generators of $\mathcal J(mu)$ gives \eqref{eq:arc-demailly}. For $u=(n-\epsilon)g/m$, $0<\epsilon<n$, we have $\mathcal J(mu)=R_n$ and $\nu(u\circ\Phi_0,0)=\ell(n-\epsilon)/m$. Thus the constant $n\ell$ is optimal.

For each $a>0$ the set $Z_{\ell,a}(D_mu)$ is algebraic. Indeed, it is defined by the vanishing of the coefficients of the terms of degree $<m\ell a$ in $f\circ\Phi_\gamma$, where $f$ runs through a system of generators of $\mathcal J(mu)$. By \eqref{eq:arc-demailly}, we have
\[
 Z_{\ell,a}(u)=\bigcap_{m\geq1}Z_{\ell,(a-n/m)_+}(D_mu).
\]
Hence the minimum in \eqref{eq:arc-invariants} is upper semicontinuous in the Zariski topology on $J_\ell^k$. Since $J_\ell^k$ is Noetherian in this topology, the minimum attains its supremum on every nonempty subset of $J_\ell^k$, in particular on $G_\ell W_{\ell,k,j}$ (see the proof of Lemma~\ref{lem:zariski-extrema}).

Assume that $\nu^{(m^2,k,j)}(u)\geq1/m$ if and only if $\nu^{(m^2,k,j)}(v)\geq1/m$ for all integers $m\geq2$, $k\geq1$ and $j\geq0$. This follows from \ref{item:arc-level} by taking $c=m$.

For $m\geq2$ put $\ell=m^2$. By \eqref{eq:arc-invariants} and the preceding assertion,
\[
 \nu^{(\ell,k,j)}(u)\geq1/m
 \quad\Longleftrightarrow\quad
 W_{\ell,k,j}\cap G_\ell(Z_{\ell,1/m}(u)^k)\ne\varnothing.
\]
Since the $W_{\ell,k,j}$ form a basis of the usual topology of $J_\ell^k$, we obtain $\overline{G_\ell(Z_{\ell,1/m}(u)^k)} =\overline{G_\ell(Z_{\ell,1/m}(v)^k)}$ for $k\geq1$, where the closures are taken in the Euclidean topology.

For $n=1$, the Riesz decomposition gives
\[
 \nu(u\circ\Phi_\gamma,0)=\nu(u,0)\min\{\ord_t(\gamma),\ell\}.
\]
Hence the closed set $Z_{\ell,a}(u)$ is invariant under $G_\ell$. Taking $k=1$ in the equality of the closures gives $Z_{\ell,1/m}(u)=Z_{\ell,1/m}(v)$. For $1\leq d<\ell$ we have
\[
 t^d\in Z_{\ell,1/m}(u)\quad\Longleftrightarrow\quad \nu(u,0)\geq m/d.
\]
Since $m/d$ runs through all positive rationals, $\nu(u,0)=\nu(v,0)$. The assertion follows from the above formula and Corollary~\ref{cor:sat-multiplier}. Assume that $n\geq2$.

\leavevmode\phantomsection\label{proof:arc-algebraic-orbit}We claim that $Z_{\ell,1/m}(u)$ and $Z_{\ell,1/m}(v)$ belong to the same $G_\ell$-orbit. We may assume that both sets are nonempty. Assign weight $i$ to the coefficients of $t^i$ in $\gamma$. Since the coefficients of $t^i$ in $\sigma\gamma$ are homogeneous of weight $i$, the space of polynomials of weighted degree at most $d$ is invariant under $P\mapsto P\circ\sigma^{-1}$ for every $\sigma\in G_\ell$. Choose $d$ sufficiently large so that this space contains defining equations of $Z_{\ell,1/m}(u)$ and $Z_{\ell,1/m}(v)$. For $w=u,v$, let $E(w)$ be the subspace of the dual spanned by $\operatorname{ev}_\gamma$, $\gamma\in Z_{\ell,1/m}(w)$. Then $\sigma\operatorname{ev}_\gamma=\operatorname{ev}_{\sigma\gamma}$ and $\gamma\in Z_{\ell,1/m}(w)\Longleftrightarrow\operatorname{ev}_\gamma\in E(w)$.

Choose $\gamma_1,\ldots,\gamma_k\in Z_{\ell,1/m}(u)$ such that $\operatorname{ev}_{\gamma_1},\ldots, \operatorname{ev}_{\gamma_k}$ form a basis of $E(u)$. By the equality of the closures, there exist $\sigma_j\in G_\ell$ and $\gamma_{i,j}\in Z_{\ell,1/m}(v)$ such that $\sigma_j\gamma_{i,j}\to\gamma_i$ for $1\leq i\leq k$. For large $j$ the evaluations $\operatorname{ev}_{\sigma_j\gamma_{i,j}}$, $1\leq i\leq k$, are linearly independent in $\sigma_j E(v)$. Thus $\dim E(u)\leq\dim E(v)$, with equality by symmetry. Hence $\sigma_j E(v)\to E(u)$ in the Grassmannian. Interchanging $u,v$ gives equality of the closures of the two families of transformed subspaces. In the action on evaluation vectors we can parametrize by the jet of $F^{-1}$, which runs through all invertible jets. The entries are polynomial in these coefficients. By the \hyperref[proof:rank-images]{rank argument} following Proposition~\ref{prop:finite-ranks}, we obtain $E(u)=\sigma E(v)$ for some $\sigma\in G_\ell$. It follows that $Z_{\ell,1/m}(u)=\sigma Z_{\ell,1/m}(v)$.

Let $\psi=a^{-1}\varphi_I$, where $I$ is an $\m$-primary ideal and $a$ is a positive integer. Let $\pi\colon X\to U$ be the normalized graph of $I$. Choose $m\geq\max\{2,a\}$ such that $\nu_E(\varphi_I)$ divides $ma$ for every prime component $E$ of the divisor of $I\OO_X$. We claim that for every psh germ $w$,
\begin{equation}\label{eq:arc-comparison}
 w\leq\psi+O(1)
 \quad\Longleftrightarrow\quad
 Z_{m^2,1/m}(\psi)\subseteq Z_{m^2,1/m}(w).
\end{equation}

The necessity is clear. Conversely, near a general point of $E$ choose local coordinates $(s,y)$ such that $E=\{s=0\}$ and $I\OO_X=(s^b)$, where $b=\nu_E(\varphi_I)$. Put $\gamma_y(t)=\pi(t^{ma/b},y)$. For every $f\in I$ we have $f(\gamma_y(t)+z)=O(|t|^{ma}+\|z\|)$. Since $ma\leq m^2$, by \eqref{eq:arc-ordinary} the $(m^2-1)$-jet of $\gamma_y$ belongs to $Z_{m^2,1/m}(\psi)\subseteq Z_{m^2,1/m}(w)$. Restricting to $z=0$, we obtain $w(\gamma_y(t))\leq m\log|t|+O(1)$. We may assume that $w\leq0$. By the maximum principle, for $r>0$ sufficiently small and $y$ in a smaller polydisc, we have
\[
 w(\gamma_y(t))\leq m\log\frac{|t|}{r},
 \qquad 0<|t|<r.
\]
Thus $w\circ\pi(s,y)\leq(b/a)\log|s|+O(1)$ and $\nu_E(w)\geq b/a$. Now \eqref{eq:arc-comparison} follows from Lemma~\ref{lem:analytic-domination}.

Let $c\geq2$ be an integer and $i\in S_c^{\mathrm M}(u)$. By the proof of Lemma~\ref{lem:saturated-retraction}, there exists a reference weight $\psi$ for $i$ such that $e_n(\psi)=\Lambda_{c,i}(cg)$ and $u\leq\psi+O(1)$. Take $m$ as in \eqref{eq:arc-comparison} and choose $F\in\Bih(\C^n,0)$ carrying $Z_{m^2,1/m}(u)$ onto $Z_{m^2,1/m}(v)$ modulo $t^{m^2}$. By \eqref{eq:arc-comparison} and \eqref{eq:arc-equivariance}, $Z_{m^2,1/m}(\psi)\subseteq Z_{m^2,1/m}(u)=Z_{m^2,1/m}(v\circ F)$. Applying \eqref{eq:arc-comparison} again, we get $v\leq\psi\circ F^{-1}+O(1)$. Since $\psi\circ F^{-1}$ is a reference weight for $i$ and $e_n(\psi\circ F^{-1})=\Lambda_{c,i}(cg)$, we have $i\in S_c^{\mathrm M}(v)$. By symmetry, $S_c^{\mathrm M}(u)=S_c^{\mathrm M}(v)$.

Conversely, assume that $S_c^{\mathrm M}(u)=S_c^{\mathrm M}(v)$ for every integer $c\geq2$. Applying Corollary~\ref{cor:sat-multiplier} with $T=\{m\}$, we obtain $F_m\in\Bih(\C^n,0)$ such that $D_m u\simeq(D_m v)\circ F_m$. Hence $\mathscr L(D_mu)=\mathscr L(D_mv)$. By \eqref{eq:arc-invariants} and \eqref{eq:arc-demailly}, we have $0\leq\nu^{(\ell,k,j)}(w) -\nu^{(\ell,k,j)}(D_mw) \leq n/m$ for $w=u,v$. Thus $\|\mathscr L(u)-\mathscr L(v)\|_{\ell^\infty} \leq n/m$. Letting $m\to\infty$ gives \ref{item:arc-numbers}, which implies \ref{item:arc-level}.
\end{proof}

\subsection{Lelong saturation sets and Siu sets}\label{sec:siu-saturation}

We use the notation of Sections~\ref{sec:intro-saturation} and~\ref{sec:arc-lelong}. We denote by $\mathcal I_{E_a(u)}$ the vanishing ideal of $E_a(u)$ in $R_n$.

\begin{lemma}\label{lem:siu-arc}
Let $u$ be a psh germ and let $\gamma\colon(\C,0)\to(\C^n,0)$ be a holomorphic curve. Then
\begin{equation}\label{eq:siu-arc-limit}
 \frac1\ell\nu(u\circ\Phi_{[\gamma]_\ell},0)
 \searrow \liminf_{t\to0}\nu(u,\gamma(t))\qquad(\ell\to\infty),
\end{equation}
where the right-hand side is the generic value of $\nu(u,\gamma(t))$. For $0<a\leq\nu(u,0)$ we have
\begin{equation}\label{eq:siu-holomorphic-arc}
 [\gamma]_\ell\in Z_{\ell,a}(u)\ \text{for all }\ell\geq2
 \quad\Longleftrightarrow\quad
 f\circ\gamma\equiv0\ \text{for all }f\in\mathcal I_{E_a(u)}.
\end{equation}
\end{lemma}

\begin{proof}
We put $\ord_t(0)=+\infty$. For $0\ne f\in R_n$, Taylor expansion gives
\begin{equation}\label{eq:siu-taylor}
 \ord_0(f\circ\Phi_{[\gamma]_\ell})
 =\min_{\alpha\in\mathbb Z_{\geq0}^n}
 \bigl(\ord_t((\partial^\alpha f)\circ\gamma)+\ell|\alpha|\bigr).
\end{equation}
Indeed, by \eqref{eq:arc-equivariance} and the observation following it, we may use $\gamma$ as a representative of $[\gamma]_\ell$. In the expansion of $f(\gamma(t)+t^{\ell-1}z)$ the coefficient of $z^\alpha$ is $t^{(\ell-1)|\alpha|}(\partial^\alpha f)(\gamma(t))/\alpha!$. This gives \eqref{eq:siu-taylor}.

It follows that
\[
 \frac1\ell\nu((D_m u)\circ\Phi_{[\gamma]_\ell},0)
 \searrow\frac1m\min\{|\alpha|:f\in\mathcal J(mu),\ (\partial^\alpha f)\circ\gamma\not\equiv0\}.
\]
Indeed, after division by $\ell$ each finite term in \eqref{eq:siu-taylor} decreases to $|\alpha|$. By \eqref{eq:arc-demailly} the left-hand side converges as $m\to\infty$ uniformly in $\ell$, so the sequence for $u$ is also decreasing.

Fix $m$. By coherence, generators of $\mathcal J(mu)$ at $0$ generate the multiplier ideal sheaf of $mu$ near $0$. For general $t$ near $0$ the minimum on the right is their least order at $\gamma(t)$, hence is equal to $m\nu(D_mu,\gamma(t))$. Applying \eqref{eq:arc-demailly} to the zero jet at $z$ near $0$, we obtain
\[
 0\leq\nu(u,z)-\nu(D_mu,z)\leq n/m.
\]
Taking the lower limit along $\gamma$ and then letting $m\to\infty$, we obtain \eqref{eq:siu-arc-limit} (cf.~\cite[Lemma~3.1 and Remark~3.5]{JM14}). By Siu's theorem, the limit in \eqref{eq:siu-arc-limit} is at least $a$ if and only if $\gamma$ lies in $E_a(u)$. This proves \eqref{eq:siu-holomorphic-arc}.

It also follows from \eqref{eq:arc-demailly} and \eqref{eq:siu-taylor} that $\gamma$ lies in $E_a(u)$ if and only if
\[
 (\partial^\alpha f)\circ\gamma\equiv0,\qquad
 f\in\mathcal J(mu),\quad |\alpha|<ma-n,\quad m=1,2,\ldots .
\]
Indeed, if $b$ is the limit in \eqref{eq:siu-arc-limit}, the least order of the generators at a general point of the curve lies between $mb-n$ and $mb$. By analytic curve selection and the analytic Nullstellensatz, the ideal generated by these derivatives has radical $\mathcal I_{E_a(u)}$.
\end{proof}

\Needspace{10\baselineskip}
\begin{proposition}\label{prop:siu-orbit}
Let $u,v\in\PSH(\C^n,0)$. For fixed $\ell\geq2$ and $a\geq0$, the following conditions are equivalent.
\begin{enumerate}
\item\label{item:siu-sat} $\mathcal S^{\mathrm L}_{\ell,k}(u;a)=\mathcal S^{\mathrm L}_{\ell,k}(v;a)$ for every $k\geq1$.
\item\label{item:siu-tests} For all $k\geq1$ and $j\geq0$, $\nu^{(\ell,k,j)}(u)\geq a$ if and only if $\nu^{(\ell,k,j)}(v)\geq a$.
\item\label{item:siu-orbit} $Z_{\ell,a}(u)$ and $Z_{\ell,a}(v)$ belong to the same $G_\ell$-orbit.
\end{enumerate}
In particular,
\[
 \mathscr L(u)=\mathscr L(v)
 \quad\Longleftrightarrow\quad
 \mathcal S^{\mathrm L}_{m^2,k}(u;1/m)=\mathcal S^{\mathrm L}_{m^2,k}(v;1/m)
 \quad(m\geq2,\ k\geq1).
\]
\end{proposition}

\begin{proof}
By the proof of Corollary~\ref{cor:arc-lelong}, $\min_i\nu(u\circ\Phi_{\gamma_i},0)$ attains its supremum on each orbit and on $G_\ell W_{\ell,k,j}$. Hence by \eqref{eq:arc-equivariance},
\begin{equation}\label{eq:siu-orbits}
 \begin{aligned}
 \mathcal S^{\mathrm L}_{\ell,k}(u;a)&=G_\ell\bigl(Z_{\ell,a}(u)^k\bigr),\\
 \nu^{(\ell,k,j)}(u)\geq a
 &\quad\Longleftrightarrow\quad
 W_{\ell,k,j}\cap\mathcal S^{\mathrm L}_{\ell,k}(u;a)\ne\varnothing.
 \end{aligned}
\end{equation}
Thus \ref{item:siu-orbit} implies \ref{item:siu-sat} and \ref{item:siu-sat} implies \ref{item:siu-tests}. Conversely, \ref{item:siu-tests} gives
$\overline{\mathcal S^{\mathrm L}_{\ell,k}(u;a)}=\overline{\mathcal S^{\mathrm L}_{\ell,k}(v;a)}$ in the Euclidean topology for every $k$. The \hyperref[proof:arc-algebraic-orbit]{argument with evaluation functionals} in the proof of Corollary~\ref{cor:arc-lelong} gives \ref{item:siu-orbit}, since $Z_{\ell,a}(u)$ and $Z_{\ell,a}(v)$ are algebraic. The same proof shows that $\mathscr L(u)=\mathscr L(v)$ if and only if \ref{item:siu-tests} holds for $\ell=m^2$, $a=1/m$, $m\geq2$.
\end{proof}

\begin{proof}[Proof of Theorem~\ref{thm:siu-saturation}]
\leavevmode\phantomsection\label{proof:siu-saturation}%
Put $X=E_a(u)$, $Y=E_a(v)$, $I=\mathcal I_X$ and $J=\mathcal I_Y$. By Proposition~\ref{prop:siu-orbit}, for each $\ell\geq2$ we can choose $F_\ell\in\Bih(\C^n,0)$ carrying $Z_{\ell,a}(u)$ onto $Z_{\ell,a}(v)$ modulo $t^\ell$. For every integer $q\geq1$ and every holomorphic curve $\gamma$ through $0$,
\begin{equation}\label{eq:siu-reparam}
 \nu(u\circ\Phi_{[\gamma(t^q)]_{q\ell}},0)
 =q\,\nu(u\circ\Phi_{[\gamma]_\ell},0).
\end{equation}
This follows from \eqref{eq:siu-taylor} for $D_mu$ and then from \eqref{eq:arc-demailly} by letting $m\to\infty$.

We claim that there is $\beta>0$, independent of $\ell$, such that
\[
 [\gamma]_\ell\in Z_{\ell,a}(u)
 \quad\Longrightarrow\quad \ord_t(f\circ\gamma)\geq\beta\ell
 \quad(f\in I),
\]
and similarly for $v,J$. Indeed, by the proof of Lemma~\ref{lem:siu-arc}, the ideal generated by $\partial^\alpha f$, $f\in\mathcal J(mu)$, $|\alpha|<ma-n$, $m\geq1$, has radical $I$. It contains $I^p$ for some $p\geq1$. Select finitely many of the indicated derivatives generating this ideal by Weierstrass division. By \eqref{eq:arc-demailly} and \eqref{eq:siu-taylor}, their orders on $\gamma$ are at least $\ell(ma-n-|\alpha|)$. Take the minimum of the finitely many positive differences $ma-n-|\alpha|$ and divide by $p$, applying the estimate to $f^p$. If $I=(0)$ there is no restriction. Decreasing $\beta$ gives both assertions.

For a reduced analytic germ $X$ we claim that there are integers $D\geq1$, $d_0\geq0$ such that for every integer $s\geq1$ and every $f\in R_n$,
\begin{equation}\label{eq:siu-disc}
 \ord_t(f\circ\gamma)\geq D(s+d_0)\ \text{for all holomorphic curves in }(X,0)
 \quad\Longrightarrow\quad f\in I+\m^s .
\end{equation}
If $X=\{0\}$, take the constant curve. Otherwise, for each irreducible component $X_i$ choose a finite linear projection $\pi_i:X_i\to\C^{\dim X_i}$ of degree $q_i$ with $\pi_i^{-1}(0)=\{0\}$ (see \cite[Chapter~II, Theorem~4.19]{De12}). Put $D=\max_i q_i$. Fix $i$ and write $x=\pi_i(z)$, $z\in X_i$. Choose a linear coordinate $z_1$ separating the points of a general fiber. For regular values $x$ put
\[
 b_j(x)=\sum_{\pi_i(z)=x} f(z)z_1^j,\qquad
 M_{jk}(x)=\sum_{\pi_i(z)=x}z_1^{j+k}\qquad(0\leq j,k<q_i).
\]
These functions extend holomorphically across the exceptional set by local boundedness. Since $\det M$ is the square of the Vandermonde determinant of the values of $z_1$ on the fiber, $\det M\not\equiv0$. Put $b=(b_j)_{0\leq j<q_i}$. By interpolation and Cramer's rule we obtain, first on general fibers and then on $X_i$ by continuity,
\[
 \delta_i f=\sum_{j=0}^{q_i-1}\bigl((\operatorname{adj}(M)b)_j\circ\pi_i\bigr)\,z_1^j,
 \qquad\delta_i=(\det M)\circ\pi_i.
\]
Suppose that $\ord_t(f\circ\gamma)\geq Dl$ for all curves in $X$. On a general line $x=\tau\xi$ through $0$ the covering is unramified for small $\tau\ne0$. Each monodromy cycle has length $e\leq q_i$. After $\tau=t^e$ its sheets lift to bounded holomorphic curves extending across $0$ with value $0$. The sum over the cycle in $b_j$ has order at least $Dl$ in $t$ and is single valued in $\tau$, hence has order at least $\lceil Dl/e\rceil\geq l$ in $\tau$. Testing general lines gives $\ord_0(b_j)\geq l$.

Thus on $X_i$ the function $\delta_i f$ is the restriction of a holomorphic germ $f_i$ of order at least $l$. Let $(f_{ij})_j$ be a system of generators of $\mathcal I_{X_i}$. Then $(f_i)_i$ belongs to the image of the fixed matrix
\[
 (\widetilde f,(c_{ij})_{i,j})\longmapsto
       \Bigl(\delta_i\widetilde f+\sum_j f_{ij}c_{ij}\Bigr)_i.
\]
By Proposition~\ref{prop:linear-division} we can choose a preimage with $\ord_0(\widetilde f)\geq l-d_0$ for some integer $d_0\geq0$ independent of $f$ and $l$. Since $\delta_i(f-\widetilde f)=0$ on $X_i$ and $\delta_i$ does not vanish identically on $X_i$, we have $f-\widetilde f\in I$. Taking $l=s+d_0$ gives \eqref{eq:siu-disc}.

Choose $D,d_0$ in \eqref{eq:siu-disc} for both $X$ and $Y$. Let $d,s_0$ be given by Theorem~\ref{thm:finite-lift} for $I,J$. For any integer $r\geq2$ put $s=\max\{s_0,r+d\}$ and choose $\ell$ divisible by $2,\ldots,r$ such that $\beta\ell\geq D(s+d_0)$.

For every holomorphic curve $\gamma$ in $(X,0)$ we have $[\gamma]_\ell\in Z_{\ell,a}(u)$ by \eqref{eq:siu-holomorphic-arc}. Hence $[F_\ell\circ\gamma]_\ell\in Z_{\ell,a}(v)$ and $\ord_t(f\circ F_\ell\circ\gamma)\geq\beta\ell$ for every $f\in J$. By \eqref{eq:siu-disc}, we have $F_\ell^*J\subseteq I+\m^s$. Applying the same argument to $F_\ell^{-1}$, we obtain $(F_\ell^{-1})^*I\subseteq J+\m^s$. Hence
\[
 I+\m^s=F_\ell^*J+\m^s.
\]
By Theorem~\ref{thm:finite-lift} there exists $F\in\Bih(\C^n,0)$ such that
\[
 I=F^*J,\qquad F\equiv F_\ell\pmod{\m^{s-d}}.
\]
Hence $F(X)=Y$ and $F\equiv F_\ell\bmod\m^r$ since $s-d\geq r$. For $2\leq j\leq r$, by \eqref{eq:siu-reparam} we have
\[
 [\gamma]_j\in Z_{j,a}(u)
 \quad\Longleftrightarrow\quad
 [\gamma(t^{\ell/j})]_\ell\in Z_{\ell,a}(u),
\]
and similarly for $v$. Thus $F_\ell$ carries $Z_{j,a}(u)$ onto $Z_{j,a}(v)$ modulo $t^j$. Since $[F]_j=[F_\ell]_j$, for each integer $r\geq2$ we can choose $F$ such that $F(X)=Y$ and
\[
 \bigl\{[F\circ\gamma]_j:\gamma\in Z_{j,a}(u)\bigr\}=Z_{j,a}(v)
 \qquad(2\leq j\leq r).\qedhere
\]
\end{proof}

\Needspace{14\baselineskip}
\subsection{Analytic singularities and applications}\label{sec:analytic-consequences}

\begin{theorem}\label{thm:complete}
Let $\varphi,\psi$ be psh germs with analytic singularities at $0\in\C^n$. The following conditions are equivalent.
\begin{enumerate}
\item\label{item:analytic:1} $\varphi\sim_{Z_0}\psi$.
\item\label{item:analytic:2} $\mathscr M(\varphi)=\mathscr M(\psi)$.
\item\label{item:analytic:3} $\varphi\simeq\psi\circ F$ for some $F\in\Bih(\C^n,0)$.
\end{enumerate}
\end{theorem}

\begin{proof}
The implication \ref{item:analytic:3} $\Rightarrow$ \ref{item:analytic:1} follows by taking $h=-c$ with $c>0$ sufficiently large, and \ref{item:analytic:1} $\Rightarrow$ \ref{item:analytic:2} follows from Theorem~\ref{thm:rho}.

Assume \ref{item:analytic:2}. By Theorem~\ref{siq0:classification}, $\rho(\varphi,\psi)=0$. Choose $F_j\in\Bih(\C^n,0)$ such that $\delta(\varphi,\psi\circ F_j)\to0$. Let $I,J$ be nonzero ideals of $R_n$ defining the analytic singularities of $\varphi,\psi$, respectively. Let $\pi\colon X\to U$ be a simultaneous log resolution of $I,J$ (see \cite{AHV18} and \cite[Theorem~1.10 and Section~13, p.~299]{BM97}).

For every prime component $E$ of the divisor of $I\OO_X$ meeting $\pi^{-1}(0)$, by \eqref{eq:divisorial-distance-bound} we have
\[
 |\nu_E(\varphi)-\nu_E(\psi\circ F_j)|
 \leq\kappa_E\delta(\varphi,\psi\circ F_j)\longrightarrow0.
\]
Since $\psi$ has analytic singularities, the numbers $\nu_E(\psi\circ F_j)$ belong to a fixed discrete set (a positive multiple of $\mathbb Z_{\geq0}$). As there are only finitely many such $E$, we have $\nu_E(\psi\circ F_j)=\nu_E(\varphi)$ for all these $E$ and all sufficiently large $j$. Hence $\psi\circ F_j\leq\varphi+O(1)$ by Lemma~\ref{lem:analytic-domination}. Since $\delta(\psi,\varphi\circ F_j^{-1})=\delta(\varphi,\psi\circ F_j)$, the same argument applied to $J\OO_X$ gives $\varphi\circ F_j^{-1}\leq\psi+O(1)$ for all sufficiently large $j$. This proves \ref{item:analytic:3}.
\end{proof}

\Needspace{7\baselineskip}
\begin{corollary}\label{cor:rho-analytic}
Let $u,v$ be psh germs with analytic singularities. Then
\[
 \rho(u,v)=0\Longleftrightarrow u\sim_{Z_0}v.
\]
In particular, $\rho$ is a distance on the set of $Z_0$-classes of psh germs with analytic singularities.
\end{corollary}

\begin{proof}
This follows from Theorems~\ref{thm:rho} and \ref{thm:complete}.
\end{proof}

\begin{theorem}\label{thm:ideal}
Let $I,J$ be ideals of $R_n$. The following conditions are equivalent.
\begin{enumerate}
\item\label{item:ideal:1} $\cl{I}=F^*\cl{J}$ for some $F\in\Bih(\C^n,0)$.
\item\label{item:ideal:2} For every integer $\ell\geq2$ and all admissible $k,j$,
\[
 e^{(\ell,k,j)}(\varphi_{I})=e^{(\ell,k,j)}(\varphi_{J}).
\]
\end{enumerate}
If $I,J$ are proper, we may replace \ref{item:ideal:2} by either of the equalities
\[
 \epsilon^{\mathrm M}(I)=\epsilon^{\mathrm M}(J),\qquad
 \epsilon^{\mathrm L}(I)=\epsilon^{\mathrm L}(J),
\]
with the notation of Section~\ref{sec:intro-spaces}. If $I,J$ are nonzero, we may also replace \ref{item:ideal:2} by $\mathscr L(\varphi_{I})=\mathscr L(\varphi_{J})$.
\end{theorem}

\begin{proof}
Assume \ref{item:ideal:1}. Since $\cl{(0)}=(0)$ in $R_n$, if one of the ideals is zero, so is the other. In this case \ref{item:ideal:2} follows from \eqref{eq:idealE} and \eqref{eq:idealLambda}. Otherwise $\varphi_{I}\simeq\varphi_{J}\circ F$ by \eqref{eq:idealweight}, and Theorem~\ref{thm:invariance} gives \ref{item:ideal:2}.

Conversely, assume \ref{item:ideal:2}. Taking $k=j=0$, we get $e^{(\ell)}(\varphi_{I})=e^{(\ell)}(\varphi_{J})$ for every $\ell\geq2$. For the zero ideal we use \eqref{eq:idealE} and \eqref{eq:idealLambda}. The radial masses vanish for the unit ideal and are positive for every proper ideal. Thus either $I=J=R_n$ or both ideals are proper. In the latter case \ref{item:ideal:2} gives $\epsilon^{\mathrm M}(I)=\epsilon^{\mathrm M}(J)$.

Suppose now that $I,J$ are proper and that $\epsilon^{\mathrm M}(I)=\epsilon^{\mathrm M}(J)$. For each $\ell\geq2$, by Proposition~\ref{prop:recover-K}, $K_\ell(I)$ and $K_\ell(J)$ belong to the same $G_\ell$-orbit. Lifting the substitution to $F_\ell\in\Bih(\C^n,0)$ and taking inverse images under $R_n\to A_\ell$, we obtain
\[
 \cl{I+\m^\ell}=F_\ell^*\cl{J+\m^\ell}.
\]
If $I=(0)$, then $J\subseteq\m^\ell$ for every $\ell\geq2$ since $\cl{\m^\ell}=\m^\ell$ by \eqref{eq:idealweight}. Thus $J=(0)$. By symmetry, we may assume that both ideals are nonzero.

By \eqref{eq:idealweight} and \eqref{eq:sum}, we have
\[
 \max(\varphi_{I},\ell g)
 \simeq\max(\varphi_{J},\ell g)\circ F_\ell.
\]
Hence Theorem~\ref{thm:invariance} gives $\mathscr M(\max(\varphi_{I},\ell g)) =\mathscr M(\max(\varphi_{J},\ell g))$. By \eqref{eq:E} and \eqref{eq:Lambda}, for every psh germ $u$ we have
\[
\begin{aligned}
 e^{(a)}(\max(u,\ell g))&=e^{(a)}(u)
 &&\text{if }\ell\geq a,\\
 e^{(m,k,j)}(b\max(u,\ell g))&=e^{(m,k,j)}(bu)
 &&\text{if }b\ell\geq m.
\end{aligned}
\]
Taking $\ell$ sufficiently large for each invariant, we obtain $\mathscr M(\varphi_{I}) =\mathscr M(\varphi_{J})$. By Theorem~\ref{thm:complete}, there exists $F\in\Bih(\C^n,0)$ such that $\varphi_{I}\simeq\varphi_{J}\circ F$. Now \ref{item:ideal:1} follows from \eqref{eq:idealweight}.

For nonzero ideals, the assertion concerning $\mathscr L$ follows from Theorems~\ref{intro:B} and~\ref{thm:complete} and \eqref{eq:idealweight}.

It remains to consider $\epsilon^{\mathrm L}$. For every proper ideal $K$ and every integer $m\geq2$, we have
\[
 Z_{m,1}(\varphi_{K+\m^m})
 =\{\gamma\in J_m:\ord_t(f\circ\gamma)\geq m\ \text{for every }f\in K\}.
\]
Indeed, since $t^{m-1}z$ has order $m$, we have $f\circ\Phi_\gamma(t,z)\equiv f(\gamma(t))\bmod(t,z)^m$, and the condition on the right holds for every $f\in\m^m$. For $K\ne(0)$ we therefore have $Z_{m,1}(\varphi_{K+\m^m})=Z_{m,1}(\varphi_K)$. By Proposition~\ref{prop:siu-orbit} we may omit $\m^m$ in the definition of $\epsilon^{\mathrm L}_{m,k,j}(K)$. Hence, if $I,J$ are nonzero, \ref{item:ideal:1} implies $\epsilon^{\mathrm L}(I)=\epsilon^{\mathrm L}(J)$ by \eqref{eq:idealweight} and the biholomorphic invariance of $\nu^{(m,k,j)}$. The assertion is clear for $I=J=(0)$.

Conversely, suppose that $\epsilon^{\mathrm L}(I)=\epsilon^{\mathrm L}(J)$. By Proposition~\ref{prop:siu-orbit}, for every $m\geq2$ the sets
\[
 Z_{m,1}(\varphi_{I+\m^m}),\qquad Z_{m,1}(\varphi_{J+\m^m})
\]
belong to the same $G_m$-orbit. If $I=(0)$, both sets coincide with $J_m$ for every $m$. Taking $\gamma(t)=tx$ for $x\in\C^n$, we obtain $\ord_0(f)\geq m$ for all $f\in J$ and all $m\geq2$. Thus $J=(0)$.

\Needspace{8\baselineskip}
By symmetry we may assume that $I,J$ are nonzero. Let $\pi\colon J_{m^2}\to J_m$ be the truncation map. For $K=I,J$ we have
\[
 Z_{m^2,1/m}(\varphi_K)=\pi^{-1}\bigl(Z_{m,1}(\varphi_K)\bigr),
\]
since both sets are defined by the conditions $\ord_t(f\circ\gamma)\geq m$, $f\in K$. Choose $F_m\in\Bih(\C^n,0)$ carrying $Z_{m,1}(\varphi_I)$ onto $Z_{m,1}(\varphi_J)$. Since $\pi([F_m\circ\gamma]_{m^2})=[F_m\circ\pi(\gamma)]_m$, the same $F_m$ carries $Z_{m^2,1/m}(\varphi_I)$ onto $Z_{m^2,1/m}(\varphi_J)$. As this holds for every $m\geq2$, Proposition~\ref{prop:siu-orbit} gives $\mathscr L(\varphi_I)=\mathscr L(\varphi_J)$ and hence \ref{item:ideal:1}.
\end{proof}

By Nakayama's lemma, a germ of embedding dimension zero is a reduced point. Let $(X,x)$ and $(Y,y)$ be complex space germs of the same embedding dimension $n\geq1$ and let $I,J\subseteq\m^2$ be their defining ideals in minimal embeddings in $(\C^n,0)$ (see Section~\ref{sec:intro-spaces}).

An isomorphism of the two germs induces an isomorphism $R_n/J\to R_n/I$. Lifting the images of the coordinate classes, we obtain a holomorphic germ $G\colon(\C^n,0)\to(\C^n,0)$. Since $I,J\subseteq\m^2$, the isomorphism of the cotangent spaces implies that $DG(0)$ is invertible. Hence $G\in\Bih(\C^n,0)$ and $I=G^*J$. The converse is clear.

\begin{proof}[Proof of Corollary~\ref{intro:corA}]
\leavevmode\phantomsection\label{proof:corA}%
By the preceding observation and Theorem~\ref{thm:ideal}, both systems are invariant under isomorphisms and independent of the minimal embedding.

Conversely, if either system takes the same value on the two germs, their embedding dimensions coincide and Theorem~\ref{thm:ideal} gives $\cl I=G^*\cl J$ for some $G\in\Bih(\C^n,0)$. Since $I,J$ are radical, they are integrally closed. Hence $I=G^*J$.
\end{proof}

\Needspace{10\baselineskip}
\begin{proof}[Proof of Corollary~\ref{intro:nonred}]
\leavevmode\phantomsection\label{proof:nonred}%
We may assume that $n\geq1$. By the preceding observation, $k$ is invariant under isomorphisms. For $k=0$ the germ is smooth. For $k=1$ the assertion follows from Theorem~\ref{thm:ideal}, since every principal ideal of $R_n$ is integrally closed.

Let $k\geq2$ and $m\geq1$. If $f\in\overline{K_I^m}$, then by the analytic criterion for integral dependence,
\[
 |f(z,y)|\leq c|f_I(z,y)|^m\|y\|^m
\]
near the origin. By the Riemann extension theorem, $f/f_I^m$ extends holomorphically across $\{f_I=0\}$. Expanding in powers of $y$, we obtain $f/f_I^m\in(y_1,\ldots,y_k)^m$. Hence $f\in K_I^m$.

Suppose that $I=G^*J$. Then
\[
 f_J(G(z),y)=f_I(z,A(z)^{\mathrm T}y)
\]
for some holomorphic matrix $A$. Since the two systems of generators of $I$ induce bases of $I/\m I$, we have $\det A(0)\ne0$. Thus the biholomorphism
\[
 (z,y)\longmapsto
 \bigl(G(z),(A(z)^{-1})^{\mathrm T}y\bigr)
\]
pulls $K_J$ back to $K_I$. Taking $G=\mathrm{id}$ gives the independence of the choice of minimal generators.

Conversely, suppose that $K_I=F^*K_J$ for some $F\in\Bih(\C^{n+k},0)$. Put $D=\{y=0\}$. Outside $D\cup F^{-1}(D)$, the functions $f_I$ and $f_J\circ F$ generate the same principal ideal. Thus the quotient $f_I/(f_J\circ F)$ and its reciprocal are holomorphic there. Since $D\cup F^{-1}(D)$ has codimension $k\geq2$, both extend holomorphically across this set by Hartogs' theorem. Their product is identically one, so $f_I$ and $f_J\circ F$ differ by a unit near $0$. Hence
\[
 (y_1,\ldots,y_k)=F^*(y_1,\ldots,y_k),
\]
and therefore $F(D)=D$.

The partial derivatives of $f_I$ restricted to $D$ generate $I$. Since $f_I$ vanishes on $D$ and differs from $f_J\circ F$ by a unit, the partial derivatives of $f_J\circ F$ restricted to $D$ also generate $I$. By the chain rule and the invertibility of $DF(z,0)$, these generate $(F|_D)^*J$. Thus $I=(F|_D)^*J$.

Since $K_I$ and $K_J$ are integrally closed, the assertion now follows from Theorem~\ref{thm:ideal}.
\end{proof}

\clearpage
\phantomsection 
\bigskip
\noindent\begin{minipage}{\linewidth}
\small {\normalfont PHAM HOANG HIEP}\\ Institute for Artificial Intelligence\\ University of Engineering and Technology\\ Vietnam National University, Hanoi, Vietnam\\ \textit{E-mail address:}\enspace \href{mailto:phhiepvn@vnu.edu.vn}{\texttt{phhiepvn@vnu.edu.vn}}
\end{minipage}
\end{document}